\documentclass{article}
\RequirePackage[OT1]{fontenc}
\RequirePackage{amsthm,amsmath,amssymb,subcaption,graphicx,epstopdf,enumerate,lmodern}
\usepackage[space]{grffile}
\usepackage{textcomp}
\RequirePackage[shortlabels]{enumitem}
\RequirePackage{natbib}
\RequirePackage[colorlinks,citecolor=blue,urlcolor=blue]{hyperref}
\RequirePackage{diagbox}
\usepackage{bm,color,fancyvrb,xcolor,mathtools}
\usepackage{amscd}
\usepackage{mathrsfs}
\usepackage{bbm}

\def\eps{\varepsilon}
\font\tencmmib=cmmib10 \skewchar\tencmmib '60
\newfam\cmmibfam
\textfont\cmmibfam=\tencmmib

\def\lessim{\ \lower4pt\hbox{$
		\buildrel{\displaystyle <}\over\sim$}\ }
\def\gessim{\ \lower4pt\hbox{$\buildrel{\displaystyle >}
		\over\sim$}\ }

\usepackage{algorithm,algorithmicx}
\usepackage[noend]{algpseudocode}
\usepackage{tensor}
\usepackage{booktabs,array,placeins,needspace}
\newenvironment{resultblock}{\par\medskip\noindent\begin{minipage}{\linewidth}}{\end{minipage}\par\medskip}
\usepackage{verbatim}

\newtheorem{theorem}{Theorem}[section]
\newtheorem{proposition}[theorem]{Proposition}
\newtheorem{lemma}[theorem]{Lemma}

\newtheorem{definition}[theorem]{Definition}
\newtheorem{corollary}[theorem]{Corollary}
\newtheorem{remark}{Remark}[section]
\newtheorem{assumption}{Assumption}

\DeclarePairedDelimiter\ceil{\lceil}{\rceil}
\DeclarePairedDelimiter\floor{\lfloor}{\rfloor}
\DeclarePairedDelimiter{\norm}{\lVert}{\rVert}

\usepackage{multirow,verbatim}

\providecommand{\norm}[1]{\left\lVert#1\right\rVert}
\renewcommand{\hat}{\widehat}
\renewcommand{\tilde}{\widetilde}

\renewcommand{\hat}{\widehat}

\newcommand{\bfm}[1]{\ensuremath{\mathbf{#1}}}

\newcommand\numberthis{\addtocounter{equation}{1}\tag{\theequation}}

\def\bb{\bfm b}

     \def\EE{\mathbb{E}}

     \def\II{\mathbb{I}}

     \def\PP{\mathbb{P}}
     
     \def\RR{\mathbb{R}}
     \def\SS{\mathbb{S}}

\def\bw{\bfm w}     
     
   \def\bY{\bfm Y}  
   \def\bZ{\bfm Z}

 \def\cB{{\cal  B}}

 \def\cE{{\cal  E}}

 \def\cS{{\cal  S}}

\newcommand{\bfsym}[1]{\ensuremath{\boldsymbol{#1}}}

\def\bbeta{\bfsym \beta}

\def\bnu{\bfsym {\nu}}

             \def\bSigma{\bfsym \Sigma}

\DeclareMathOperator{\Cov}{Cov}

\DeclareMathOperator{\E}{E}

\DeclareMathOperator{\sgn}{sgn}

\DeclareMathOperator{\Var}{Var}

\DeclareMathOperator{\tr}{tr}

\def\eps{\varepsilon}

\def\wh{\widehat}

\newcommand{\vertiii}[1]{{\left\vert\kern-0.25ex\left\vert\kern-0.25ex\left\vert #1 
		\right\vert\kern-0.25ex\right\vert\kern-0.25ex\right\vert}}

\newcommand{\R}{\mathbb{R}}
\def\P{\mathbb{P}}
\def\E{\mathbb{E}}

\def\Law{\mathcal{L}}

\title{Interaction and Minimax Rates in Differentially Private Vertical Federated Linear Regression}
\author{Arnab Auddy\thanks{Department of Statistics, The Ohio State University, Columbus, OH 43210, USA} \quad T. Tony Cai\thanks{Department of Statistics and Data Science, The Wharton School, University of Pennsylvania, Philadelphia, PA 19104, USA} \quad Abhinav Chakraborty\thanks{Department of Statistics, Columbia University, New York, NY 10027, USA}}

\begin{document}
	
	\date{}
	
	\maketitle	 
	
	\vspace{-20pt}
	\begin{abstract}
		We study vertical federated linear regression in which one server holds the response and a covariate block, while a second server holds complementary covariates for the same individuals. We develop estimators and minimax risk bounds under record-level differential privacy, allowing the servers to have different block dimensions and privacy budgets. The estimators release only the cross-block moments needed for gradient updates, avoiding estimation of the full cross-covariance matrix. We compare non-interactive and two-message interactive protocols that use a fresh sample block in each round. For non-interactive protocols, the upper and lower bounds match up to logarithmic factors at every sample size. For interactive protocols, we give upper bounds valid at every sample size and identify the dimensions, budgets, and sample sizes for which the bounds also match up to logarithmic factors. With balanced dimensions and budgets, interaction reduces the leading dimension dependence from quadratic to linear and can permit consistent estimation where non-interactive protocols cannot. Simulations and an NHANES blood-pressure benchmark illustrate the methods and the effects of unequal privacy budgets.
	\end{abstract}

	\section{Introduction}

	Many scientific questions depend on bringing together measurements collected for different purposes. A study of blood pressure, for example, may draw on clinical measurements, medication histories, and information about patients' activities and living conditions. Linking records for the same people allows researchers to examine how these factors relate to blood pressure. When different institutions hold these measurements, a joint analysis depends on what they can share while protecting individual records. This is the regime of \emph{vertically federated} learning, where the data are partitioned by feature rather than by sample~\citep{yang2019federated, liu2024vertical}. This scenario arises in numerous practical applications, including integrated health analytics, credit-loss prediction, and cross domain public policy programs.

We consider the above problem with privacy constraints, which arises naturally due to the sensitive nature of the data. Each data location (or server) observes only a subset of all available features and prohibits direct pooling of features across individuals, and can only release differentially private messages \citep{dwork2014algorithmic}, summaries that limit what an adversary can infer about any individual. We ask how much accuracy can improve when one institution uses the other's message to decide what to compute from its own measurements on that same group of individuals. While estimation and prediction algorithms exist in such settings, (see, e.g., asynchronous gradient methods for VFL \citep{chen2020vafl} and privacy-preserving tree models \citep{wu2020privacy}), understanding the statistical cost of this cooperation, and optimizing the nature of communication across servers, are not completely understood. This motivates the current work.
	
	\subsection{Problem Formulation}\label{sec:intro-problem}
	
	We observe $n$ aligned, independent triples $(Y_i,X_i,Z_i)$. Server~1 holds $(Y_i,X_i)_{i=1}^n$, with $X_i\in\mathbb R^{d_X}$, and Server~2 holds $(Z_i)_{i=1}^n$, with $Z_i\in\mathbb R^{d_Z}$. We assume that the response $Y$ is generated from a linear model in $(X,Z)$ as
	\begin{equation}\label{eq:intro-model}
	Y_i=X_i^\top\bbeta_X+Z_i^\top\bbeta_Z+\xi_i,
	\qquad i=1,\ldots,n,
	\end{equation}
	where the regression coefficient $\bbeta=(\bbeta_X^\top,\bbeta_Z^\top)^\top$ is our estimand. Both covariates are centered and sub-Gaussian, their joint covariance $\Sigma=\Var((X^\top,Z^\top)^\top)$ has eigenvalues bounded above and away from zero, and the independent noise $\xi$ is centered and sub-Gaussian with variance bounded above and away from zero. 
	
	We consider linear regression methods under differential privacy requirements for each server. A central question is whether the servers should \emph{interact}, that is, whether one server can base its private message on the transcript from the other server. We study two protocol classes that differ based on the permissibility of interaction. We consider sample-splitting versions of each protocol, where the dataset is split into disjoint blocks and each round of an iterative algorithm uses a fresh block of samples.
	\begin{itemize}
		\item \textbf{Non-interactive (NI):} each server releases private summaries based on its own observations in the current block and the past transcript, without using the other server's message from the current block.
		
		\item \textbf{Interactive (INT):} servers communicate sequentially and adaptively: each server can condition its message on what the other has already sent, with the communication order within each round chosen adaptively.
	\end{itemize}
	\noindent We use iterative estimation methods under both the non-interactive and interactive protocols. Each algorithm first divides the $n$ observations into disjoint blocks, and uses a new block in every iteration. Section~\ref{sec:protocols} defines both of the above protocols and their privacy requirements precisely.
		
	For $\mathsf A\in\{\mathrm{NI},\mathrm{INT}\}$, let $\mathcal E_{\mathsf A}$ be the estimators generated by the corresponding protocol class. Let $\mathcal P$ be the distribution class defined in Section~\ref{sec:protocols}; it includes both non-Gaussian sub-Gaussian laws for the upper bounds and a Gaussian subfamily for the lower bounds. We study the minimax squared $\ell_2$ risk
	\[
	R_{\mathsf A}
	=
	\inf_{\widehat\bbeta\in\mathcal E_{\mathsf A}}
	\sup_{P\in\mathcal P}
	\mathbb E_P\|\widehat\bbeta-\bbeta(P)\|_2^2.
	\]
	The goal is to determine $R_{\mathrm{NI}}$ and $R_{\mathrm{INT}}$, construct procedures that attain them, and identify when interaction produces a genuine statistical advantage.

	\subsection{Our Contributions}

\paragraph{Minimax rates and the value of interaction.}
We establish matching upper and lower bounds, up to logarithmic factors,
for non-interactive protocols. For two-message interactive protocols, Theorem~\ref{prop:rate-synthesis} identifies regimes with matching lower and upper bounds. For illustration, the equal-budget case makes the separation clear. We write $\asymp_{\log}$ for equivalence up to factors polylogarithmic in $n$ and $1/\delta$. If $d_X\asymp d_Z\asymp d$ and both servers use $(\eps,\delta)$, then
\begin{equation}\label{eq:intro-equal-rates}
R_{\rm NI}\asymp_{\log}\left(1\wedge\frac{d^2}{n\eps^2}\right),
\qquad
R_{\rm INT}\asymp_{\log}
\left( 1\wedge
\frac{d}{n\eps^2}\right).
\end{equation}
For the general cases of unequal dimensions and privacy budgets, estimation error bounds and corresponding minimax lower bounds for each protocol are given in Theorems~\ref{prop:rate-synthesis} and \ref{th:int-general}.

\paragraph{Nearly minimax optimal algorithms.} The upper bounds behind our minimax rates are achieved by specific algorithms tuned to the non-interactive and interactive classes. 

\begin{enumerate}[(a)]
	\item \noindent\textbf{Non-interactive:} We provide Algorithm~\ref{alg:lin-reg-gd-non-int} which is a multi-step private gradient descent estimator. Using fresh sample blocks at each iteration, this algorithm belongs to the non-interactive class, since for each server, the messages in every iteration only uses their own features in the current block, and the already privatized estimates from the previous rounds, but not the counterpart features from the other server's current block. Theorem~\ref{th:up-bd-ni-grad} bounds the estimation error of this algorithm.

	\item\noindent\textbf{Interactive:} We develop private gradient descent algorithms that allow servers to exchange information about their current sample block within each iteration. The choice of communication order depends on the servers' privacy budgets and feature dimensions. When the budgets are comparable relative to the dimensions, we use Algorithm~\ref{alg:lin-reg-gd} which alternates the server that speaks first. When one server faces a substantially tighter privacy constraint, we switch to Algorithms~\ref{alg:lin-reg-gd-asym} and \ref{alg:lin-reg-gd-asym-2}, which let that server respond after receiving a message from the other. We specify estimation error bounds for these algorithms in Theorems~\ref{th:up-bd-int-grad} and \ref{th:up-bd-int-grad-asym}.
\end{enumerate}

\paragraph{Lower bounds and the role of unknown cross-covariance.}
We establish minimax lower bounds that explain the statistical advantage of interaction. Without interaction, each server must summarize its current data block without seeing the other server's message. Interaction allows the responding server to combine a received private message with its own records, revealing cross-block relationships more efficiently. Establishing a fundamental separation requires going beyond arguments for horizontal federation with independent observations across servers. The servers hold dependent measurements of the same individuals, and information about the regression coefficients can reside entirely in this dependence, even when the separate data distributions reveal nothing about those coefficients. We bound how much information each protocol can reveal about these cross-server dependencies, even when messages adapt across rounds. These arguments yield distinct lower bounds for the two protocol classes; see Section~\ref{sec:lower-bounds-main}.

\paragraph{Experiments on simulated and real data.} We verify our theoretical results on extensive simulated data experiments in Section~\ref{sec:simul}, where we examine sample size, privacy budgets, block dimensions, and the difference between the non-interactive and interactive protocol classes. We apply our vertically federated regression methods in a vertically partitioned NHANES blood-pressure analysis. All results, scope, and reproducibility details of our experiment are stated in Section~\ref{sec:nhanes-application}.

	\subsection{Related Work}\label{sec:related}

\paragraph{Vertical federated learning.}
The concept of vertical federated learning was formalized by
\citet{yang2019federated}, and comprehensive surveys of its algorithmic and systems landscape appear in \citet{liu2024vertical} and \citet{wei2022vertical};
see also \citet{kairouz2021advances} for a broad treatment of the federated learning problem.  The specific task of fitting a linear model across vertically partitioned, privacy-sensitive data has been studied from an
applied cryptographic perspective by \citet{gascon2017privacy} and \citet{hardy2017private}, using secure multi-party computation and homomorphic encryption respectively.  Further algorithmic work from optimizational and computational perspectives include asynchronous gradient methods for VFL \citep{chen2020vafl}, privacy-preserving generalized linear models in \cite{wang2020hybrid}, as well as tree models in \cite{wu2020privacy}. Differentially private block co-ordinate descent methods for VFL have been considered in \cite{de2022differentially}. The present paper complements this line of work by establishing minimax risk bounds and constructing estimators that attain them, up to logarithmic factors, in the identified regimes. We note that the problem of determining the minimax rates under VFL has been previously considered in the framework of local privacy in \cite{amorino2023minimax}, and in the context of correlation estimation in \cite{chakraborty2025when}. In the current work, we use the practical framework of server-wise record level privacy under vertical federation, while allowing the regression covariates to be large-dimensional.

\paragraph{Differential privacy and statistical estimation.}
Differential privacy was introduced by \citet{dwork2014algorithmic}, who also
established the basic composition and post-processing properties we use
throughout.  The minimax theory of private estimation is well developed in
the centralized setting: \citet{smith2011privacy} gave the first optimal
convergence rates for private parametric estimation, and subsequent work has
extended these results to high-dimensional distributions
\citep{kamath2019privately}, mean and covariance estimation
\citep{biswas2020coinpress}, private PCA \citep{dwork2014analyze}, and private
empirical risk minimisation \citep{bassily2014private}.  The connection between
Fisher information and local differential privacy that underlies our lower
bounds is developed in \citet{barnes2020fisher}.

\paragraph{Federated learning with differential privacy: statistical theory.}
Minimax-optimal rates for federated learning under heterogeneous privacy
constraints have been studied in the horizontal setting by
\citet{cai2024optimalnpr} for nonparametric regression and by
\citet{zhang2024dpfederated} for linear models.  The behaviour under
communication constraints without explicit privacy is studied in
\citet{szabo2022distributed} and \citet{szabo2023optimal}.  Performance under
differential privacy with algorithms and convergence guarantees appears in
\citet{wei2020federated}.  Related problems such as federated hypothesis
testing and classification under DP are treated in \citet{cai2024federated}
and \citet{auddy2024minimax}.

\paragraph{Interactive versus non-interactive protocols.}
The value of interaction in distributed inference is a recurring theme. \citet{chakraborty2025when} is the most directly related work: they show that
for the two-server problem of estimating the correlation between a pair of variables, interaction strictly improves the minimax rate only when the two servers have \emph{different} privacy budgets. For vector-valued covariates considered in this paper, the two minimax risks can differ by a growing factor even at equal budgets. We extend the transcript Fisher-information argument of \citet{chakraborty2025when} to vector-valued regression, multiple fresh blocks, and adaptive speaking order. The reductions in Section~\ref{sec:lower-bounds-main} also account for the unknown cross-covariance. For related communication bounds without privacy constraints, see \citet{hadar2019communication}.

\subsection{Organization}
The remainder of the paper is organized as follows. Section~\ref{sec:protocols} defines the statistical model and the two protocol classes formally.  Section~\ref{sec:main-results} gives the risk bounds and explains when they match. Sections~\ref{sec:non-int} and~\ref{sec:int} then present the non-interactive and interactive algorithms and their upper bounds. Section~\ref{sec:lower-bounds-main} explains the main ideas behind the lower bounds. Sections~\ref{sec:simul} and~\ref{sec:nhanes-application} present simulations and the NHANES benchmark. We conclude the main paper with a discussion in Section~\ref{sec:discussion}. All proofs and implementation details are given in the supplement.

\section{Problem Setup}\label{sec:protocols}
We first specify the distribution class, then the information and privacy constraints that define an admissible estimator. Server~1 holds the response $Y$ and the covariate block $X$, and Server~2 holds the covariate block $Z$ for the same individuals. The observations are $n$ independent, identically distributed triples $(X_i,Z_i,Y_i)$ with $X_i\in\RR^{d_X}$, $Z_i\in\RR^{d_Z}$, and $Y_i\in\RR$, satisfying
\begin{equation}\label{eq:gaussian-lb-model}
Y_i=X_i^\top\bbeta_X+Z_i^\top\bbeta_Z+\xi_i,
\qquad
\EE 
\begin{pmatrix}
X_i\\ Z_i
\end{pmatrix}
=\mathbf{0},\,\,
\Var		\begin{pmatrix}
X_i\\ Z_i
\end{pmatrix}
=\Sigma,
\qquad
\EE(\xi_i)=0,\,\,
\Var(\xi_i)=\sigma^2,
\end{equation}
where $\xi_i$ is independent of $(X_i,Z_i)$ for each $i$. The following assumption fixes the distributional and parameter scales.

\begin{assumption}\label{assum:params} We make the following assumptions:
	\begin{enumerate}
		\item (Vertical federation)   \emph{Server~1} holds $(Y_i,X_i)_{i=1}^n$ with $X_i\in\RR^{d_X}$, \emph{Server~2} holds $(Z_i)_{i=1}^n$ with $Z_i\in\RR^{d_Z}$.
		
		\item (Covariate scale) Let us write $D:=d_X+d_Z$ and define the covariance class
		\begin{equation}\label{assn:covariate-scaling-a1}
		\cS_{XZ}
		:=
		\left\{
		\Sigma\in\RR^{D\times D}_{\rm sym}:
		c_1\II_D \preceq \Sigma \preceq c_2\II_D
		\right\},
		\end{equation}
		where $0<c_1< 1< c_2<\infty$ are fixed constants and $\Sigma\in \cS_{XZ}$ may have arbitrary nonzero cross-covariance.
		
		\item (Parameter scale) The true coefficients $\bbeta_X,\bbeta_Z$ belong to the parameter class
		\begin{equation}\label{eq:beta-parameter-class}
		\cB_{XZ}
		:=
		\left\{
		(\bbeta_X,\bbeta_Z)\in\RR^{d_X}\times\RR^{d_Z}:
		\|\bbeta_X\|_2\le 1,\ 
		\|\bbeta_Z\|_2\le 1
		\right\}.
		\end{equation}
		
		\item (Sub-Gaussian tails) The covariates and noise in \eqref{eq:gaussian-lb-model} satisfy, for constants
		$K_X,K_Z,K_{\xi}\ge \sqrt{8/3}$, and $\sigma_{\min},\sigma_{\max}>0$ that,
		\[
		\bigl\|\langle X,u\rangle\bigr\|_{\psi_2}\le K_X \ \ \forall\,\|u\|_2=1,
		\quad
		\bigl\|\langle Z,v\rangle\bigr\|_{\psi_2}\le K_Z \ \ \forall\,\|v\|_2=1,
		\quad
		\|\xi\|_{\psi_2}\le K_{\xi}\sigma ,
		\quad 
		\sigma_{\min}\le\sigma\le\sigma_{\max}
		\]
		where $\|W\|_{\psi_2}=\inf\{t>0:\E\exp(W^2/t^2)\le2\}$ is the sub-Gaussian norm. 
		
	\end{enumerate}
	
\end{assumption}
Let $\mathcal P$ be the class of sample laws satisfying
\eqref{eq:gaussian-lb-model} and Assumption~\ref{assum:params},
and let $\bbeta(P)$ denote the regression coefficient under $P$.
The unit radii in \eqref{eq:beta-parameter-class} fix the scale
of the coefficient class. By rescaling, one could equivalently work with any other fixed constant radius.

The covariate scaling above includes $c_1<1<c_2$, so both the independent subfamily and the covariance-encoded local subfamilies used in the lower-bound proofs lie inside $\cS_{XZ}$. We write $P_{\bbeta,\Sigma}$ for the joint law of $\{(x_i,z_i,y_i):1\le i\le n\}$ under \eqref{eq:gaussian-lb-model} with parameter $\bbeta=(\bbeta_X^\top\,\bbeta_Z^\top)^\top$ and covariance matrix $\Sigma$. The lower bounds are minimax over $\mathcal P$. The supremum
ranges jointly over the regression coefficient and the unknown
covariance. In particular, in the covariance-encoded submodel,
$\Sigma$ varies with $\bbeta_X$.

In both classes the block partition is fixed independently of the data and is common to the two servers. We use public randomness $R$ independent of the observations. Each server samples its private random draws independently of the data and of the other server's private draws, conditional on $R$. A message may contain several components, including a vector or a list of privatized batch means. The protocol classes constrain when messages can be used and allow arbitrary message lengths. For a related use of fresh blocks in private estimation, see \citet{xue2024optimal}.

\subsection{Non-interactive protocol class}

For the non-interactive class, we consider sample-splitting protocols in which each server replies in parallel from its own fresh block after the past transcript is frozen. Note however that this protocol restricts each server to not use transcripts from the other server that are based on the current block.

\begin{definition}[Non-interactive two-server sample-splitting protocol]
	\label{def:ni-two-server}
	Fix a partition of the samples into fresh blocks
	\[
	(Y,X)=((Y,X)^{(1)},\dots,(Y,X)^{(K)}),
	\qquad
	Z=(Z^{(1)},\dots,Z^{(K)}),
	\]
	with block sizes $m_k$. A $K$-round non-interactive sample-splitting protocol consists of messages
	\[
	\Pi_{1,k}=M_{1,k}(Y^{(k)},X^{(k)},\Pi_{<k},R),
	\qquad
	\Pi_{2,k}=M_{2,k}(Z^{(k)},\Pi_{<k},R),
	\]
	where $\Pi_k=(\Pi_{1,k},\Pi_{2,k})$ and $\Pi_{<k}=(\Pi_1,\dots,\Pi_{k-1})$.
	Here, $R$ denotes shared public randomness.
\end{definition}

\begin{definition}[Conditional roundwise privacy for the non-interactive class]
	\label{def:ni-two-server-dp}
	We say that the protocol above satisfies conditional roundwise
	$(\eps_1,\delta_1;\eps_2,\delta_2)$-DP if for each round $k$:
	\begin{enumerate}
		\item for every realized value of $(\Pi_{<k},R)$, the mechanism $M_{1,k}$ is $(\eps_1,\delta_1)$-DP with respect to replacing one sample $(Y_i,X_i)$ in $(Y,X)^{(k)}$;
		\item for every realized value of $(\Pi_{<k},R)$, the mechanism $M_{2,k}$ is $(\eps_2,\delta_2)$-DP with respect to replacing one sample in $Z^{(k)}$.
	\end{enumerate}
	Let $\cE_{\rm NI}$ denote the class of all estimators based on such non-interactive sample-splitting protocols.
\end{definition}

After the past transcript is frozen, every active server still replies in parallel from its own fresh block only, which is exactly the structure used in the non-interactive Fisher-information bound.

\begin{remark}[Relation to the traditional non-interactive model]
	With a single block ($K=1$), Definition~\ref{def:ni-two-server} reduces to the
	traditional non-interactive model: the servers release their messages in
	parallel, with no interaction whatsoever. Allowing multiple fresh blocks
	and dependence on the past transcript enlarges this benchmark class, while
	still forbidding same-round interaction. Our results show that even relative
	to this enlarged non-interactive class, the gap to sequentially interactive
	protocols can remain substantial.
\end{remark}

\begin{figure}[t]
	\centering
	\includegraphics[width=\linewidth]{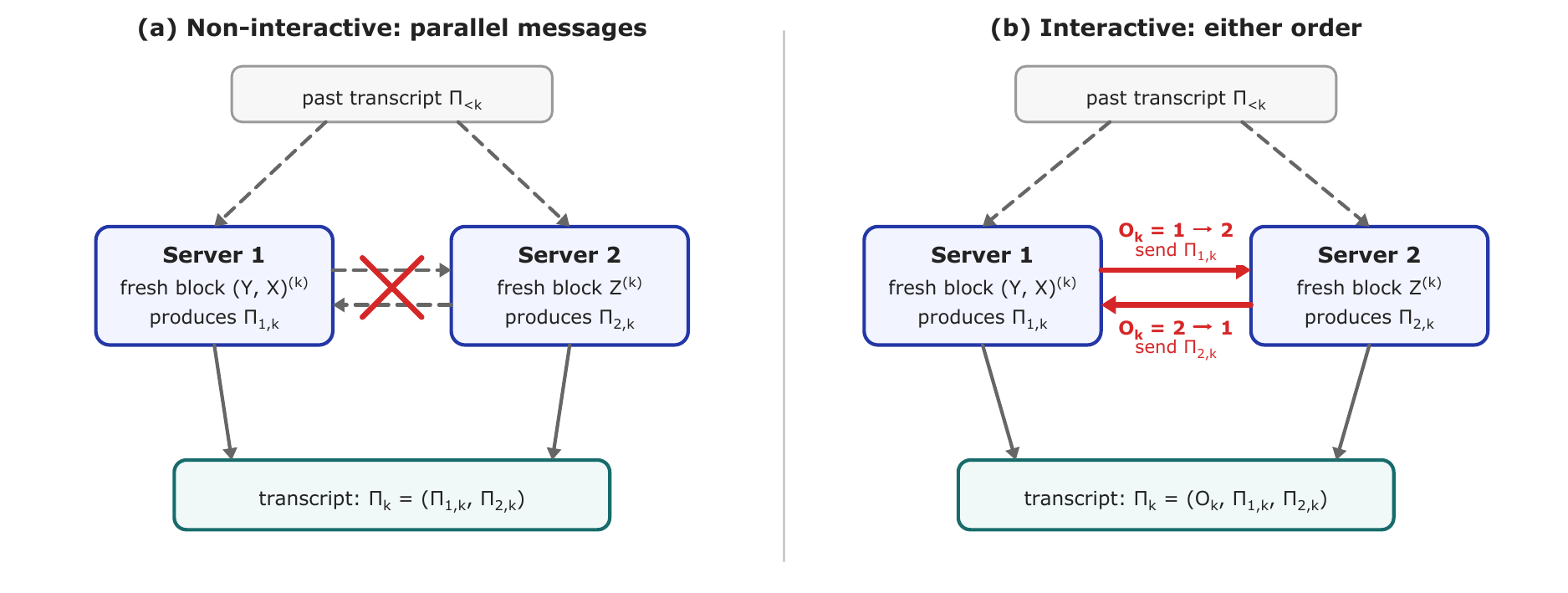}
	\caption{Side-by-side comparison of one protocol round. In both classes the servers can use earlier releases. In the parallel protocol the messages are generated separately on the current block. In the interactive protocol the public order $O_k$ selects a first speaker, and only the second server can use the other server's current message.}
	\label{fig:protocol-comparison}
\end{figure}

Figure~\ref{fig:protocol-comparison} provides a schematic comparison of the non-interactive and sequential communication patterns within one round.

\subsection{Sequential protocol class}

For the interactive lower bound, we enlarge the class to sequential sample-splitting protocols in which the two servers communicate in an \emph{adaptive} order. Within a fresh block, the public history determines which server sends the first message. The other server responds using that message and its own records on the same block. Both servers retain access to the past transcript. This \emph{adaptivity} is precisely the essence of interaction in this protocol and forms the basis for the improved rates reported earlier.

\begin{definition}[Two-server sample-splitting sequential protocol class]
	\label{def:two-server-samplesplit}
	\label{def:seq-two-server}
	Fix a partition of the samples into fresh blocks
	\[
	(Y,X)=((Y,X)^{(1)},\dots,(Y,X)^{(K)}),
	\qquad
	Z=(Z^{(1)},\dots,Z^{(K)}),
	\]
	with block sizes $m_k$. A $K$-round protocol includes an order variable
	\[
	O_k \in \{1\to 2,\; 2\to 1\},
	\]
	measurable with respect to $(\Pi_{<k},R)$, together with messages generated as follows.
	Here, $R$ denotes shared public randomness.
	If $O_k = (1\to 2)$, Server~1 speaks first and Server~2 responds:
	\[
	\Pi_{1,k}=M_{1,k}(Y^{(k)},X^{(k)},\Pi_{<k},R),\qquad
	\Pi_{2,k}=M_{2,k}(Z^{(k)},\Pi_{1,k},\Pi_{<k},R).
	\]
	If $O_k = (2\to 1)$, Server~2 speaks first and Server~1 responds:
	\[
	\Pi_{2,k}=M_{2,k}(Z^{(k)},\Pi_{<k},R),\qquad
	\Pi_{1,k}=M_{1,k}(Y^{(k)},X^{(k)},\Pi_{2,k},\Pi_{<k},R).
	\]
	The round transcript is $\Pi_k=(O_k,\Pi_{1,k},\Pi_{2,k})$ and the past transcript is $\Pi_{<k}=(\Pi_1,\dots,\Pi_{k-1})$.
\end{definition}

\begin{definition}[Conditional roundwise privacy for the sequential class]
	\label{def:seq-two-server-dp}
	We say that the protocol in Definition~\ref{def:two-server-samplesplit} satisfies conditional roundwise
	$(\eps_1,\delta_1;\eps_2,\delta_2)$-DP if for each round $k$:
	\begin{enumerate}
		\item On the event $\{O_k=(1\to 2)\}$: for every realized $(\Pi_{<k},R)$, the mechanism $M_{1,k}$ is $(\eps_1,\delta_1)$-DP with respect to replacing one sample $(Y_i,X_i)$ in $(Y,X)^{(k)}$; and for every realized $(\Pi_{<k},R,\Pi_{1,k})$, the mechanism $M_{2,k}$ is $(\eps_2,\delta_2)$-DP with respect to replacing one sample in $Z^{(k)}$.
		\item On the event $\{O_k=(2\to 1)\}$: for every realized $(\Pi_{<k},R)$, the mechanism $M_{2,k}$ is $(\eps_2,\delta_2)$-DP with respect to replacing one sample in $Z^{(k)}$; and for every realized $(\Pi_{<k},R,\Pi_{2,k})$, the mechanism $M_{1,k}$ is $(\eps_1,\delta_1)$-DP with respect to replacing one sample $(Y_i,X_i)$ in $(Y,X)^{(k)}$.
	\end{enumerate}
	Let $\cE_{\rm INT}$ denote the class of all estimators based on such sequential sample-splitting protocols. 
\end{definition}
Appendix~\ref{app:protocol-proofs} verifies privacy for the full transcript. Replacing one local record at Server~$j$ while keeping the other server's data fixed gives $(\eps_j,\delta_j)$-DP. Multiple releases from the same server on the affected block share this budget. Later rounds use unchanged data and process the existing transcript. The analysis covers two messages per block and one use of each block.

\section{Minimax Rates and the Value of Interaction}\label{sec:main-results}
In this section, we state the minimax rates for the noninteractive and interactive classes for general privacy budgets. The minimax risks depend on the sample size, covariate dimensions, and server privacy budgets. The comparison uses the following rate benchmarks.
\begin{align}
Q_{\rm NI}&=\left\{\frac{d_X^2+d_Z}{n\eps_1^2}+\frac{d_Z^2+d_X}{n\eps_2^2}\right\},\label{eq:ni-rate-display}\\
Q_{\rm INT}&=\left\{\left(\frac{d_X}{n\eps_2^2}\wedge\frac{d_X^2}{n\eps_1^2}\right)
+\left(\frac{d_Z}{n\eps_1^2}\wedge\frac{d_Z^2}{n\eps_2^2}\right)
+\frac{d_X^2+d_Z^2}{n^2\eps_1^2\eps_2^2}\right\}.\label{eq:int-rate-display}
\end{align}
In the small-$\eps_j$ range considered here, both benchmarks dominate the non-private rate $(d_X+d_Z)/n$. We say that the bounds match when they agree up to the displayed logarithmic factors. The following theorem states the minimax rates for the two protocol classes.

\begin{theorem}[Non-interactive and interactive minimax rates]\label{prop:rate-synthesis}
	Let us assume $n, d_X,d_Z\ge2$, $0<\eps_1,\eps_2\le c_0$, $0<\delta_1,\delta_2<1/2$, and
	\[
	\delta_1\{d_X+\log(1/\delta_1)\}\le c\eps_1^2,
	\qquad 
	\delta_2\{d_Z+\log(1/\delta_2)\}\le c\eps_2^2,
	\]
	where $c,c_0>0$ are fixed constants. For the distribution class $\mathcal P$ and the conditional roundwise protocol classes defined above, the following statements hold, with constants depending only on the fixed model constants:
	\begin{itemize}
		\item \textbf{Non-interactive:} $c_L(1\wedge Q_{\rm NI})\le R_{\rm NI}\le C_{\rm NI}(\log n)^2\max_j\log(1/\delta_j)(1\wedge \,Q_{\rm NI})$.
		\item \textbf{Interactive:} $c_L(1\wedge Q_{\rm INT})
		\le R_{\rm INT}
		\le C_{\rm INT}\{1\wedge\Lambda_{n,\boldsymbol\delta}
		Q_{\rm INT}\}$\\
		in any of the following privacy regimes:
		\begin{enumerate}[(i)]
			\item $\eps_1^2\le d_X\eps_2^2$ and $\eps_2^2\le d_Z\eps_1^2$,
			\item $\eps_2^2> d_Z\eps_1^2$ and $d_X^2\ge d_Z^3$,
			\item $\eps_1^2> d_X\eps_2^2$ and $d_Z^2\ge d_X^3$
		\end{enumerate}
		or with the sufficient sample size
		\begin{equation}\label{eq:rate-synthesis-absorption}
		n\ge C_0(\log n)^3\left\{
		\frac{d_X\log(1/\delta_2)}{\eps_2^2}
		+\frac{d_Z\log(1/\delta_1)}{\eps_1^2}\right\}
		\end{equation}			
	\end{itemize}
	for a sufficiently large constant $C_0>0$.	In the above $\Lambda_{n,\boldsymbol\delta}
	=\{\log(en)\}^5\{1+\log(2/\delta_1)+\log(2/\delta_2)\}^2$.
	
\end{theorem}
\noindent All of the above bounds are uniform over the distribution and protocol classes in Section~\ref{sec:protocols}. The two privacy-tail inequalities are used only for the lower bounds.

Theorem~\ref{prop:rate-synthesis} explains how the protocol affects accuracy. For a non-interactive estimator, each server releases information without seeing the other's current message. This restriction produces the squared-dimension terms in $Q_{\rm NI}$. The non-interactive minimax rate follows from the upper bound result in Theorem~\ref{th:up-bd-ni-grad} and the corresponding lower bound in Theorem~\ref{th:lb-lin-reg-ni}. When interaction is allowed, Theorem~\ref{th:lb-lin-reg-int} supplies the lower bound at every sample size. The upper bounds from our estimators match it up to logarithmic factors when the budgets are comparable relative to block dimensions, when the dimensions meet the stated conditions under unequal budgets, or when the sample size satisfies \eqref{eq:rate-synthesis-absorption}. Appendix~\ref{app:envelope-comparison} gives more detailed comparison of the bounds.

\begin{remark}[Equal privacy budgets]
	For illustration, let us consider the case of equal privacy budgets, i.e.,
	$\eps_1=\eps_2=\eps$ and $\delta_1=\delta_2=\delta$. Writing $D=d_X+d_Z$, it follows from Theorem~\ref{prop:rate-synthesis} that the upper bounds from the non-interactive and interactive estimator matches the minimax lower bounds
	\[
	R_{\rm NI}\asymp_{\log}
	\left(1\wedge\frac{D^2}{n\eps^2}\right),
	\qquad
	R_{\rm INT}\asymp_{\log}
	\left(1\wedge
	\frac{D}{n\eps^2}
	\right).
	\]
	In the above setting the dimensionality of the problem is completely captured by $D$, the sum of the covariate dimensions. Note that the non-interactive risk stays bounded away from zero when $n\eps^2=O(D^2)$. However, whenever
	\(
	{\Lambda_{n,\boldsymbol\delta}D}/{n\eps^2}\to 0
	\), the interactive risk $R_{\rm INT}$ converges to 0, thus implying that sequential protocols remain consistent. The advantage of interaction therefore enables a phase transition in learnability in the regime $\Lambda_{n,\boldsymbol{\delta}}D\ll n\eps^2\ll D^2$. Finally, when $\Lambda_{n,\boldsymbol{\delta}}D^2=o(n\eps^2)$, both rates diminish to zero with increasing $n$, but their ratio is 
	\[R_{\rm NI}/R_{\rm INT}
	\asymp_{\log} D:=d_X+ d_Z
	.
	\]
	Thus even when the non-interactive protocol allows consistent estimation, the corresponding error rate is worse than that of the interactive protocol, whenever the dimensionality factor $D/\Lambda_{n,\boldsymbol\delta}$ diverges. For a particular example, if we fix a sufficiently small common $\eps>0$, set $\delta=n^{-2}$, and take $n\asymp D^{3/2}$, the interactive upper bound tends to zero, while the non-interactive minimax risk stays bounded away from zero.
\end{remark}

In order to demonstrate the interactive risk bounds in more detail, we distinguish the rates into three constituent parts, based on the specified orders of interaction. These three procedures give the following interactive risk bounds, apart from logarithmic factors and the constant upper limit on risk:
\begin{align}
H_0= \frac{d_X}{n\eps_2^2}+\frac{d_Z}{n\eps_1^2}
&+\frac{(d_X^2+d_Z^2)}{n^2\eps_1^2\eps_2^2},\label{eq:int-H0}\\
H_1=\frac{d_X^2+d_Z}{n\eps_1^2}
+\frac{d_X^3+d_Z^2}{n^2\eps_1^2\eps_2^2},\quad&\quad 
H_2=\frac{d_X+d_Z^2}{n\eps_2^2}
+\frac{d_X^2+d_Z^3}{n^2\eps_1^2\eps_2^2}.\label{eq:int-H1-H2}
\end{align}
The rates $H_0$, $H_1$, $H_2$ arise out of interaction in an alternating speaking order, Server~1 first, and Server~2 first, respectively. 

\begin{theorem}[Interactive bounds for all sample sizes.]\label{th:int-general}
	Let us assume $n, d_X,d_Z\ge2$, $0<\eps_1,\eps_2\le c_0$, $0<\delta_1,\delta_2<1/2$. For the distribution class $\mathcal P$ and the conditional roundwise protocol classes defined above, the following statement holds, with constant $C>0$: 
	\begin{equation}\label{eq:int-all-sample-matching}
	R_{\rm INT}
	\le C\{\{1\wedge\Lambda_{n,\boldsymbol\delta}
	\min(H_0,H_1,H_2)\}\}.
	\end{equation}
	
\end{theorem}
\noindent The above upper 
bounds on $R_{\rm INT}$ hold for any sample size $n\ge 2$. When any of the sufficient conditions in Theorem~\ref{prop:rate-synthesis} holds, a comparison of the three constructive bounds $H_0,H_1,H_2$ leads to the upper bound of $Q_{\rm INT}$ up to poly-logarithmic terms, thus showing our interactive methods to be nearly minimax optimal.

Table~\ref{tab:procedure-selector} selects a speaking order from the dimensions and effective budgets $\tilde\eps_j=\eps_j/\sqrt{\log(2/\delta_j)}$. An intermediate ratio favors the alternating construction. At either extreme, the server with the larger effective budget speaks first. The rule attains the upper bound in Theorem~\ref{th:int-general} up to a constant. The proof compares worst-case risk bounds for the three constructions. When the sufficient conditions on privacy budgets or sample size mentioned in Theorem~\ref{prop:rate-synthesis} are not satisfied, the best of the three upper bounds above can exceed the lower bound $Q_{\rm INT}$. The details on this case of extremely unequal budgets are given in Appendix~\ref{sec:int-beyond-absorption}.

\begin{table}[htbp]
	\centering
	\caption{Effective-budget selection for the interactive procedures in
		Sections~\ref{sec:int}. Here $\tilde{\eps}_j=\eps_j/\sqrt{\log(2/\delta_j)}$ for $j=1,2$.
		}
	\label{tab:procedure-selector}
	\small
	\begin{tabular}{@{}p{.21\linewidth}p{.17\linewidth}p{.42\linewidth}p{.13\linewidth}@{}}
		\toprule
		Privacy regime & Procedure & \leavevmode{First message} & Upper bound \\
		\midrule
		$\frac{1}{d_Z}\le  {\tilde{\eps}_1^2}/{\tilde{\eps}_2^2}\le d_X$ 
        & Alternating 
        & A scalar projection or residual for each row 
        & Theorem~\ref{th:up-bd-int-grad} \\
		${\tilde{\eps}_1^2}/{\tilde{\eps}_2^2}< \frac{1}{d_Z}$ & Server~2 first & $Z$ vectors, projections, and a local $Z$ step & Theorem~\ref{th:up-bd-int-grad-asym} \\[3pt]
		${\tilde{\eps}_1^2}/{\tilde{\eps}_2^2}> d_X$ 
        & Server~1 first 
        & $X$ vectors, residuals, and a local $X$ step
        & Theorem~\ref{th:up-bd-int-grad-asym} \\[3pt]
		\bottomrule
	\end{tabular}
\end{table}

\section{Estimation Procedures and Upper Bounds}\label{sec:up-bd}
In this section, we provide estimation algorithms and state the upper bounds on estimation error rates obtained by these algorithms. A joint regression update uses products of variables that may be held at different servers. At a given iterate, the servers need only the products that enter the current gradient. We use this fact to construct projected-gradient procedures for both protocol classes.

Let us write
$\Sigma_{AB}=\E[AB^\top]$ for $A,B\in\{X,Z\}$ and define
\begin{equation}\label{eq:def-nu}
\nu=\begin{pmatrix}\bnu_X\\\bnu_Z\end{pmatrix},
\qquad \bnu_X=\E[YX],\qquad \bnu_Z=\E[YZ].
\end{equation}
For a candidate $\bb=(\bb_X^\top,\bb_Z^\top)^\top$, let $g(\bb)$ be the gradient of half the expected squared prediction error:
\begin{equation}\label{eq:common-gradient}
g(\bb):=
\frac{1}{2}
\frac{\partial}{\partial\bb}
\EE[(Y-X^{\top}\bb_X-Z^{\top}\bb_Z)^2]
=\Sigma \bb-\bnu
=\begin{pmatrix}
\Sigma_{XX}\bb_X+\Sigma_{XZ}\bb_Z-\bnu_X\\
\Sigma_{XZ}^\top \bb_X+\Sigma_{ZZ}\bb_Z-\bnu_Z
\end{pmatrix}.
\end{equation}
Note that $g(\bb)=\mathbf{0}$ has the unique solution equal to $\bbeta=(\bbeta_X^{\top},\bbeta_Z^{\top})^{\top}$, the true regression coefficient. We build non-interactive and interactive procedures using repeated descent iterations along the gradient direction $g(\bb_t)$ where $\bb_t$ is the iterate at the $t$-th step. Due to vertical federation, Server~1 can compute the terms depending only on  $(X,Y)$, while Server~2 can compute the terms depending on $Z$. The estimation of cross terms, e.g., $\bnu_Z=\EE(YZ)$
require information from both servers, and leads to the main cost of vertical federated privacy in our problem. As we shall see in the next two subsections, the cost of estimating these cross terms vary across non-interactive and interactive protocols.

%

Throughout this section, we will use the Gaussian mechanism with analytic Gaussian noise multiplier following \citet{balle2018improving}. This is given by $\kappa(\eps,\delta)$ defined as the positive solution of
\begin{equation}\label{eq:analytic-gaussian-multiplier}
\delta=
\Phi\!\left(\frac{1}{2\kappa}-\eps\kappa\right)
-e^{\eps}\Phi\!\left(-\frac{1}{2\kappa}-\eps\kappa\right).
\end{equation}

\subsection{Non-interactive Protocol}
\label{sec:non-int}
We first focus on the protocol where transcripts from either server cannot depend on transcripts from the other server computed on the same observations. The estimation procedure builds on the technique of using privatized block means to estimate moments of the joint distribution. This idea was earlier used for correlation estimation in \cite{chakraborty2025when}.

As mentioned earlier, given an initialization $(\bbeta_{X,0},\bbeta_{Z,0})$ we update our estimator in $T$ gradient iterations using descent along the gradient direction $g(\bb)$ as defined in \eqref{eq:common-gradient}. Since $g(\bb)$ involves unknown population quantities, we plug in moment based estimators for each quantity, namely $\Sigma_{XX}$, $\Sigma_{ZZ}$, $\bnu_X$, $\bnu_Z$, as well as $\Sigma_{XZ}\bb_Z$ and $\Sigma_{XZ}^{\top}\bb_X$. The last two quantities depend on the current coefficients and are recomputed at each iteration. We clip the quantities used in each private release to bound its sensitivity and project each coefficient block onto a fixed Euclidean ball after its gradient update. Algorithm~\ref{alg:lin-reg-gd-non-int} specifies the updates.

To fix ideas, we demonstrate the batch-mean estimator of the cross term $\bnu_Z=\EE(YZ)$ as the other estimators follow analogously. For a scalar $u$ and $R>0$, we define
\[
\Pi_R(u)=\operatorname{sgn}(u)(|u|\wedge R),
\]
and extend $\Pi_R$ coordinatewise to vectors. Euclidean clipping of a vector $u$ at radius $R$ is given by $u\min\{1,R/\|u\|_2\}$, with the zero vector mapped to zero.

Let us define the privatized batch means
\[
(T_1(\bZ))_j
=
\sqrt{m}(\bar Z^{(j)}+\bw_Z^{(j)})
\quad
\text{ and }
\quad 
(T_2(\bY))_j
=
\sqrt{m}(\bar Y^{(j)}+w_Y^{(j)}),
\]
where
\[
\bar Z^{(j)}
=
\frac1m\sum_{i\in B_j}\Pi_{R_z}(Z_i),
\quad 
\bar Y^{(j)}
=
\frac1m\sum_{i\in B_j}
\sgn(Y_i)(|Y_i|\wedge R_y),
\]
with $|B_j|=m$, $n=Bm$, are the batch means of clipped $Z_i$ and $Y_i$, while $\bw_Z^{(j)}\in \RR^{d_Z}$  and $w_Y^{(j)}\in \RR$ are calibrated Gaussian noise to ensure privacy.
Then we construct the non-interactive estimator
\[
\hat{\bnu}^{\rm (NI)}_{ZY}
=
\frac{1}{B}\sum_{j=1}^{B}
(T_1(\bZ))_j(T_2(\bY))_j
\]
for $\bnu_{Z}=\EE(ZY)$. The estimation error is minimized by balancing within-batch privacy noise and smaller statistical error over averaging across batches. Smaller batches require larger privacy noise while allowing the averaging to occur across a greater number of batches. The optimal batch size $m$ depends on the privacy parameters and problem dimensions, and are reported in our theorem below.

The gradient algorithm uses two versions of this construction, one for each cross-block gradient term. Within each fresh block $J_t$ of size $N=\floor{n/(2T)}$, we use $B_{xz}=\floor{N/m_{XZ}}$ complete batches for the $XZ$ moment and $B_{zy}=\floor{N/m_{ZY}}$ for the $ZY$ moment, in both cases discarding any rows left over after forming its batches. The two servers use the same row indices in each matched batch, denoted by $\mathcal B_{XZ,tj}$
or $\mathcal B_{ZY,tj}$.

For the previously computed coefficients $\beta_{X,k-1}$ and $\beta_{Z,k-1}$, let us define
\[
\overline q_{tj}(\beta_{Z,k-1})
= \frac{1}{m_{XZ}}
\sum_{i\in\mathcal B_{XZ,tj}}\Pi_{R_z}(Z_i^\top \beta_{Z,k-1}),
\qquad
\overline r_{tj}(\beta_{X,k-1})
= \frac{1}{m_{ZY}}
\sum_{i\in\mathcal B_{ZY,tj}}
\left\{\Pi_{R_y}(Y_i)-\Pi_{R_x}(X_i^\top \beta_{X,k-1})\right\}.
\]
\begin{align*}\label{eq:def-transcripts-non-int-gd}
S_t^{(x)(1)}=&~
\sqrt{m_{XZ}}\left(
\bar{X}_{t1}+\bw_{XZ,t1}\,\ldots \,
\bar{X}_{tB_{xz}}+\bw_{XZ,tB_{xz}}
\right)
\\
S_t^{(z)(1)}=&~
\sqrt{m_{ZY}}\left(
\bar{Z}_{t1}+\bw_{ZY,t1}\,\ldots \,
\bar{Z}_{tB_{zy}}+\bw_{ZY,tB_{zy}}
\right)
\\
S_t^{(y,x)(2)}( {\bbeta}_{X,k-1})=&~
\sqrt{m_{ZY}}
\left(
\bar{r}_{t1}({\bbeta}_{X,k-1})+w_{zy,t1}\,\ldots \,
\bar{r}_{tB_{zy}}({\bbeta}_{X,k-1})+w_{zy,tB_{zy}}
\right)		
\\
S_t^{(z)(2)}( {\bbeta}_{Z,k-1})=&~
\sqrt{m_{XZ}}
\left(
\bar{q}_{t1}({\bbeta}_{Z,k-1})+w_{xz,t1}\,\ldots \,
\bar{q}_{tB_{xz}}({\bbeta}_{Z,k-1})+w_{xz,tB_{xz}}
\right)				\numberthis
\end{align*}
where each mean is over observations clipped coordinate-wise before averaging, using the indicated batching. The noise vectors $\bw$ defined above are Gaussian distributed as follows: 
\begin{align*}\label{eq:def-transcripts-one-step-server-10}
\bw_{XZ,tj}\stackrel{iid}{\sim} 
\mathcal{N}\left(0,
\frac{4d_XR_x^2(\kappa(\eps_1/3,\delta_1/3))^2}{m^2_{XZ}}\II_{d_X}
\right)
\quad
\bw_{ZY,tj}\stackrel{iid}{\sim} \mathcal{N}\left(0,\frac{4d_ZR_z^2(\kappa(\eps_2/2,\delta_2/2))^2}{m^2_{ZY}}\II_{d_Z}\right).
\end{align*}
For the scalar transcripts, the scalar Gaussian noises are mutually independent,
independent of the data and past transcript, and satisfy
\[
\begin{aligned}
w_{zy,tj}
&\sim N\left(
0,\frac{4(R_y+R_x)^2}{m_{ZY}^2}
\kappa(\varepsilon_1,\delta_1)^2
\right),\quad 
w_{xz,tj}
\sim N\left(
0,\frac{4R_z^2}{m_{XZ}^2}
\kappa(\varepsilon_2,\delta_2)^2
\right).
\end{aligned}
\]

With these transcripts given above, the following theorem gives the privacy and risk guarantees for Algorithm~\ref{alg:lin-reg-gd-non-int}. The private local covariance estimators $\hat\Sigma_{XX}^{(t)}$ and $\hat\Sigma_{ZZ}^{(t)}$ use Euclidean clipping of the covariate vectors, followed by averaging their outer products and adding symmetric Gaussian noise. Each estimator uses the current fresh block and the privacy allocation specified in the algorithm.

\begin{algorithm}[h]
	\caption{Non-interactive Multi-Step Linear Regression in Two Servers}\label{alg:lin-reg-gd-non-int}
	\begin{algorithmic}[1]
		\State \textbf{Input}: vertically split data $\mathcal D_n$, budgets $(\eps_1,\delta_1)$ and $(\eps_2,\delta_2)$, step size $\eta$, iteration count $T$, and the clipping and batching constants specified below.
		\State Set $N=\floor{n/(2T)}$. Return zero if $N=0$.
		\State Form $2T$ disjoint blocks $J_1,\dots,J_{2T}$ of size $N$ and use the matched batches defined above.
		\State Initialize $\bbeta_{X,0}=\mathbf{0}$, $\bbeta_{Z,0}=\mathbf{0}$, $k=1$.
		\For{$t$ in $1$ to $2T$}
		
		\If{$t$ is odd}
		\State \textbf{Server 2} shares $(\eps_2,\delta_2)$-DP $S_t^{(z)(2)}( {\bbeta}_{Z,k-1})$ as in \eqref{eq:def-transcripts-non-int-gd}.
		\State \textbf{Server 1} shares $(\eps_1/3,\delta_1/3)$-DP $S_t^{(x)(1)}$ as in \eqref{eq:def-transcripts-non-int-gd}, $(\eps_1/3,\delta_1/3)$-DP covariance estimator  $\hat{\Sigma}_{XX}^{(t)}$, and
		\[
		\hat{\nu}_{X,t}=\frac{2T}{n}
		\sum_{i\in J_t}\Pi_{R_{x,y}}(X_iY_i)
		+\bw_{\nu_X}
		\text{ where }
		\bw_{\nu_X}\sim \mathcal{N}\left(\mathbf{0},4d_X\left(\frac{R_{x,y}\kappa(\eps_1/3,\delta_1/3)}{n/2T}\right)^2\II_{d_X}\right).
		\]
		\State Update
		\(
		{\bb}_{X,k}= {\bbeta}_{X,k-1}
		-\eta\left(\hat{\Sigma}_{XX}^{(t)} {\bbeta}_{X,k-1}
		+\frac{1}{B_{xz}}
		\displaystyle
		\sum_{j=1}^{B_{xz}}\left(S_t^{(z)(2)}( {\bbeta}_{Z,k-1})\right)_j(S_t^{(x)(1)})_j
		-
		\hat{\nu}_{X,t}
		\right)
		\).
		
		\State Compute  
		\[
		\bbeta_{X,k}=
		\left(
		\frac{C_p}{\|\bb_{X,k}\|}
		\wedge 1
		\right)\bb_{X,k}.
		\]
		
		\EndIf
		
		\If{$t$ is even}
		\State \textbf{Server 1} shares $(\eps_1,\delta_1)$-DP  $S_t^{(y,x)(2)}$ as in  \eqref{eq:def-transcripts-non-int-gd}.
		\State \textbf{Server 2} shares $(\eps_2/2,\delta_2/2)$-DP $S_t^{(z)(1)}$ as in \eqref{eq:def-transcripts-non-int-gd}, $(\eps_2/2,\delta_2/2)$-DP covariance estimator $\hat{\Sigma}_{ZZ}^{(t)}$.
		\State Update
		\( 
		{\bb}_{Z,k}= {\bbeta}_{Z,k-1}
		-\eta\left(\hat{\Sigma}_{ZZ}^{(t)} {\bbeta}_{Z,k-1}
		-
		\frac{1}{{B_{zy}}}
		\displaystyle
		\sum_{j=1}^{B_{zy}}
		\left(S_t^{(y,x)(2)}\right)_j(S_t^{(z)(1)})_j
		\right)
		\).
		\State Compute  
		\[
		\bbeta_{Z,k}=
		\left(
		\frac{C_p}{\|\bb_{Z,k}\|}
		\wedge 1
		\right)
		\bb_{Z,k}
		.
		\]
		
		\State Update $k:=k+1$.
		\EndIf
		\EndFor
		\State \textbf{Output}: $ \hat{\bbeta}^{\rm (NI\text{--}\,gd)}:=(({\bbeta}_{X,T}^{\top} \quad {\bbeta}_{Z,T}^{\top})^{\top})$.
	\end{algorithmic}
\end{algorithm}

\begin{theorem}\label{th:up-bd-ni-grad} In the linear regression problem introduced in \eqref{eq:gaussian-lb-model}, there exist sufficiently large constants $C,C_x,C_z,$ $C_y,C_{zy},C_{xz},C_t>0$ such that choosing the projection radius $C_p\ge 1$, clipping bounds $R_k =C_k\sqrt{\log n}$ for $k\in \{x,y,z\}$, $R_{x,y}=C_{xy}\log (n)$, number of iterations $T=C_t\log n$, batch sizes
	\begin{enumerate}[(i)]
		\item $m_{ZY}=
        \ceil*{1\vee C_{zy}\log(n)\sqrt{d_Z\log(2/\delta_1)\log(2/\delta_2)}/(\eps_1\eps_2)}\wedge \floor{n/2T}$
		\item $m_{XZ}=
        \ceil*{1\vee C_{xz}\log(n)\sqrt{d_X\log(2/\delta_1)\log(2/\delta_2)}/(\eps_1\eps_2)}
        \wedge \floor{n/2T}$	,	
	\end{enumerate}	
	step size $\eta \in \left(
	\frac{0.75}{c_2} ,\frac{0.9}{c_2} 
	\right)$ where $c_1,c_2$ are as defined in \eqref{assn:covariate-scaling-a1},
	we have under Assumption~\ref{assum:params} that the output of Algorithm~\ref{alg:lin-reg-gd-non-int} satisfies conditional roundwise $(\eps_1,\delta_1;\eps_2,\delta_2)$ privacy in the sense of Definition~\ref{def:ni-two-server-dp} and 
	\[
	\EE\|\hat{\bbeta}^{\rm (NI\text{--}\,gd)}-\bbeta\|^2
	\le 
	C\wedge \,\,C(\log(n))^2
	\left(
	\frac{\sigma^2(d_X+d_Z)}{n}
	+
	\frac{(d_X^2+d_Z)\log(1/\delta_1)}{n{\eps}_1^2}
	+
	\frac{(d_Z^2+d_X)\log(1/\delta_2)}{n{\eps}_2^2}
	\right)
	\]
	provided $0<\eps_k\le c_0$  and $0<\delta_k<1/2$, for $k\in \{1,2\}$.
\end{theorem}

The two privacy terms match the non-interactive lower bound in
Theorem~\ref{th:lb-lin-reg-ni}, up to logarithmic factors. The estimator
uses only the cross-block directions required for regression.
Its proof in Appendix~\ref{app:upper-bounds} controls the error in each
directional moment conditional on the past, then propagates these errors
through the projected-gradient recursion.

\subsection{Interactive Protocols}
\label{sec:int}

We now show how an iterative procedure leads to improved estimation of regression coefficients for linear regression. In each case and every iteration, the first message supplies information that the second server can use to compute an update on the same rows. With alternating order, the first server sends one scalar per row, and the second server releases an averaged update. Both updates use the coefficient pair fixed at the start of the iteration and are computed on separate blocks.

For alternating order, the $X$ and $Z$ updates use two independent fresh blocks, of which both transcripts are evaluated at the old coefficient pair. When Server~1 is required to speak first, the initial message contains a private scalar residual, a private $X$
vector for each row, and a private local $X$-gradient. Then, Server~2 supplies the
remaining cross-gradient and its full $Z$ update. On the other hand when Server~2 is required to speak first, Server~2 sends private scalar projections, $Z$ vectors, and its local $Z$-gradient; Server~1 responds with averaged updates.

Once the order of interaction is established, all interactive algorithms are based on gradient descent iterations modified for the particular vertically federated setting. In the following, we specify the algorithm in each case, along with their tuning parameters, as well as the statistical and privacy guarantees.

\subsubsection{Moderately Symmetric Privacy Budgets: Alternating order}

We now focus on the case where the privacy budgets are moderately symmetric in the following sense:
\[
\frac{1}{d_Z}\le  \frac{\tilde{\eps}_1^2}{\tilde{\eps}_2^2}\le d_X,\quad
\text{where}\quad \tilde{\eps}_j=\eps_j/\sqrt{\log(2/\delta_j)} \quad\text{for}\quad j=1,2.
\]

In this case of moderately symmetric budgets, we use Algorithm~\ref{alg:lin-reg-gd}. This version is \emph{symmetric} in its nature of communications. On the first block, Server~2 sends private values of $Z_i^\top\bbeta_{Z,t}$ so that Server~1 can form the residual and update $\bbeta_X$. On the second block, Server~1 sends private values of $X_i^\top\bbeta_{X,t}-Y_i$ so that Server~2 can update $\bbeta_Z$. Both messages use the same frozen coefficient pair. The following theorem bounds the estimation error for the output of the symmetric interactive linear regression Algorithm~\ref{alg:lin-reg-gd}.

\begin{theorem}\label{th:up-bd-int-grad}
	In the linear regression problem introduced in \eqref{eq:gaussian-lb-model}, there exist numerical constants $C,C_x, C_y, C_z,$ $C_{xy}$, $C_{zxy}, C_{xyz}, C_t,C_p, c_0>0$ such that choosing 
	\begin{enumerate}[i)]
		\item data clip radii: $R_k=C_k\sqrt{\log n}$ for $k\in\{xy,x,y,z\}$,  
		\item gradient clip radii: $R_{x,(y),(z)}=C_{xyz}\frac{(\log n)^{3/2}}{1\wedge ({\eps}_2/\sqrt{\log(\delta_2^{-1})})}$, $R_{z,(x),(y)}=C_{zxy}\frac{(\log n)^{3/2}}{1\wedge ({\eps}_1/\sqrt{\log(\delta_1^{-1})})}$ 
		\item number of iterations: $T=\ceil{C_t\log (n)}$, projection radius: $C_p\ge 1$,
		\item stepsize: $\eta \in \left(
		\frac{0.75}{c_2} ,\frac{0.9}{c_2} 
		\right)$ where $c_2$ is as defined in \eqref{assn:covariate-scaling-a1}.
	\end{enumerate}
	we have under Assumption~\ref{assum:params} that
	the output from Algorithm~\ref{alg:lin-reg-gd} satisfies conditional roundwise $(\eps_1,\delta_1;\eps_2,\delta_2)$ privacy in the sense of Definition~\ref{def:seq-two-server-dp} and 
	\begin{align*}
	\EE\|\hat{\bbeta}^{(\rm INT)}-\bbeta\|^2
	\le
	C\wedge 
	\left(\frac{C}{\lambda_{\min}(\bSigma)}\right)^2
	&~
	\bigg\{
	L_{n,\delta_1,\delta_2}
	\left(
	\frac{d_X+d_Z}{n}
	+
	\frac{d_X}{n{\eps}_2^2}
	+
	\frac{d_Z}{n{\eps}_1^2}
	\right)
	~
	+L_{n,\delta_1,\delta_2}^2
	\left(	
	\frac{d_X^2+d_Z^2}{n^2{\eps}_1^2{\eps}_2^2}\right) 
	\bigg\}
	\end{align*}
	where $L_{n,\delta_1,\delta_2}:=(\log (n))^{5/2}\log(1/(\delta_1\wedge \delta_2))$, provided $\eps_k\le c_0$ and $0<\delta_k<1/2$, for $k\in \{1,2\}$.
\end{theorem}

\begin{algorithm}[htbp]
	\caption{Interactive estimation with alternating speaking order}\label{alg:lin-reg-gd}
	\begin{algorithmic}[1]
		\State \textbf{Input}:  vertically split data $\mathcal D_n$, budgets $(\eps_1,\delta_1)$ and $(\eps_2,\delta_2)$, step size $\eta$, iteration count $T$, clipping and batching constants specified in Theorem~\ref{th:up-bd-int-grad}.
		\State Split sample indices $[n]$ into $2T$ disjoint blocks $J_1,\ldots,J_{2T}$, each of size $N=\lfloor n/(2T)\rfloor$.
		\State Return zero if the prescribed block size is zero.
		\State Initialize $\bbeta_{X,0}=\mathbf{0}$, $\bbeta_{Z,0}=\mathbf{0}$,  $\tilde{v}_{X,Y,i}=0$ for $i\in J_2$ and $\tilde{v}_{Z,i}=0$ for $i\in J_1$.
		\For{$t=0,\ldots,T-1$}
		\State \textbf{Block $J_{2t+1}$, first message (Server 2):} For $t=0$, release $\tilde{v}_{Z,i}=0$ for $i\in J_1$.
		Otherwise release 
		\[
		\tilde{v}_{Z,i}
		=\Pi_{R_{z}}(z_i^{\top}\bbeta_{Z,t})+w_{Z,i},\quad\text{where}\quad
		w_{Z,i}\stackrel{\rm iid}{\sim}N\{0,4R_z^2\kappa(\eps_2,\delta_2)^2\},\quad
		\text{for}
		\quad
		i\in J_{2t+1}
		.
		\]
		\State \textbf{Block $J_{2t+1}$, response (Server~1):} generate $\bw_{X,t} {\sim} \mathcal{N}\left(0, 4\eta^2 
		R_{x,(y),(z)}^2 d_X\frac{(\kappa(\eps_1,\delta_1))^2}{(n/2T)^2}
		\II_{d_X}
		\right)$
		and 
		\[\bb_{X,t+1} 
		= \bbeta_{X,t}
		- 
		\frac{2\eta T}{n}
		\displaystyle
		\sum_{i\in J_{2t+1}} 
		\Pi_{R_{x,(y),(z)}}
		\left(
		\big(
		x_i^\top \bbeta_{X,t}
		+\tilde{v}_{Z,i}
		- y_i
		\big)
		x_i\right)
		+\bw_{X,t}.\]
		\State \textbf{Block $J_{2t+1}$, response (Server~1):} compute and publish
		\[\bbeta_{X,t+1}
		=
		\left(
		\frac{C_p}{\|\bb_{X,t+1}\|}
		\wedge 
		1
		\right)
		\bb_{X,t+1}
		.
		\]
		\State \textbf{Block $J_{2t+2}$, first message (Server~1):} For $t=0$, release $\tilde{v}_{X,Y,i}=0$ for $i\in J_2$. Otherwise release 
		\[
		\tilde{v}_{X,Y,i}=\Pi_{R_{x,y}}(x_i^\top \bbeta_{X,t}-y_i)+w_{XY,i},\quad\text{where}\quad
		w_{XY,i}\stackrel{\rm iid}{\sim}N\{0,4R_{x,y}^2\kappa(\eps_1,\delta_1)^2\}
		\quad
		\text{for}
		\quad
		i\in J_{2t+2}.
		\]
		\State \textbf{Block $J_{2t+2}$, response (Server~2):} generate $\bw_{Z,t}^{(1)} {\sim} 
		\mathcal{N}\left(0, 4\eta^2 R_{z,(x),(y)}^2d_Z \frac{(\kappa(\eps_2,\delta_2))^2}{(n/2T)^2}\II_{d_Z}\right)$
		and 
		\[\bb_{Z,t+1} 
		= \bbeta_{Z,t}
		- 
		\frac{2\eta T}{n}
		\displaystyle
		\sum_{i\in J_{2t+2}}
		\Pi_{R_{z,(x),(y)}}
		\left(
		\big(
		z_i^{\top}\bbeta_{Z,t}
		+
		\tilde{v}_{X,Y,i}
		\big)z_i\right)
		+\bw_{Z,t}^{(1)}.\]
		\State \textbf{Block $J_{2t+2}$, response (Server~2):} compute and publish 
		\[\bbeta_{Z,t+1}
		=
		\left(
		\frac{C_p}{\|\bb_{Z,t+1}\|}
		\wedge 
		1
		\right)
		\bb_{Z,t+1}
		.
		\]        
		\EndFor
		\State \textbf{Output}: $(\bbeta_{X,T}^\top,\bbeta_{Z,T}^\top)^\top$.
	\end{algorithmic}
\end{algorithm}

\subsubsection{Strongly Asymmetric Privacy Budgets}
To complement the previous subsection, we now consider the cases where the privacy budgets are considerably asymmetric. At either extreme of the effective budget ratio, we use the fixed order in Table~\ref{tab:procedure-selector}. The first speaker uses its more permissive budget for row-level releases. The second server uses its more restrictive budget for averaged gradient steps.

\paragraph{Tighter privacy at Server~2:} This considers the case where
\[
\frac{\tilde{\eps}_1^2}{\tilde{\eps}_2^2}\ge d_X,\quad
\text{where}\quad \tilde{\eps}_j=\eps_j/\sqrt{\log(2/\delta_j)} \quad\text{for}\quad j=1,2.
\]
The stricter privacy budget enforces Server~2 to reduce outgoing communications. Instead, Server~1 sends the private residual, the private $X$ vector, and its local, $X$ half of the gradient update step. Server~2 multiplies the residual by $Z_i$ to form the $Z$ update and uses the vector to estimate the missing term in the $X$ update. It releases both coefficient blocks. The steps are detailed in Algorithm~\ref{alg:lin-reg-gd-asym}.

\begin{algorithm}[h]
	\caption{Interactive Linear Regression in Two Servers: Asymmetric Version where Server~1 speaks first}\label{alg:lin-reg-gd-asym}
	\begin{algorithmic}[1]
		\State \textbf{Input}: $\mathcal D_n$, budgets $(\eps_j,\delta_j)$, step size $\eta$, iteration count $T$, and clipping and projection radii.
		\State Split sample indices $[n]$ into $T$ disjoint blocks $J_1,\dots,J_{T}$ each of size $\floor{n/T}$.
        \State Return zero if the prescribed block size is zero.
		\State Initialize $k=1$, $\bbeta_{X,0}=\mathbf{0}$, $\bbeta_{Z,0}=\mathbf{0}$.
		
		\For{$t$ in $0$ to $T-1$}
		\If{$k$ is odd}
		\State \textbf{Server 1} generates
		\(
		\bw_{X,t}^{(1)}\sim\mathcal{N}
		\left(0,4d_XR_{x,(y)}^2\eta^2\frac{(\kappa(\eps_1/3,\delta_1/3))^2}{(n/T)^2}
		\II_{d_X}
		\right)
		\).
		\State \textbf{Server 1} generates
		$w_{XY,i}\stackrel{iid}{\sim}
		\mathcal{N}\left(0,{4R_{x,y}^2(\kappa(\eps_1/3,\delta_1/3))^2}\right)$ for $i\in J_{t+1}$.
		\State \textbf{Server 1} generates
		$\bw_{X,i}\stackrel{iid}{\sim}\mathcal{N}
		\left(0,
		4R_x^2d_X
		{(\kappa(\eps_1/3,\delta_1/3))^2}\II_{d_X}\right)$ for $i\in J_{t+1}$.
		\State \textbf{Server 1} computes
		\(
		\bb_{X,t+0.5}
		=\bbeta_{X,t}-
		\frac{\eta T}{n}
		\displaystyle
		\sum_{i\in J_{t+1}} 
		\Pi_{R_{x,(y)}}
		\left(
		\big(
		x_i^\top \bbeta_{X,t}
		- y_i
		\big)
		x_i\right)
		+\bw_{X,t}^{(1)}
		\).
		
		\State \textbf{Server 1} computes
		\(
		\tilde{v}_{X,Y,i}=\Pi_{R_{x,y}}(x_i^{\top}\bbeta_{X,t}-y_i)+w_{XY,i}
		\quad 
		\tilde{x}_i:=\Pi_{R_x}(x_i)+\bw_{X,i}	
		\text{	for }i\in J_{t+1}.\)

		\State \textbf{Server 1} publishes $\bb_{X,t+0.5} $ and $\{(\tilde{x}_i,\tilde{v}_{X,Y,i}):i\in J_{t+1}\}$.
		\State Update $k:=k+1$.
		\EndIf
		\If{{$k$ is even}}
		
		\State \textbf{Server 2} generates
		\(
		\bw_{X,t}^{(2)}\sim\mathcal{N}\left(0,4d_XR_{z,(x)}^2\eta^2\frac{(\kappa(\eps_2/2,\delta_2/2))^2}{(n/T)^2}
		\II_{d_X}
		\right)
		\).
		\State \textbf{Server 2} generates
		\(
		\bw_{Z,t}\sim\mathcal{N}\left(0,4d_ZR_{z,(x),(y)}^2\eta^2\frac{(\kappa(\eps_2/2,\delta_2/2))^2}{(n/T)^2}
		\II_{d_Z}
		\right)
		\)
		.
		
		\State \textbf{Server 2} computes
		\(\bb_{X,t+1}
		=\bb_{X,t+0.5}
		-
		\frac{\eta T}{n}
		\displaystyle
		\sum_{i\in J_{t+1}}\Pi_{R_{z,(x)}}((z_i^{\top}\bbeta_{Z,t})\tilde{x}_i)
		+ \bw_{X,t}^{(2)}
		\).
		
		\State \textbf{Server 2} computes
		\(\bb_{Z,t+1} 
		=
		\bbeta_{Z,t}
		- 
		\frac{\eta T}{n}
		\displaystyle
		\sum_{i\in J_{t+1}}
		\Pi_{R_{z,(x),(y)}}
		\left(
		\big(
		z_i^{\top}\bbeta_{Z,t}
		+
		\tilde{v}_{X,Y,i}
		\big)z_i\right)
		+\bw_{Z,t}
		\).
		
		\State \textbf{Server 2} computes and broadcasts
		\[\bbeta_{q,t+1}
		=
		\left(
		\frac{C_p}{\|\bb_{q,t+1}\|}
		\wedge 
		1
		\right)
		\bb_{q,t+1}
		\text{ for }
		q\in \{X,Z\}
		.
		\]      
		\State Update $k:=k+1$.
		\EndIf
		\EndFor
		\State \textbf{Output}: $\hat{\bbeta}^{(\rm INT)}:=(({\bbeta}_{X,T}^{\top} \quad {\bbeta}_{Z,T}^{\top})^{\top})$.
	\end{algorithmic}
\end{algorithm}

\paragraph{Tighter privacy at Server~1:} This considers the case where
\[
\frac{\tilde{\eps}_1^2}{\tilde{\eps}_2^2}\le \frac{1}{d_Z},\quad
\text{where}\quad \tilde{\eps}_j=\eps_j/\sqrt{\log(2/\delta_j)} \quad\text{for}\quad j=1,2.
\]
The stricter privacy budget enforces Server~1 to reduce outgoing communications. Server~2 sends a private projection, a private $Z$ vector for each row, and its local $Z$ step. Server~1 uses the projection to form its full residual for the $X$ update. It combines the private $Z$ vectors with its own residuals to complete the $Z$ update, and releases both coefficient blocks. The steps are detailed in Algorithm~\ref{alg:lin-reg-gd-asym-2}. 

\begin{algorithm}[h]
	\caption{Interactive Linear Regression in Two Servers: Asymmetric Version where Server~2 speaks first}\label{alg:lin-reg-gd-asym-2}
	\begin{algorithmic}[1]
		\State \textbf{Input}: $\mathcal D_n$, budgets $(\eps_j,\delta_j)$, step size $\eta$, iteration count $T$, and clipping and projection radii.
		\State Split sample indices $[n]$ into $T$ disjoint blocks $J_1,\dots,J_{T}$ each of size $\floor{n/T}$.
		\State Return zero if the prescribed block size is zero.
		\State Initialize $k=1$, $\bbeta_{X,0}=\mathbf{0}$, $\bbeta_{Z,0}=\mathbf{0}$.
		
		\For{$t$ in $0$ to $T-1$}
		\If{$k$ is odd}
		\State \textbf{Server 2} generates
		\(
		\bw_{Z,t}^{(1)}\sim\mathcal{N}
		\left(0,4d_ZR_{z,{\rm loc}}^2
		\eta^2\frac{(\kappa(\eps_2/3,\delta_2/3))^2}{(n/T)^2}
		\II_{d_Z}
		\right)
		\).
		\State \textbf{Server 2} generates
		$w^{\rm sc}_{Z,i}\stackrel{iid}{\sim}
		\mathcal{N}\left(0,{4R_{z}^2(\kappa(\eps_2/3,\delta_2/3))^2}\right)$ for $i\in J_{t+1}$.
		\State \textbf{Server 2} generates
		$\bw^{\rm vec}_{Z,i}\stackrel{iid}{\sim}\mathcal{N}
		\left(0,
		4R_z^2d_Z
		{(\kappa(\eps_2/3,\delta_2/3))^2}\II_{d_Z}\right)$ for $i\in J_{t+1}$.
		\State \textbf{Server 2} computes
		\(
		\bb_{Z,t+0.5}
		=\bbeta_{Z,t}-
		\frac{\eta T}{n}
		\displaystyle
		\sum_{i\in J_{t+1}} 
		\Pi_{R_{z,{\rm loc}}}
		\left(
		\big(
		z_i^\top \bbeta_{Z,t}
		\big)
		z_i\right)
		+\bw_{Z,t}^{(1)}
		\).
		
		\State \textbf{Server 2} computes
		\(
		\tilde{v}_{Z,i}=\Pi_{R_{z}}(z_i^{\top}\bbeta_{Z,t})+w^{\rm sc}_{Z,i}
		\quad 
		\tilde{z}_i:=\Pi_{R_z}(z_i)+\bw^{\rm vec}_{Z,i}	
		\text{	for }i\in J_{t+1}.\)

		\State \textbf{Server 2} publishes $\bb_{Z,t+0.5} $ and $\{(\tilde{z}_i,\tilde{v}_{Z,i}):i\in J_{t+1}\}$.
		\State Update $k:=k+1$.
		\EndIf
		\If{{$k$ is even}}
		
		\State \textbf{Server 1} generates
		\(
		\bw_{Z,t}^{(2)}\sim\mathcal{N}\left(0,4d_ZR_{x,(z)}^2
		\eta^2\frac{(\kappa(\eps_1/2,\delta_1/2))^2}{(n/T)^2}
		\II_{d_Z}
		\right)
		\).
		\State \textbf{Server 1} generates
		\(
		\bw_{X,t}\sim\mathcal{N}\left(0,4d_XR_{x,(y),(z)}^2
		\eta^2\frac{(\kappa(\eps_1/2,\delta_1/2))^2}{(n/T)^2}
		\II_{d_X}
		\right)
		\)
		.
		
		\State \textbf{Server 1} computes
		\(\bb_{Z,t+1}
		=\bb_{Z,t+0.5}
		-
		\frac{\eta T}{n}
		\displaystyle
		\sum_{i\in J_{t+1}}\Pi_{R_{x,(z)}}((x_i^{\top}\bbeta_{X,t}-y_i)\tilde{z}_i)
		+ \bw_{Z,t}^{(2)}
		\).
		
		\State \textbf{Server 1} computes
		\(\bb_{X,t+1} 
		=
		\bbeta_{X,t}
		- 
		\frac{\eta T}{n}
		\displaystyle
		\sum_{i\in J_{t+1}}
		\Pi_{R_{x,(y),(z)}}
		\left(
		\big(
		x_i^{\top}\bbeta_{X,t}-y_i
		+
		\tilde{v}_{Z,i}
		\big)x_i\right)
		+\bw_{X,t}
		\).
		
		\State \textbf{Server 1} computes and broadcasts
		\[\bbeta_{q,t+1}
		=
		\left(
		\frac{C_p}{\|\bb_{q,t+1}\|}
		\wedge 
		1
		\right)
		\bb_{q,t+1}
		\text{ for }
		q\in \{X,Z\}
		.
		\]      
		\State Update $k:=k+1$.
		\EndIf
		\EndFor
		\State \textbf{Output}: $\hat{\bbeta}^{(\rm INT)}:=(({\bbeta}_{X,T}^{\top} \quad {\bbeta}_{Z,T}^{\top})^{\top})$.
	\end{algorithmic}
\end{algorithm}

The interactive algorithms specified above have the following privacy and statistical error rate guarantees in the strongly asymmetric privacy regime. We distinguish the rates into two cases based on the direction of asymmetry, along with the use of the corresponding algorithm.

\begin{theorem}\label{th:up-bd-int-grad-asym}
	In the linear regression problem introduced in \eqref{eq:gaussian-lb-model}, there exist numerical constants $C,C_x, C_y, C_z,$ $C_{xy}$, $C_{zxy}, C_{xyz}, C_t,C_p, c_0>0$ such that choosing 
	\begin{enumerate}[i)]
		\item data clip radii: $R_k=C_k\sqrt{\log n}$ for $k\in\{xy,x,y,z\}$,  $R_{x,(y)}=C_{xy}(\log n)$, $R_{z,{\rm loc}}=C_z(\log n)$.
		\item gradient clip radii: $R_{a,(b)}=C_{ab}(\log(n))^{3/2}\sqrt{1\vee d_B\log(2/\delta_k)/\eps_k^2}$ for $(a,b,B,k)\in \{(x,z,Z,2),(z,x,X,1)\}$.
		
		\item gradient clip radii: $R_{x,(y),(z)}=C_{xyz}\frac{(\log n)^{3/2}}{1\wedge ({\eps}_2/\sqrt{\log(\delta_2^{-1})})}$, $R_{z,(x),(y)}=C_{zxy}\frac{(\log n)^{3/2}}{1\wedge ({\eps}_1/\sqrt{\log(\delta_1^{-1})})}$
		\item number of iterations: $T=\ceil{C_t\log (n)}$, projection radius: $C_p\ge 1$,
		\item stepsize: $\eta \in \left(
		\frac{0.75}{c_2} ,\frac{0.9}{c_2} 
		\right)$ where $c_2$ is as defined in \eqref{assn:covariate-scaling-a1}.
	\end{enumerate}
	we have under Assumption~\ref{assum:params} that
	\begin{enumerate}
		\item when $\tilde{\eps}_1^2\ge d_X\tilde{\eps}_2^2$, the output from Algorithm~\ref{alg:lin-reg-gd-asym} satisfies conditional roundwise $(\eps_1,\delta_1;\eps_2,\delta_2)$ privacy in the sense of Definition~\ref{def:seq-two-server-dp} and 
		\begin{align*}
		\EE\|\hat{\bbeta}^{(\rm INT)}-\bbeta\|^2
		\le
		C\wedge 
		\left(\frac{C}{\lambda_{\min}(\bSigma)}\right)^2
		&~
		\bigg\{
		\frac{\sigma^2(\log (n))(d_X+d_Z)}{n}
		\\
		&~+
		L_{n,\delta_1,\delta_2}
		\left(
		\frac{d_X^2+d_Z}{n{\eps}_1^2}
		\right)
		~
		+L_{n,\delta_1,\delta_2}^2
		\left(	
		\frac{d_X^3+d_Z^2}{n^2{\eps}_1^2{\eps}_2^2}\right)
		\end{align*}
		\item when $\tilde{\eps}_1^2\le \tilde{\eps}_2^2/d_Z$, the output from Algorithm~\ref{alg:lin-reg-gd-asym-2} satisfies conditional roundwise $(\eps_1,\delta_1;\eps_2,\delta_2)$ privacy in the sense of Definition~\ref{def:seq-two-server-dp} and 
		\begin{align*}
		\EE\|\hat{\bbeta}^{(\rm INT)}-\bbeta\|^2
		\le
		C\wedge 
		\left(\frac{C}{\lambda_{\min}(\bSigma)}\right)^2
		&~
		\bigg\{
		\frac{\sigma^2(\log (n))(d_X+d_Z)}{n}
		\\
		&~+
		L_{n,\delta_1,\delta_2}
		\left(
		\frac{d_X+d_Z^2}{n{\eps}_2^2}
		\right)
		~
		+L_{n,\delta_1,\delta_2}^2
		\left(	
		\frac{d_X^2+d_Z^3}{n^2{\eps}_1^2{\eps}_2^2}\right).
		\end{align*}
	\end{enumerate}
	Here $L_{n,\delta_1,\delta_2}:=(\log (n))^{5/2}\log(1/(\delta_1\wedge \delta_2))$, provided $\eps_k\le c_0$ and $0<\delta_k<1/2$, for $k\in \{1,2\}$.
\end{theorem}

\section{Minimax Lower Bounds}\label{sec:lower-bounds-main}

The preceding estimators show what the two protocol classes can achieve. To determine whether another procedure can improve on them, we bound how much the full private transcript can reveal about the regression coefficients. This information can depend on relationships between variables held at different servers, even for a predictor held with the response.

We treat the two coefficient blocks in model~\eqref{eq:gaussian-lb-model} separately. For $\bbeta_Z$, the response $Y$ and the covariate block $Z$ are held by different servers. A Gaussian submodel with independent covariate blocks is enough to establish the lower bound. For $\bbeta_X$, Server~1 holds both $Y$ and $X$, but the coefficient measures the association between them after accounting for $Z$. We choose a Gaussian submodel in which the unknown cross-covariance $\Sigma_{XZ}$ varies with $\bbeta_X$. In this \emph{covariance-encoded submodel}, defined in \eqref{eq:covariance-encoded-family}, the information about the direction of $\bbeta_X$ lies across the two servers. The construction reduces estimation of $\bbeta_X$ to a regression problem in which the response and predictors are held separately, as in the argument for $\bbeta_Z$.

We state the lower bounds for the non-interactive and interactive
protocol classes defined in
Definitions~\ref{def:ni-two-server} and~\ref{def:seq-two-server}.
Both classes allow multiple rounds, each using a fresh sample
block and one message from each server. In the non-interactive class, neither server's message can use the other server's message from the same block. In the interactive class, the second message may depend on
the first, with the speaking order chosen using the past
transcript and public randomness.
Both lower bounds hold on Gaussian subfamilies and hence over
the full distribution class $\mathcal P$ defined in
Section~\ref{sec:protocols}.

	\begin{theorem}[Non-interactive minimax lower bound]\label{th:lb-lin-reg-ni}
		Assume $d_X,d_Z\ge 2$. There are constants $c,c_0,c_\delta>0$, depending only on the fixed constants in Assumption~\ref{assum:params}, for which the following holds. Consider model~\eqref{eq:gaussian-lb-model} over the Gaussian subfamily of $\mathcal P$. If
		\[
		0<\eps_1,\eps_2\le c_0,\quad 0<\delta_1,\delta_2<1/2,
		\qquad
		\delta_1\bigl(d_X+\log(1/\delta_1)\bigr)\le c_\delta\eps_1^2,
		\qquad
		\delta_2\bigl(d_Z+\log(1/\delta_2)\bigr)\le c_\delta\eps_2^2,
		\]
		then
		\begin{align*}
		\inf_{\hat{\bbeta}\in \cE_{\rm NI}}
		\sup_{\substack{
				\bbeta\in\cB_{XZ}\\
				\Sigma\in\cS_{XZ}}}
		\EE_{P_{\bbeta,\Sigma}}\|\hat{\bbeta}-\bbeta\|_2^2
		\ge
		c\min\Bigg\{
		1,\,
		\frac{d_X^2+d_Z}{n\eps_1^2}
		+
		\frac{d_X+d_Z^2}{n\eps_2^2}
		\Bigg\}.
		\end{align*}
	\end{theorem}

The non-interactive bound shows the cost of requiring each server to send its message before seeing the other's. The next theorem shows how much of this cost can be avoided when one server can respond to the first message.

	\begin{theorem}[Interactive minimax lower bound]\label{th:lb-lin-reg-int}
		Assume $d_X,d_Z\ge2$. There are constants $c,c_0,c_\delta>0$, depending only on the fixed constants in Assumption~\ref{assum:params}, for which the following holds. Consider the two-message interactive fresh-block protocol class for model~\eqref{eq:gaussian-lb-model} over the Gaussian subfamily of $\mathcal P$. If
		\[
		0<\eps_1,\eps_2\le c_0,\quad 0<\delta_1,\delta_2<1/2,
		\qquad
		\delta_1\bigl(d_X+\log(1/\delta_1)\bigr)\le c_\delta\eps_1^2,
		\qquad
		\delta_2\bigl(d_Z+\log(1/\delta_2)\bigr)\le c_\delta\eps_2^2,
		\]
		then
		\begin{align*}
		\inf_{\hat{\bbeta}\in \cE_{\rm INT}}
		\sup_{\substack{
				\bbeta\in\cB_{XZ}\\
				\Sigma\in\cS_{XZ}}}
		\EE_{P_{\bbeta,\Sigma}}\|\hat{\bbeta}-\bbeta\|_2^2
		&\ge
		c\min\Bigg\{
		1,\,
		\left(
		\frac{d_X}{n\eps_2^2}
		\wedge
		\frac{d_X^2}{n\eps_1^2}
		\right)
		+
		\left(
		\frac{d_Z}{n\eps_1^2}
		\wedge
		\frac{d_Z^2}{n\eps_2^2}
		\right)
		+
		\frac{d_X^2+d_Z^2}{n^2\eps_1^2\eps_2^2}
		\Bigg\}.
		\end{align*}
	\end{theorem}
Theorem~\ref{th:lb-lin-reg-int} applies to either speaking order on each fresh block, including orders selected from the public history. Together with the constructions of Section~\ref{sec:up-bd}, these lower bounds give Theorem~\ref{prop:rate-synthesis} and leave the gap described in Appendix~\ref{sec:int-beyond-absorption}. We now explain where the directional minima and the product of privacy budgets come from.

\subsection{Information bounds for the auxiliary experiment}
\label{sec:lower-roadmap}\label{sec:two-server-aux}
As discussed at the beginning of Section~\ref{sec:lower-bounds-main}, both coefficient blocks lead to an auxiliary regression problem in which the response and covariates are held by different servers. For $\bbeta_Z$, this separation follows directly by restricting to independent covariate blocks. For $\bbeta_X$, it follows from the covariance-encoded submodel. We now introduce this auxiliary problem and bound the information about its regression coefficient contained in the servers' private messages. These information bounds lead to squared-error lower bounds for the non-interactive
and interactive protocol classes. Section~\ref{sec:non-int-lower-bounds} then gives the reductions from the original model, and all proofs are in Appendix~\ref{app:lower-bounds}.

Consider $n$ independent, identically distributed observations
$(Y_i,W_i)$, $i=1,\ldots,n$, satisfying
\begin{equation}\label{eq:two-server-setting}
Y_i=W_i^\top\theta+\xi_i,\qquad
W_i\sim N(0,I_d),\qquad \xi_i\sim N(0,\tau^2),
\end{equation}
where $\theta\in\mathbb R^d$ is the unknown regression
coefficient, $\tau>0$ is fixed, and $W_i$ and $\xi_i$ are
independent. One server holds the responses
$Y^n=(Y_1,\ldots,Y_n)$, and the other holds the covariates
$W^n=(W_1,\ldots,W_n)$, with aligned sample indices.
Their respective privacy budgets are
$(\eps_Y,\delta_Y)$ and $(\eps_W,\delta_W)$, protecting
replacement of one response or one covariate vector.
The servers communicate through either a non-interactive
or an interactive fresh-block protocol, as in
Definitions~\ref{def:ni-two-server}--\ref{def:seq-two-server-dp},
with the local data replaced by $Y^n$ and $W^n$.
The goal is to estimate $\theta$ from the released transcript
under squared Euclidean loss.

The information analysis uses a Gaussian cross-covariance representation.
On a fixed sphere $\|\theta\|_2=B>0$, define
$\widetilde Y_i=Y_i/\sqrt{\tau^2+B^2}$ and
$\vartheta=\theta/\sqrt{\tau^2+B^2}$. Then
\begin{equation}\label{eq:two-server-crosscov}
\begin{pmatrix}W_i\\ \widetilde Y_i\end{pmatrix}
\sim N\!\left(0,
\begin{pmatrix}I_d&\vartheta\\ \vartheta^\top&1\end{pmatrix}\right),
\qquad \|\vartheta\|_2<1.
\end{equation}
Fixing the radius makes response normalization a parameter-free local
transformation. At $\vartheta=0$, the two servers' data are independent.
This null experiment exposes the difference between non-interactive and
interactive messages.

Let $I_F(T;\vartheta)$ denote the Fisher-information matrix of the
observable transcript $T$, including public randomness, for parameter
$\vartheta$. Under the privacy-tail conditions of
Lemma~\ref{lem:null-fi-vector-model}, a one-round non-interactive transcript
based on $n$ observations satisfies
\begin{equation}\label{eq:two-server-null-fi}
\tr I_F(T;0)\lesssim n\eps_W^2\wedge dn\eps_Y^2.
\end{equation}
The asymmetry reflects the scalar response and the $d$-dimensional
covariate. Lemma~\ref{lem:vector-reduction-general-to-null} extends
this bound from the independent case to each fixed-radius sphere
inside the unit ball, without changing privacy or the protocol class.
The van~Trees inequality converts the information bound into a
squared-error lower bound, giving
Lemma~\ref{lem:ss-ni-two-server}. Its proof, including the extension
to fresh-block partitions, is in Appendix~\ref{app:auxiliary-proof}.

Interaction changes the information bound. For independent blocks of
sizes $m_1,\ldots,m_K$, Lemmas~\ref{lem:null-fi-yx} and~\ref{lem:null-fi-zw}
give different bounds for the two speaking orders. Under their stated
privacy conditions, the resulting transcript obeys
\begin{equation}\label{eq:two-server-seq-fi-bound}
\tr I_F(\Pi;0)\lesssim
\sum_{k=1}^K
\left[
\bigl(d m_k\eps_Y^2\vee m_k\eps_W^2\bigr)
\wedge m_k^2\eps_W^2\eps_Y^2
\right].
\end{equation}
The maximum allows the speaking order to depend on the past transcript.
The product term limits both orders. After extending the information bound beyond the independent case
and applying the van~Trees inequality, these two features give the
directional minimum and the privacy-product term in the risk bound. The complete argument is given
in Lemma~\ref{lem:two-server-sequential}.

\subsection{The two coefficient blocks and unknown cross-covariance}
\label{sec:non-int-lower-bounds}
For $\bbeta_Z$, the auxiliary experiment arises from an independent
submodel: take $\bbeta_X=0$ and $\Sigma_{XZ}=0$. The sample $X^n$ is
then parameter-free and independent of $(Y^n,Z^n)$, so it may be
disclosed without removing the difficulty of estimating $\bbeta_Z$.
The remaining regression has covariate $Z$, response $Y$, and privacy
levels $(\eps_W,\eps_Y)=(\eps_2,\eps_1)$.

The same restriction is not useful for $\bbeta_X$: it leaves both the
response and target covariate at Server~1 and misses the cost of vertical
federation. Instead, we encode $\bbeta_X$ in the unknown cross-covariance.
Fix $b=1/2$ and an admissible Gaussian noise standard deviation $\sigma$.
Choose fixed constants $B_*>0$, $\alpha_*\in(0,1)$, and $\sigma_*^2>0$
as specified in Appendix~\ref{app:non-interactive-reductions}, and put
\begin{equation}\label{eq:covariance-slice}
\Theta_*=\{\bbeta_X\in\mathbb R^{d_X}:\|\bbeta_X\|_2=B_*\}.
\end{equation}
For $\bbeta_X\in\Theta_*$, consider the family
\begin{equation}\label{eq:covariance-encoded-family}
\Sigma(\bbeta_X)=
\begin{pmatrix}
I_{d_X}&-\bbeta_Xe_1^\top/b\\
-e_1\bbeta_X^\top/b&I_{d_Z}
\end{pmatrix},
\qquad
Y_i=X_i^\top\bbeta_X+bZ_{i,1}+\varepsilon_i,
\end{equation}
where $e_1$ is the first coordinate vector in $\mathbb R^{d_Z}$ and
$\varepsilon_i\sim N(0,\sigma^2)$ is independent of $(X_i,Z_i)$.
The constants ensure that this family belongs to $\mathcal P$.
Writing $Z_{-1}$ for the remaining coordinates, define
\begin{equation}\label{eq:covariance-encoded-transform}
V_i=(1-\alpha_*)Y_i-bZ_{i,1},
\qquad \mathcal N=(Y^n,Z_{-1}^n).
\end{equation}

\begin{lemma}[Covariance-encoded slice reduction]
	\label{lem:covariance-slice}
	Under~\eqref{eq:covariance-encoded-family}, with the definitions
	in~\eqref{eq:covariance-slice}--\eqref{eq:covariance-encoded-transform},
	\[
	V_i=X_i^\top\bbeta_X+\xi_i,
	\qquad
	\xi_i\sim N(0,\sigma_*^2),
	\]
	where the law of $\xi_i$ is parameter-free on $\Theta_*$. Moreover,
	$\mathcal N$ is parameter-free on $\Theta_*$ and independent of $(X^n,V^n)$.
\end{lemma}

We now relate estimation of $\bbeta_X$ in this submodel
to the auxiliary regression problem in
Section~\ref{sec:two-server-aux}.
Lemma~\ref{lem:covariance-slice} gives the regression
$V_i=X_i^\top\bbeta_X+\xi_i$, so the auxiliary covariate
and coefficient are $(W,\theta)=(X,\bbeta_X)$.
The remaining step is to explain why Server~2 can be
viewed as holding the response $V$, with its original
privacy budget.

Suppose both servers are also given $\mathcal N=(Y^n,Z_{-1}^n)$. By Lemma~\ref{lem:covariance-slice}, these variables have a distribution that does not depend on $\bbeta_X$ and are independent of $(X^n,V^n)$, so they provide no additional information about $\bbeta_X$. With $Y_i$ given, the relation $V_i=(1-\alpha_*)Y_i-bZ_{i,1}$ in~\eqref{eq:covariance-encoded-transform}
is an invertible transformation between $Z_{i,1}$ and $V_i$. Replacing one response $V_i$ therefore corresponds to replacing one record at Server~2, so its privacy guarantee also protects the responses in the auxiliary regression.

Thus both coefficient blocks lead to the auxiliary problem of Section~\ref{sec:two-server-aux}, with the servers' roles reversed between the two reductions.
Theorems~\ref{thm:beta-z-branch} and~\ref{thm:beta-x-branch} establish these reductions and their privacy guarantees. Their combination proves Theorem~\ref{th:lb-lin-reg-ni}. The complete proof is given in Appendix~\ref{app:proof-ni-minimax}.

\begin{remark}[Role of the unknown covariance]
	The cross-term lower bound exploits the fact that $\Sigma_{XZ}$ is unknown: the least-favorable family~\eqref{eq:covariance-encoded-family} varies it with $\bbeta_X$. Hence this construction is unavailable when $\Sigma_{XZ}$ is
	fixed and known, including when $\Sigma_{XZ}=0$; under such restrictions the
	fundamental difficulty may differ from the lower bound over $\cS_{XZ}$.
	This is consistent with the upper bound, which needs only the directional
	quantities $\Sigma_{XZ}\bbeta_Z$ and $\Sigma_{XZ}^{\top}\bbeta_X$, rather
	than an estimate of the entire cross-covariance matrix.
\end{remark}

\subsection{Why the same reductions cover interaction}
\label{sec:seq-lower-bounds}
The reductions in Section~\ref{sec:non-int-lower-bounds}
also apply to interactive protocols. They preserve one
message from each server on every fresh block, with either
server speaking first and the second message allowed to
depend on the first. The speaking order may also depend
on the past transcript.
The reduced experiment has privacy levels
$(\eps_W,\eps_Y)=(\eps_2,\eps_1)$ for $\bbeta_Z$ and
$(\eps_W,\eps_Y)=(\eps_1,\eps_2)$ for $\bbeta_X$.
Theorems~\ref{thm:seq-beta-z-branch} and~\ref{thm:seq-beta-x-branch}
verify the induced kernels and conditional privacy. Applying the
interactive auxiliary bound to these two experiments and combining
their risks gives Theorem~\ref{th:lb-lin-reg-int}; all details are in
Appendix~\ref{app:interactive-reductions}.

The lower bounds thus distinguish a genuine information constraint
from a limitation of one estimator. They also explain why speaking
order and unknown cross-covariance are central to the comparison.
The numerical studies that follow examine how these effects appear
in finite-sample implementations.

\section{Numerical Experiments}\label{sec:simul}
We examine our theoretical developments in numerical experiments on simulated data in this section. We will first demonstrate the cost of federation in vertical tasks, and then make a comparison of multiple algorithms within the non-interactive and interactive class. We also explore the effect of asymmetric privacy budgets and unequal dimensions on the estimation error. Every synthetic mechanism uses public clipping rules and the mentioned privacy budgets at each server. 

In the first experiments, $X$ and $Z$ have Gaussian marginals with identity covariance matrices and cross-covariance $\rho Q$, where $Q_{jk}=\mathbf 1_{\{j=k\}}$ is $d_X\times d_Z$. We take $\rho=0.25$ and, for each simulation setting, sample $\bbeta_X$ and $\bbeta_Z$ uniformly from the unit spheres $\SS^{d_X-1}$ and $\SS^{d_Z-1}$, respectively, so that
$\|\bbeta_X\|_2=\|\bbeta_Z\|_2=1$. These coefficient vectors are held fixed across the 50 replications within that setting. We use independent standard Gaussian regression errors. Each setting in these experiments uses 50 independent datasets with independent mechanism noise. We report the mean of the scaled squared error $\|\hat\bbeta-\bbeta\|_2^2/\|\bbeta\|_2^2$. The zero estimator has scaled squared error one. Appendix~\ref{app:simulation-details} gives the clipping, privacy accounting, and tuning details.

\subsection{Comparison of different privacy frameworks under equal budgets}
\begin{figure}[htbp]
	\centering
	\begin{subfigure}[htbp]{0.48\textwidth}
		\centering
		\includegraphics[width=\linewidth]
		{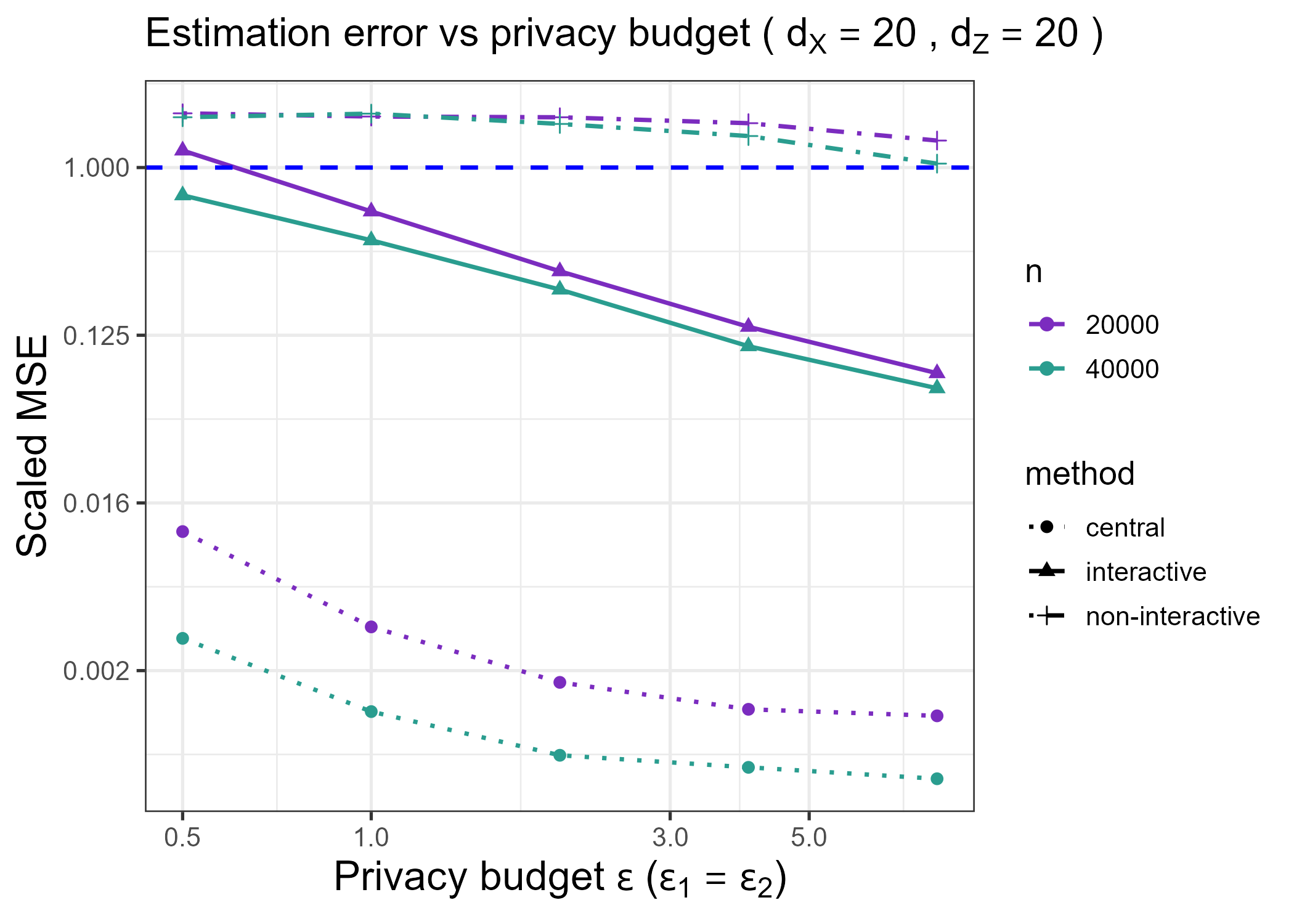}
		\caption{Mean squared errors against a common privacy budget $\varepsilon$ for various sample sizes $n$.}
		\label{fig:multi-comp-mse-vs-eps}
	\end{subfigure}\hfill
	\begin{subfigure}[htbp]{0.48\textwidth}
		\centering
		\includegraphics[width=\linewidth]
		{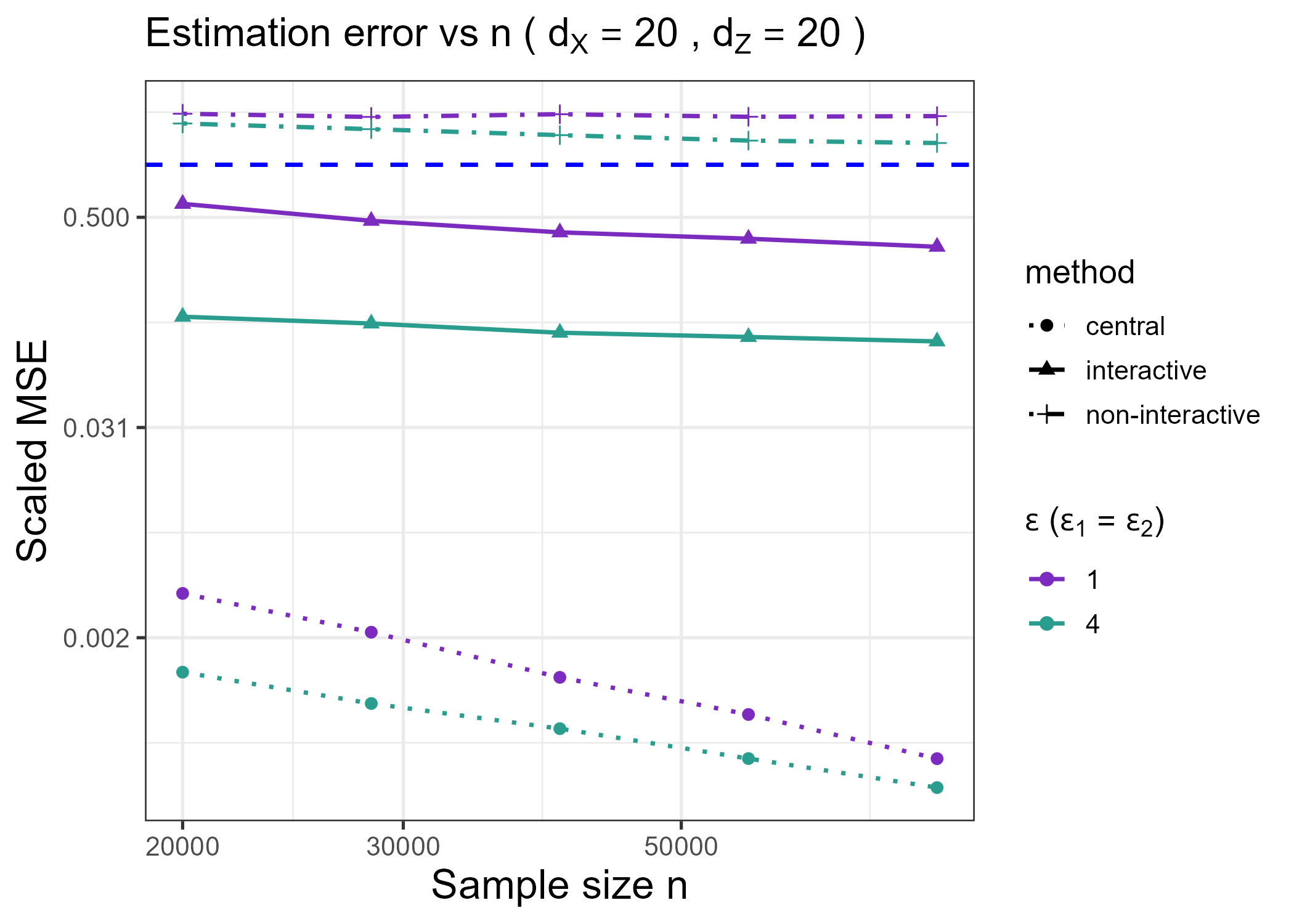}
		\caption{Mean squared errors against sample sizes for various values of the common privacy budget $\varepsilon$.}
		\label{fig:multi-comp-mse-vs-n}
	\end{subfigure}
	\caption{Mean squared errors under equal privacy budgets for different privacy mechanisms. Both X and Y axes use logarithmic scales. The dashed blue line shows the error of the estimator that sets all regression coefficients to zero.}
	\label{fig:simul-all-mse}
\end{figure}

In our first set of simulation experiments, we compare the vertically federated methods with that of central privacy. We fix the dimensions $d_X=d_Z=20$, cross-covariance parameter $\rho=0.25$, and use a common privacy budget $\eps(=\eps_1=\eps_2)$. We then study the change in MSE across different privacy mechanisms by varying the common privacy budget $\eps\in \{0.5,1,2,4,8\}$, while keeping the sample size fixed at 20000 and 40000. We also examine the effect of fixing $\eps$ at 1 or 4, and then varying the sample size from 20000 to 80000 across 5 different values equally spaced on a logarithmic scale. The results are given in Figure~\ref{fig:simul-all-mse}, where the Y-axis in both plots shows the scaled MSE, i.e., $\|\hat{\bbeta}-\bbeta\|^2/\|\bbeta\|^2$, where $\bbeta=(\bbeta_X^{\top}\, \bbeta_Z^{\top})^{\top}$ is the concatenated coefficient vector while $\hat{\bbeta}$ ranges over the different estimators. The points denote scaled MSE averaged over 50 replications.

Figure~\ref{fig:simul-all-mse} illustrates the cost of vertical federation. The smallest MSEs are found for central privacy, which refers to the case where $Y$, $X$, $Z$ are all contained in the same server. Across all methods, we see the familiar pattern of approximately linear decay in MSEs across both the privacy budget ($\eps$) and sample size $(n)$ when transformed in the logarithmic scale. Moreover, the above figure confirms our theoretically demonstrated advantage of the interactive mechanism. At small to moderate values of $\eps$, the non-interactive estimator obtained from  Algorithm~\ref{alg:lin-reg-gd-non-int} with $T=5$, $\eta=0.75$ behaves similar to a random vector of norm $\sqrt{2}$ and shows a scaled MSE of 2, and decays only for very high privacy budgets $(\eps\ge 4)$ and sample sizes $(n\ge 25000)$. In comparison, the interactive mechanism obtained from  Algorithm~\ref{alg:lin-reg-gd} with $T=10$, $\eta=0.75$, shows a rapidly decaying MSE in both plots across different $\eps$ and $n$ values.

\begin{figure}[htbp]
	\centering
	\begin{subfigure}[htbp]{0.48\textwidth}
		\centering
		\includegraphics[width=\linewidth]
		{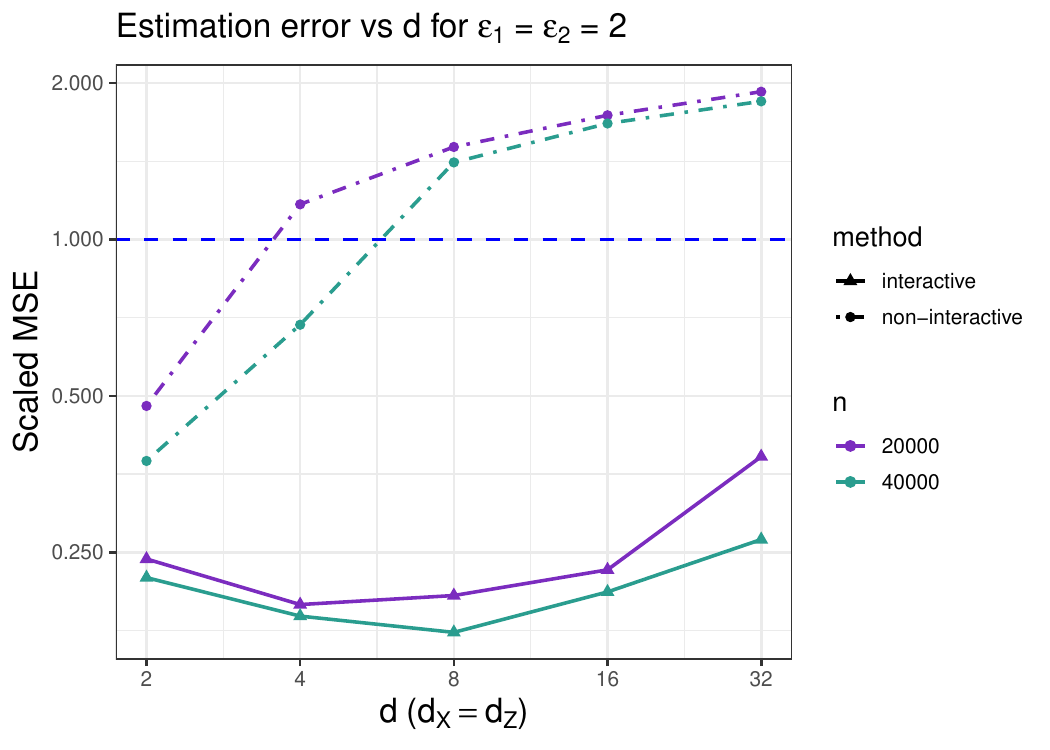}
		\caption{Mean squared errors against the common dimension for $\varepsilon_1=\eps_2=2$ and various sample sizes $n$.}
		\label{fig:multi-comp-mse-vs-d-eps2}
	\end{subfigure}\hfill
	\begin{subfigure}[htbp]{0.48\textwidth}
		\centering
		\includegraphics[width=\linewidth]
		{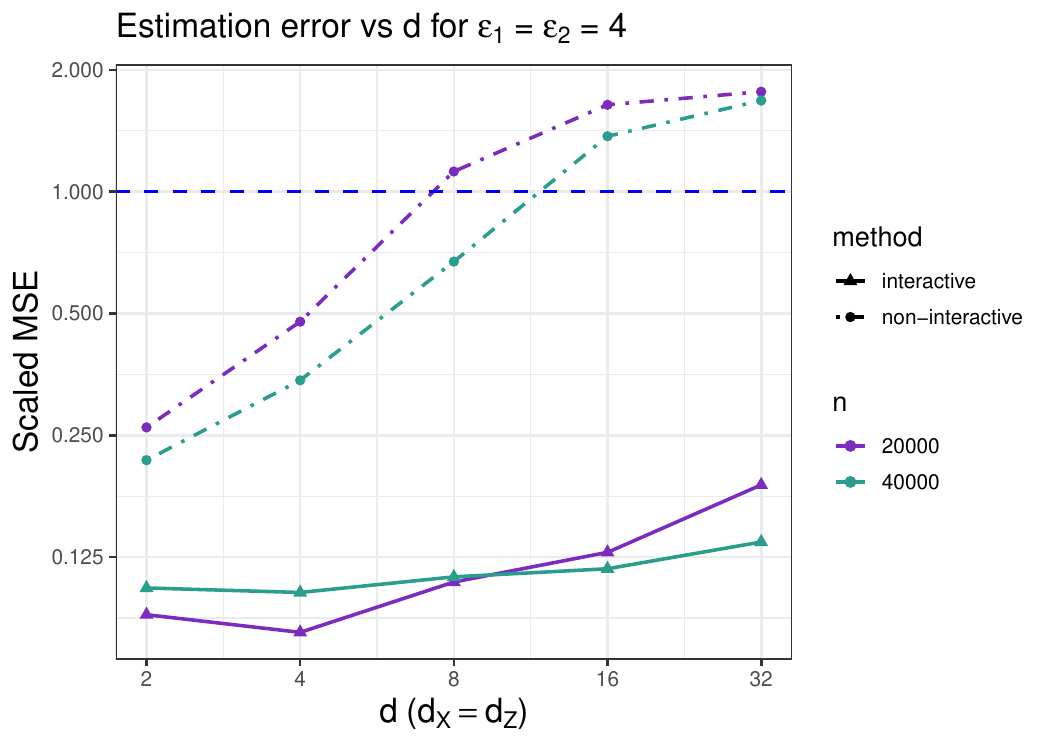}
		\caption{Mean squared errors against the common dimension for $\varepsilon_1=\eps_2=4$ and various sample sizes $n$.}
		\label{fig:multi-comp-mse-vs-d-eps4}
	\end{subfigure}
	\caption{Mean squared errors for the non-interactive and interactive mechanisms against the common dimension for two privacy budgets. Both X and Y axes use logarithmic scales. The dashed blue line shows the error of the zero estimator.}
	\label{fig:simul-all-mse-vs-d}
\end{figure}

Next, we examine the different dependence on dimension for the
non-interactive and interactive estimators. Figure~\ref{fig:simul-all-mse-vs-d} shows the scaled MSE as the common covariate dimension $d_X=d_Z=d$ varies over $\{2,4,8,16,32\}$, for sample sizes $n\in\{20000,40000\}$ and equal privacy budgets $\eps_1=\eps_2=\eps\in\{2,4\}$. The remaining settings follow the
preceding experiment. Up to logarithmic factors, Theorem~\ref{prop:rate-synthesis} predicts minimax risks $1\wedge d^2/(n\eps^2)$ and $1\wedge d/(n\eps^2)$ for non-interactive and interactive estimation, respectively, corresponding to quadratic and linear growth with dimension before the respective risks reach constant order. For both privacy budgets, the non-interactive error increases rapidly with dimension, approaching a scaled MSE of two at the larger values of $d$. The interactive error grows much more gradually and remains well below one throughout the displayed range. Evidently, the difference between the two methods becomes more pronounced as dimension increases. Increasing the common privacy budget from 2 to 4 improves accuracy, but the contrasting dependence on dimension persists at both sample sizes. These results illustrate the advantage of interaction as the number of covariates grows.

\subsection{Effect of asymmetry on the interactive estimators}
\begin{figure}[htbp]
	\centering
		\includegraphics[width=\linewidth]
		{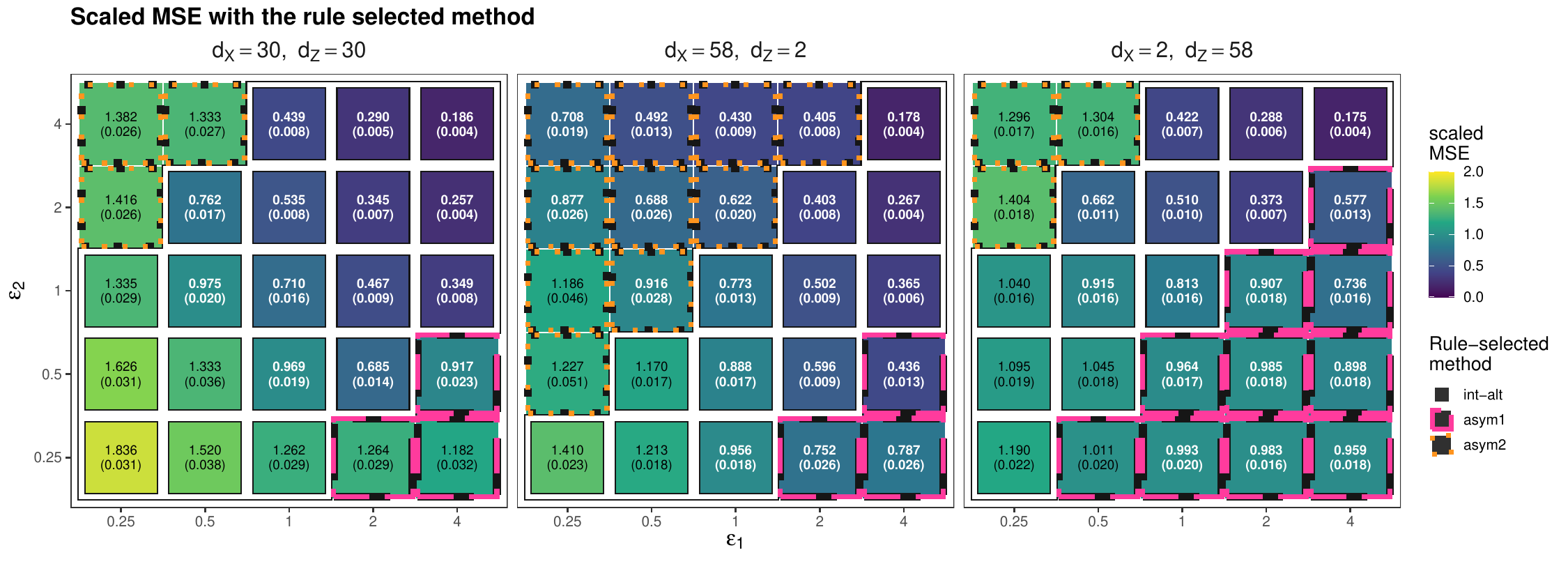}
	\caption{Scaled MSEs of the interactive procedure selected
		according to Table~\ref{tab:procedure-selector}, at different
		privacy budgets and sample size $n=20000$. Each cell reports
		the mean over 50 replications, with its Monte Carlo standard
		error in parentheses. Borders identify the selected
		speaking order.}
	\label{fig:simul-int-vs-eps1-eps2}
\end{figure}

We examine the performance of the speaking-order rule in Table~\ref{tab:procedure-selector} at $n=20000$, with the dimension pairs chosen as $(d_X,d_Z)\in\{(30,30),(58,2),(2,58)\}$ and privacy budgets $\eps_1,\eps_2\in\{0.25,0.5,1,2,4\}$. Figure~\ref{fig:simul-int-vs-eps1-eps2} reports the scaled MSE of the procedure selected by this rule at each budget pair. The selection uses only the dimensions and privacy budgets. The three procedures are denoted by ``int-alt'', ``asym1'', and ``asym2'', corresponding to alternating order, Server~1 first, and Server~2 first, respectively. We use 10 iterations for alternating order, and 5, 3 respectively for the Server~1 first, and Server~2 first speaking algorithms. We use a common step size $\eta=0.75$. Each cell reports the mean scaled MSE over 50 replications, with its Monte Carlo standard error in parentheses.

Figure~\ref{fig:simul-int-vs-eps1-eps2} illustrates how the selected speaking order and its estimation error depend
jointly on the dimensions and privacy budgets. The rule selects alternating order for comparable budgets and switches
to a fixed order when the budgets are sufficiently unequal, with the more permissive server speaking first. The boundaries between these choices differ across the three dimension settings. Accuracy generally improves as the privacy budgets increase: when $\eps_1=\eps_2=4$, the scaled MSE is approximately $0.18$ in all three settings. At smaller budgets, several configurations have scaled MSEs close to or above one, the error of the zero estimator.

For comparison, Figure~\ref{fig:best-interactive-appendix}
in the supplement reports the smallest empirical mean scaled MSE among the three procedures at each budget pair. We compare the public rule with this benchmark by computing the percentage increase in mean scaled MSE for each budget pair and summarizing these increases over the 25 pairs. For $(d_X,d_Z)=(30,30),(58,2),(2,58)$, respectively, the mean increases are $16.3\%$, $29.4\%$, and $26.7\%$, while the corresponding medians are $0\%$, $16.1\%$, and $0\%$. The rule's mean scaled MSE is within $20\%$ of the empirical minimum in $68\%$, $56\%$, and $76\%$ of the budget pairs, respectively.

The zero median increases in the balanced setting and the setting with larger $d_Z$ indicate that the rule given in Table~\ref{tab:procedure-selector} attains the empirical minimum in at least half of their budget pairs, although larger differences occur elsewhere. Both the mean and median increases are largest when the
response server holds the larger covariate block. These comparisons illustrate the distinction between choosing a procedure through worst-case risk bounds and minimizing finite-sample error under a particular design and fixed tuning choices.

	\section{NHANES Data Application}\label{sec:nhanes-application}
	
	We evaluate the proposed interactive procedure using the 2017--March
	2020 pre-pandemic National Health and Nutrition Examination Survey
	(NHANES). The analytic sample consists of 7,572 non-pregnant adults aged at least 20 years with at least one valid systolic blood-pressure measurement. The response $Y$ is each participant's mean over the available systolic readings.

	\paragraph{Vertical partition.} We construct a two-party vertical partition
	that follows the NHANES data-collection modalities. The label-holding
	$(Y,X)$ server represents the Mobile Examination Center (MEC) and contains
	eight examination and laboratory predictors, whereas the $Z$ server
	represents the household interview and contains 20 encoded demographic,
	socioeconomic, medication, and behavioral predictors.
	
	This construction should be viewed as a benchmark rather than as an
	existing institutional separation, because the public NHANES files can be
	linked for analysis. Nevertheless, it captures the defining structure of
	vertical federated learning: the same participants appear at both
	parties, the response is available only to the clinical party, and the
	feature blocks arise from distinct collection processes. It therefore
	approximates settings in which clinical outcomes and measurements are
	held separately from questionnaire or administrative covariates, while
	record linkage is available but pooling of raw features is restricted.
	
	\paragraph{Evaluation protocol.}
	We use a fixed random split of 4,543 training, 1,514 validation, and 1,515
	test observations. As non-private benchmarks, ordinary least squares
	(OLS) yields test $R^2=0.091$ using $X$ alone and $R^2=0.235$ using
	$(X,Z)$, indicating substantial incremental predictive information in
	the Interview block. We examine how this predictive gain changes with
	server-specific privacy budgets using an implementation of Algorithm~\ref{alg:lin-reg-gd} over
	$(\eps_1,\eps_2)\in\{0.5,1,2,4,8\}^2$, with
	$\delta_1=\delta_2=10^{-5}$. For this real-data illustration, we make
	practical adjustments to the theoretical algorithm: participant gradients are
	clipped in Euclidean norm and Gaussian noise is calibrated to the resulting
	replacement sensitivity using the analytic Gaussian mechanism of
	\citet{balle2018improving}. For each selected fit, we use 50 evaluation runs on the fixed test set. Each run randomly reassigns the training observations to blocks and draws fresh privacy noise.
	
	We report test $R^2$ and the relative coefficient discrepancy
	\[
	\frac{\|\hat\bbeta-\hat\bbeta_{\rm OLS}\|_2^2}
	{\|\hat\bbeta_{\rm OLS}\|_2^2},
	\]
	where $\hat\bbeta_{\rm OLS}$ is the matched non-private OLS fit on the
	training sample. We also compare one-sided fits in which noise is removed at one server, corresponding to $\eps=\infty$ for that server. We use both separately tuned fits and a comparison holding the other implementation choices fixed.

	\paragraph{Privacy and uncertainty scope.}
	Conditional on fixed preprocessing and tuning choices, the message mechanism has the stated serverwise privacy budgets. Preprocessing and validation selection use unprotected records, so the full selected pipeline is not an end-to-end private analysis. The reported variability is conditional on the fixed train--validation--test split, preprocessing, and selected tuning parameters. We compare the interactive fit with a joint non-interactive fit and a full-sample MEC-only fit on the same split. Appendix~\ref{app:nhanes-implementation} gives the preprocessing provenance, sensitivities, noise calibration, and tuning details.
	
\begin{figure}[h]
		\centering
		\begin{subfigure}[t]{0.48\textwidth}
			\centering
			\includegraphics[width=\linewidth]
			{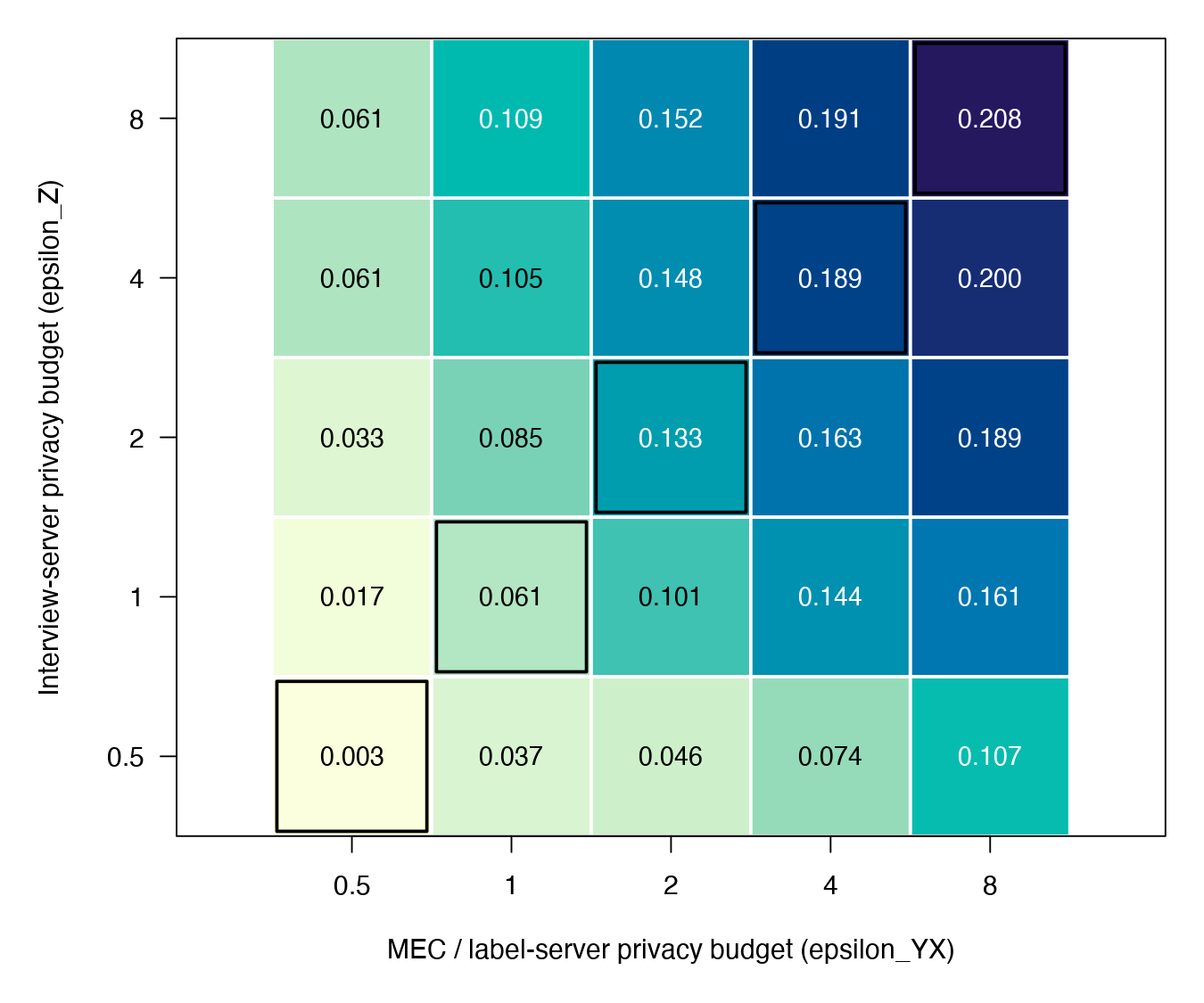}
			\caption{Mean held-out test $R^2$.}
			\label{fig:nhanes-asymmetric-r2}
		\end{subfigure}\hfill
		\begin{subfigure}[t]{0.48\textwidth}
			\centering
			\includegraphics[width=\linewidth]
			{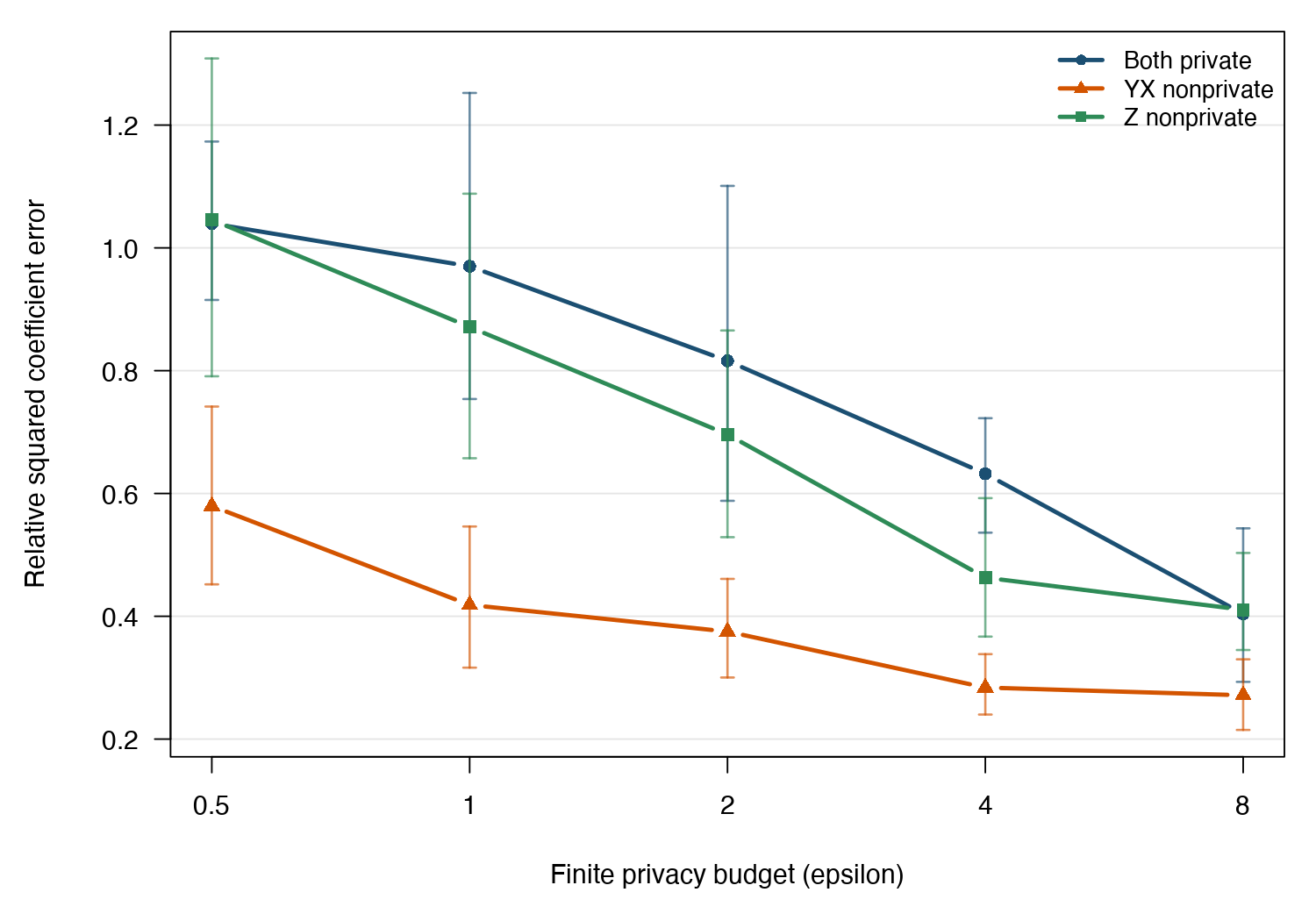}
			\caption{Relative coefficient error along three privacy paths.}
			\label{fig:nhanes-asymmetric-beta}
		\end{subfigure}
		\caption{NHANES results under asymmetric privacy budgets. Panel~(a)
			reports mean held-out test $R^2$ over 50 runs with
			fresh training-block assignments and privacy-noise draws after
			cell-specific validation tuning; black borders identify
			$\eps_1=\eps_2$. Panel~(b) reports relative coefficient discrepancy	along the symmetric path and two separately tuned one-sided paths. ``YX nonprivate'' denotes $(\eps_1,\eps_2)=(\infty,\eps)$, and ``Z nonprivate'' denotes
			$(\eps_1,\eps_2)=(\eps,\infty)$. Error bars are the 10th and
			90th percentiles across these runs, not population confidence
			intervals.}
		\label{fig:nhanes-application}
	\end{figure}

	\paragraph{Predictive performance.}
	Table~\ref{tab:nhanes-diagonal} summarizes the equal-budget results. As the common budget increases, the mean test $R^2$ rises from essentially zero to $0.208$, compared with $0.235$ for the full nonprivate OLS fit. This pattern shows how the total prediction error changes with the common budget. Figure~\ref{fig:nhanes-application}(a) also reveals an asymmetric response to the two budgets: $(\eps_1,\eps_2)=(1,8)$ gives mean $R^2=0.109$, whereas $(8,1)$ gives $0.161$. Both constraints affect accuracy, with greater sensitivity to the examination/response server's budget for this implementation.

\begin{table}[htbp]
\centering
\caption{NHANES test performance at equal privacy budgets. Each row summarizes 50 runs that vary the training-block assignments and privacy noise. The train--validation--test split, preprocessing, and tuning parameters are fixed, with $\delta_1=\delta_2=10^{-5}$. The percentiles describe variability across these runs.}
\label{tab:nhanes-diagonal}
\begin{tabular}{@{}ccc@{}}
\toprule
$\eps_1=\eps_2$ & Mean test $R^2$ & 10th--90th percentiles \\
\midrule
$0.5$ & $0.003$ & $[-0.038,\ 0.039]$ \\
$1$ & $0.061$ & $[-0.010,\ 0.114]$ \\
$2$ & $0.133$ & $[0.073,\ 0.173]$ \\
$4$ & $0.189$ & $[0.169,\ 0.210]$ \\
$8$ & $0.208$ & $[0.195,\ 0.225]$ \\
\bottomrule
\end{tabular}
\end{table}
	
	\paragraph{Matched protocol comparison.}
	We compare three fits on the same split at five budget pairs. The two joint fits use alternating interaction or parallel releases of private gradients and matched batch means. The examination-only fit divides the full training set into $T$ blocks and uses the full Server~1 budget on each block. All three fits use the same validation criterion, followed by 50 evaluation runs. Table~\ref{tab:nhanes-diagonal} reports the interactive fit from the staged search over the full budget grid. For Table~\ref{tab:nhanes-matched}, we retune the interactive fit using the grid in Appendix~\ref{app:nhanes-matched}, so its test $R^2$ can differ at the same budget pair.
	
	At equal budgets of $1$, the mean test $R^2$ of the interactive fit ($0.079$) is close to that of the Mobile Examination Center (MEC)-only fit ($0.076$), which uses only the covariates available in Server~1, i.e., the MEC. The differences are larger at equal budgets of $2$ and $4$. The interactive fit reaches $0.125$ and $0.180$, compared with $0.081$ and $0.084$ for the MEC-only fit. The joint interactive fit also has higher mean test $R^2$ than the joint parallel fit at each tested budget pair. Table~\ref{tab:nhanes-matched} reports each method's mean and its individual Monte Carlo standard error.

\begin{table}[!htbp]
\centering
\captionsetup{labelfont={color=blue}}
\caption{{Held-out $R^2$ in the NHANES comparisons. The MEC-only fit uses the full training sample. Parentheses give Monte Carlo standard errors over 50 runs at the fixed split.}}
\label{tab:nhanes-matched}
{
	\small\setlength{\tabcolsep}{5pt}
	\begin{tabular}{@{}cccccc@{}}
		\toprule
		$(\eps_1,\eps_2)$ & Interactive & Non-interactive & MEC (Server~1) only\\
		\midrule
		$(1,1)$ & $0.079\;(0.006)$ & $0.007\;(0.007)$ & $0.076\;(0.001)$ \\
		$(2,2)$ & $0.125\;(0.006)$ & $0.027\;(0.006)$ & $0.081\;(0.001)$ &\\ 
		$(4,4)$ & $0.180\;(0.003)$ & $0.038\;(0.005)$ & $0.084\;(0.001)$ \\
		$(1,8)$ & $0.101\;(0.004)$ & $0.035\;(0.007)$ & $0.076\;(0.001)$ \\
		$(8,1)$ & $0.161\;(0.003)$ & $0.020\;(0.009)$ & $0.085\;(0.001)$ \\
		\bottomrule
	\end{tabular}
}
\end{table}

	\paragraph{Coefficient discrepancy.}
	The coefficient results in Figure~\ref{fig:nhanes-application}(b) are consistent with the predictive comparison. At a finite budget of $0.5$, the mean relative discrepancy is $1.04$ when both servers are private, $0.58$ when only the Interview server remains private, and $1.05$ when only the label server remains private. At a finite budget of $8$, the	corresponding values are $0.40$, $0.27$, and $0.41$. 

    In the separately tuned profiles, removing noise at the MEC server produces the larger reduction. To isolate the effect of noise removal, we hold the fully private tuning choices and sampled blocks fixed at equal budgets. At $\eps=2$, the mean discrepancy is $0.826$ with both servers private, $0.614$ after removing MEC-server noise, and $0.723$ after removing interview-server noise. The same ordering holds at $\eps=1$ and $4$ in this comparison. This shows greater sensitivity to the MEC server's noise for the fitted procedure and split.

\section{Discussion}\label{sec:discussion}

This paper develops private estimators and risk bounds for vertical federated  linear regression when two servers hold complementary variables for the same individuals. The estimators recover the directions needed for gradient updates rather than the full cross-covariance matrix. The non-interactive procedure attains the minimax rate up to logarithmic factors. The interactive procedures attain the lower bound, up to logarithmic factors, in the stated regimes and give explicit upper bounds elsewhere.

Allowing one server to respond to the other's current message can change the best possible accuracy. With comparable dimensions and budgets, interaction reduces the leading dimension dependence from quadratic to linear. With unequal budgets, the preferred speaking order depends on the block dimensions and on which server holds the response. Keeping all products of privacy errors also shows that unequal dimensions can permit matching bounds at sample sizes below the general sufficient threshold.

These conclusions concern linked records, unknown cross-covariance, and record-level privacy for each server. The non-interactive class forbids responses within a block, whereas the interactive class permits one message from each server in either order. Theorem~\ref{th:int-general} states the bounds, and Theorem~\ref{prop:rate-synthesis} identifies where they match. The sample-size condition \eqref{eq:rate-synthesis-absorption} gives matching upper and lower bounds for all budget orderings, but is not needed in the three regimes in the interactive case of Theorem~\ref{prop:rate-synthesis}.

In the NHANES benchmark, the joint interactive fit has higher mean test $R^2$ than the joint parallel fit across the tested budgets. At the smallest equal budget, its accuracy is close to that of a full-sample MEC-only fit. At the two larger equal budgets in the matched comparison, the joint interactive fit shows a larger predictive gain. These results describe prediction on a fixed public-data split. Deployment with confidential data would require accounting for data preparation, tuning, and any released evaluation statistics.

Two theoretical questions remain. First, when block dimensions are comparable and privacy budgets are extremely unequal, the lower bound contains a quadratic dimension factor, whereas the available construction has a cubic factor. Proposition~\ref{prop:int-envelope-excess} quantifies the resulting gap. Closing it will require a better procedure, a stronger lower bound, or both. Second, additional messages on the same block or repeated use of the records may further improve accuracy. Such protocols belong to a larger class and require a separate analysis. Both are interesting problems for future research.

\bibliographystyle{plainnat}
\bibliography{references-new}

	\clearpage
\appendix
\section*{Supplementary Material}
\addcontentsline{toc}{section}{Supplementary Material}
This supplement gives the proofs and implementation details for the
comparison between non-interactive and two-message interactive regression.
Appendix~\ref{app:implementation} verifies full-transcript privacy.
Appendix~\ref{app:upper-bounds} proves the risk bounds for the estimators.
Appendix~\ref{app:lower-bounds} first establishes information bounds,
then applies them to each coefficient block.
Appendices~\ref{app:simulation-details} and~\ref{app:nhanes-implementation}
give the simulation and NHANES details.
The one-step full-moment estimator and its privacy proof appear beside
its simulation comparison in Appendix~\ref{app:one-step}.
Notation and assumptions follow the main paper unless stated otherwise.

\paragraph{Reading guide.}
The table locates the main arguments and implementation details.
Appendix~\ref{app:upper-moments} states and proves the shared moment
bounds before their use in the estimator proofs. For the lower bounds,
Appendix~\ref{app:shared} develops the common information tools,
Appendix~\ref{app:auxiliary-proof} treats regression across two Servers,
and Appendices~\ref{app:non-interactive-reductions}--\ref{app:interactive-reductions}
apply those results to the two coefficient blocks.
\begin{center}
	\small
	\begin{tabular}{@{}p{.50\linewidth}p{.35\linewidth}r@{}}
		\toprule
		Result or construction & Location & Page\\
		\midrule
		Full-transcript privacy and Proposition~\ref{prop:normal-form-equivalence}
		& Appendix~\ref{app:protocol-proofs} & \pageref{app:protocol-proofs}\\[3pt]
		Main rates and matching regimes, Theorem~\ref{prop:rate-synthesis}
		and Theorem~\ref{th:int-general}
		& Appendix~\ref{app:envelope-comparison} & \pageref{app:envelope-comparison}\\[3pt]
		Non-interactive upper bound, Theorem~\ref{th:up-bd-ni-grad}
		& Appendix~\ref{app:non-interactive-proof} & \pageref{app:non-interactive-proof}\\[3pt]
		Interactive upper bounds, Theorems~\ref{th:up-bd-int-grad} and~\ref{th:up-bd-int-grad-asym}
		& Appendix~\ref{app:effective-budget-proof} 
		& \pageref{app:effective-budget-proof} \\[3pt]
		Non-interactive and interactive lower bounds, Theorems~\ref{th:lb-lin-reg-ni} and~\ref{th:lb-lin-reg-int}
		& Appendices~\ref{app:non-interactive-reductions}, \ref{app:interactive-reductions}
		& \pageref{app:non-interactive-reductions}, \pageref{app:interactive-reductions}\\[3pt]
		Auxiliary regression bounds, Lemmas~\ref{lem:two-server} and~\ref{lem:two-server-sequential}
		& Appendix~\ref{app:auxiliary-proof} & \pageref{app:auxiliary-proof}\\[3pt]
		Synthetic mechanisms and uncertainty summaries
		& Appendix~\ref{app:simulation-details} & \pageref{app:simulation-details}\\[3pt]
		Full-moment comparator and privacy proof
		& Appendix~\ref{app:one-step} & \pageref{app:one-step}\\[3pt]
		NHANES preprocessing, fitting, and diagnostics
		& Appendix~\ref{app:nhanes-implementation} & \pageref{app:nhanes-implementation}\\
		\bottomrule
	\end{tabular}
\end{center}

\section{Protocol Details}\label{app:implementation}
We first verify the full-transcript privacy guarantee and the
two-message normal form. We then specify the non-interactive gradient messages,
using the Gaussian calibration in~\eqref{eq:analytic-gaussian-multiplier}.
The full-moment comparator is given separately in
Appendix~\ref{app:one-step}, alongside its empirical evaluation.
Privacy budgets are allocated
within each fresh block; releases that reuse observations share the
corresponding Server's budget.

\subsection{Full-transcript privacy and the two-message normal form}
\label{app:protocol-proofs}
The definitions in Section~\ref{sec:protocols} impose privacy on each
conditional release. The first argument verifies the resulting guarantee
for the complete transcript; the second identifies the two equivalent
representations of the interactive protocol class.

\begin{proposition}[Exact two-message normal-form equivalence]
	\label{prop:normal-form-equivalence}
	The sequential class in Definitions~\ref{def:two-server-samplesplit}--\ref{def:seq-two-server-dp} is exactly the class of conditionally serverwise-private two-message fully interactive fresh-block protocols. The equivalence preserves the joint law of the public transcript, the estimator, the serverwise privacy budgets, and the block sizes.
\end{proposition}

\medskip

\begin{proof}[Privacy of the full transcript]
	Fix the other Server's database and the index of a changed record at
	Server~$j$. All messages before the block containing that record have the
	same distribution under the adjacent databases. Within the affected
	block, Server~$j$'s release is private for every fixed preceding message;
	a response from the other Server is post-processing with its database
	held fixed. Every later block uses unchanged observations, so its
	messages are further randomized post-processing of the transcript.
	Integrating the conditional privacy inequalities proves the required privacy statements for the full transcript with the same
	$(\eps_j,\delta_j)$. Multiple components released by one Server on the
	affected block must therefore share its budget, whereas disjoint fresh
	blocks do not incur an additional composition cost.
	
	For a replacement at both servers in the same block, one conditions on the common past and public randomness. In the selected order, each channel changes through one local record, with the second channel evaluated at every fixed first message. Basic sequential composition gives $(\eps_1+\eps_2, \delta_1 +\delta_2)$-DP for the affected block.
	Integrating over the common past and applying post-processing to the later blocks gives the same bound for the full transcript. The non-interactive case is included by representing the second release as a channel that ignores the first.
\end{proof}

\begin{proof}[Proof of Proposition~\ref{prop:normal-form-equivalence}]
	A protocol in Definition~\ref{def:two-server-samplesplit} already has the stated two-message form. Conversely, expose the first-speaker indicator of any two-message fully interactive fresh-block protocol as $O_k$. If Server~1 speaks first, take its first kernel as $M_{1,k}$ and the	conditional response kernel as $M_{2,k}$; if Server~2 speaks first,
	reverse the roles. Regular conditional distributions exist on the
	standard Borel message spaces used here. This reproduces the transcript
	law exactly. The conditional privacy requirements are identical after
	this relabeling, and the final estimator is unchanged because it is a
	measurable function of the same transcript.
\end{proof}

\section{Upper Bounds: Constructions and Proofs}\label{app:upper-bounds}
We first verify Gaussian noise calibration and prove the shared
moment bounds. We then follow the order of Section~\ref{sec:up-bd}:
non-interactive estimation, interactive bounds valid at every sample size,
and the implementations selected by effective budgets.
The comparison with the lower bound follows the general interactive
result. Each proof treats privacy on arbitrary databases separately
from risk under Assumption~\ref{assum:params}.

\subsection{Gaussian calibration and moment bounds}\label{app:upper-moments}

Throughout the upper-bound proofs, write
$\tilde\eps_j=\eps_j/\sqrt{\log(2/\delta_j)}$; hence
$a_j=\tilde\eps_j^{-2}$. These quantities describe the Gaussian noise scale; they do not
replace the original privacy budgets.

The symbol $n$ denotes the full sample size, $N$ a fresh-block size,
and $m$ a within-block batch size when batching is used. The effective
scales $a_j$ include Gaussian calibration logarithms; all privacy
statements refer to the original $(\eps_j,\delta_j)$ budgets and their
explicitly allocated fractions.

\subsubsection{Gaussian privacy calibration}
\label{app:gaussian-calibration}
We first derive the privacy guarantee used by every Gaussian release.
Fix a privacy budget $e>0$.
Let two query values be separated by $h$, and add isotropic Gaussian
noise of coordinate standard deviation $s>0$. Under the first output
law $P$, the log density ratio against the second law $Q$ is
$L\sim N(\alpha^2/2,\alpha^2)$, where $\alpha=h/s$.
Indeed, expanding the two squared distances in their Gaussian densities
gives this linear function of the noise.
For every measurable set $A$,
\[
P(A)-e^eQ(A)\le\int(p-e^eq)_+
=P(L>e)-e^eQ(L>e)
=\Phi(\alpha/2-e/\alpha)-e^e\Phi(-\alpha/2-e/\alpha).
\]
The event $\{p>e^eq\}$ attains the integral, and reversing the
two means gives the same expression. If $\varphi$ denotes the
standard normal density, differentiation with respect to $\alpha$
gives $\varphi(\alpha/2-e/\alpha)>0$; here
$e^e\varphi(-\alpha/2-e/\alpha)=\varphi(\alpha/2-e/\alpha)$.
Thus the worst case is $h=\Delta$, the sensitivity.
The expression increases continuously from zero to one as $\alpha$
increases from zero to infinity. Consequently
$s=\Delta\kappa(e,\delta')$, with the multiplier in
\eqref{eq:analytic-gaussian-multiplier}, gives exactly the required
$(e,\delta')$ guarantee; for $\Delta=0$ use a deterministic release.
This also proves existence and uniqueness of that multiplier.

The following bound controls the analytic Gaussian multiplier in the
risk calculations.

For $0<\varepsilon\le c_0$ and $0<\delta<1$, put
$\ell=\log(1.25/\delta)$ and define
\[
\bar\kappa
=\frac{\sqrt{2\ell}+\sqrt{2\ell+2\varepsilon}}
{2\varepsilon}.
\]
Then $\varepsilon\bar\kappa-1/(2\bar\kappa)=\sqrt{2\ell}$. Consequently, the analytic Gaussian
privacy profile at $\bar\kappa$ satisfies 
\[
\Phi\!\left(\frac1{2\bar\kappa}
-\varepsilon\bar\kappa\right)
-e^\varepsilon
\Phi\!\left(-\frac1{2\bar\kappa}
-\varepsilon\bar\kappa\right)
\le \Phi(-\sqrt{2\ell})
\le e^{-\ell}
<\delta.
\]
Thus $\bar\kappa$ is a sufficient Gaussian multiplier. By minimality of
the analytic multiplier in~\eqref{eq:analytic-gaussian-multiplier},
\begin{equation}\label{eq:analytical-classical-comp}
\kappa(\varepsilon,\delta)
\le \bar\kappa
=\frac{1+\sqrt{1+\varepsilon/\ell}}2\,
\kappa_{\mathrm{cl}}(\varepsilon,\delta)
\le C(c_0)\cdot\frac{2\sqrt{\log(1.25/\delta)}}{\eps},
\end{equation}
where $\kappa_{\mathrm{cl}}(\varepsilon,\delta)=\sqrt{2\log(1.25/\delta)}/\varepsilon$ and
\[
C(c_0)=\frac{1+\sqrt{1+c_0/\log(1.25)}}2.
\]
The Gaussian moment and tail bounds below therefore remain valid under
analytic calibration, with constants depending only on $c_0$.

\subsubsection{Paired moments and local covariances}
We use this variance bound in two complementary estimates.
The first lemma controls paired vector--scalar moments, including the
cross-block directions used by the non-interactive gradient procedure.
The second controls the local covariance estimates in that procedure.
Neither requires a private estimate of the full cross-covariance matrix.

\begin{lemma}[Private paired and directional moments]\label{lem:nu-est-bound}
	Assume Assumption~\ref{assum:params}, $n\ge2$, $0<\eps_k\le c_0$ and
	$0<\delta_k<1$ for $k\in\{1,2\}$, where $c_0>0$ is fixed. Let us write
	$\ell_n=\log n$ and $a_k=\log(2/\delta_k)/\eps_k^2$.
	There exist sufficiently large constants $C,C_X,C_Z,C_Y,C_q,C_{xy}$,
	depending only on $c_0$, the constants in Assumption~\ref{assum:params},
	the fixed budget fractions, the stated uniform sub-Gaussian bounds
	on $(U,V)$ in part (i), and a fixed coefficient bound $C_p$, such that
	the following hold. Use $R_x=C_X\sqrt{\ell_n}$,
	$R_z=C_Z\sqrt{\ell_n}$, $R_y=C_Y\sqrt{\ell_n}$,
	scalar-projection radii $R_q=C_q\sqrt{\ell_n}$ and
	$R_{x,y}=C_{xy}\ell_n$.
	
	\begin{enumerate}
		\item[(i)] \emph{(Paired vector--scalar batch means.)}
		Let $(U_i,V_i)_{i=1}^N$ be independent copies of a centered pair with
		$U_i\in\RR^p$ and $V_i\in\RR$, where the sub-Gaussian norms of the
		coordinates of $U_i$ and of $V_i$ are uniformly bounded. Here $1\le N\le n$.
		For any integer $1\le m\le N$, form $B=\lfloor N/m\rfloor$ matched batches
		$S_1,\ldots,S_B$ of size $m$, retaining $N_m=Bm$ rows, and put
		\[
		\bar U^{(j)}=\frac1m\sum_{i\in S_j}\Pi_{R_U}(U_i),\qquad
		\bar V^{(j)}=\frac1m\sum_{i\in S_j}\Pi_{R_V}(V_i),
		\]
		where $R_U=C_U\sqrt{\ell_n}$ and $R_V=C_V\sqrt{\ell_n}$ have sufficiently
		large fixed constants. The vector clipping is coordinatewise. Define
		\[
		\hat M_{UV}=\frac mB\sum_{j=1}^B
		(\bar U^{(j)}+\bw_U^{(j)})(\bar V^{(j)}+w_V^{(j)}),
		\qquad M_{UV}=\EE[UV].
		\]
		The Gaussian noises are mutually independent and independent of the data.
		At allocated budgets $(e_U,d_U)$ and $(e_V,d_V)$, their variances are
		\[
		\bw_U^{(j)}\sim N(0,s_U^2I_p),\quad
		s_U^2=\frac{4pR_U^2}{m^2}\kappa(e_U,d_U)^2,
		\qquad
		w_V^{(j)}\sim N(0,s_V^2),\quad
		s_V^2=\frac{4R_V^2}{m^2}\kappa(e_V,d_V)^2.
		\]
		Write $a_U=\log(2/d_U)/e_U^2$ and $a_V=\log(2/d_V)/e_V^2$, with
		$0<e_U,e_V\le c_0$. Then
		\begin{equation}\label{eq:paired-vector-scalar-unoptimized}
		\EE\|\hat M_{UV}-M_{UV}\|^2
		\le C\left\{
		\frac{pm}{N}
		+\frac{pR_V^2a_V}{N}
		+\frac{p^2R_U^2a_U}{N}
		+\frac{p^2R_U^2R_V^2a_Ua_V}{Nm}
		\right\}.
		\end{equation}
		Consequently, if the integer batch size
		\[
		m_0=1\vee\left\lceil C\ell_n\sqrt{pa_Ua_V}\right\rceil
		\]
		satisfies $m_0\le N$, taking $m=m_0$ gives
		\begin{equation}\label{eq:paired-vector-scalar-optimized}
		\EE\|\hat M_{UV}-M_{UV}\|^2
		\le C\ell_n\left\{
		\frac pN+\frac{p^2a_U}{N}+\frac{pa_V}{N}\right\}.
		\end{equation}
		The unoptimized bound holds also for capped batch sizes. No optimized
		bound for an unprojected moment estimator is asserted when $m_0>N$.
		
		\item[(ii)] \emph{(The outcome moments in Algorithm~\ref{alg:lin-reg-gd-non-int-one-step}.)}
		Let $\hat\bnu_Z$ be the paired estimator in (i) for $(U,V)=(Z,Y)$ on
		$N=n$ rows, with budgets equal to the prescribed fixed fractions of
		$(\eps_2,\delta_2)$ and $(\eps_1,\delta_1)$, respectively. Use the feasible
		choice $m_{ZY}=1\vee\lceil C\ell_n\sqrt{d_Za_1a_2}\rceil\le n$.
		Let $\hat\bnu_X$ be the local coordinate-clipped mean of $X_iY_i$, with
		radius $R_{x,y}$ and analytically calibrated Gaussian noise at its
		prescribed fixed fraction of $(\eps_1,\delta_1)$.
		For $\bnu=(\bnu_X^\top\,\bnu_Z^\top)^\top$ and
		$\hat\bnu=(\hat\bnu_X^\top\,\hat\bnu_Z^\top)^\top$,
		\begin{equation}\label{eq:hat-nu-upbd-0}
		\EE\|\hat\bnu-\bnu\|^2
		\le C\ell_n\left\{
		\frac{d_X+d_Z}{n}
		+\frac{d_X^2\ell_n\log(2/\delta_1)}{n^2\eps_1^2}
		+\frac{d_Z^2\log(2/\delta_2)}{n\eps_2^2}
		+\frac{d_Z\log(2/\delta_1)}{n\eps_1^2}\right\}.
		\end{equation}
		More generally, on $N$ fresh rows the local estimator obeys
		\begin{equation}\label{eq:local-xy-moment-upbd}
		\EE\|\hat\bnu_X-\bnu_X\|^2
		\le C\left\{\frac{d_X}{N}
		+\frac{d_X^2\ell_n^2a_1}{N^2}\right\}.
		\end{equation}
		
		\item[(iii)] \emph{(Directional cross moments for Algorithm~\ref{alg:lin-reg-gd-non-int}.)}
		Let $\mathcal F$ be the past transcript, independent of a fresh block
		of $N$ rows, and let $u\in\RR^{d_X}$ and $v\in\RR^{d_Z}$ be
		$\mathcal F$-measurable with $\|u\|,\|v\|\le C_p$.
		Apply the construction in (i), conditionally on $\mathcal F$, to
		$(X,Z^\top v)$ and $(Z,X^\top u)$, respectively, clipping each scalar
		projection before averaging. With feasible directional batch sizes
		\[
		m_{XZ}^{\rm dir}=1\vee\left\lceil C\ell_n\sqrt{d_Xa_1a_2}\right\rceil,
		\qquad
		m_{ZX}^{\rm dir}=1\vee\left\lceil C\ell_n\sqrt{d_Za_1a_2}\right\rceil,
		\]
		the resulting estimates satisfy, almost surely,
		\begin{align}
		\EE\left[\|\hat M_{XZ}(v)-\Sigma_{XZ}v\|^2\mid\mathcal F\right]
		&\le C\ell_n\left\{\frac{d_X}{N}
		+\frac{d_X^2a_1}{N}+\frac{d_Xa_2}{N}\right\},
		\label{eq:xz-directional-moment-upbd}\\
		\EE\left[\|\hat M_{ZX}(u)-\Sigma_{XZ}^{\top}u\|^2\mid\mathcal F\right]
		&\le C\ell_n\left\{\frac{d_Z}{N}
		+\frac{d_Z^2a_2}{N}+\frac{d_Za_1}{N}\right\}.
		\label{eq:zx-directional-moment-upbd}
		\end{align}
		The unoptimized bound in (i) applies for any other feasible batch size.
		
		\item[(iv)] \emph{(Outcome and residual moments for Algorithm~\ref{alg:lin-reg-gd-non-int}.)}
		Under the same conditioning, applying (i) to $(Z,Y)$ on fresh rows gives
		\begin{equation}\label{eq:zy-fresh-moment-upbd}
		\EE\left[\|\hat M_{ZY}-\bnu_Z\|^2\mid\mathcal F\right]
		\le C\ell_n\left\{\frac{d_Z}{N}
		+\frac{d_Z^2a_2}{N}+\frac{d_Za_1}{N}\right\}.
		\end{equation}
		For the combined residual transcript, set
		\[
		\tilde V_i(u)=\Pi_{R_y}(Y_i)-\Pi_{R_q}(X_i^\top u),\qquad
		\bar V^{(j)}(u)=\frac1m\sum_{i\in S_j}\tilde V_i(u).
		\]
		Use a single scalar Gaussian release of these batch means with sensitivity
		$2(R_y+R_q)/m$ at the allocated response-server budget, paired with the
		private Z-vector batch means. Its moment estimate $\hat M_{Z,Y-Xu}$ satisfies
		\begin{equation}\label{eq:zy-residual-moment-upbd}
		\EE\left[\|\hat M_{Z,Y-Xu}-(\bnu_Z-\Sigma_{XZ}^{\top}u)\|^2
		\mid\mathcal F\right]
		\le C\ell_n\left\{\frac{d_Z}{N}
		+\frac{d_Z^2a_2}{N}+\frac{d_Za_1}{N}\right\}.
		\end{equation}
		Both optimized bounds use a feasible batch size of order
		$1\vee\ell_n\sqrt{d_Za_1a_2}$; otherwise (i) gives their unoptimized versions,
		with $R_V=R_y+R_q$ for the residual. The residual statement also holds
		for a direct scalar clipping of $Y-X^\top u$ at a sufficiently large
		constant times $\sqrt{\ell_n}$, with its corresponding scalar sensitivity.
	\end{enumerate}
\end{lemma}

\begin{lemma}[Local covariance moments]\label{lem:sigmaxz-est-bound}
	Under Assumption~\ref{assum:params}, let $n\ge2$ and
	$W\in\{X,Z\}$ have dimension $p=d_W$. Consider $N$ fresh observations
	with $p\le N\le n$, and put $\ell_n=\log n$.
	Let $j=1$ for $W=X$ and $j=2$ for $W=Z$, with
	$0<\eps_j\le c_0$, $0<\delta_j<1/2$, and
	$a_j=\log(2/\delta_j)/\eps_j^2$.
	For a sufficiently large fixed $C_W$, set
	$R_w=C_W\sqrt{\ell_n}$, $\rho_W=\sqrt p R_w$, and
	\[
	\widetilde W_i=W_i\min\{1,\rho_W/\|W_i\|_2\},
	\qquad
	\hat\Sigma_{WW}=N^{-1}\sum_{i=1}^N
	\widetilde W_i\widetilde W_i^\top+E_W,
	\]
	with $\widetilde W_i=0$ when $W_i=0$.
	The noise $E_W$ is independent of the data and isotropic Gaussian
	in the space of symmetric matrices with its Frobenius inner product.
	Choose a fixed $\lambda_j\in(0,1]$ and set
	$(\eps'_j,\delta'_j)=(\lambda_j\eps_j,\lambda_j\delta_j)$.
	Use standard deviation
	$(2\rho_W^2/N)\kappa(\eps'_j,\delta'_j)$ in each Frobenius-orthonormal coordinate.
	Then this query is $(\eps'_j,\delta'_j)$-DP and
	\[
	\E\|\hat\Sigma_{WW}-\Sigma_{WW}\|_{\rm op}^2
	\le C\left\{\frac pN+\frac{p^3\ell_n^2a_j}{N^2}\right\}.
	\]
	The constants depend only on the fixed model bounds, $c_0$, and the
	budget fraction. The same bound holds conditionally on a past
	transcript independent of the fresh observations.
\end{lemma}

\medskip

\subsubsection{Proofs of the moment bounds}\label{app:moment-proofs}
We now prove the two moment lemmas above. The calculations account
for sampling variation, clipping, and both private batch-mean noises.
\begin{proof}[Proof of Lemma~\ref{lem:nu-est-bound}]
	We write $\bnu=(\bnu_X^\top\,\bnu_Z^\top)^\top$, where
	$\bnu_X=\EE[XY]$ and $\bnu_Z=\EE[ZY]$. We first prove (i), retaining the
	four-term expansion for $\bnu_Z$ with $(U,V)=(Z,Y)$ as a special case.
	Throughout this calculation, $N_m=Bm$ is the actual number of retained rows.
	In particular, $N/2\le N_m\le N$ even when $m$ does not divide $N$.
	
	Expanding the paired estimator gives $\hat M_{UV}=A_1+A_2+A_3+A_4$, where
	\begin{align*}
	A_1&=\frac mB\sum_{j=1}^B\bar U^{(j)}\bar V^{(j)},&
	A_2&=\frac mB\sum_{j=1}^B\bar U^{(j)}w_V^{(j)},\\
	A_3&=\frac mB\sum_{j=1}^B\bw_U^{(j)}\bar V^{(j)},&
	A_4&=\frac mB\sum_{j=1}^B\bw_U^{(j)}w_V^{(j)}.
	\end{align*}
	
	We first study $A_1$. Clipped mean-zero variables need not remain mean zero.
	We therefore initially use the unclipped batch means $\bar U_0^{(j)}$ and
	$\bar V_0^{(j)}$, and define $A_1^0=(m/B)\sum_j\bar U_0^{(j)}\bar V_0^{(j)}$.
	Expanding these means,
	\[
	A_1^0=\frac1{N_m}\sum_{i=1}^{N_m}U_iV_i+R_m,
	\qquad
	R_m=\frac1{N_m}\sum_{j=1}^B
	\sum_{\substack{i,i'\in S_j\\i\ne i'}}U_iV_{i'}.
	\]
	Since $\EE U=0$ and $\EE V=0$, $\EE R_m=0$. Independence across rows
	implies that only the identical and reversed ordered pairs survive in
	the second-moment expansion of $R_m$. Consequently,
	\begin{align*}
	\EE\|R_m\|^2
	&=\frac{Bm(m-1)}{N_m^2}
	\left\{\EE\|U\|^2\,\EE[V^2]+\|\EE[UV]\|^2\right\}\\
	&\le\frac{Cp(m-1)}{N_m}.
	\end{align*}
	The same-row moment is bounded by fourth moments, not by an assertion
	that clipping contracts variance:
	\[
	\EE\|UV\|^2=\sum_{r=1}^p\EE[U_r^2V^2]
	\le\sum_{r=1}^p(\EE U_r^4\,\EE V^4)^{1/2}\le Cp.
	\]
	Thus independence across rows gives
	\[
	\EE\left\|\frac1{N_m}\sum_{i=1}^{N_m}(U_iV_i-M_{UV})\right\|^2
	\le\frac{Cp}{N_m},\qquad
	\EE\|A_1^0-M_{UV}\|^2\le\frac{Cpm}{N_m}.
	\]
	
	We next control the effect of clipping without assuming symmetry.
	For each coordinate $r$, let $E_r$ be the event that none of the retained
	$U_{i,r}$ or $V_i$ is clipped. Sub-Gaussian tails and a union bound give,
	for sufficiently large clipping constants,
	\[
	\PP(E_r^c)\le 2N_m
	\{e^{-cR_U^2}+e^{-cR_V^2}\}\le Cn^{-30}.
	\]
	The coordinate $(A_1)_r$ equals $(A_1^0)_r$ on $E_r$. Moreover, Jensen's
	inequality and bounded eighth moments give
	\[
	\EE|(A_1)_r|^4+\EE|(A_1^0)_r|^4\le Cm^4.
	\]
	For example,
	$\EE|(A_1)_r|^4\le m^4B^{-1}\sum_j
	(\EE|\bar U_r^{(j)}|^8\,\EE|\bar V^{(j)}|^8)^{1/2}\le Cm^4$;
	coordinate clipping only reduces the individual absolute moments.
	By Cauchy--Schwarz and $m\le n$,
	\[
	\EE|(A_1)_r-(A_1^0)_r|^2
	\le\{\EE|(A_1)_r-(A_1^0)_r|^4\}^{1/2}\PP(E_r^c)^{1/2}
	\le Cm^2n^{-15}\le Cn^{-13}.
	\]
	Summing over coordinates and using $N_m\le n$ proves
	\[
	\EE\|A_1-M_{UV}\|^2\le\frac{Cpm}{N_m}.
	\]
	This comparison controls both the clipping bias and its contribution
	to the second moment, including the nonzero means induced by clipping.
	
	We now study $A_2$. First, the clipped batch means obey
	\begin{equation}\label{eq:clipped-batch-second-moments}
	\EE\|\bar U^{(j)}\|^2\le Cp/m,
	\qquad \EE[(\bar V^{(j)})^2]\le C/m.
	\end{equation}
	Indeed, for $\tilde U_r=\Pi_{R_U}(U_r)$,
	\[
	|\EE\tilde U_r|^2
	=|\EE(\tilde U_r-U_r)|^2
	\le\EE[(\tilde U_r-U_r)^2]
	\le(\EE U_r^4)^{1/2}\PP(|U_r|>R_U)^{1/2}
	\le Cn^{-15}.
	\]
	Therefore
	$\EE[(\bar U_r^{(j)})^2]
	=m^{-1}\operatorname{Var}(\tilde U_r)+|\EE\tilde U_r|^2
	\le C/m+Cn^{-15}\le C/m$; sum over $r$ and use the identical scalar
	argument for $V$ to obtain \eqref{eq:clipped-batch-second-moments}.
	
	Conditioning on the data and using the independent mean-zero scalar noises,
	\[
	\EE[\|A_2\|^2\mid U_1,\ldots,U_{N_m}]
	=\frac{m^2}{B^2}\sum_{j=1}^B\|\bar U^{(j)}\|^2s_V^2.
	\]
	The analytical multiplier bound at the beginning of this appendix gives
	$s_V^2\le CR_V^2a_V/m^2$. Hence
	\[
	\EE\|A_2\|^2\le\frac{CpR_V^2a_V}{Bm}
	=\frac{CpR_V^2a_V}{N_m}.
	\]
	Similarly, conditioning on the scalar data,
	\[
	\EE[\|A_3\|^2\mid V_1,\ldots,V_{N_m}]
	=\frac{m^2}{B^2}\sum_{j=1}^B(\bar V^{(j)})^2\EE\|\bw_U^{(j)}\|^2.
	\]
	Since
	$\EE\|\bw_U^{(j)}\|^2=ps_U^2\le Cp^2R_U^2a_U/m^2$,
	\[
	\EE\|A_3\|^2\le\frac{Cp^2R_U^2a_U}{N_m}.
	\]
	Finally, independence of the two noise families gives
	\begin{align*}
	\EE\|A_4\|^2
	&=\frac{m^2}{B^2}\sum_{j=1}^B
	\EE\|\bw_U^{(j)}\|^2\,\EE[(w_V^{(j)})^2]\\
	&\le\frac{Cp^2R_U^2R_V^2a_Ua_V}{N_mm}.
	\end{align*}
	Combining these bounds with
	$\|z_1+z_2+z_3+z_4\|^2\le4\sum_{j=1}^4\|z_j\|^2$
	and $N_m\ge N/2$ proves \eqref{eq:paired-vector-scalar-unoptimized}.
	
	The two batch-size-dependent terms are bounded by
	\[
	C\left\{\frac{pm}{N}
	+\frac{p^2\ell_n^2a_Ua_V}{Nm}\right\}.
	\]
	Their balance gives $m_0$ in (i). When $m_0\le N$, integer rounding
	changes the bound by at most $Cp/N$, and
	\[
	\frac{\ell_n p^{3/2}\sqrt{a_Ua_V}}{N}
	\le\frac{\ell_n}{2N}(p^2a_U+pa_V).
	\]
	This proves \eqref{eq:paired-vector-scalar-optimized}. If the prescribed
	size exceeds $N$, the actual capped size must instead be substituted
	in \eqref{eq:paired-vector-scalar-unoptimized}; Gaussian noise products
	prevent claiming the same optimized bound for an unprojected moment
	in that regime.
	
	For (ii), apply (i) with $(U,V)=(Z,Y)$, $p=d_Z$ and $N=n$.
	Fixed budget fractions replace $a_U,a_V$ by at most constant multiples
	of $a_2,a_1$, respectively. This proves the claimed Z-moment bound.
	For the local X-moment on $N$ rows, put $H_i=X_iY_i$ and
	$\tilde H_i=\Pi_{R_{x,y}}(H_i)$. The products $X_{i,r}Y_i$ have uniformly
	bounded moments and sub-exponential tails. Thus, choosing
	$R_{x,y}=C_{xy}\ell_n$ with sufficiently large $C_{xy}$ gives
	\[
	\|\EE\tilde H_i-\EE H_i\|^2\le Cd_Xn^{-15},\qquad
	\EE\|\tilde H_i\|^2\le\EE\|H_i\|^2\le Cd_X.
	\]
	The clipped mean has sensitivity $2\sqrt{d_X}R_{x,y}/N$. Its independent
	Gaussian noise therefore has trace at most
	$Cd_X^2R_{x,y}^2a_1/N^2$.
	Its variance and squared bias therefore give
	\eqref{eq:local-xy-moment-upbd}. The extra $\ell_n^2$ here is required
	by the specified product-clipping radius. Since the squared Euclidean
	error of the concatenated vector is the sum of its two block errors,
	\eqref{eq:hat-nu-upbd-0} follows.
	
	For (iii), condition on $\mathcal F$. The fresh rows retain their original
	i.i.d. distribution, while $u,v$ become fixed. The sub-Gaussian assumptions
	and $\|u\|,\|v\|\le C_p$ imply
	\[
	\|Z^\top v\|_{\psi_2}\le C_pK_Z,\qquad
	\|X^\top u\|_{\psi_2}\le C_pK_X.
	\]
	These scalar projections have mean zero. Consequently (i) applies
	uniformly with $(U,V)=(X,Z^\top v)$ or $(Z,X^\top u)$, respectively.
	Their moments are $\Sigma_{XZ}v$ and $\Sigma_{XZ}^{\top}u$, proving
	\eqref{eq:xz-directional-moment-upbd}--\eqref{eq:zx-directional-moment-upbd}.
	
	For (iv), the $(Z,Y)$ result follows in the same way. The raw residual
	$V(u)=Y-X^\top u$ is centered and uniformly sub-Gaussian conditional
	on $\mathcal F$, and $\EE[ZV(u)]=\bnu_Z-\Sigma_{XZ}^{\top}u$.
	For a directly clipped residual, apply (i) immediately. For the combined
	transcript using $\tilde V(u)=\Pi_{R_y}(Y)-\Pi_{R_q}(X^\top u)$,
	the same proof applies: $\tilde V(u)=V(u)$ whenever both scalar clips
	are inactive, the probability of failure is at most $Cn^{-31}$ per row,
	and its eighth moment is uniformly bounded by those of $Y$ and $X^\top u$.
	Also $|\EE\tilde V(u)|^2\le Cn^{-15}$ and
	$\EE\tilde V(u)^2\le C$, yielding the scalar batch bound used above.
	Replacement of one $(X_i,Y_i)$ changes a residual batch mean by at most
	$2(R_y+R_q)/m$. Its calibrated scalar-noise variance is therefore at most
	$C(R_y+R_q)^2a_1/m^2$. Using this variance in the unchanged calculations
	for $A_2,A_3,A_4$ proves \eqref{eq:zy-residual-moment-upbd}.
\end{proof}

\medskip

\begin{proof}[Proof of Lemma~\ref{lem:sigmaxz-est-bound}]
	Each clipped outer product has Frobenius norm at most $\rho_W^2$.
	Replacing one row therefore changes its mean by at most
	$2\rho_W^2/N$ in Frobenius norm. Gaussian calibration in an
	orthonormal coordinate system proves the claimed privacy guarantee.
	
	Let $\Sigma_N=N^{-1}\sum_i W_iW_i^\top$. For a unit vector $v$,
	the centered squared projection $(v^\top W_i)^2-\E(v^\top W_i)^2$
	has uniformly bounded sub-exponential norm. To see the needed
	concentration without an external matrix result, integrate the
	sub-Gaussian tail to obtain
	$\E|(v^\top W)^2-\E(v^\top W)^2|^k\le k!C^k$.
	Expanding the centered exponential series gives an mgf bound
	$\exp(C't^2)$ for sufficiently small $|t|$.
	Independence, exponential Markov, and optimization over
	$t\asymp\min(x,1)$ yield
	$2\exp\{-cN\min(x^2,x)\}$ for the sample quadratic-form error.
	For completeness, choose a maximal $1/4$-separated subset $\mathcal V$
	of the Euclidean unit sphere. The radius-$1/8$ balls centered at its
	points are disjoint and lie inside the radius-$9/8$ ball, so
	$|\mathcal V|\le9^p$ by comparing volumes. Maximality makes
	$\mathcal V$ a $1/4$-net. For a symmetric matrix $A$, approximating
	a maximizing unit vector by $v\in\mathcal V$ gives
	$\|A\|_{\rm op}\le\max_{v\in\mathcal V}|v^\top Av|+
	\frac12\|A\|_{\rm op}$, hence
	$\|A\|_{\rm op}\le2\max_{v\in\mathcal V}|v^\top Av|$.
	A union bound over this net, with the quadratic-form
	threshold of order $\sqrt{(p+t)/N}+(p+t)/N$, gives
	\[
	\P\!\left(\|\Sigma_N-\Sigma_{WW}\|_{\rm op}>
	C\left\{\sqrt{\frac{p+t}{N}}+\frac{p+t}{N}\right\}\right)
	\le2e^{-t},\qquad t\ge1.
	\]
	If a nonnegative variable $Z$ satisfies
	$\P\{Z>f(t)\}\le2e^{-t}$ for $t\ge1$ and increasing $f$,
	layer-cake integration gives
	$\E Z^2\le f(1)^2+\int_1^\infty2e^{-t}(f(t)^2)'\,dt$.
	Use a larger threshold whose square is
	$C\{(p+t)/N+(p+t)^2/N^2\}$, which dominates the displayed
	threshold squared. Integrating its polynomial derivative gives
	$\E\|\Sigma_N-\Sigma_{WW}\|_{\rm op}^2
	\le C(p/N+p^2/N^2)\le Cp/N$, since $N\ge p$.
	
	We next control clipping. If $\|W_i\|_2>\rho_W$, at least one
	coordinate exceeds $R_w$ in absolute value. Since $p\le n$,
	the sub-Gaussian tail bound and sufficiently large $C_W$ give
	$\P(\|W_i\|_2>\rho_W)\le Cn^{-40}$.
	Also $\E\|W_i\|_2^8\le Cp^4$ by summing coordinate eighth moments.
	For $D_i=\widetilde W_i\widetilde W_i^\top-W_iW_i^\top$,
	radial clipping gives
	$\|D_i\|_{\rm F}\le\|W_i\|_2^2
	\mathbf1_{\{\|W_i\|_2>\rho_W\}}$.
	Cauchy--Schwarz and Jensen therefore imply
	\[
	\E\left\|N^{-1}\sum_i D_i\right\|_{\rm F}^2
	\le N^{-1}\sum_i\E\|D_i\|_{\rm F}^2
	\le Cp^2n^{-20}\le Cp/N.
	\]
	
	Finally, write $s_W$ for the standard deviation of each orthonormal
	Gaussian coordinate. Equation~\eqref{eq:analytical-classical-comp}
	gives $s_W^2\le Cp^2\ell_n^2a_j/N^2$.
	For each unit $v$, $v^\top E_Wv$ is centered Gaussian with variance
	$s_W^2\|vv^\top\|_{\rm F}^2=s_W^2$.
	The same net inequality and a Gaussian tail bound yield
	\[
	\P\{\|E_W\|_{\rm op}>Cs_W\sqrt{p+t}\}\le2e^{-t},
	\qquad
	\E\|E_W\|_{\rm op}^2\le Cp s_W^2.
	\]
	Decompose the total error into sampling, clipping, and Gaussian
	terms and use $\|A+B+C\|_{\rm op}^2
	\le3(\|A\|_{\rm op}^2+\|B\|_{\rm op}^2+\|C\|_{\rm op}^2)$.
	This proves the bound. Conditioning on an independent past transcript
	leaves the fresh-sample law unchanged, proving the final assertion.
\end{proof}

\subsection{The non-interactive gradient estimator}\label{app:non-interactive-proof}
The proof first checks the allocations for every released component,
then bounds the conditional gradient error on a fresh block and
propagates that error through the projected update.
\begin{proof}[Proof of Theorem~\ref{th:up-bd-ni-grad}]
	The local covariance releases are precisely those in Lemma~\ref{lem:sigmaxz-est-bound}, at their allocated budget fractions. Their privacy assertion holds for every positive block size; its moment assertion will only be used when the block size is at least the corresponding dimension.
	
	\paragraph{Privacy and vertical federation.}
	Condition on the public history before a fresh block. All coefficients
	in its messages are now fixed. Each coordinatewise-clipped vector
	batch mean has sensitivity $2\sqrt pR_x/m_{XZ}$ or
	$2\sqrt qR_z/m_{ZY}$. The scalar batch sensitivities are
	$2R_z/m_{XZ}$ and $2(R_y+R_x)/m_{ZY}$.
	The noises defined following \eqref{eq:def-transcripts-non-int-gd}. have exactly these sensitivities times their allocated Gaussian multipliers; multiplication by $\sqrt m$ is post-processing.
	Within each list the batches are disjoint, so no additional cost is
	incurred for the number of batches.
	
	On an odd round, Server~1 allocates one third of its budget to each
	of its vector means, covariance, and local $XY$ query. Its $XY$
	query is multiplied by $\alpha=2T/n$, so its sensitivity is exactly
	bounded by $2\alpha\sqrt pR_{x,y}$, as in the algorithm.
	Server~2 makes one scalar release at its full budget.
	On an even round, Server~1 makes one scalar release, and Server~2
	splits its budget between vector means and local covariance.
	The Gaussian covariance sensitivity is $2pR_x^2/N$ or
	$2qR_z^2/N$, where $N=\lfloor n/(2T)\rfloor$.
	Basic composition within a message and post-processing of the
	messages prove conditional roundwise privacy.
	The messages are non-interactive because neither uses the other Server's
	current release. The disjoint-block argument gives full-transcript
	privacy. If there are too few rows to form the blocks, the
	prescribed zero estimator is private.

	\paragraph{Estimation error bounds.} 
	To prove the estimation error bounds, note that the projection steps in Algorithm~\ref{alg:lin-reg-gd-non-int} imply
	\[
	\|{\bbeta}^{{\rm NI}}-\bbeta\|\le \|{\bbeta}^{{\rm NI}}\|+\|\bbeta\|\le \sqrt{2}(C_p+1).
	\]
	Thus, to prove Theorem~\ref{th:up-bd-ni-grad}, it is enough to bound the rate when the minimum of the two terms on the right hand side of the inequality in Theorem~\ref{th:up-bd-ni-grad} is attained by the non-constant term, which occurs when the sample size $n$ is large enough so that
	\begin{align}\label{eq:n-large-ni}
	\frac{n}{C(\log n)^2}\ge 
	d_X+d_Z
	+
	\frac{(d_X^2+d_Z)}{\tilde{\eps}_1^2}
	+
	\frac{(d_Z^2+d_X)}{\tilde{\eps}_2^2}=:B
	\end{align}
	for a sufficiently large constant $C_*>0$.
	
	Under \eqref{eq:n-large-ni}, $T=\lceil C_t\ell\rceil$ satisfies $N\ge n/(4T)\ge C\ell B$, after increasing $C_*$. In particular $N\ge\max(d_X,d_Z)$. For either dimension $h=d_X$ or $h=d_Z$, the optimized directional batch size has order $1\vee\ell\sqrt{ha_1a_2}$. The inequality
	\[
	h^{3/2}\sqrt{a_1a_2}
	\le\tfrac12(h^2a_1+ha_2)
	\]
	and its exchanged-Server version show that both batch sizes are at most $C\ell B$ and hence fit in a block. The logs $\log(1/\delta_j)$ in the public tuning are within a
	constant factor of $\log(2/\delta_j)$. Thus these batch choices are within fixed constant factors of the optimizers in Lemma~\ref{lem:nu-est-bound}. Substituting them in that lemma's unoptimized inequality proves the same optimized estimates; exact integer divisibility is not required because $\lfloor N/m\rfloor m\ge N/2$.

	From Algorithm~\ref{alg:lin-reg-gd-non-int}, using the updates from steps $t=2k-1$ and $t=2k$ we have:
	\begin{align*}
	{\bb}_{X,k}
	=&~{\bbeta}_{X,k-1}
	-\eta\left( 
	\Sigma_{XX}{\bbeta}_{X,k-1}
	+\Sigma_{XZ}{\bbeta}_{Z,k-1}
	-
	\nu_X 
	\right)
	+\eta (-A_{XX,k}-A_{XZ,k}+A_{XY,k})\\
	{\bb}_{Z,k}
	=&~{\bbeta}_{Z,k-1}
	-\eta\left( 
	\Sigma_{ZZ}{\bbeta}_{Z,k-1}
	+\Sigma_{XZ}^{\top}{\bbeta}_{X,k-1}
	-
	\bnu_Z
	\right)
	+\eta (-A_{ZZ,k}+A_{R,k}).
	\end{align*}
	Note that 
	\begin{align*}
	\bnu_X=\EE(XY)=&~\Sigma_{XX}\bbeta_{X}+\Sigma_{XZ}\bbeta_{Z}\\
	\bnu_Z=\EE(ZY)=&~\Sigma_{XZ}^{\top}\bbeta_{X}+\Sigma_{ZZ}\bbeta_{Z}
	\end{align*}
	so that:
	\begin{align*}\label{eq:non-int-gd-recursion}
	\begin{pmatrix}
	{\bb}_{X,k}-\bbeta_X \\ {\bb}_{Z,k} -\bbeta_Z 
	\end{pmatrix}
	=\left[\II_{d_X+d_Z}-\eta 
	\begin{pmatrix}
	\Sigma_{XX}  &\Sigma_{XZ}\\
	\Sigma_{XZ}^{\top} &\Sigma_{ZZ}
	\end{pmatrix}
	\right]\begin{pmatrix}
	{\bbeta}_{X,k-1} -\bbeta_X \\ {\bbeta}_{Z,k-1} -\bbeta_Z 
	\end{pmatrix}
	+\eta \begin{pmatrix}
	-A_{XX,k}-A_{XZ,k}+A_{XY,k}\\
	-A_{ZZ,k}+A_{R,k}
	\end{pmatrix}\numberthis
	\end{align*}
	where
	\begin{align*}
	A_{XX,k}
	&:= \bigl(\hat{\Sigma}_{XX}^{(2k-1)}-\Sigma_{XX}\bigr)
	\bbeta_{X,k-1},\\
	A_{ZZ,k}
	&:= \bigl(\hat{\Sigma}_{ZZ}^{(2k)}-\Sigma_{ZZ}\bigr)
	\bbeta_{Z,k-1},\\
	A_{XZ,k}
	&:= \frac{1}{B_{xz}}\sum_{j=1}^{B_{xz}}
	\bigl[S_{2k-1}^{(z)(2)}(\bbeta_{Z,k-1})\bigr]_j
	\bigl[S_{2k-1}^{(x)(1)}\bigr]_j
	- \Sigma_{XZ}\bbeta_{Z,k-1},\\
	A_{XY,k}
	&:= \frac{2T}{n}\sum_{i\in J_{2k-1}}\Pi_{R_{x,y}}(X_iY_i)
	- \bnu_X + \bw_{\nu_X},\\
	A_{R,k}
	&:= \frac{1}{B_{zy}}\sum_{j=1}^{B_{zy}}
	\bigl[S_{2k}^{(y,x)(2)}(\bbeta_{X,k-1})\bigr]_j
	\bigl[S_{2k}^{(z)(1)}\bigr]_j
	- \bigl(\bnu_Z-\Sigma_{XZ}^{\top}\bbeta_{X,k-1}\bigr).
	\end{align*}
	Here $\bw_{\nu_X}$ is the Gaussian noise in the local $XY$
	moment release on block $J_{2k-1}$.

	Now taking $\ell_2$ norm on both sides of \eqref{eq:non-int-gd-recursion}, since $\eta\in \left(
	\frac{0.75}{c_2},
	\frac{0.9}{c_2}
	\right)$ by assumption,
	\begin{align*}\label{eq:beta-ni-rec-bd}
	\left\Vert 
	\begin{pmatrix}
	{\bb}_{X,k}-\bbeta_X \\ {\bb}_{Z,k} -\bbeta_Z 
	\end{pmatrix}
	\right\Vert
	\le&~ \left(1-
	\frac{\lambda_{\min}(\Sigma)}{2c_2}
	\right) \|{\bbeta}_{k-1}-\bbeta\|\\
	&~+\eta \left(
	[\|A_{XZ,k}\|]+
	[\|A_{XY,k}\|]+
	[\|A_{R,k}\|]+
	\sum_{\zeta\in \{X,Z\}}
	\big[\|A_{\zeta\zeta,k}\|\big]
	\right).\numberthis
	\end{align*}
	
	Let $\mathcal F_{k-1}$ be the sigma-field generated by the public
	randomness and the transcript through block $J_{2k-2}$. Conditional
	on $\mathcal F_{k-1}$, the pair $\bbeta_{k-1}$ is fixed and both
	$J_{2k-1}$ and $J_{2k}$ contain fresh observations. Note that under Assumption~\ref{assum:params}, specifically \eqref{eq:beta-parameter-class}, $\|\bbeta_X\|,\|\bbeta_Z\|\le 1$, choosing $C_p>1$, we have
	\[
	\|\bbeta_k-\bbeta\|\le 
	\left\Vert 
	\begin{pmatrix}
	{\bb}_{X,k}-\bbeta_X \\ {\bb}_{Z,k} -\bbeta_Z 
	\end{pmatrix}
	\right\Vert
	\]
	by property of $\ell_2$ projection. Now using the above two inequalities and writing the two terms on the RHS in \eqref{eq:beta-ni-rec-bd} as $a$ (contraction) and $b$ (error), then using the inequality $(a+b)^2\le (1+\epsilon)a^2+(1+1/\epsilon)b^2$, with $\epsilon=2\lambda_{\min}(\bSigma)/(6c_2-3\lambda_{\min}(\bSigma))+
	(\lambda_{\min}(\bSigma))^2/(6c_2-3\lambda_{\min}(\bSigma))^2
	$ we have:
	\begin{align*}
	&~\EE\left(\|{\bbeta}_k-\bbeta\|^2\mid\mathcal F_{k-1}\right)\\
	\le&~ \left(1-
	\frac{\lambda_{\min}(\Sigma)}{3c_2}
	\right)^2 \|{\bbeta}_{k-1}-\bbeta\|^2\\
	&~+
	\left(\frac{6\eta Cc_2}{\lambda_{\min}(\bSigma)}\right)^2
	\EE\left(
	\|A_{XX,k}\|^2+\|A_{ZZ,k}\|^2+\|A_{XZ,k}\|^2
	+\|A_{XY,k}\|^2+\|A_{R,k}\|^2
	\,\middle|\,\mathcal F_{k-1}
	\right)
	\end{align*}
	Lemma~\ref{lem:nu-est-bound}(iii)--(iv) bounds the two paired
	moment errors $A_{XZ,k}$ and $A_{R,k}$, and
	Lemma~\ref{lem:sigmaxz-est-bound} bounds the two local covariance
	errors $A_{XX,k}$ and $A_{ZZ,k}$. These bounds use the fresh block
	size $N=\lfloor n/(2T)\rfloor$.	For the local $XY$ moment, let $\theta=2TN/n$ and let $\hat{\nu}^{\rm mean}_{X,2k-1}$ be the same release with $1/N$ in place of $2T/n$ in both the query and the noise standard deviation. Then
	\[
	A_{XY,k}
	=\theta\bigl(\hat{\nu}^{\rm mean}_{X,2k-1}-\bnu_X\bigr)
	+(\theta-1)\bnu_X.
	\]
	Since $0\le 1-\theta<2T/n$ and $\|\bnu_X\|\le C$,
	\eqref{eq:local-xy-moment-upbd} gives
	\[
	\EE\!\left[\|A_{XY,k}\|^2\mid\mathcal F_{k-1}\right]
	\le C\left\{
	\frac{d_X}{N}
	+\frac{d_X^2\ell_n^2a_1}{N^2}
	+\frac{T^2}{n^2}
	\right\}.
	\]
	
	Combining these bounds, with $B$ as defined above, yields
	\begin{align*}
	\EE\!\left[\|\bbeta_k-\bbeta\|^2\mid\mathcal F_{k-1}\right]
	\le \rho\|\bbeta_{k-1}-\bbeta\|^2
	+C\left\{
	\frac{\ell_n B}{N}
	+\frac{\ell_n^2(d_X^3a_1+d_Z^3a_2)}{N^2}
	+\frac{T^2}{n^2}
	\right\}.
	\end{align*}
	Since $T/n\le 1/(2N)$ and $N\ge 1$, the last term is
	absorbed by $\ell_n B/N$. Thus we may take
	\[
	V_N=C\left\{
	\frac{\ell_n B}{N}
	+\frac{\ell_n^2(d_X^3a_1+d_Z^3a_2)}{N^2}
	\right\}
	\]
	where $0<\rho:=\left(1-
	\frac{\lambda_{\min}(\Sigma)}{3c_2}
	\right)<1$ is fixed. Let $r_k=\EE\|{\bbeta}_k-\bbeta\|^2$ and let $V_N$ denote the additive bound in the preceding recursion. Taking expectations and iterating gives
	\[
	r_T\le \rho^T r_0+V_N\sum_{j=0}^{T-1}\rho^j
	=\rho^T r_0+\frac{1-\rho^T}{1-\rho}V_N
	\le C\rho^T+CV_N,
	\]
	where $0<\rho=\left(1-
	\frac{\lambda_{\min}(\Sigma)}{3c_2}
	\right)<1$ is fixed and $r_0\le2$. Let us choose $T=\lceil C_t\log n\rceil$ with
	$C_t\ge10/\log(1/\rho)$, so that $\rho^T\le n^{-10}$.
	Since $N=\lfloor n/(2T)\rfloor\ge n/(4T)$,
	\[
	r_T\le Cn^{-10}
	+C\left\{
	\frac{\ell_n B}{N}
	+\frac{\ell_n^2(d_X^3a_1+d_Z^3a_2)}{N^2}
	\right\}
	\le \frac{C\ell_n^2 B}{n},
	\]
	where the last inequality uses $T\asymp\ell_n$ and
	$n\ge C\ell_n^2B$. Combining this with the constant bound
	from projection proves the theorem.
\end{proof}

\medskip

\subsection{Comparison of interactive upper and lower bounds}
\label{app:envelope-comparison}
Appendix~\ref{app:effective-budget-proof} bounds the risk of the three interactive procedures at every sample size. We now compare the smallest of these bounds with the lower-bound benchmark $Q_{\rm INT}$ from
Section~\ref{sec:main-results}, first where they match and then elsewhere.

\begin{proof}[Proof of Theorem~\ref{prop:rate-synthesis}]
	We choose $c_0\le1$ and the privacy-tail constant small enough for
	both lower-bound theorems. Theorems~\ref{th:lb-lin-reg-ni}
	and~\ref{th:lb-lin-reg-int} give the two asserted lower bounds.
	For the non-interactive upper bound we write
	\[
	A=\frac{d_X^2+d_Z}{n\eps_1^2}+\frac{d_Z^2+d_X}{n\eps_2^2},
	\qquad M=\max_j\log(1/\delta_j).
	\]
	Since $\eps_j\le1$, $(d_X+d_Z)/n\le A$.
	The bounded noise variance and $M\ge\log2$ allow
	Theorem~\ref{th:up-bd-ni-grad} to be written
	$R_{\rm NI}\le C\min\{1,(\log n)^2MA\}$.
	
	If $A\le 1$, the preceding bound gives
	$R_{\rm NI}\le C(\log n)^2MA$. If $A>1$, use the constant
	risk bound and $(\log n)^2M\ge(\log 2)^3$ to obtain
	$R_{\rm NI}\le C(\log n)^2M$ after enlarging $C$.
	Since $A=Q_{\rm NI}$, this proves the non-interactive upper bound.
	
	For the interactive upper bound, we use the comparisons below, and write $\tau_j=\eps_j^{-2}$ for $j=1,2$.
	
	In regime (i), the two minima in $Q_{\rm INT}$ select the
	linear-dimension terms, so $H_0=Q_{\rm INT}$.
	
	In the ordering $\tau_1>d_Z\tau_2$, we have
	\[
	Q_{\rm INT}
	=\frac{(d_X+d_Z^2)\tau_2}{n}
	+\frac{(d_X^2+d_Z^2)\tau_1\tau_2}{n^2},
	\qquad
	H_2-Q_{\rm INT}
	=\frac{d_Z^2(d_Z-1)\tau_1\tau_2}{n^2}.
	\]
	If $d_X^2\ge d_Z^3$, the excess is at most the product term
	in $Q_{\rm INT}$. It is also at most the first-order term whenever
	\[
	n\ge\frac{d_Z^2(d_Z-1)}{d_X+d_Z^2}\,\tau_1.
	\]
	In either case, $H_2\le 2Q_{\rm INT}$.
	
	In the ordering $\tau_2>d_X\tau_1$, the same comparison gives
	$H_1\le 2Q_{\rm INT}$ if $d_Z^2\ge d_X^3$ or if
	\[
	n\ge\frac{d_X^2(d_X-1)}{d_X^2+d_Z}\,\tau_2.
	\]
	Thus $\min_r H_r\le 2Q_{\rm INT}$ in each of the three regimes
	in the interactive case of Theorem~\ref{prop:rate-synthesis}. The result now follows from	Theorem~\ref{th:int-general}.
	
	The two sample-size thresholds above are bounded by $d_Z\tau_1$
	and $d_X\tau_2$, respectively. Since $\log n$ and $\log(1/\delta_j)$
	are at least $\log 2$, \eqref{eq:rate-synthesis-absorption} implies
	both thresholds for sufficiently large $C_0$. This proves the
	matching bounds under that condition for every budget ordering.
\end{proof}

\medskip

\begin{proof}[Proof of Theorem~\ref{th:int-general}]	
	
	For the upper bound, we put
	\[
	a_j=\frac{\log(2/\delta_j)}{\eps_j^2},
	\qquad L=\{\log(en)\}^5,
	\]
	and let $\bar H_r$ be the expression obtained from $H_r$ by
	replacing $\eps_j^{-2}$ with $a_j$, for $r=0,1,2$.
	Let $r_*$ denote the procedure selected by
	Table~\ref{tab:procedure-selector}. The bounds in
	Appendix~\ref{app:effective-budget-proof} give this procedure
	worst-case risk at most $C\{1\wedge L\bar H_{r_*}\}$.
	Here we use $a_j\ge1$ to absorb $(d_X+d_Z)/n$ into $\bar H_{r_*}$.
	If there are too few rows to form the prescribed blocks, use the
	zero estimator. Then $n\le C\log(en)$ and
	$L\bar H_{r_*}\ge L(d_X+d_Z)/n$ is bounded below by a positive
	constant, so the same risk bound holds.
	
	In the balanced regime, $a_2\le d_Xa_1$ and $a_1\le d_Za_2$.
	Comparing the first-order and product terms gives
	$\bar H_0\le\bar H_1$ and $\bar H_0\le\bar H_2$, so the alternating
	procedure attains the smallest bound.
	
	If $a_2>d_Xa_1$, the table selects Server~1 first. In this case
	$\bar H_2\ge\bar H_0$, and
	\[
	\bar H_1
	\le \bar H_0+\frac{d_X^3a_1a_2}{n^2}
	\le \bar H_0+\left(\frac{d_Xa_2}{n}\right)^2
	\le \bar H_0+\bar H_0^2.
	\]
	If $L\bar H_0<1$, then $\bar H_0<1$, and hence
	$\bar H_1\le2\bar H_0$. If $L\bar H_0\ge1$, the cap gives
	$1\wedge L\bar H_1\le1$. In either case,
	$1\wedge L\bar H_1\le2(1\wedge L\bar H_0)$.
	The regime $a_1>d_Za_2$ follows by exchanging $X$ with $Z$
	and $a_1$ with $a_2$. Thus, in every regime,
	\[
	1\wedge L\bar H_{r_*}
	\le 2\left\{1\wedge L\min_{r=0,1,2}\bar H_r\right\}.
	\]
	
	Each term in $\bar H_r$ contains at most two additional privacy
	logarithms relative to the corresponding term in $H_r$. Consequently,
	\[
	L\bar H_r
	\le L\{1+\log(2/\delta_1)+\log(2/\delta_2)\}^2 H_r
	=\Lambda_{n,\boldsymbol\delta}H_r.
	\]
	Taking the infimum over admissible interactive estimators gives
	\[
	R_{\rm INT}
	\le C\left\{1\wedge
	\Lambda_{n,\boldsymbol\delta}\min(H_0,H_1,H_2)\right\},
	\]
	as claimed.
\end{proof}

\medskip

The next proposition calculates the difference between
$\min(H_0,H_1,H_2)$ and $Q_{\rm INT}$.
It compares the available bounds; it does not give an additional
lower bound for every interactive procedure.
\begin{resultblock}
	\begin{proposition}[Gap between the available bounds]\label{prop:int-envelope-excess}
		For $d_X,d_Z\ge2$ and positive $\tau_1,\tau_2$,
		\[
		\min(H_0,H_1,H_2)=Q_{\rm INT}+E_{\rm INT},
		\]
		where
		\begin{equation}\label{eq:int-envelope-excess}
		E_{\rm INT}=\begin{cases}
		\displaystyle \min\left\{\frac{d_Z(\tau_1-d_Z\tau_2)}{n},
		\frac{d_Z^2(d_Z-1)\tau_1\tau_2}{n^2}\right\},
		&\tau_1>d_Z\tau_2,\\[6pt]
		\displaystyle \min\left\{\frac{d_X(\tau_2-d_X\tau_1)}{n},
		\frac{d_X^2(d_X-1)\tau_1\tau_2}{n^2}\right\},
		&\tau_2>d_X\tau_1,\\[6pt]
		0,&\text{otherwise}.
		\end{cases}
		\end{equation}
	\end{proposition}
\end{resultblock}
\begin{proof}
	If $\tau_1>d_Z\tau_2$, then $d_X\tau_1>\tau_2$, so both
	the first-order and product terms of $H_1$ dominate those of $H_0$.
	Subtracting $Q_{\rm INT}$ from $H_0$ and $H_2$ gives the two
	candidates in the first row. If $\tau_2>d_X\tau_1$, then
	$H_2\ge H_0$; subtract $Q_{\rm INT}$ from $H_0$ and $H_1$.
	The two strict regimes cannot overlap since $d_Xd_Z\ge4$.
	In their complement, $H_0=Q_{\rm INT}$ and each $H_r\ge Q_{\rm INT}$.
\end{proof}

\subsubsection{Matching regimes and the remaining gap}
\label{sec:int-beyond-absorption}
A bound valid at every sample size need not match the minimax lower
bound for every combination of dimensions and budgets.
Proposition~\ref{prop:int-envelope-excess} gives the exact difference
between the available bounds. The following examples explain both
the benefit of unequal dimensions in Section~\ref{sec:main-results}
and the remaining gap.

\paragraph{A heterogeneous-dimension gain.}
Take $d_X=d^2$, $d_Z=d$, $\eps_1=c d^{-3}$, $\eps_2=c$,
$n=\lceil d^{11/2}\rceil$, and $\delta_1=\delta_2=n^{-2}$,
where $c>0$ is sufficiently small and fixed. The first privacy-tail
quantity has order $d^{-9}$, which is smaller than $\eps_1^2\asymp d^{-6}$;
the second has order $d^{-10}$ and is smaller than the fixed $\eps_2^2$.
Moreover, $\tau_1>d_Z\tau_2$ and $d_X^2\ge d_Z^3$ for large $d$.
The first-order and product terms in $Q_{\rm INT}$ have orders
$d^{-7/2}$ and $d^{-1}$, respectively. Thus, case (ii) under interaction applies, and $\Lambda_{n,\boldsymbol\delta}\asymp(\log d)^7$. Theorem~\ref{prop:rate-synthesis}
therefore gives
\[
c'd^{-1}\le R_{\rm INT}\le C'(\log d)^7d^{-1}.
\]
The right side of~\eqref{eq:rate-synthesis-absorption} has order
$d^7(\log d)^4$. That sufficient condition would exclude this sequence,
although matching, vanishing-risk bounds hold.

\paragraph{The remaining extreme-privacy regime.}
Take $d_X=d_Z=d$, $n=\lceil d^{7/2}\rceil$,
$\eps_1=c d^{-2}$, $\eps_2=c$, and $\delta_j=n^{-2}$.
Here $\delta_j\{d+\log(1/\delta_j)\}\asymp d^{-6}$, so both
privacy-tail restrictions hold for large $d$. The first-order part of
$Q_{\rm INT}$ has order $d^{-3/2}$ and its product term has order $d^{-1}$.
In the first row of~\eqref{eq:int-envelope-excess}, the two candidates
have orders $d^{3/2}$ and $1$, respectively. Thus
$Q_{\rm INT}\asymp d^{-1}$ but the excess has constant order, leaving
only $c'd^{-1}\le R_{\rm INT}\le C'$. The upper bound does not prove
inconsistency, and the lower bound does not prove that $d^{-1}$ is
achievable. Resolving this polynomial gap requires a different
construction, a stronger lower bound, or both. All matching claims
retain their stated logarithmic factors.

\paragraph{Why the cubic term is not an additional lower bound.}
To see its origin, condition on fixed public vectors
$V_1,\ldots,V_N\in\mathbb R^q$ and consider
$f(r)=N^{-1}\sum_i r_iV_i$, with $r_i\in[-R,R]$.
Its exact Euclidean replacement sensitivity is
$2R\max_i\|V_i\|_2/N$: one scalar can move from $-R$ to $R$.
Our calibration therefore gives noise trace
\[
\frac{4qR^2\max_i\|V_i\|_2^2}{N^2}
\kappa(\eps_1,\delta_1)^2
\lessim
\frac{32qR^2\max_i\|V_i\|_2^2\log(2/\delta_1)}{N^2\eps_1^2}.
\]
In the first-message vector channel, the noise contribution to the squared
vector norm has order $q^2a_2$, apart from clipping logarithms. This
explains the cubic $q^3a_1a_2/N^2$ term for this Gaussian construction.
It is not a lower bound for arbitrary first messages, nonlinear
responses, or all approximate-DP mechanisms. The general transcript
lower bound gives only the quadratic product term in $Q_{\rm INT}$;
the distinction is the unresolved issue identified in
Proposition~\ref{prop:int-envelope-excess}.

\subsection{Proofs of Interactive Upper Bounds}
\label{app:effective-budget-proof}
This subsection proves the guarantees for the implementations in
Section~\ref{sec:int}.

\begin{proof}[Proof of Theorem~\ref{th:up-bd-int-grad}]
	Let us write $D=d_X+d_Z$, $\ell=\log n$, and
	$a_j=\log(2/\delta_j)/\eps_j^2$. We take $c_0\le1$, so
	$a_j\ge1$. All constants below depend only on the fixed model bounds
	and the fixed projection radius $C_p\ge1$.
	
	\paragraph{Exact transcripts and privacy.}
	In Algorithm~\ref{alg:lin-reg-gd}, each iteration uses two fresh
	blocks of size $N=\lfloor n/(2T)\rfloor$ and multiplier
	$\alpha=2T/n$. Before either block is used the coefficient pair
	$(u_t,v_t)$ is public and fixed. The two round transcripts are
	\[
	(2\to1,(S_i)_{i\in J_{2t+1}},\bbeta_{X,t+1}),\qquad
	(1\to2,(Q_i)_{i\in J_{2t+2}},\bbeta_{Z,t+1}).
	\]
	In particular the residual in the second block uses $u_t$, not
	$\bbeta_{X,t+1}$. A replacement changes one scalar coordinate of
	the first message by at most $2R_z$ or $2R_{x,y}$.
	Conditional on every first message, a responding gradient is clipped
	coordinatewise; its update sensitivity is at most
	$2\eta\alpha\sqrt p R_{x,(y),(z)}$ or
	$2\eta\alpha\sqrt q R_{z,(x),(y)}$.
	The displayed algorithm adds independent Gaussian noise with exactly
	the corresponding sensitivity times $\kappa$ in each coordinate.
	At $t=0$ the first messages are constants and need no privacy budget;
	the response bounds are unchanged.

	\paragraph{Estimation error of the symmetric Algorithm~\ref{alg:lin-reg-gd}.} To prove the estimation error bounds, note that the projection steps in Algorithms~\ref{alg:lin-reg-gd},
	\[
	\|{\bbeta}^{{\rm INT}}-\bbeta\|\le \|{\bbeta}^{{\rm INT}}\|+\|\bbeta\|\le \sqrt{2}C_p+1.
	\]

	Let us write $\bbeta_t=(\bbeta_{X,t}^\top,\bbeta_{Z,t}^\top)^\top$,
	$\phi_i=(x_i^\top,z_i^\top)^\top$, $\ell_n=\log n$, $D=d_X+d_Z$,
	$a_j=\log(2/\delta_j)/\eps_j^2$, and
	\begin{equation}\label{eq:def-notation-int-sym}
	N=\lfloor n/(2T)\rfloor,\qquad \alpha=2T/n,\qquad
	S=d_Xa_2+d_Za_1,\qquad
	P=d_X^2a_1(1\vee a_2)+d_Z^2a_2(1\vee a_1).
	\end{equation}
	Let us choose $T=\lceil C_t\ell_n\rceil$, $C_p\ge1$, and
	\begin{align}\label{eq:symmetric-clip-radii}
	R_k&=C_k\sqrt{\ell_n}\quad(k\in\{x,y,z\}),\qquad
	R_{x,y}=C_{xy}\sqrt{\ell_n},\notag\\
	R_{x,(y),(z)}&=C_{xyz}\ell_n^{3/2}\sqrt{1\vee a_2},\qquad
	R_{z,(x),(y)}=C_{zxy}\ell_n^{3/2}\sqrt{1\vee a_1}.
	\end{align}
	Here $R_{x,y}$ clips the scalar residual $x_i^\top\bbeta_{X,t}-y_i$;
	the gradient clipping is coordinatewise.
	The constants may depend on the constants in Assumption~\ref{assum:params},
	the fixed bound $c_0$ and $C_p$.
	Projection gives $\|\bbeta_t-\bbeta\|^2\le2(C_p+1)^2$.
	It therefore suffices to consider the nonconstant regime
	\begin{equation}\label{eq:n-large-int-symm}
	\mathcal R_{\rm sym}:=
	\frac{\sigma^2\ell_nD}{n}+\frac{\ell_n^2S}{n}
	+\frac{\ell_n^5P}{n^2}\le\frac1C.
	\end{equation}
	Since $a_j\ge\log(2)/c_0^2$, this implies $N\ge C(D+\ell_n)$ and $(2T/n)N\ge8/9$.
	
	The initial messages on $J_1,J_2$ are zero. We start the risk recursion
	at $t=1$, with $\|\bbeta_1-\bbeta\|^2\le2(C_p+1)^2$.
	For $1\le t\le T-1$, the first messages on the two fresh blocks
	use the coefficient pair $(\bbeta_{X,t},\bbeta_{Z,t})$ fixed at
	the start of iteration $t$:
	\begin{align*}
	\tilde v_{Z,i}&=\Pi_{R_z}(z_i^\top\bbeta_{Z,t})+w_{Z,i},
	&&i\in J_{2t+1},\\
	\tilde v_{X,Y,i}&=\Pi_{R_{x,y}}(x_i^\top\bbeta_{X,t}-y_i)+w_{XY,i},
	&&i\in J_{2t+2}.
	\end{align*}
	The independent scalar Gaussian noises have variances
	\[
	s_Z^2=4R_z^2\kappa(\eps_2,\delta_2)^2\le C\ell_na_2,\qquad
	s_{XY}^2=4R_{x,y}^2\kappa(\eps_1,\delta_1)^2\le C\ell_na_1.
	\]
	
	\emph{The good event.}
	Let us put $S_k=N^{-1}\sum_{i\in J_k}\phi_i\phi_i^\top$ and define
	$\mathcal E_0$ as the event that
	\[
	\max_{1\le k\le2T}\|S_k-\Sigma\|_{\rm op}
	\le\frac{c_1}{4\sqrt2},\qquad
	\max_{1\le i\le n}|y_i|\le R_y.
	\]
	Using a scalar Bernstein inequality over a $1/4$-net, we have for $s\ge1$,
	\[
	\mathbb P\left(\|S_k-\Sigma\|_{\rm op}>
	C\left\{\sqrt{\frac{D+s}{N}}+\frac{D+s}{N}\right\}\right)
	\le2e^{-s}.
	\]
	Let us take $s=16\ell_n+\log(8T)$.
	Using $N\ge C(D+\ell_n)$ and the sub-Gaussian tail of $y_i$, we obtain
	$\mathbb P(\mathcal E_0^c)\le\tfrac12n^{-12}$.
	
	Let us define $\mathcal F_t$ as the sigma-field generated by the observations and primitive Gaussian noises associated with $J_1,\ldots,J_{2t}$. Then $\bbeta_t$ is $\mathcal F_t$-measurable and the observations and message noises on $J_{2t+1},J_{2t+2}$ are independent of $\mathcal F_t$. The current first messages use the frozen coefficient pair and independent draws on the fresh blocks. Conditional on $\mathcal F_t$, the scalar projections and residuals have
	uniformly bounded sub-Gaussian norms. The coordinates of
	\[
	(x_i^\top\bbeta_{X,t}+\tilde v_{Z,i}-y_i)x_i,
	\qquad (z_i^\top\bbeta_{Z,t}+\tilde v_{X,Y,i})z_i
	\]
	have sub-exponential norms at most
	$C\sqrt{\ell_n(1\vee a_2)}$ and
	$C\sqrt{\ell_n(1\vee a_1)}$, respectively.
	This follows from the product inequality for sub-Gaussian variables,
	without requiring independence between their factors.
	
	Let us define $\mathcal E_t$ as the event that both scalar message clips and both
	gradient clips on these blocks are inactive. The radii in
	\eqref{eq:symmetric-clip-radii} make each scalar or coordinate failure
	probability at most $n^{-16}/8$, uniformly conditional on $\mathcal F_t$.
	There are at most $N(D+2)$ such conditions, so
	\[
	\mathbb P(\mathcal E_t^c\mid\mathcal F_t)
	\le\frac{n^{-12}}{2T}.
	\]
	Consequently, defining
	\begin{align}
	\mathcal E&=\mathcal E_0\cap\bigcap_{t=1}^{T-1}\mathcal E_t,
	\label{eq:def-E-int-symm}\\
	\mathbb P(\mathcal E^c)&\le n^{-12}.
	\label{eq:prob-Ec-int-symm}
	\end{align}
	The proof for the upper bounds will focus on the high probability event $\mathcal{E}$, and use a tail bound on $\mathcal{E}^c$.

	From the algorithm, stacking the two servers' updates and subtracting $\bbeta$:
	\begin{align*}\label{eq:gd-update-symm}
	\begin{pmatrix}
	\bb_{X,t+1}-\bbeta_X\\
	\bb_{Z,t+1}-\bbeta_Z
	\end{pmatrix}
	=&~
	\bbeta_t-\bbeta
	-\frac{2\eta T}{n}
	\begin{pmatrix}
	\sum_{i\in J_{2t+1}}
	\left(
	(x_i^{\top}\ z_i^{\top})\bbeta_t
	-y_i
	\right)x_i\\ 
	\sum_{i\in J_{2t+2}}
	\left(
	(x_i^{\top}\ z_i^{\top})\bbeta_t
	-y_i
	\right)
	z_i
	\end{pmatrix}
	+
	\begin{pmatrix}
	w_{X,t}\\ w_{Z,t}
	\end{pmatrix}\\
	&~
	-
	\frac{2\eta T}{n}
	\begin{pmatrix}
	\sum_{i\in J_{2t+1}}
	\Pi_{R_{x,(y),(z)}}
	\left(
	\big(
	x_i^\top \bbeta_{X,t}
	+\tilde{v}_{Z,i}
	- {y}_i
	\big)
	x_i\right)
	-\left(
	(x_i^{\top}\ z_i^{\top})\bbeta_t
	-y_i
	\right)x_i\\
	\sum_{i\in J_{2t+2}}
	\Pi_{R_{z,(x),(y)}}
	\left(
	\big(
	z_i^{\top}\bbeta_{Z,t}
	+
	\tilde{v}_{X,Y,i}
	\big)z_i\right)
	-\left(
	(x_i^{\top}\ z_i^{\top})\bbeta_t
	-y_i
	\right)z_i
	\end{pmatrix}.\numberthis
	\end{align*}
	Using $y_i = \phi_i^\top\bbeta + \xi_i$, the first line reorganizes as
	\begin{align*}
	&\bbeta_t - \bbeta - \frac{2\eta T}{n}
	\begin{pmatrix}
	\sum_{i\in J_{2t+1}}(\phi_i^\top\bbeta_t - y_i)x_i\\
	\sum_{i\in J_{2t+2}}(\phi_i^\top\bbeta_t - y_i)z_i
	\end{pmatrix}\\
	=&~
	\left(\II_{d_X+d_Z} - \frac{2\eta T}{n}
	\begin{pmatrix}
	\sum_{i\in J_{2t+1}}x_i\phi_i^\top\\
	\sum_{i\in J_{2t+2}}z_i\phi_i^\top
	\end{pmatrix}
	\right) 
	(\bbeta_t-\bbeta)
	+
	\frac{2\eta T}{n}
	\begin{pmatrix}
	\sum_{i\in J_{2t+1}}x_i\xi_i\\
	\sum_{i\in J_{2t+2}}z_i\xi_i
	\end{pmatrix}.
	\end{align*}
	We therefore define
	\begin{align*}\label{eq:def-At-Bt}
	A_t
	:=
	\frac{2\eta T}{n}
	\begin{pmatrix}
	\sum_{i\in J_{2t+1}}
	\left[
	\Pi_{R_{x,(y),(z)}}
	\left(
	\big(
	x_i^\top \bbeta_{X,t}
	+\tilde{v}_{Z,i}
	- {y}_i
	\big)
	x_i\right)
	-\left(
	(x_i^{\top}\ z_i^{\top})\bbeta_t
	-y_i
	\right)x_i\right]\\
	\sum_{i\in J_{2t+2}}
	\left[
	\Pi_{R_{z,(x),(y)}}
	\left(
	\big(
	z_i^{\top}\bbeta_{Z,t}
	+
	\tilde{v}_{X,Y,i}
	\big)z_i\right)
	-\left(
	(x_i^{\top}\ z_i^{\top})\bbeta_t
	-y_i
	\right)z_i\right]
	\end{pmatrix},
	\qquad
	B_t := \begin{pmatrix}\bw_{X,t}\\ \bw^{(1)}_{Z,t}\end{pmatrix},\numberthis
	\end{align*}
	so that $A_t$ captures the bias arising from the noisy and truncated inter-server communications, while $B_t$ collects the Gaussian noise injected for differential privacy. The iteration then reads
	\begin{align}
	\label{eq:lin-reg-grad-iter}
	\begin{pmatrix}
	\bb_{X,t+1}-\bbeta_X\\
	\bb_{Z,t+1}-\bbeta_Z
	\end{pmatrix}
	=
	\left(I_{d_X+d_Z} - \frac{2\eta T}{n}
	\begin{pmatrix}
	\sum_{i\in J_{2t+1}}x_i\phi_i^\top\\
	\sum_{i\in J_{2t+2}}z_i\phi_i^\top
	\end{pmatrix}
	\right)
	(\bbeta_t-\bbeta)
	+
	\frac{2\eta T}{n}
	\begin{pmatrix}
	\sum_{i\in J_{2t+1}}x_i\xi_i\\
	\sum_{i\in J_{2t+2}}z_i\xi_i
	\end{pmatrix}
	-A_t+B_t.
	\end{align}
	%
	%
	
	Let $\theta=2TN/n$. On $\mathcal E_0$, the covariance bounds
	for the two blocks give
	\begin{align*}
	\left\|
	\frac{2T}{n}
	\begin{pmatrix}
	\sum_{i\in J_{2t+1}}x_i\phi_i^\top\\
	\sum_{i\in J_{2t+2}}z_i\phi_i^\top
	\end{pmatrix}
	-\theta\Sigma
	\right\|_{\rm op}
	&\le
	\theta\left(
	\|S_{2t+1}-\Sigma\|_{\rm op}^2
	+\|S_{2t+2}-\Sigma\|_{\rm op}^2
	\right)^{1/2}
	\le \frac{\theta c_1}{4}.
	\end{align*}
	Since $\eta\theta c_2\le 9/10$, the matrix
	$\II_D-\eta\theta\Sigma$ is positive definite. Using
	$\theta\ge 8/9$, $\eta\ge 3/(4c_2)$, and
	$c_1\le\lambda_{\min}(\Sigma)$, we obtain
	\begin{align*}
	\left\|
	\II_D-\frac{2\eta T}{n}
	\begin{pmatrix}
	\sum_{i\in J_{2t+1}}x_i\phi_i^\top\\
	\sum_{i\in J_{2t+2}}z_i\phi_i^\top
	\end{pmatrix}
	\right\|_{\rm op}
	&\le \|\II_D-\eta\theta\Sigma\|_{\rm op}
	+\frac{\eta\theta c_1}{4}
	=1-\eta\theta\bigl(\lambda_{\min}(\Sigma)-c_1/4\bigr)
	\le 1-\frac{\lambda_{\min}(\Sigma)}{2c_2}.
	\end{align*}
	Now taking the $\ell_2$ norm on both sides of \eqref{eq:lin-reg-grad-iter} one obtains that on $\mathcal{E}$:
	\begin{align*}
	\left\Vert
	\begin{pmatrix}
	\bb_{X,t+1}-\bbeta_X\\
	\bb_{Z,t+1}-\bbeta_Z
	\end{pmatrix}\right\Vert
	\le 
	\left(
	1-\frac{\lambda_{\min}(\bSigma)}{2c_2}
	\right)    
	\|\bbeta_t-\bbeta\|
	+
	\left( 
	\left\Vert 
	\frac{2\eta T}{n}
	\begin{pmatrix}
	\sum_{i\in J_{2t+1}}x_i\xi_i\\
	\sum_{i\in J_{2t+2}}z_i\xi_i
	\end{pmatrix}
	\right\Vert 
	+\|A_t\|+\|B_t\|
	\right),
	\end{align*}
	so that writing the above two terms as $a$ (contraction) and $b$ (error), then using the inequality $(a+b)^2\le (1+\epsilon)a^2+(1+1/\epsilon)b^2$, with $\epsilon=2\lambda_{\min}(\bSigma)/(6c_2-3\lambda_{\min}(\bSigma))+
	(\lambda_{\min}(\bSigma))^2/(6c_2-3\lambda_{\min}(\bSigma))^2
	$ we have
	\begin{align*}\label{eq:low-dim-beta-recursion}
	\EE\|\bbeta_{t+1}-\bbeta\|^2\mathbbm{1}(\mathcal{E})
	\le &~
	\EE
	\left\Vert
	\begin{pmatrix}
	\bb_{X,t+1}-\bbeta_X\\
	\bb_{Z,t+1}-\bbeta_Z
	\end{pmatrix}\right\Vert^2\mathbbm{1}(\mathcal{E})\\
	\le&~
	\left(
	1-\frac{\lambda_{\min}(\bSigma)}{3c_2}
	\right) ^2   
	\EE(\|\bbeta_t-\bbeta\|^2\mathbbm{1}(\mathcal{E}))\\
	&~
	+
	\left(\frac{6c_2}{\lambda_{\min}(\bSigma)}\right)^2
	\bigg( 
	3
	\EE
	\left\Vert 
	\frac{2\eta T}{n}
	\begin{pmatrix}
	\sum_{i\in J_{2t+1}}x_i\xi_i\\
	\sum_{i\in J_{2t+2}}z_i\xi_i
	\end{pmatrix}
	\right\Vert^2
	+3\EE(\|A_t\|^2\mathbbm{1}(\mathcal{E}))
	+3\EE(\|B_t\|^2\mathbbm{1}(\mathcal{E}))
	\bigg)\\
	\le&~
	\left(
	1-\frac{\lambda_{\min}(\bSigma)}{3c_2}
	\right) ^2   
	\EE(\|\bbeta_t-\bbeta\|^2\mathbbm{1}(\mathcal{E}))\\
	&~
	+
	\left(\frac{6c_2}{\lambda_{\min}(\bSigma)}\right)^2
	\bigg( 
	\frac{C\sigma^2\eta^2T(d_X+d_Z)}{n}
	+3\EE(\|A_t\|^2\mathbbm{1}(\mathcal{E}))
	+3\EE(\|B_t\|^2\mathbbm{1}(\mathcal{E}))
	\bigg).\numberthis
	\end{align*}
	In the above the first inequality follows from the property of the $\ell_2$ projection steps in Algorithm~\ref{alg:lin-reg-gd} since $\|\bbeta_X\|,\|\bbeta_Z\|\le 1$ by \eqref{eq:beta-parameter-class} in Assumption~\ref{assum:params}, and $C_p\ge 1$.
	
	It remains to bound the second moments of $A_t$ and $B_t$
	uniformly over $1\le t\le T-1$. Let us define
	\[
	A_t^0:=\frac{2\eta T}{n}
	\begin{pmatrix}
	\displaystyle\sum_{i\in J_{2t+1}} w_{Z,i}x_i\\[4pt]
	\displaystyle\sum_{i\in J_{2t+2}} w_{XY,i}z_i
	\end{pmatrix}
	\]
	on the whole probability space. On $\mathcal E_t$, the scalar
	message clips and the responding gradient clips are inactive.
	Substituting the unclipped messages into \eqref{eq:def-At-Bt}
	therefore gives $A_t=A_t^0$ on $\mathcal E_t$.
	
	Since $\mathcal E\subseteq\mathcal E_t$, and the scalar noises
	are centered and independent across rows and of the observations,
	\begin{align*}
	\EE\!\left[\|A_t\|^2\mathbbm{1}(\mathcal E)\right]
	=\EE\!\left[\|A_t^0\|^2\mathbbm{1}(\mathcal E)\right]
	&\le \EE\|A_t^0\|^2
	=\left(\frac{2\eta T}{n}\right)^2 N
	\left\{
	s_Z^2\operatorname{tr}(\Sigma_{XX})
	+s_{XY}^2\operatorname{tr}(\Sigma_{ZZ})
	\right\}\\
	&\le \frac{C\eta^2 T\ell_n}{n}
	\left(d_Xa_2+d_Za_1\right).
	\end{align*}
	The last inequality uses $N\le n/(2T)$ and the bounds on
	$s_Z^2$ and $s_{XY}^2$ above.
	
	Similarly to bound the term arising from $B_t$, we note that
	\[
	\bw_{X,t}\stackrel{iid}{\sim}
	\mathcal{N}\left(0,
	\frac{4T^2\eta^2 R^2_{x,(y),(z)}d_X(\kappa(\eps_1,\delta_1))^2}{n^2}\II_{d_X}
	\right)
	\qquad
	\bw_{Z,t}^{(1)}\stackrel{iid}{\sim}
	\mathcal{N}\left(0,
	\frac{4T^2\eta^2 R^2_{z,(x),(y)}d_Z(\kappa(\eps_2,\delta_2))^2}{n^2}\II_{d_Z}
	\right) 
	\]
	so that by \eqref{eq:analytical-classical-comp}
	\begin{align*}
	\EE\left(
	\|B_t\|^2\mathbbm{1}(\mathcal{E})
	\right)
	\le&~	
	\frac{C\eta^2T^2R^2_{x,(y),(z)}d_X^2(\kappa(\eps_1,\delta_1))^2}{n^2}
	+
	\frac{C\eta^2T^2R^2_{z,(x),(y)}d_Z^2\log(2/\delta_2)}{n^2\eps_2^2}\\
	\le&~
	\frac{2CT^2d_X^2(\log(n))^3\log(2/\delta_1)}{(c_2)^2n^2\eps_1^2
		(1\wedge(\eps_2^2/\log(2/\delta_2)))}\\
	&~+
	\frac{2CT^2d_Z^2(\log(n))^3\log(2/\delta_2)}{(c_2)^2n^2\eps_2^2
		(1\wedge (\eps_1^2/\log(2/\delta_1)))}
	\end{align*}	
	since we choose $R_{z,(x),(y)}\le C(\log n)^{3/2}/(1\wedge (\eps_1/\sqrt{\log(2/\delta_1)}))$ and $R_{x,(y),(z)}\le C(\log n)^{3/2}/(1\wedge (\eps_2/\sqrt{\log(2/\delta_2)}))$ for a sufficiently large constant $C>0$. 
	
	Substituting the moment bounds into \eqref{eq:low-dim-beta-recursion},
	and using $T\asymp\ell_n$, gives
	\[
	r_{t+1}\le \rho r_t+
	\frac{C}{\lambda_{\min}(\Sigma)^2}\mathcal R_{\rm sym},
	\qquad 1\le t\le T-1,
	\]
	where
	\[
	r_t=\EE\!\left[\|\bbeta_t-\bbeta\|^2\mathbbm{1}(\mathcal E)\right],
	\qquad
	\rho=\left(1-\frac{\lambda_{\min}(\Sigma)}{3c_2}\right)^2,
	\]
	and $\mathcal R_{\rm sym}$ is defined in \eqref{eq:n-large-int-symm}.
	Projection gives $r_1\le 2(C_p+1)^2$. Iterating from $t=1$ yields
	\begin{equation}\label{eq:beta-T-mse}
	r_T\le \rho^{T-1}r_1
	+\frac{C\mathcal R_{\rm sym}}{\lambda_{\min}(\Sigma)^2}
	\sum_{j=0}^{T-2}\rho^j
	\le Cn^{-10}
	+\frac{C\mathcal R_{\rm sym}}{\lambda_{\min}(\Sigma)^2}.
	\end{equation}
	Here $\lambda_{\min}(\Sigma)\ge c_1$, so the geometric sum is
	bounded and the choice $T=\lceil C_t\ell_n\rceil$ with sufficiently
	large $C_t$ gives $\rho^{T-1}r_1\le Cn^{-10}$.
	
	On the complement of $\mathcal E$, projection gives
	\[
	\EE\!\left[\|\bbeta_T-\bbeta\|^2\mathbbm{1}(\mathcal E^c)\right]
	\le 2(C_p+1)^2\PP(\mathcal E^c)
	\le Cn^{-12}.
	\]
	The sampling term in $\mathcal R_{\rm sym}$ absorbs both remainders.
	Combining this with the constant risk bound from projection we obtain
	\begin{equation}\label{eq:symmetric-final-risk}
	\mathbb E\|\bbeta_T-\bbeta\|^2
	\le C\wedge\frac{C}{\lambda_{\min}(\Sigma)^2}
	\left\{\frac{\sigma^2(\log n)D}{n}
	+\frac{(\log n)^2S}{n}+\frac{(\log n)^5P}{n^2}\right\}.
	\end{equation}
	Plugging in the values of $D$, $S$ and $P$ from \eqref{eq:def-notation-int-sym} finishes the proof.
\end{proof}

\medskip

\begin{proof}[Proof of Theorem~\ref{th:up-bd-int-grad-asym}] We now prove the privacy guarantees and estimation error bounds for the interactive estimator in the strongly asymmetric privacy regime.
	
	\paragraph{Privacy guarantee.}  In Algorithm~\ref{alg:lin-reg-gd-asym}, we use
	$N=\lfloor n/T\rfloor$ and $\alpha=T/n$.
	Server~1 releases the private local $X$ step, the clipped scalar
	residuals, and the clipped $X$ vectors. Their sensitivities are
	$2\eta\alpha\sqrt pR_{x,(y)}$, $2R_{x,y}$, and $2\sqrt pR_x$,
	respectively. Each uses $(\eps_1/3,\delta_1/3)$.
	For every fixed first message, Server~2's cross-$X$ and full-$Z$
	step sensitivities are $2\eta\alpha\sqrt pR_{z,(x)}$ and
	$2\eta\alpha\sqrt qR_{z,(x),(y)}$. Each uses
	$(\eps_2/2,\delta_2/2)$, and the response publishes the projected
	pair of coefficients. Basic composition applies within each Server
	message. Post-processing and the disjoint-block arguments give the asserted full-transcript budgets in both algorithms. This argument is valid on arbitrary databases and does not condition on a high-probability event.
	
	Preparing a first message earlier does not alter these formulas if
	it uses the same frozen pair and no intervening update reads that
	message. Coupling noises by row and block then gives the same
	coefficient path by induction. The displayed blockwise algorithms,
	rather than an unspecified delayed implementation, define the
	procedures analyzed here.
	
	For Server~1 first, we write $\kappa_1=\kappa(\eps_1/3,\delta_1/3)$ and
	$\kappa_2=\kappa(\eps_2/2,\delta_2/2)$. A coordinate of the private $X$ vector has noise variance $s_X^2=4pR_x^2\kappa_1^2\le Cp\ell a_1$, while its scalar
	residual noise has variance $s_Q^2\le C\ell a_1$. The local-$X$, cross-$X$, and full-$Z$ gradient coordinates consequently have product-tail scales $C$, $C\sqrt{p\ell a_1}$, and $C\sqrt{\ell a_1}$. The prescribed radii $\ell$, $\ell^{3/2}\sqrt{1\vee pa_1}$,
	and $\ell^{3/2}\sqrt{1\vee a_1}$ make their clipping probabilities at most $n^{-20}$. Coordinate clipping of $X$ and scalar clipping of the residual are controlled in the same way. The constants in the first-message radii are fixed before the
	gradient-radius constants.
	
	An analogous argument provides the privacy guarantee for Algorithm~\ref{alg:lin-reg-gd-asym-2} where Server~2 releases the private local $Z$ step, the clipped scalar
	residuals, and the clipped $Z$ vectors, while Server~1 responds with the corresponding remaining messages using the $(X,Y)$ pairs. Let us fix the past transcript. Server~2 sends the scalar projections
	$\tilde v_{Z,i}$, the clipped noisy vectors $\tilde z_i$, and the
	local step $\bb_{Z,t+0.5}$. The replacement sensitivities of these
	three queries, in order, are at most
	\[
	2R_z,\qquad 2\sqrt{d_Z}R_z,\qquad
	2\eta\alpha\sqrt{d_Z}R_{z,\mathrm{loc}}.
	\]
	For example, changing one row changes only one summand of the local
	step, and that summand has Euclidean norm at most
	$\sqrt{d_Z}R_{z,\mathrm{loc}}$ before multiplication by $\eta\alpha$.
	Set $\kappa_2=\kappa(\eps_2/3,\delta_2/3)$. The algorithm multiplies
	each sensitivity bound by $\kappa_2$ to obtain the corresponding
	coordinate noise standard deviation. In particular,
	\begin{equation}
	\operatorname{Var}({w^{\rm sc}_{Z,i}})=4R_z^2\kappa_2^2,\qquad
	\operatorname{Cov}({\bw^{\rm vec}_{Z,i}})=4d_ZR_z^2\kappa_2^2 I_{d_Z},\qquad
	\operatorname{Cov}(\bw_{Z,t}^{(1)})
	=4\eta^2\alpha^2d_ZR_{z,\mathrm{loc}}^2\kappa_2^2 I_{d_Z}.
	\label{eq:reverse-Server2-variances-0}
	\end{equation}
	
	Conditional on that entire message, the two responding steps have
	replacement sensitivities at most
	\[
	2\eta\alpha\sqrt{d_X}R_{x,(y),(z)}
	\qquad\text{and}\qquad
	2\eta\alpha\sqrt{d_Z}R_{x,(z)}.
	\]
	Set $\kappa_1=\kappa(\eps_1/2,\delta_1/2)$. The corresponding
	noise covariances are
	\begin{equation}
	\operatorname{Cov}(\bw_{X,t})
	=4\eta^2\alpha^2d_XR_{x,(y),(z)}^2\kappa_1^2 I_{d_X},
	\qquad
	\operatorname{Cov}(\bw_{Z,t}^{(2)})
	=4\eta^2\alpha^2d_ZR_{x,(z)}^2\kappa_1^2 I_{d_Z}.
	\label{eq:reverse-Server1-variances-0}
	\end{equation}
	The first message, including $\bb_{Z,t+0.5}$, is held fixed in this
	sensitivity calculation. Composition within each message and
	post-processing by projection give the stated conditional budgets.
	The argument in Appendix~\ref{app:protocol-proofs} then gives the
	same budgets for the full transcript.

	\paragraph{Estimation error bounds for Algorithm~\ref{alg:lin-reg-gd-asym} when $\tilde{\eps}_1^2\ge d_X\tilde{\eps}_2^2$.} Let us use the notation $\bbeta_t,\phi_i,\ell_n,D,a_j$ from the proof of Theorem~\ref{th:up-bd-int-grad}, and put
	\[
	N=\lfloor n/T\rfloor,\qquad \alpha=T/n,\qquad
	S_{\rm asym}=(d_X^2+d_Z)a_1,\qquad
	P=d_X^2a_1(1\vee a_2)+d_Z^2a_2(1\vee a_1).
	\]
	Let us consider the branch $a_2\ge d_Xa_1$, choose
	$\eta \in (3/(4c_2), 0.9/c_2)$, $T=\lceil C_t\ell_n\rceil$, $C_p\ge1$, and assume
	\begin{equation}\label{eq:n-large-int-asym}
	\frac{\sigma^2\ell_nD}{n}
	+\frac{\ell_n^2S_{\rm asym}}{n}
	+\frac{\ell_n^5P}{n^2}\le\frac1C.
	\end{equation}
	The constants may depend on $c_0,C_p$ and the constants in
	Assumption~\ref{assum:params}.
	Let us choose the coordinatewise clipping radii as
	\begin{align}\label{eq:asymmetric-clip-radii}
	R_x&=C_x\sqrt{\ell_n},\qquad
	R_y=C_y\sqrt{\ell_n},\qquad R_{x,y}=C_{xy}\sqrt{\ell_n},\notag\\
	R_{x,(y)}&=C_{x(y)}\ell_n,\qquad
	R_{z,(x)}=C_{zx}\ell_n^{3/2}\sqrt{1\vee d_Xa_1},\notag\\
	R_{z,(x),(y)}&=C_{zxy}\ell_n^{3/2}\sqrt{1\vee a_1}.
	\end{align}
	Here $R_{x,y}$ clips the scalar residual, $R_{x,(y)}$ clips the local
	$X$-gradient, and $R_{z,(x)}$ clips the separate cross-gradient in
	Step~14 of Algorithm~\ref{alg:lin-reg-gd-asym}.
	At the allocated budgets, analytical calibration gives
	\[
	\bw_{X,i}\sim N(0,s_X^2I_{d_X}),\quad
	s_X^2=4d_XR_x^2\kappa(\eps_1/3,\delta_1/3)^2
	\le Cd_X\ell_na_1,
	\]
	\[
	w_{XY,i}\sim N(0,s_{XY}^2),\quad
	s_{XY}^2=4R_{x,y}^2\kappa(\eps_1/3,\delta_1/3)^2
	\le C\ell_na_1.
	\]
	All primitive Gaussian noises are mutually independent and independent of
	the observations.
	
	Similar to the symmetric proof, let us put
	$S_k=N^{-1}\sum_{i\in J_k}\phi_i\phi_i^\top$ and define
	$\mathcal E_0'$ as the event that
	\[
	\max_{1\le k\le T}\|S_k-\Sigma\|_{\rm op}\le c_1/4,\qquad
	\max_{1\le i\le n}|y_i|\le R_y,\qquad
	\max_{i,j}|x_{ij}|\le R_x.
	\]
	The covariance concentration bound in the symmetric proof, with
	$s=16\ell_n+\log(8T)$, and scalar sub-Gaussian tails give
	$\mathbb P((\mathcal E_0')^c)\le\tfrac12n^{-12}$.
	
	For $0\le t\le T-1$, let us define $\mathcal F_t$ as the sigma-field
	generated by the observations and primitive Gaussian noises associated
	with $J_1,\ldots,J_t$. Then $\bbeta_t$ is $\mathcal F_t$-measurable,
	and the observations and primitive noises on $J_{t+1}$ are independent
	of $\mathcal F_t$.
	Conditionally on $\mathcal F_t$, the scalar residual
	$x_i^\top\bbeta_{X,t}-y_i$ has uniformly bounded sub-Gaussian norm.
	Each coordinate of $\tilde x_i$ has sub-Gaussian norm at most
	$C\sqrt{\ell_n(1\vee d_Xa_1)}$, and the noisy scalar residual
	$\tilde v_{X,Y,i}$ has sub-Gaussian norm at most
	$C\sqrt{\ell_n(1\vee a_1)}$.
	Consequently, the coordinates of the local $X$-gradient, the cross-gradient
	$(z_i^\top\bbeta_{Z,t})\tilde x_i$, and the $Z$-gradient have
	sub-exponential norms bounded by
	\[
	C,\qquad C\sqrt{\ell_n(1\vee d_Xa_1)},\qquad
	C\sqrt{\ell_n(1\vee a_1)},
	\]
	respectively. Independence between the factors in these products is not needed.
	
	Let us define $\mathcal E_{t+1}'$ as the event that the scalar residual clip
	and all three gradient clips on $J_{t+1}$ are inactive. With the radii in
	\eqref{eq:asymmetric-clip-radii}, every scalar or coordinate failure has
	conditional probability at most $n^{-16}/8$. There are at most
	$N(2d_X+d_Z+1)$ such conditions, so
	\[
	\mathbb P((\mathcal E_{t+1}')^c\mid\mathcal F_t)
	\le\frac{n^{-12}}{2T}.
	\]
	Let us therefore define
	\begin{align}
	\mathcal E'&=\mathcal E_0'\cap\bigcap_{k=1}^{T}\mathcal E_k',
	\label{eq:def-E'-int-asym}\\
	\mathbb P((\mathcal E')^c)&\le n^{-12}.
	\label{eq:prob-Ec-int-asym}
	\end{align}
	
	For the estimator obtained from Algorithm~\ref{alg:lin-reg-gd-asym},
	let us write the gradients as
	\begin{align*}
	g_{X,i,t}&=\Pi_{R_{x,(y)}}\bigl((x_i^\top\bbeta_{X,t}-y_i)x_i\bigr)
	+\Pi_{R_{z,(x)}}\bigl((z_i^\top\bbeta_{Z,t})\tilde x_i\bigr),\\
	g_{Z,i,t}&=\Pi_{R_{z,(x),(y)}}
	\bigl((z_i^\top\bbeta_{Z,t}+\tilde v_{X,Y,i})z_i\bigr).
	\end{align*}
	In particular, the $X$ update uses two separate clips, rather than
	$\Pi_{R_{x,(y),(z)}}$ applied to their sum.
	Let us define
	\begin{align}\label{eq:def-At-Bt-asym}
	\tilde A_t&=\eta\alpha\sum_{i\in J_{t+1}}
	\begin{pmatrix}
	g_{X,i,t}-(\phi_i^\top\bbeta_t-y_i)x_i\\
	g_{Z,i,t}-(\phi_i^\top\bbeta_t-y_i)z_i
	\end{pmatrix},\qquad
	\tilde B_t=\begin{pmatrix}\bw_{X,t}^{(1)}+\bw_{X,t}^{(2)}\\\bw_{Z,t}\end{pmatrix},
	\notag\\
	H_t&=\alpha\sum_{i\in J_{t+1}}\phi_i\phi_i^\top,\qquad
	M_t=\eta\alpha\sum_{i\in J_{t+1}}\phi_i\xi_i.
	\end{align}
	Using $y_i=\phi_i^\top\bbeta+\xi_i$, the stacked update becomes
	\begin{equation}\label{eq:gd-update-asymm}
	\begin{pmatrix}\bb_{X,t+1}-\bbeta_X\\\bb_{Z,t+1}-\bbeta_Z\end{pmatrix}
	=(I_D-\eta H_t)(\bbeta_t-\bbeta)+M_t-\tilde A_t+\tilde B_t.
	\end{equation}
	On $\mathcal E_0'$, $\|H_t-\theta\Sigma\|_{\rm op}\le\theta c_1/4$,
	where $\theta=\alpha N\ge8/9$. Let us put
	$\lambda_-=\lambda_{\min}(\Sigma)$ and
	$\rho=(1-\lambda_-/(3c_2))^2$.
	The same contraction and Young's inequality as in the symmetric proof give
	\begin{equation}\label{eq:low-dim-beta-recursion-asym}
	r_{t+1}'\le\rho r_t'+\frac{Cc_2}{\lambda_-}
	\left\{\mathbb E\|M_t\|^2+
	\mathbb E[\|\tilde A_t\|^2\mathbf1_{\mathcal E'}]
	+\mathbb E\|\tilde B_t\|^2\right\},\qquad
	r_t'=\mathbb E[\|\bbeta_t-\bbeta\|^2\mathbf1_{\mathcal E'}].
	\end{equation}
	Here projection is nonexpansive because $C_p\ge1$ and both true
	coefficient blocks have norm at most one.
	
	It remains to bound the error terms uniformly in $t$. First,
	\[
	\mathbb E\|M_t\|^2
	=\eta^2\alpha^2N\sigma^2\operatorname{tr}(\Sigma)
	\le\frac{C\eta^2\sigma^2TD}{n}.
	\]
	On $\mathcal E'$, all clips are inactive, and hence
	\[
	\tilde A_t=\eta\alpha\sum_{i\in J_{t+1}}
	\begin{pmatrix}(z_i^\top\bbeta_{Z,t})\bw_{X,i}\\w_{XY,i}z_i\end{pmatrix}
	=:\tilde A_t^0.
	\]
	Let us drop the event indicator before taking conditional moments.
	The fresh noises are centered and independent of the fresh covariates,
	so
	\begin{align*}
	\mathbb E[\|\tilde A_t\|^2\mathbf1_{\mathcal E'}]
	&\le\mathbb E\|\tilde A_t^0\|^2\\
	&=\eta^2\alpha^2N\,
	\mathbb E\{d_Xs_X^2\bbeta_{Z,t}^\top\Sigma_{ZZ}\bbeta_{Z,t}
	+s_{XY}^2\operatorname{tr}(\Sigma_{ZZ})\}\\
	&\le\frac{C\eta^2T\ell_n(d_X^2+d_Z)a_1}{n}.
	\end{align*}
	
	Let us put $\kappa_1=\kappa(\eps_1/3,\delta_1/3)$ and
	$\kappa_2=\kappa(\eps_2/2,\delta_2/2)$.
	The three gradient-step sensitivities are
	$2\eta\alpha\sqrt{d_X}R_{x,(y)}$,
	$2\eta\alpha\sqrt{d_X}R_{z,(x)}$, and
	$2\eta\alpha\sqrt{d_Z}R_{z,(x),(y)}$.
	Using the scaling of the analytical Gaussian multiplier we have
	\begin{align*}
	\mathbb E\|\tilde B_t\|^2
	&=4\eta^2\alpha^2
	\{d_X^2R_{x,(y)}^2\kappa_1^2
	+d_X^2R_{z,(x)}^2\kappa_2^2
	+d_Z^2R_{z,(x),(y)}^2\kappa_2^2\}\\
	&\le\frac{C\eta^2T^2}{n^2}
	\{\ell_n^2d_X^2a_1+
	\ell_n^3d_X^2a_2(1\vee d_Xa_1)
	+\ell_n^3d_Z^2a_2(1\vee a_1)\}.
	\end{align*}
	Since $a_1\ge\log(2)/c_0^2$ and $d_X\ge1$,
	$1\vee d_Xa_1\le Cd_Xa_1$.
	Thus, by \eqref{eq:n-large-int-asym}, the cross-gradient contribution,
	after $T\le C\ell_n$, is at most
	\[
	\frac{C\eta^2\ell_n^5(d_X^3+d_Z^2)a_1a_2}{n^2}.
	\]
	
	Following the symmetric proof, let us substitute these bounds into
	\eqref{eq:low-dim-beta-recursion-asym} and sum the geometric series.
	Using $(1-\rho)^{-1}\le Cc_2/\lambda_-$ and choosing $C_t$ sufficiently
	large gives
	\begin{align}\label{eq:beta-T-mse-asym}
	r_T'&\le\rho^Tr_0'+\frac{Cc_2}{\lambda_-}
	\sup_{0\le t<T}\left\{\mathbb E\|M_t\|^2+
	\mathbb E[\|\tilde A_t\|^2\mathbf1_{\mathcal E'}]
	+\mathbb E\|\tilde B_t\|^2\right\}
	\sum_{j=0}^{T-1}\rho^j\notag\\
	&\le Cn^{-10}+\frac{C}{\lambda_-^2}
	\left\{\frac{\sigma^2\ell_nD}{n}
	+\frac{\ell_n^2(d_X^2+d_Z)a_1}{n}
	+\frac{\ell_n^5(d_X^3+d_Z^2)a_1a_2}{n^2}\right\}.
	\end{align}
	Here $r_0'\le2$, since $\bbeta_0=0$.
	On the bad event, projection gives the explicit bound
	\[
	\mathbb E[\|\bbeta_T-\bbeta\|^2\mathbf1_{(\mathcal E')^c}]
	\le2(C_p+1)^2\mathbb P((\mathcal E')^c)\le Cn^{-12}.
	\]
	Adding this bound and absorbing the remainders into the $n^{-1}$ privacy
	term proves
	\begin{equation}\label{eq:asymmetric-final-risk}
	\mathbb E\|\bbeta_T-\bbeta\|^2
	\le C\wedge\frac{C}{\lambda_{\min}(\Sigma)^2}
	\left\{\frac{\sigma^2(\log n)D}{n}
	+\frac{(\log n)^2(d_X^2+d_Z)a_1}{n}
	+\frac{(\log n)^5(d_X^3+d_Z^2)a_1a_2}{n^2}\right\}.
	\end{equation}
	Plugging in the definition of $D,a_1,a_2$ finishes the proof.
	
\paragraph{Estimation error bounds for
	Algorithm~\ref{alg:lin-reg-gd-asym-2} when
	$\tilde\eps_2^2\ge d_Z\tilde\eps_1^2$.}
Let us use the notation $\bbeta_t,\phi_i,\ell_n,D,a_j$ from the
preceding proof, and put
\[
N=\lfloor n/T\rfloor,\qquad \alpha=T/n,\qquad
\theta=\alpha N,\qquad
S_{\rm rev}=(d_X+d_Z^2)a_2,\qquad
P_{\rm rev}=(d_X^2+d_Z^3)a_1a_2.
\]
We take $T=\lceil C_t\ell_n\rceil$ and return zero if $N=0$.
Projection gives $\|\bbeta_t-\bbeta\|^2\le 2(C_p+1)^2$. It therefore
suffices to consider the regime
\begin{equation}\label{eq:n-large-int-reverse}
\frac{\sigma^2\ell_nD}{n}
+\frac{\ell_n^2S_{\rm rev}}{n}
+\frac{\ell_n^5P_{\rm rev}}{n^2}
\le \frac{1}{C_*},
\end{equation}
for a sufficiently large fixed $C_*$. Indeed, outside this regime
the constant risk bound suffices, after increasing the constant in
the theorem. Since $S_{\rm rev}\ge D$ and $T\asymp\ell_n$, the
first-order privacy term in \eqref{eq:n-large-int-reverse} implies
$N\ge C(D+\ell_n)$ and $\theta\ge 8/9$ for sufficiently large $C_*$.
Here and below, the constants may depend on the fixed model bounds
and the fixed projection radius $C_p$.

The coordinatewise clipping radii used in this branch are
\begin{align}
R_z&=C_z\sqrt{\ell_n},&
R_{z,\mathrm{loc}}&=C_z\ell_n,\notag\\
R_{x,(y),(z)}
&=C_{xyz}\frac{\ell_n^{3/2}}
{1\wedge\{\eps_2/\sqrt{\log(1/\delta_2)}\}},&
R_{x,(z)}
&=C_{xz}\ell_n^{3/2}\sqrt{1\vee d_Za_2}.
\label{eq:reverse-radii}
\end{align}
The radius $R_z$ is used for the scalar and vector first messages,
$R_{z,\mathrm{loc}}$ for the local $Z$ gradient, and $R_{x,(z)}$
for the cross $Z$ gradient. The constants for the responding
gradient clips are chosen after $C_z$ is fixed.

Write $\kappa_2=\kappa(\eps_2/3,\delta_2/3)$ and
$\kappa_1=\kappa(\eps_1/2,\delta_1/2)$. From the noise calibration
above, the scalar and vector first-message noises have variances
$s_{\rm sc}^2$ and $s_{\rm vec}^2I_{d_Z}$, respectively, where
\[
s_{\rm sc}^2=4R_z^2\kappa_2^2\le C\ell_n a_2,\qquad
s_{\rm vec}^2=4d_ZR_z^2\kappa_2^2\le Cd_Z\ell_n a_2.
\]
All primitive Gaussian noises are mutually independent and
independent of the observations.

Similar to the proof for Algorithm~\ref{alg:lin-reg-gd-asym}, let
$S_k=N^{-1}\sum_{i\in J_k}\phi_i\phi_i^\top$ and define
$\mathcal E_0''$ by
\begin{equation}\label{eq:reverse-cov-good}
\max_{1\le k\le T}\|S_k-\Sigma\|_{\rm op}\le c_1/4,
\qquad
\max_{i,j}|z_{ij}|\le R_z.
\end{equation}
The covariance concentration bound from the alternating-order
proof, with $s=16\ell_n+\log(8T)$, gives the first inequality with
failure probability at most $n^{-12}/4$, since
$N\ge C(D+\ell_n)$. The coordinatewise sub-Gaussian tails and
$nd_Z\le n^2$ give the second inequality with the same failure
bound for sufficiently large $C_z$. Thus
$\PP((\mathcal E_0'')^c)\le n^{-12}/2$.

Let $\mathcal F_t$ be the sigma-field generated by the observations
and primitive noises on $J_1,\ldots,J_t$. Then $\bbeta_t$ is
$\mathcal F_t$-measurable and the data and noises on $J_{t+1}$ are
independent of $\mathcal F_t$. For $i\in J_{t+1}$, write
\[
r_i=x_i^\top\bbeta_{X,t}-y_i,\qquad
s_i=z_i^\top\bbeta_{Z,t}.
\]
Conditional on $\mathcal F_t$, $r_i$ and $s_i$ have uniformly bounded
sub-Gaussian norms. The scalar message $\tilde v_{Z,i}$ and each
coordinate of $\tilde z_i$ have sub-Gaussian norms at most
$C\sqrt{\ell_n(1\vee a_2)}$ and
$C\sqrt{\ell_n(1\vee d_Za_2)}$, respectively. Consequently, the
coordinates of
\[
s_i z_i,\qquad
(r_i+\tilde v_{Z,i})x_i,\qquad
r_i\tilde z_i
\]
have sub-exponential norms at most
\[
C,\qquad C\sqrt{\ell_n(1\vee a_2)},\qquad
C\sqrt{\ell_n(1\vee d_Za_2)},
\]
respectively. This uses the product bound for sub-Gaussian variables,
which does not require independence between the factors.

Let $\mathcal E_{t+1}''$ be the event that the scalar projection clip
and all three gradient clips on $J_{t+1}$ are inactive. With the
radii in \eqref{eq:reverse-radii}, we can make the conditional
failure probability of each scalar or coordinate clip at most
$n^{-18}$. There are at most $N(d_X+2d_Z+1)$ such conditions on the
block. Their union over the $T$ blocks has probability at most
$n^{-12}/2$, using $TN\le n$ and $D\le n$. Define
\begin{equation}\label{eq:reverse-good-prob}
\mathcal E''=\mathcal E_0''\cap\bigcap_{k=1}^T\mathcal E_k'',
\qquad
\PP((\mathcal E'')^c)\le n^{-12}.
\end{equation}

For the estimator in Algorithm~\ref{alg:lin-reg-gd-asym-2}, let us
write the gradients as
\begin{align*}
g_{X,i,t}
&=\Pi_{R_{x,(y),(z)}}\bigl((r_i+\tilde v_{Z,i})x_i\bigr),\\
g_{Z,i,t}
&=\Pi_{R_{z,\mathrm{loc}}}(s_i z_i)
+\Pi_{R_{x,(z)}}(r_i\tilde z_i).
\end{align*}
Thus the $Z$ update uses two separate clips. Define
\begin{align*}
\tilde A_t
&=\eta\alpha\sum_{i\in J_{t+1}}
\begin{pmatrix}
g_{X,i,t}-(\phi_i^\top\bbeta_t-y_i)x_i\\
g_{Z,i,t}-(\phi_i^\top\bbeta_t-y_i)z_i
\end{pmatrix},
&
\tilde B_t
&=\begin{pmatrix}
\bw_{X,t}\\ \bw_{Z,t}^{(1)}+\bw_{Z,t}^{(2)}
\end{pmatrix},\\
H_t&=\alpha\sum_{i\in J_{t+1}}\phi_i\phi_i^\top
=\theta S_{t+1},
&
M_t&=\eta\alpha\sum_{i\in J_{t+1}}\phi_i\xi_i.
\end{align*}
Using $y_i=\phi_i^\top\bbeta+\xi_i$, the stacked update becomes
\begin{equation}\label{eq:reverse-update-identity}
\begin{pmatrix}
\bb_{X,t+1}-\bbeta_X\\[2pt]
\bb_{Z,t+1}-\bbeta_Z
\end{pmatrix}
=(I_D-\eta H_t)(\bbeta_t-\bbeta)
+M_t-\tilde A_t+\tilde B_t.
\end{equation}

On $\mathcal E_0''$, we have
$\|H_t-\theta\Sigma\|_{\rm op}\le\theta c_1/4$.
Let $\lambda_-=\lambda_{\min}(\Sigma)$. Since
$\eta\theta c_2\le 9/10$, the stated step-size range and
$\theta\ge 8/9$ give
\[
\|I_D-\eta H_t\|_{\rm op}
\le 1-\eta\theta\lambda_-+\eta\theta c_1/4
\le 1-\frac{\lambda_-}{2c_2}.
\]
Let $\rho=(1-\lambda_-/(3c_2))^2$ and
$r_t''=\E[\|\bbeta_t-\bbeta\|^2\mathbf1_{\mathcal E''}]$.
Projection is nonexpansive relative to the true coefficient, since
both true blocks lie in their projection balls. Applying Young's
inequality as in the preceding proof yields
\begin{equation}\label{eq:reverse-recursion}
r_{t+1}''\le \rho r_t''+
\frac{Cc_2}{\lambda_-}
\left\{
\E\|M_t\|^2
+\E[\|\tilde A_t\|^2\mathbf1_{\mathcal E''}]
+\E\|\tilde B_t\|^2
\right\}.
\end{equation}
In particular, one can use the Young coefficient $\gamma>0$ defined
by $(1+\gamma)(1-\lambda_-/(2c_2))^2=\rho$, for which
$1+\gamma^{-1}\le Cc_2/\lambda_-$.

It remains to bound the error terms uniformly in $t$. First,
\[
\E\|M_t\|^2
=\eta^2\alpha^2N\sigma^2\operatorname{tr}(\Sigma)
\le \frac{C\eta^2\sigma^2TD}{n}.
\]
On $\mathcal E''$, the scalar and vector messages equal
$s_i+{w^{\rm sc}_{Z,i}}$ and $z_i+{\bw^{\rm vec}_{Z,i}}$, respectively, and the gradient
clips are inactive. Therefore
\[
\tilde A_t
=\eta\alpha\sum_{i\in J_{t+1}}
\begin{pmatrix}x_i{w^{\rm sc}_{Z,i}}\\ r_i{\bw^{\rm vec}_{Z,i}}\end{pmatrix}
=:\tilde A_t^0 .
\]
We define $\tilde A_t^0$ by the displayed sum on the entire
probability space, so that
$\E[\|\tilde A_t\|^2\mathbf1_{\mathcal E''}]
\le \E\|\tilde A_t^0\|^2$.
Conditional on $\mathcal F_t$, the model and projection bounds give
\[
\E(r_i^2\mid\mathcal F_t)
\le c_2\{\|\bbeta_{X,t}-\bbeta_X\|^2+\|\bbeta_Z\|^2\}
+\sigma^2
\le C.
\]
Independence and centering of the fresh noises across rows now give
\begin{align}
\E\|\tilde A_t^0\|^2
&=\eta^2\alpha^2N
\left\{s_{\rm sc}^2\operatorname{tr}(\Sigma_{XX})
+d_Zs_{\rm vec}^2\E(r_i^2)\right\}\notag\\
&\le \frac{C\eta^2T\ell_n(d_X+d_Z^2)a_2}{n}.
\label{eq:reverse-first-stage-moment}
\end{align}
The moments in this calculation are taken without conditioning
on $\mathcal E''$.

Finally, taking traces of the three independent gradient-step noise
covariances gives
\begin{align}
\E\|\tilde B_t\|^2
&=4\eta^2\alpha^2
\left\{
d_Z^2R_{z,\mathrm{loc}}^2\kappa_2^2
+d_X^2R_{x,(y),(z)}^2\kappa_1^2
+d_Z^2R_{x,(z)}^2\kappa_1^2
\right\}\notag\\
&\le \frac{C\eta^2T^2}{n^2}
\left\{\ell_n^2d_Z^2a_2
+\ell_n^3(d_X^2+d_Z^3)a_1a_2\right\}.
\label{eq:reverse-second-stage-moment}
\end{align}
For the last inequality, use \eqref{eq:reverse-radii},
$\kappa_j^2\le Ca_j$, and $a_j\ge 1$. The $d_Z^3$ term comes
from $d_Z^2 R_{x,(z)}^2$, since the cross $Z$ gradient uses
the noisy $d_Z$-dimensional vector message.

Substitute these bounds into \eqref{eq:reverse-recursion} and sum
the geometric series. We have $r_0''\le 2$ and
$(1-\rho)^{-1}\le Cc_2/\lambda_-$. Choose $C_t$ using the lower
bound $\lambda_-\ge c_1$ so that $\rho^T\le n^{-12}$. Using
$T\asymp\ell_n$, and adding the contribution on $(\mathcal E'')^c$
bounded by $2(C_p+1)^2\PP((\mathcal E'')^c)$, gives
\begin{equation}\label{eq:reverse-unabsorbed}
\E\|\bbeta_T-\bbeta\|^2
\le \frac{C}{\lambda_-^2}
\left\{
\frac{\sigma^2\ell_nD}{n}
+\frac{\ell_n^2(d_X+d_Z^2)a_2}{n}
+\frac{\ell_n^5(d_X^2+d_Z^3)a_1a_2}{n^2}
+\frac{\ell_n^4d_Z^2a_2}{n^2}
+n^{-12}
\right\}.
\end{equation}
The local-step noise term is bounded by a constant multiple of
the first-order privacy term because $\ell_n^2/n$ is bounded;
the same first-order term absorbs $n^{-12}$. Combining with
the constant risk bound from projection yields
\[
\E\|\bbeta_T-\bbeta\|^2
\le C\wedge\frac{C}{\lambda_-^2}
\left\{
\frac{\sigma^2\ell_nD}{n}
+\frac{\ell_n^2(d_X+d_Z^2)a_2}{n}
+\frac{\ell_n^5(d_X^2+d_Z^3)a_1a_2}{n^2}
\right\}.
\]
Finally, $\log(2/\delta_j)\le 2\log(1/(\delta_1\wedge\delta_2))$
for $0<\delta_j<1/2$. Substituting the definitions of $a_1,a_2$
therefore proves the bound in the second part of
Theorem~\ref{th:up-bd-int-grad-asym}.
\end{proof}

\medskip





\section{Lower Bounds: Information and Regression Reductions}
\label{app:lower-bounds}

The lower-bound argument has three stages. First, we bound the
information that private messages can reveal about Gaussian data.
Lemmas~\ref{lem:vector-dp-moment} and~\ref{lem:scalar-dp-moment}
give posterior-mean bounds. These yield one information bound for
non-interactive messages and one for each interactive speaking order
(Lemmas~\ref{lem:null-fi-vector-model}, \ref{lem:null-fi-yx},
and~\ref{lem:null-fi-zw}).
Second, we combine information across fresh blocks and extend
the bounds from independent inputs to nonzero cross-covariance,
using Lemmas~\ref{lem:ss-fi-decomp}
and~\ref{lem:vector-reduction-general-to-null}.
A prior on a fixed-radius sphere then converts information into
a squared-error lower bound (Lemma~\ref{lem:fixed-radius}).
Third, we apply this auxiliary result to each coefficient block,
giving Theorems~\ref{th:lb-lin-reg-ni} and~\ref{th:lb-lin-reg-int}.

All response normalizations below are made on fixed-radius spheres,
so their scale does not depend on the unknown parameter.
In the auxiliary experiment, $X$ (or $W$) denotes the covariate vector
held separately from the response; it need not be the original $X$
block. Appendices~\ref{app:non-interactive-reductions} and~\ref{app:interactive-reductions}
explain how each coefficient block leads to this experiment.

\subsection{Shared privacy and information inequalities}
\label{app:shared}

\subsubsection{Gaussian posterior-mean bounds}
The information argument begins with a posterior-mean bound: a private
release cannot reveal a large mean-square component of a Gaussian input.
We first control the tail remainder needed for approximate differential
privacy, then derive the vector bound and its scalar specialization.
\begin{lemma}[Tail bound for Gaussian posterior inner products]
\label{lem:gaussian-posterior-tail}
Let $G\sim N(0,I_m)$, let $U$ be any random variable, and set
\[
\mu(U):=\E(G\mid U),
\qquad
A:=\langle G,\mu(U)\rangle.
\]
Let $G'$ be an independent copy of $G$, let $U'$ be any random variable with the
same law as $U$ and independent of $G$, and define
\[
A':=\langle G,\mu(U')\rangle.
\]
Then there exist universal constants $c,C,C_0>0$ such that, for every
$M\ge C_0 m$,
\[
\int_M^\infty \PP(|A|\ge t)\,dt
\le
C e^{-cM},
\qquad
\int_M^\infty \PP(|A'|\ge t)\,dt
\le
C e^{-cM}.
\]
In particular, if
\[
M=C_1\bigl(m+\log(1/\delta)\bigr)
\]
for a sufficiently large universal constant $C_1$, then
\[
\int_M^\infty \PP(|A|\ge t)\,dt
\;+\;
\int_M^\infty \PP(|A'|\ge t)\,dt
\le
C\delta.
\]
\end{lemma}

\begin{proof}
By Cauchy--Schwarz and the inequality $2ab\le a^2+b^2$,
\[
|A|
\le
\norm{G}_2\,\norm{\mu(U)}_2
\le
\frac12\norm{G}_2^2+\frac12\norm{\mu(U)}_2^2.
\]
Hence, if $|A|\ge M$, then either $\norm{G}_2^2\ge M$ or
$\norm{\mu(U)}_2^2\ge M$, so
\[
\PP(|A|\ge M)
\le
\PP(\norm{G}_2^2\ge M)+\PP(\norm{\mu(U)}_2^2\ge M).
\]

Now fix $\lambda\in(0,1/2)$. Since $x\mapsto e^{\lambda \norm{x}_2^2}$ is convex,
conditional Jensen gives
\[
e^{\lambda \norm{\mu(U)}_2^2}
\le
\E\!\left[e^{\lambda \norm{G}_2^2}\middle| U\right].
\]
Averaging over $U$ yields
\[
\E e^{\lambda \norm{\mu(U)}_2^2}
\le
\E e^{\lambda \norm{G}_2^2}.
\]
Therefore $\norm{\mu(U)}_2^2$ has the same chi-square mgf upper bound as
$\norm{G}_2^2\sim\chi_m^2$. Taking $\lambda=1/4$ and applying exponential Markov gives
$\P(\|G\|^2\ge t)\le2^{m/2}e^{-t/4}$, with the identical
bound for $\|\mu(U)\|^2$. For $t\ge4m\log2$ this is at most
$e^{-t/8}$. Thus there are universal $c_0,C_0,C>0$ such that
for every $t\ge C_0m$,
\[
\PP(\norm{G}_2^2\ge t)\le C e^{-c_0 t},
\qquad
\PP(\norm{\mu(U)}_2^2\ge t)\le C e^{-c_0 t}.
\]
Consequently,
\[
\PP(|A|\ge t)\le C e^{-c_0 t},
\qquad t\ge C_0 m.
\]
Integrating over $t\in[M,\infty)$ gives
\[
\int_M^\infty \PP(|A|\ge t)\,dt\le C e^{-cM}
\]
for universal $c,C>0$ and every $M\ge C_0 m$.

The same argument applies to $A'$, since $G$ is independent of $U'$ by
assumption and $U'$ has the same marginal law as $U$. The final displayed bound
follows by choosing
$C_1$ sufficiently large.
\end{proof}

\begin{lemma}[Vector Gaussian posterior mean bound]
\label{lem:vector-dp-moment}
Let $G\sim N(0,I_m)$. Let $Q(\cdot\mid g)$ be a Markov kernel from $\R^m$ to a
transcript space $\mathsf U$, and let
\[
U\mid \{G=g\}\sim Q(\cdot\mid g).
\]
Assume that $Q$ is $(\eps,\delta)$-DP in the sense that for every measurable
$A\subseteq \mathsf U$ and every $g,g'\in\R^m$,
\[
Q(A\mid g)\le e^\eps Q(A\mid g')+\delta.
\]
Assume
\[
0<\eps\le 1,\qquad 0<\delta<1/2,\qquad
\delta\bigl(m+\log(1/\delta)\bigr)\lesssim \eps^2.
\]
Then
\[
\E\bigl[\norm{\E(G\mid U)}_2^2\bigr]
\le
C_{\mathrm{dp}}\,\eps^2.
\]
\end{lemma}

\begin{proof}
We follow the positive/negative truncation argument of \citet{chakraborty2025when},
adapted to the present vector setting.

Set
\[
\mu(U):=\E(G\mid U),
\qquad
A:=\langle G,\mu(U)\rangle.
\]
\begin{equation}\label{eq:relating-A-and-U}
\E[A]=\E\norm{\mu(U)}_2^2,
\end{equation}
because $\E[A\mid U]=\langle \E(G\mid U),\mu(U)\rangle=\|\mu(U)\|_2^2$.

Let $G'$ be an independent copy of $G$, let $U'$ be generated from $G'$ through
the same kernel $Q$, and define
\[
A':=\langle G,\mu(U')\rangle.
\]
Then $\E[A']=0$, since $G$ is independent of $U'$ and centered.

Let $M>0$ and let $T_M:\R\to[-M,M]$ denote truncation at level $M$. Set
\[
A_M:=T_M(A),
\qquad
A'_M:=T_M(A').
\]
For any real-valued $W$, write $W^+:=\max\{W,0\}$ and $W^-:=\max\{-W,0\}$.

For fixed $(G,G')$, define the measurable transcript sets
\[
B_t^+(G):=\{u\in\mathsf U:\langle G,\mu(u)\rangle\ge t\},
\qquad
B_t^-(G):=\{u\in\mathsf U:\langle G,\mu(u)\rangle\le -t\}.
\]
Since $U\mid\{G\}\sim Q(\cdot\mid G)$ and
$U'\mid\{G,G'\}\sim Q(\cdot\mid G')$, the layer-cake formula gives
\[
\E[A_M^+\mid G,G']
=
\int_0^M Q(B_t^+(G)\mid G)\,dt.
\]
Also,
\[
\E[(A'_M)^+\mid G,G']
=
\int_0^M Q(B_t^+(G)\mid G')\,dt,
\]
because $A'=\langle G,\mu(U')\rangle$ and $G$ is fixed under the conditioning.
Applying the $(\eps,\delta)$-DP condition to the sets $B_t^+(G)$ yields
\[
Q(B_t^+(G)\mid G)\le e^\eps Q(B_t^+(G)\mid G')+\delta,
\]
hence
\[
\E[A_M^+\mid G,G']
\le
e^\eps \E[(A'_M)^+\mid G,G']+\delta M.
\]

Similarly,
\[
\E[A_M^-\mid G,G']
=
\int_0^M Q(B_t^-(G)\mid G)\,dt.
\]
Likewise,
\[
\E[(A'_M)^-\mid G,G']
=
\int_0^M Q(B_t^-(G)\mid G')\,dt.
\]
Applying the DP inequality with $G$ and $G'$ interchanged gives
\[
Q(B_t^-(G)\mid G)
\ge
e^{-\eps}Q(B_t^-(G)\mid G')-e^{-\eps}\delta,
\]
so
\[
\E[A_M^-\mid G,G']
\ge
e^{-\eps}\E[(A'_M)^-\mid G,G']-\delta M.
\]
Subtracting the two displays and averaging over $(G,G')$ yields
\[
\E[A_M]
\le
e^\eps \E[(A'_M)^+]-e^{-\eps}\E[(A'_M)^-]+2\delta M.
\]
Since
\[
e^\eps \E[(A'_M)^+]-e^{-\eps}\E[(A'_M)^-]
=
\frac{e^\eps+e^{-\eps}}{2}\E[A'_M]
+
\frac{e^\eps-e^{-\eps}}{2}\E|A'_M|.
\]
Since $\E[A']=0$,
\[
\E[A'_M]
=
\E[A'_M-A']
\le
\E|A'_M-A'|.
\]
Using also $|A'_M|\le |A'|$, we conclude that
\[
\E[A_M]
\le
C\eps\,\E|A'|+C\E|A'_M-A'|+2\delta M,
\]
where we used $0<\eps\le 1$.

Since $\E[A]\le \E[A_M]+\E|A-A_M|$, we obtain
\[
\E[A]
\le
C\eps\,\E|A'|
+
C\E|A-A_M|
+
C\E|A'-A'_M|
+
2\delta M.
\]

Conditionally on $U'$, the vector $\mu(U')$ is fixed and $G\sim N(0,I_m)$ is
independent of $U'$, so
\[
A'\mid U' \sim N\!\left(0,\norm{\mu(U')}_2^2\right).
\]
Hence
\[
\E|A'|
\le
\sqrt{\frac{2}{\pi}}\sqrt{\E\norm{\mu(U')}_2^2}
=
\sqrt{\frac{2}{\pi}}\sqrt{\E[A]}.
\]
where we used~\eqref{eq:relating-A-and-U}.
Also, by Lemma~\ref{lem:gaussian-posterior-tail}, if
\[
M=C_1\bigl(m+\log(1/\delta)\bigr)
\]
for a sufficiently large universal constant $C_1$, then
\[
\E|A-A_M|
=
\int_M^\infty \PP(|A|\ge t)\,dt
\le
C\delta,
\]
and similarly
\[
\E|A'-A'_M|
\le
C\delta.
\]
Absorbing the tail terms into the $\delta M$ term gives
\[
\E[A]\le C\eps\sqrt{\E[A]}+C\delta\bigl(m+\log(1/\delta)\bigr).
\]
The displayed bound follows from the hypothesis on $\delta$ and the elementary
inequality $x\le a\sqrt{x}+b\Rightarrow x\le 2a^2+2b$.
\end{proof}

\begin{corollary}[Scalar Gaussian posterior mean bound]
\label{lem:scalar-dp-moment}
Let $G\sim N(0,1)$, and let $U$ be any $(\eps,\delta)$-DP transcript with respect
to replacing $G$. If
\[
0<\eps\le 1,\qquad 0<\delta<1/2,\qquad
\delta\log(1/\delta)\lesssim \eps^2,
\]
then
\[
\E\bigl[\E(G\mid U)^2\bigr]\le C_{\mathrm{dp}}\eps^2.
\]
\end{corollary}

\begin{proof}
For $0<\delta<1/2$, $\log(1/\delta)\ge\log2$, and hence
$1+\log(1/\delta)\le(1+1/\log2)\log(1/\delta)$.
The scalar tail condition therefore implies the condition of
Lemma~\ref{lem:vector-dp-moment} with $m=1$, whose conclusion
is the claimed bound.
\end{proof}

\subsubsection{Transcript information and Gaussian normalization}
In this subsection the observable transcript includes public randomness:
$I_F(T_X,T_Y;\theta)$ denotes the information in $(R,T_X,T_Y)$.
Privacy must hold for each fixed value of $R$.
Including $R$ matters because a message can reveal more information
when its random seed is also observed.

We define Fisher information through the square-integrable score.
If an experiment has score $\dot\ell_\theta$, its information matrix is
$I_F(\theta)=\E_\theta(\dot\ell_\theta\dot\ell_\theta^\top)$.
For a continuously differentiable prior density $\zeta$, write
$I_F(\zeta)=\int\|\nabla\log\zeta(u)\|^2\zeta(u)\,du$.
The next lemma establishes score projection for arbitrary randomized
transcripts and the resulting information inequality.

\begin{lemma}[Fisher information under a channel and post-processing]
\label{lem:fi-data-processing}
Let $\{P_\theta\}$ be a locally mutually absolutely continuous experiment
differentiable in quadratic mean at $\theta_0$, with score
$s(D)=\dot\ell_{\theta_0}(D)$.
Let $V$ be produced from $D$ by a parameter-independent Markov kernel,
and let $U$ be a measurable function of $V$.
Then both induced experiments are differentiable in quadratic mean, with
\[
\dot\ell_{\theta_0}^{\,V}(V)=\E_{\theta_0}(s(D)\mid V),\qquad
\dot\ell_{\theta_0}^{\,U}(U)=
\E_{\theta_0}(\dot\ell_{\theta_0}^{\,V}(V)\mid U).
\]
In particular $I_F(U;\theta_0)\preceq I_F(V;\theta_0)$.
All nonsingular Gaussian experiments used below satisfy these hypotheses.
\end{lemma}

\begin{proof}
Work under the joint law at $\theta_0$ and put
$L_h=(dP_{\theta_0+h}/dP_{\theta_0})^{1/2}$.
Quadratic-mean differentiability means
\[
L_h=1+\tfrac12h^\top s+r_h,\qquad
\E r_h^2=o(\|h\|^2).
\]
The induced likelihood ratio is
$dP_{\theta_0+h}^V/dP_{\theta_0}^V=\E(L_h^2\mid V)$:
integrating this identity over an output event verifies it directly.
Set $a_h=\E(L_h\mid V)\ge0$ and
$v_h=\E\{(L_h-a_h)^2\mid V\}\ge0$.
Its square root is $b_h=(a_h^2+v_h)^{1/2}$.

Conditional $L_2$ contraction gives
$a_h=1+\tfrac12h^\top\E(s\mid V)+o_{L_2}(\|h\|)$.
We verify that $\|b_h-a_h\|_{L_2}=o(\|h\|)$.
First $a_h\to1$ in probability and $v_h=O_P(\|h\|^2)$.
Moreover the family
\[
\frac{v_h}{\|h\|^2}
\le \E\left\{\frac{(L_h-1)^2}{\|h\|^2}\,\middle|\,V\right\}
\]
is uniformly integrable as $h\to0$. Indeed,
$(L_h-1)/\|h\|$ is an $L_2$-small perturbation of
$\tfrac12(h/\|h\|)^\top s$; their squares are uniformly integrable,
and conditional expectation preserves uniform integrability.
For the latter assertion, approximate the nonnegative integrands
uniformly in $L_1$ by bounded random variables and use conditional
$L_1$ contraction. Finally,
\[
0\le (b_h-a_h)^2
=\frac{v_h^2}{(b_h+a_h)^2}\le v_h.
\]
The middle expression divided by $\|h\|^2$ tends to zero in
probability, because its numerator is $O_P(\|h\|^4)$ and its
denominator tends to four. Uniform integrability therefore gives
$\E(b_h-a_h)^2=o(\|h\|^2)$.
Combining with the expansion of $a_h$ proves the asserted
quadratic-mean derivative and score for $V$.
Apply the same argument to the channel $V\mapsto U$ for the second identity.
For any vector $c$, conditional Jensen gives
\[
c^\top I_F(U;\theta_0)c
=\E\{\E(c^\top\dot\ell_{\theta_0}^{\,V}\mid U)^2\}
\le\E(c^\top\dot\ell_{\theta_0}^{\,V})^2
=c^\top I_F(V;\theta_0)c,
\]
which proves the matrix inequality.

For completeness, in the Gaussian covariance family
$\Omega_\theta=\left(\begin{smallmatrix}I_d&\theta\\
\theta^\top&1\end{smallmatrix}\right)$, fix an interior point
$\|\theta_0\|<1$. In a sufficiently small neighborhood the eigenvalues
are bounded away from zero. The density and its first two derivatives
are a Gaussian exponential times polynomials of degree at most four;
in a still smaller neighborhood their squares relative to the
density at $\theta_0$ have an integrable Gaussian envelope.
Taylor's formula and dominated convergence give the required
quadratic-mean expansion, also for any finite independent sample.
At zero, differentiation of the Gaussian log density gives
\[
\partial_{\theta_j}\log p_\theta(x,y)\big|_{\theta=0}
=-\tfrac12\operatorname{tr}(\partial_{\theta_j}\Omega_\theta)
+\tfrac12(x^\top,y)
(\partial_{\theta_j}\Omega_\theta)(x^\top,y)^\top=x_jy.
\]
Thus the sample score is $\sum_iX_iY_i$.
The same domination permits differentiation under any transcript
kernel by conditioning, as used in the subsequent integration by parts.
\end{proof}

\begin{lemma}[Regression to Gaussian cross-covariance reduction]
	\label{lem:reg-to-crosscov}
	Fix $B\ge 0$ and $\sigma>0$. For
	\[
	\theta(\beta):=\frac{\beta}{\sqrt{\sigma^2+\norm{\beta}_2^2}},
	\qquad
	\tau_\beta:=\sqrt{\sigma^2+\norm{\beta}_2^2},
	\]
	define $W_i:=Y_i/\tau_\beta$ in the two-server model
	\[
	Y_i = X_i^\top \beta + \varepsilon_i,
	\qquad
	X_i \sim N(0,I_d),
	\qquad
	\varepsilon_i\sim N(0,\sigma^2).
	\]
	Then
	\[
	(X_i,W_i)\sim
	N\!\left(
	0,\
	\begin{pmatrix}
		I_d & \theta(\beta)\\
		\theta(\beta)^\top & 1
	\end{pmatrix}
	\right).
	\]
	Moreover, on $\cB_2(B)$ the map $\beta\mapsto \theta(\beta)$ is bi-Lipschitz with
	inverse
	\[
	\beta = \frac{\sigma\theta}{\sqrt{1-\norm{\theta}_2^2}}.
	\]
\end{lemma}

\begin{proof}
	The covariance computation is direct:
	\[
	\Cov(X_i)=I_d,
	\qquad
	\Var(W_i)=1,
	\qquad
	\E[X_iW_i]=\frac{\E[X_iY_i]}{\tau_\beta}=\theta(\beta).
	\]
	Writing $t=(\sigma^2+\|\beta\|^2)^{1/2}$, differentiation gives
\[
D\theta(\beta)=t^{-1}I-t^{-3}\beta\beta^\top.
\]
Its tangential eigenvalues are $t^{-1}$ and its radial eigenvalue
is $\sigma^2t^{-3}$. Thus on $\|\beta\|\le B$ they lie between
$\sigma^2/(\sigma^2+B^2)^{3/2}$ and $1/\sigma$.
For $\beta,\beta'$ in this convex ball, integrate the Jacobian
along their line segment. The upper bound gives
$\|\theta(\beta)-\theta(\beta')\|\le\|\beta-\beta'\|/\sigma$;
taking the inner product with $\beta-\beta'$ and using the
lower eigenvalue bound gives the reverse Lipschitz inequality.
Finally $\|\theta\|^2=\|\beta\|^2/(\sigma^2+\|\beta\|^2)$
can be solved explicitly to yield the stated inverse.
The distributional normalization depends on $\beta$ on a ball;
it is an admissible statistical transformation only after
restricting to a fixed-radius sphere, as done in every use below.
\end{proof}

\subsubsection{Transport from the null experiment}\label{app:null-transport}
	To apply van~Trees, the null bound must hold on a parameter set containing
	points other than the null. The following randomized transport extends the
	bound while preserving the distributed privacy constraints. Let $P_\vartheta$
	denote the law in~\eqref{eq:two-server-crosscov}. Fix
	$\vartheta_0\in\R^d$ with $r:=\|\vartheta_0\|_2<1$, and set
	\[
	v:=
	\begin{cases}
	\vartheta_0/\|\vartheta_0\|_2, & \vartheta_0\ne0,\\
	\text{any fixed unit vector}, & \vartheta_0=0.
	\end{cases}
	\]
	Let $R_0$ denote the original public randomness of the protocol.  Let
	$G\sim N(0,I_d)$ be fresh public randomness, independent of $(R_0,W,\widetilde
	Y)$, and set
	\begin{equation}\label{eq:null-transport-map}
	H_{\vartheta_0}(w,\widetilde y):=
	\Bigl(\sqrt{1-r}\,w+\sqrt r\,G,
	\sqrt{1-r}\,\widetilde y+\sqrt r\,\langle v,G\rangle\Bigr).
	\end{equation}
	Given an original observable transcript
	$T_\vartheta=(R_0,\Pi_\vartheta)$, apply $H_{\vartheta_0}$ samplewise using
	independent public Gaussian vectors $G^n=(G_1,\ldots,G_n)$.  Run the original private transcripts on the transformed observations, using $R_0$ as their original
	shared randomness but not otherwise supplying $G^n$ to those kernels, and denote the
	resulting messages by $\widetilde\Pi_h$.  Define the marginal and augmented
	transported transcripts by
	\begin{equation}\label{eq:transported-null-transcript}
	\overline T_h:=(R_0,\widetilde\Pi_h),
	\qquad
	T_h^+:=(G^n,R_0,\widetilde\Pi_h).
	\end{equation}
	
	\begin{lemma}[Randomized transport from a general parameter to the null]
		\label{lem:vector-reduction-general-to-null}
		For the map~\eqref{eq:null-transport-map}, for every $h$ with
		$\|h\|_2<1$,
		\[
		H_{\vartheta_0}(W_h,\widetilde Y_h)
		\sim P_{\vartheta_0+(1-r)h}
		\qquad\text{when }(W_h,\widetilde Y_h)\sim P_h.
		\]
		Moreover,
		\[
		\overline T_h\ \overset{d}{=}\ T_{\vartheta_0+(1-r)h}.
		\]
		The augmented experiment $T^+$ is a valid public-coin protocol for the base
		family $P_h$: it preserves adjacency, the privacy guarantees of $T$, and its
		non-interactive or interactive protocol structure.  Whenever the corresponding Fisher information is well defined, the parameter in $T$ is $\vartheta$ and that in $\overline T$ and $T^+$ is $h$. In this notation,
		\[
		I_F(T;\vartheta_0)
		=\frac{1}{(1-r)^2}I_F(\overline T;0)
		\preceq
		\frac{1}{(1-r)^2}I_F(T^+;0).
		\]
		In particular, for the non-interactive transcript considered here, the null
		Fisher-information bound~\eqref{eq:two-server-null-fi} applies to $T^+$,
		with $(R_0,G^n)$ treated as its public randomness.
	\end{lemma}

For the covariance calculation in the proof, write
$(X_h,Y_h,Z,\theta_0)$ for $(W_h,\widetilde Y_h,G,\vartheta_0)$;
these are only local changes of notation.

\begin{proof}[Proof of Lemma~\ref{lem:vector-reduction-general-to-null}]
Write
\[
\widetilde X:=\sqrt{1-r}\,X_h+\sqrt r\,Z,
\qquad
\widetilde Y:=\sqrt{1-r}\,Y_h+\sqrt r\,\langle v,Z\rangle,
\]
so that $H_{\theta_0}(X_h,Y_h)=(\widetilde X,\widetilde Y)$.  Here $Z$ is
independent of $(X_h,Y_h)$, and the construction is repeated samplewise with
independent copies.  Since
\[
\Var(X_h)=I_d,\qquad \Var(Y_h)=1,\qquad \E[X_hY_h]=h,
\]
and $\E[Z\langle v,Z\rangle]=v$, we obtain
\[
\Var(\widetilde X)=I_d,\qquad
\Var(\widetilde Y)=1,
\qquad
\E[\widetilde X\widetilde Y]
=(1-r)h+rv=(1-r)h+\theta_0.
\]
The transformed pair is jointly Gaussian, and hence
\[
(\widetilde X,\widetilde Y)\sim P_{\theta_0+(1-r)h}.
\]
This is a marginal statement, after averaging over $Z$.

Let the original observable transcript be
$T_\theta=(R_0,\Pi_\theta)$, where $R_0$ is its public randomness.  Using
independent copies $Z^n=(Z_1,\ldots,Z_n)$ in the samplewise transformation,
let $\widetilde\Pi_h$ be the messages obtained by running the original message
kernels on the transformed observations.  Those kernels receive $R_0$ but do
not otherwise receive $Z^n$.  Define
\[
\overline T_h=(R_0,\widetilde\Pi_h),
\qquad
T_h^+=(Z^n,R_0,\widetilde\Pi_h).
\]
The preceding marginal Gaussian calculation, together with independence from
$R_0$, gives the exact law identity
\[
\overline T_h\ \overset{d}{=}\ T_{\theta_0+(1-r)h}.
\]

The exact marginal law is a reparametrization by
$h\mapsto\theta_0+(1-r)h$. Its quadratic-mean score is
$\dot\ell^{\,\overline T}_0=(1-r)\dot\ell^T_{\theta_0}$.
Taking its outer product and expectation gives
\[
I_F(\overline T;0)=(1-r)^2I_F(T;\theta_0).
\]
Since $\overline T_h$ is obtained from $T_h^+$ by dropping the public Gaussian
vectors, Lemma~\ref{lem:fi-data-processing} gives
\[
I_F(\overline T;0)\preceq I_F(T^+;0).
\]
Combining the last two displays proves the asserted information inequality.

It remains to verify that the null bound applies to $T^+$.  Regard
$Z^n$ as additional public randomness for a protocol whose private inputs are
the base observations $(X_h^n,Y_h^n)$.  Conditional on $(R_0,Z^n)$, the
transport is a deterministic samplewise local map.  Replacing one base record
therefore replaces only the corresponding transformed record, so adjacency
and each conditional $(\eps,\delta)$-DP guarantee are preserved.  In the
non-interactive class, conditional on $(R_0,Z^n)$ and the past transcript, the
two current messages still depend on disjoint current inputs and are generated
in parallel.  In the sequential class, the original order remains measurable
with respect to the enlarged public history, the first message has the same
local form, and the second message may condition on precisely that first
message.  Thus both possible speaking orders are preserved.  Finally, at
$h=0$ the base $X$- and $Y$-samples are mutually independent, independent of
$(R_0,Z^n)$, and independent across fresh blocks.  Hence the conditional null
factorizations and the sample-splitting Fisher-information decomposition apply
to the augmented transcript $T^+$.  The case $r=0$ is included: the transport
is then the identity and the information factor equals one.
\end{proof}

\subsubsection{Fixed-radius priors and risk lower bounds}
We next turn the information bound into a squared-error lower bound
on a sphere. A coordinate chart describes a portion of the sphere
by a vector with one fewer coordinate. On this chart we use a prior
density that vanishes at the boundary, so integration by parts has
no boundary term. The same construction serves both protocol classes.

\begin{lemma}[Fixed-radius parametrization and van Trees prior]
\label{lem:fixed-radius}
Let $d\ge2$, fix $r\in(0,1)$, and set
\[
s:=r/\sqrt2,
\qquad
\mathcal U:=\{u\in\R^{d-1}:\norm{u}_2\le s\}.
\]
Define
\[
\theta(u)=
\begin{pmatrix}
u\\
\sqrt{r^2-\norm{u}^2}
\end{pmatrix},
\qquad
\quad u\in\mathcal U.
\]
Let $T$ be any transcript induced from the Gaussian cross-covariance model
\eqref{eq:two-server-crosscov} under the parameterization $\theta=\theta(u)$.
Write $I_F^{(u)}(T;u)$ for the transcript Fisher information in the
$u$-parametrization, and $I_F^{(\theta)}(T;\theta(u))$ for the same transcript
in the original $\theta$-parametrization. Put $k=d-1$ and use the
boundary-vanishing radial prior on $\mathcal U$ given by
\[
\zeta(u)=
\frac{\Gamma(k/2+3)}{2\pi^{k/2}s^k}
\left(1-\frac{\norm{u}_2^2}{s^2}\right)^2
\mathbf 1_{\{\norm{u}\le s\}}.
\]
Then $\tr(I_F^{(u)}(T;u))\le 2\,\tr(I_F^{(\theta)}(T;\theta(u)))$ for every
$u\in\mathcal U$, and the prior Fisher information satisfies
$I_F(\zeta)=2k(k+4)/s^2\le C d^2/s^2$ for a universal constant $C$. Consequently, every
estimator $\widehat u=\widehat u(T)$
satisfies
\[
\E\norm{\widehat u-u}_2^2
\ge
\frac{(d-1)^2}{\E_u[\tr I_F^{(u)}(T;u)]+C d^2/s^2}.
\]
\end{lemma}

\begin{proof}
The map $u\mapsto \theta(u)$ has Jacobian
\[
J(u)=
\begin{pmatrix}
I_{d-1}\\
-u^\top/\sqrt{r^2-\norm{u}^2}
\end{pmatrix},
\]
so the reparametrization rule gives
\[
\tr(I_F^{(u)}(T;u))
=
\tr(I_F^{(\theta)}(T;\theta(u))JJ^\top)
\le
\tr(I_F^{(\theta)}(T;\theta(u)))\|J^\top J\|_{\mathrm{op}}.
\]
Since
\[
J^\top J = I_{d-1} + \frac{uu^\top}{r^2-\norm{u}^2},
\]
and $\norm{u}^2\le s^2=r^2/2$, we have
\[
\|J^\top J\|_{\mathrm{op}}
=
1+\frac{\norm{u}^2}{r^2-\norm{u}^2}
\le 2,
\]
which proves the first claim.

We compute the prior information including the radial measure and its
normalization. Put $t=\|u\|_2^2/s^2$. Polar integration gives
\[
\int_{\|u\|\le s}(1-\|u\|^2/s^2)^2\,du
=\frac{\pi^{k/2}s^k}{\Gamma(k/2)}
\int_0^1 t^{k/2-1}(1-t)^2\,dt
=\frac{2\pi^{k/2}s^k}{\Gamma(k/2+3)}.
\]
Under the normalized prior, $t$ therefore has the beta density with
parameters $k/2$ and $3$. Since
$\nabla\log\zeta(u)=-4u/(s^2-\|u\|^2)$ in the interior,
\[
I_F(\zeta)=\frac{16}{s^2}
\frac{\int_0^1 t^{k/2}\,dt}{\int_0^1 t^{k/2-1}(1-t)^2\,dt}
=\frac{2k(k+4)}{s^2}.
\]
The calculation includes $k=1$, or $d=2$, without an exceptional case.
The density and its first derivatives vanish on the boundary; its
extension by zero is continuously differentiable.

We give the integration-by-parts argument underlying the van Trees
inequality of \citet{gill1995applications}. Let $p_u(t)$ be a transcript
density with respect to a common dominating measure, and set
$q(u,t)=\zeta(u)p_u(t)$. Such a measure exists because the underlying
nonsingular Gaussian laws are mutually absolutely continuous. Their
smooth likelihoods on the compact chart allow differentiation under
the transcript kernel; equivalently, the conditional-score identity in
Lemma~\ref{lem:fi-data-processing} gives the weak derivative needed here.
Write $S=\nabla_u\log p_u(T)+\nabla_u\log\zeta(u)$ for the joint score.
The conditional transcript score has mean zero, so
\[
\E\|S\|^2=\E_u\tr I_F^{(u)}(T;u)+I_F(\zeta).
\]
It suffices first to consider bounded estimators. Boundary vanishing
and integration by parts yield, for every $j\le k$,
\[
\E\{(\widehat u_j(T)-u_j)S_j\}
=\iint(\widehat u_j(t)-u_j)\,\partial_{u_j}q(u,t)\,du\,dt=1.
\]
Summing and applying Cauchy--Schwarz gives
\[
k^2\le \E\|\widehat u-u\|^2
\{\E_u\tr I_F^{(u)}(T;u)+2k(k+4)/s^2\}.
\]
For a general estimator of finite risk, coordinatewise truncation and
$L_2$ convergence extend the inequality; infinite risk is immediate.
If the information denominator is infinite, the asserted bound is zero.
This proves the claim for every $d\ge2$.
\end{proof}

The following consequence converts a uniform transcript-information
bound on the sphere into a lower bound for squared error.
\begin{lemma}[van~Trees reduction]\label{lem:two-server-vantrees}
		Let $d\ge2$ and $r\in(0,1)$. For a transcript $T$ in
		model~\eqref{eq:two-server-crosscov}, let $I_F(T;\vartheta)$ denote the
		Fisher-information matrix of the transcript distribution at $\vartheta$. Then
		\[
		\inf_{\widehat\vartheta}\sup_{\|\vartheta\|_2\le r}
		\E_\vartheta\|\widehat\vartheta-\vartheta\|_2^2
		\gtrsim
		\frac{d^2}{\displaystyle\sup_{\|\vartheta\|_2=r}
			\tr I_F(T;\vartheta)+d^2/r^2},
		\]
		where the infimum is over all estimators measurable with respect to $T$.
	\end{lemma}

\begin{proof}[Proof of Lemma~\ref{lem:two-server-vantrees}]
Restrict the parameter to the fixed-radius chart $\theta(u)$ in
Lemma~\ref{lem:fixed-radius}. For every estimator $\widehat\theta$, its first
$d-1$ coordinates define an estimator $\widehat u$, and
$\|\widehat\theta-\theta(u)\|_2^2\ge\|\widehat u-u\|_2^2$. The ambient trace is bounded by
$B:=\sup_{\|\theta\|_2=r}\tr I_F(T;\theta)$, so the chart
trace is at most $2B$. The last display in
Lemma~\ref{lem:fixed-radius} gives
\[
\sup_{\|\theta\|_2\le r}
\E_\theta\|\widehat\theta-\theta\|_2^2
\ge
\frac{(d-1)^2}{2B+C d^2/r^2}
\gtrsim
\frac{d^2}{B+d^2/r^2},
\]
where $(d-1)^2\ge d^2/4$ for every $d\ge2$. Taking the infimum over
$\widehat\theta$ proves the result.
\end{proof}

\subsubsection{Information accumulation across fresh blocks}
The remaining common ingredient combines the information from successive
fresh blocks. It will be used after conditioning on the public history
and, for interactive protocols, the selected speaking order.

\begin{lemma}[Sample-splitting Fisher-information decomposition]
\label{lem:ss-fi-decomp}
Let
\[
\mathcal F_k:=\sigma(\Pi_1,\dots,\Pi_k,R),
\qquad
\mathcal F_0:=\sigma(R).
\]
Let $S_1,\dots,S_K$ be square-integrable random vectors such that, at the null,
\[
\E(S_k\mid \mathcal F_{k-1})=0,
\qquad
\E(S_k\mid \mathcal F_\ell)=\E(S_k\mid \mathcal F_k)
\quad \text{for every } \ell\ge k.
\]
Then
\[
\E\!\left[
\sum_{k=1}^K S_k
\middle|
\mathcal F_K
\right]
=
\sum_{k=1}^K \E(S_k\mid \mathcal F_k),
\]
the summands on the right-hand side are pairwise orthogonal in $L_2$, and hence
\[
\E\!\left\|
\E\!\left[
\sum_{k=1}^K S_k
\middle|
\mathcal F_K
\right]
\right\|_2^2
=
\sum_{k=1}^K
\E\norm{\E(S_k\mid \mathcal F_k)}_2^2.
\]
\end{lemma}

\begin{proof}
For each $k$ and each $\ell\ge k$,
\[
\E(S_k\mid \mathcal F_\ell)=\E(S_k\mid \mathcal F_k),
\]
so
\[
\E\!\left[
\sum_{k=1}^K S_k
\middle|
\mathcal F_K
\right]
=
\sum_{k=1}^K \E(S_k\mid \mathcal F_K)
=
\sum_{k=1}^K \E(S_k\mid \mathcal F_k).
\]
Now fix $j<k$. Since $\mathcal F_j\subseteq \mathcal F_{k-1}$,
\[
\E\!\left[
\left\langle \E(S_j\mid \mathcal F_j),\E(S_k\mid \mathcal F_k)\right\rangle
\right]
=
\E\!\left[
\left\langle \E(S_j\mid \mathcal F_j),\E(S_k\mid \mathcal F_{k-1})\right\rangle
\right]
=0
\]
by the hypothesis $\E(S_k\mid \mathcal F_{k-1})=0$. Thus the vectors
$\E(S_k\mid \mathcal F_k)$ are pairwise orthogonal in $L_2$, and the squared-norm
identity follows by expanding the norm of their sum.
\end{proof}

\subsection{The auxiliary regression experiment}\label{app:auxiliary-proof}

We now apply the preceding tools to a response and a covariate vector
held by different servers. The non-interactive argument is followed by the two
directed information bounds needed for interactive protocols.
\subsubsection{Non-interactive messages: protocol and null information}
\label{app:ni-two-server-ingredient}

We begin with non-interactive messages. First we bound Fisher information
when the response and covariates are independent. We then use
Lemma~\ref{lem:reg-to-crosscov} to obtain the Gaussian regression
lower bound in Lemma~\ref{lem:ss-ni-two-server}.
The term \emph{non-interactive} in the auxiliary definitions and lemmas
means non-interactive within each fresh block, as in the main paper.

For the auxiliary step, let
$\theta\in\R^d$ with $\norm{\theta}_2<1$ and consider
\[
(X_\theta,Y_\theta)\sim
N\!\left(
0,\
\begin{pmatrix}
I_d & \theta\\
\theta^\top & 1
\end{pmatrix}
\right).
\]
The null point $\theta=0$ is the independence model, and the transcript Fisher
information in Lemma~\ref{lem:null-fi-vector-model} is with respect to this
parameter~$\theta$ at the null point $\theta=0$.

\begin{definition}[Non-interactive two-server sample-splitting protocol]
\label{def:ni-two-server-aux}
Fix a partition of the samples into fresh blocks
\[
X=(X^{(1)},\dots,X^{(K)}),
\qquad
Y=(Y^{(1)},\dots,Y^{(K)}),
\]
with block sizes $m_k$. A $K$-round non-interactive two-server
sample-splitting protocol consists of messages
\[
\Pi_{Y,k}=M_{Y,k}(Y^{(k)},\Pi_{<k},R),
\qquad
\Pi_{X,k}=M_{X,k}(X^{(k)},\Pi_{<k},R),
\qquad
\Pi_k=(\Pi_{Y,k},\Pi_{X,k}),
\]
with the analogous conditional per-round privacy guarantees.
\end{definition}

\noindent
We first control information from one fresh block, whose sample size is
denoted by $m$.

\begin{lemma}[Non-interactive null information bound]
\label{lem:null-fi-vector-model}
Let $T_X$ and $T_Y$ be the two parallel messages based on $(X_i)_{i=1}^m$ and $(Y_i)_{i=1}^m$, respectively, with public randomness $R$ independent of the data. The pairs follow \eqref{eq:two-server-crosscov}. Let us assume $0<\eps_X,\eps_Y\le1$ and $0<\delta_X,\delta_Y<1/2$, and suppose the messages satisfy the following privacy conditions.
\begin{itemize}[leftmargin=1.5em]
    \item $T_X$ is $(\eps_X,\delta_X)$-DP with respect to replacing one vector
    observation $X_i\in\R^d$;
    \item $T_Y$ is $(\eps_Y,\delta_Y)$-DP with respect to replacing one scalar
    observation $Y_i\in\R$;
\end{itemize}
and
\[
\delta_X\bigl(d+\log(1/\delta_X)\bigr)\lesssim \eps_X^2,
\qquad
\delta_Y\log(1/\delta_Y)\lesssim \eps_Y^2.
\]
Let $T=(T_X,T_Y)$, and let $I_F(T;0)$ denote the Fisher information matrix for
the parameter $\theta\in\R^d$ at $\theta=0$. Then
\[
\tr(I_F(T;0))
\le
C_{\mathrm{dp}}\,(m\eps_X^2 \wedge d\,m\eps_Y^2).
\]
\end{lemma}

\begin{proof}
At $\theta=0$, the score vector is
\[
S=\sum_{i=1}^m X_iY_i \in \R^d.
\]
Hence
\[
\tr(I_F(T;0))
=
\E\Bigl[\norm{\E(S\mid T_X,T_Y,R)}_2^2\Bigr].
\]
Since $X$ and $Y$ are independent at the null and $T_X,T_Y$ depend on disjoint
data blocks,
\[
\E(X_iY_i\mid T_X,T_Y,R)
=
\E(X_i\mid T_X,R)\,\E(Y_i\mid T_Y,R).
\]
Define
\[
a_i:=\E(X_i\mid T_X,R)\in\R^d,
\qquad
b_i:=\E(Y_i\mid T_Y,R)\in\R.
\]
Then
\[
\E(S\mid T_X,T_Y,R)=\sum_{i=1}^m a_i b_i.
\]
For fixed $R$, conditional expectation contracts $L_2$.
In particular, for every $c\in\R^m$,
$\E\{(\sum_i c_ib_i)^2\mid R\}
\le\E\{(\sum_i c_iY_i)^2\mid R\}=\|c\|^2$.
Thus $\E(bb^\top\mid R)\preceq I_m$.
At the null, the arrays $(a_i)$ and $(b_i)$ are independent given
$R$, so conditioning on $(T_X,R)$ gives
\[
\tr(I_F(T;0))
\le
\sum_{i=1}^m \E\norm{a_i}_2^2.
\]
For fixed $R$ and $X_{-i}$, replacement of $X_i$ defines a
one-record private vector channel. Apply
Lemma~\ref{lem:vector-dp-moment} to
$\widetilde a_i=\E(X_i\mid T_X,R,X_{-i})$, and then use
$a_i=\E(\widetilde a_i\mid T_X,R)$ and conditional Jensen. This gives
\[
\sum_{i=1}^m \E\norm{a_i}_2^2
\le
C_{\mathrm{dp}}\,m\eps_X^2.
\]

Conditioning on $(T_Y,R)$ instead gives
\[
\tr(I_F(T;0))
\le
d\sum_{i=1}^m \E[b_i^2].
\]
Applying Corollary~\ref{lem:scalar-dp-moment} to the induced one-sample
mechanisms on $Y_i$ yields
\[
\sum_{i=1}^m \E[b_i^2]\le C_{\mathrm{dp}}\,m\eps_Y^2.
\]
Substituting this into the previous display gives the alternative estimate
\[
\tr(I_F(T;0))
\le
d\,C_{\mathrm{dp}}\,m\eps_Y^2.
\]
Earlier we also obtained
\[
\tr(I_F(T;0))
\le
C_{\mathrm{dp}}\,m\eps_X^2.
\]
Since both upper bounds hold simultaneously, we may take their minimum. After
absorbing the common constant into $C_{\mathrm{dp}}$, this gives
\[
\tr(I_F(T;0))
\le
C_{\mathrm{dp}}\,(m\eps_X^2 \wedge d\,m\eps_Y^2),
\]
which is exactly the claimed estimate.
\end{proof}

\subsubsection{Non-interactive regression risk}
We add the information bounds across fresh blocks, normalize the
response on a fixed-radius sphere, and extend the bound beyond the
independent case. The resulting risk bound holds for every public
partition of the sample.

\begin{lemma}[Sample-splitting two-server non-interactive lower bound]
\label{lem:ss-ni-two-server}
Fix $B\ge 0$ and $\sigma>0$. There exist constants $c,c_0>0$, depending only on
$B$ and $\sigma$, such that the following holds. Consider the Gaussian linear
regression model
\[
Y_i=X_i^\top\beta+\varepsilon_i,
\qquad
X_i\sim N(0,I_d),
\qquad
\varepsilon_i\sim N(0,\sigma^2),
\]
with independent samples $(X_i,Y_i)_{i=1}^n$. Partition the samples into $K$
disjoint blocks of sizes
\[
m_1,\dots,m_K,
\qquad
\sum_{k=1}^K m_k=n,
\]
and consider a protocol satisfying Definition~\ref{def:ni-two-server-aux}. Assume
that $d\ge 2$, and assume that for every realized value of $(\Pi_{<k},R)$ the
mechanisms $M_{Y,k}$ and $M_{X,k}$ are respectively
$(\eps_Y,\delta_Y)$-DP and $(\eps_X,\delta_X)$-DP on block $k$, and also
\[
0<\eps_X,\eps_Y\le c_0,\qquad 0<\delta_X,\delta_Y<1/2,
\qquad
\delta_X\bigl(d+\log(1/\delta_X)\bigr)\lesssim \eps_X^2,
\qquad
\delta_Y\log(1/\delta_Y)\lesssim \eps_Y^2.
\]
Then the minimax regression risk satisfies
\begin{equation}
\label{eq:ss-ni-lb}
\inf_{\hat\beta}
\sup_{\beta\in\R^d:\,\norm{\beta}_2\le B}
\E_\beta \norm{\hat\beta-\beta}_2^2
\gtrsim
\min\!\left\{
B^2,\,
\frac{d^2}{
\sum_{k=1}^K
\bigl(
m_k\eps_X^2
\wedge
d\,m_k\eps_Y^2
\bigr)}
\right\}.
\end{equation}
\end{lemma}

\begin{proof}[Proof of Lemma~\ref{lem:ss-ni-two-server}]
We first prove the auxiliary null Fisher-information bound in the Gaussian
cross-covariance parameter $\theta$:
\begin{equation}
\label{eq:ss-ni-null-fi}
\tr I_F(\Pi;0)
\lesssim
\sum_{k=1}^K
\Bigl(
m_k\eps_X^2
\wedge
d\,m_k\eps_Y^2
\Bigr).
\end{equation}
At the null parameter $\theta=0$, define the blockwise score vectors
\[
S_k:=\sum_{i\in \mathrm{block}\ k} X_iY_i \in \R^d,
\qquad
S:=\sum_{k=1}^K S_k.
\]
Let
\[
\mathcal F_k:=\sigma(\Pi_1,\dots,\Pi_k,R),
\qquad k=0,1,\dots,K,
\]
with $\mathcal F_0=\sigma(R)$. Since the fresh block $(X^{(k)},Y^{(k)})$ is
independent of $\mathcal F_{k-1}$ at the null,
\[
\E(S_k\mid \mathcal F_{k-1})=0.
\]
Because round $\ell>k$ uses only block $\ell$ together with the past transcript,
the future rounds contain no additional information about $S_k$ beyond
$\mathcal F_k$. More precisely, after fixing $\mathcal F_k$,
their joint conditional law is obtained by integrating successive
message kernels against fresh independent block laws. It is a
function only of $\mathcal F_k$, not of the unreleased part of
block $k$. Hence block $k$ and the future transcript are
conditionally independent given $\mathcal F_k$, which proves
\[
\E(S_k\mid \mathcal F_\ell)=\E(S_k\mid \mathcal F_k),
\qquad \ell\ge k.
\]
Lemma~\ref{lem:ss-fi-decomp} therefore yields
\[
\tr I_F(\Pi;0)
=
\E\norm{\E(S\mid \Pi,R)}_2^2
=
\sum_{k=1}^K \E\norm{\E(S_k\mid \mathcal F_k)}_2^2.
\]

Now fix $k$. Conditional on $\mathcal F_{k-1}$, block $k$ is exactly a
non-interactive Gaussian protocol on an independent sample of size $m_k$, so
Lemma~\ref{lem:null-fi-vector-model} gives
\[
\E\!\left[
\norm{\E(S_k\mid \mathcal F_k)}_2^2
\middle|
\mathcal F_{k-1}
\right]
\le
C\Bigl(
m_k\eps_X^2
\wedge
d\,m_k\eps_Y^2
\Bigr)
\qquad\text{a.s.}
\]
Taking expectations and summing over $k$ yields \eqref{eq:ss-ni-null-fi}.

We now turn to the minimax lower bound. If $B=0$, then
\eqref{eq:ss-ni-lb} is trivial, so assume $B>0$. Since a minimax lower bound
may be proved on any smaller parameter subfamily, it suffices to restrict to
the fixed-radius sphere
\[
\Theta_B:=\{\beta\in\R^d:\norm{\beta}_2=B\}.
\]
Set
\[
\tau_B:=\sqrt{\sigma^2+B^2},
\qquad
r:=\frac{B}{\tau_B}\in(0,1),
\qquad
s:=\frac{r}{\sqrt2},
\qquad
\mathcal U:=\{u\in\R^{d-1}:\norm{u}_2\le s\},
\]
and parameterize the sphere of radius $r$ in $\R^d$ by
\[
\theta(u):=
\begin{pmatrix}
u\\
\sqrt{r^2-\norm{u}_2^2}
\end{pmatrix},
\qquad
u\in\mathcal U.
\]
Define the corresponding regression subfamily by
\[
\beta(u):=\tau_B\,\theta(u),
\qquad
u\in\mathcal U.
\]
Then $\norm{\beta(u)}_2=\tau_B\norm{\theta(u)}_2=B$, so
$\{\beta(u):u\in\mathcal U\}\subseteq \Theta_B$.

For this subfamily, the variance normalizing factor is constant:
$\tau_{\beta(u)}=\tau_B$ for every $u$. Hence if we write
\[
W_i:=Y_i/\tau_B,
\]
then Lemma~\ref{lem:reg-to-crosscov} shows that under parameter $\beta(u)$ the
pairs $(X_i,W_i)$ follow the Gaussian cross-covariance model
\eqref{eq:two-server-crosscov} with parameter $\theta(u)$.
Moreover, because the map $y\mapsto y/\tau_B$ is deterministic and
parameter-free on this fixed-radius family, the original sample-splitting
protocol on $(X,Y)$ induces a sample-splitting protocol on $(X,W)$ with the
same conditional privacy guarantees.

Fix $u_0\in\mathcal U$ and write $\theta_0:=\theta(u_0)$. Let $T$ denote the
transcript of the induced protocol in the $(X,W)$ model. To bound the Fisher
information of $T$ at $\theta_0$, apply
Lemma~\ref{lem:vector-reduction-general-to-null} to the cross-covariance family
at $\theta_0$. Let $\overline T$ and $T^+$ be, respectively, the marginal
and augmented transported transcripts from that lemma.  Conditional on the
enlarged public randomness, $T^+$ is a valid sample-splitting non-interactive
protocol on the base null experiment with the same per-block privacy
parameters.  Therefore the null bound~\eqref{eq:ss-ni-null-fi} applies to
$T^+$ and yields
\[
\tr I_F(T^+;0)
\lesssim
\sum_{k=1}^K
\Bigl(
m_k\eps_X^2
\wedge
d\,m_k\eps_Y^2
\Bigr).
\]
The marginal law identity and Fisher-information data processing in
Lemma~\ref{lem:vector-reduction-general-to-null} then give
\[
\tr I_F(T;\theta_0)
\le
\frac{1}{(1-r)^2}\tr I_F(T^+;0)
\lesssim_{B,\sigma}
\sum_{k=1}^K
\Bigl(
m_k\eps_X^2
\wedge
d\,m_k\eps_Y^2
\Bigr),
\]
where the dependence on $B$ and $\sigma$ enters only through
$r=B/\sqrt{\sigma^2+B^2}$. Since $u_0\in\mathcal U$ was arbitrary, this
uniformly bounds the transcript Fisher information over the entire localized
family $\{\theta(u):u\in\mathcal U\}$.

We may therefore apply Lemma~\ref{lem:fixed-radius} to the transcript $T$
under the parameterization $u\mapsto \theta(u)$. Using the preceding uniform
bound and the fact that $s=r/\sqrt2$, we obtain
\[
\inf_{\widehat u}
\sup_{u\in\mathcal U}
\E\norm{\widehat u-u}_2^2
\gtrsim_{B,\sigma}
\min\!\left\{
1,\,
\frac{d^2}{
\sum_{k=1}^K
\bigl(
m_k\eps_X^2
\wedge
d\,m_k\eps_Y^2
\bigr)}
\right\}.
\]
Finally, every estimator $\hat\beta$ of $\beta(u)$ induces an estimator
$\widehat u:=\tau_B^{-1}(\hat\beta_1,\dots,\hat\beta_{d-1})$ of $u$, and for
every $u\in\mathcal U$,
\[
\norm{\hat\beta-\beta(u)}_2^2
\ge
\sum_{j=1}^{d-1}(\hat\beta_j-\beta_j(u))^2
=
\tau_B^2\norm{\widehat u-u}_2^2.
\]
Therefore
\[
\sup_{\beta\in\R^d:\,\norm{\beta}_2\le B}
\E_\beta\norm{\hat\beta-\beta}_2^2
\ge
\sup_{u\in\mathcal U}\E\norm{\hat\beta-\beta(u)}_2^2
\gtrsim_{B,\sigma}
\min\!\left\{
\tau_B^2,\,
\frac{\tau_B^2 d^2}{
\sum_{k=1}^K
\bigl(
m_k\eps_X^2
\wedge
d\,m_k\eps_Y^2
\bigr)}
\right\}.
\]
Since $\tau_B^2=\sigma^2+B^2$ and the implicit constants may depend on $B$ and
$\sigma$, this is exactly \eqref{eq:ss-ni-lb}. The same proof establishes
the bound with the supremum restricted to $\|\beta\|=B$ when $B>0$.
\end{proof}

\paragraph{One-round specialization.}
Taking $K=1$ in Lemma~\ref{lem:ss-ni-two-server} gives the auxiliary
result used in Section~\ref{sec:non-int-lower-bounds}. We state it with
the response-side and covariate-side notation of
model~\eqref{eq:two-server-setting}.
\begin{lemma}[Non-interactive two-server Gaussian regression lower bound]\label{lem:two-server}
		Fix $\tau>0$. There are constants $c,c_0,c_\delta>0$, depending only on $\tau$, for which the following holds. Suppose the response server and covariate server release one message each, based on all $n$ observations and possibly using public randomness independent of the data, and that these messages are $(\eps_Y,\delta_Y)$-DP and $(\eps_W,\delta_W)$-DP, respectively. Suppose $d\ge2$ and
		\[
		0<\eps_W,\eps_Y\le c_0,\qquad 0<\delta_W,\delta_Y<1/2,
		\qquad
		\delta_Y\log(1/\delta_Y)\lesssim \eps_Y^2,
		\qquad
		\delta_W\bigl(d+\log(1/\delta_W)\bigr)\lesssim \eps_W^2.
		\]
		Let $\mathcal E^{W,Y}_{\rm NI}$ denote the estimators based on such
		non-interactive two-server protocols. Then
		\[
		\inf_{\hat\theta\in\mathcal E^{W,Y}_{\rm NI}}
		\sup_{\|\theta\|_2\le 1}
		\E_\theta\|\hat\theta-\theta\|_2^2
		\ge
		c\min\!\left\{
		1,\,
		\frac{d^2}{n\eps_W^2\wedge dn\eps_Y^2}
		\right\}.
		\]
	\end{lemma}

\begin{proof}[Proof of Lemma~\ref{lem:two-server}]
Apply Lemma~\ref{lem:ss-ni-two-server} with radius $B=1$, noise
standard deviation $\sigma=\tau$, covariate-side budget
$(\eps_X,\delta_X)=(\eps_W,\delta_W)$, and a single block $m_1=n$.
The information denominator is $n\eps_W^2\wedge dn\eps_Y^2$.
The model, protocol, and privacy-tail assumptions are exactly those
of that lemma under this change of notation.
\end{proof}

\subsubsection{Information bounds for directed messages}

The next two lemmas distinguish the possible speaking orders in the
auxiliary Gaussian experiment. The response-first bound has a
dimension-dependent first-order term; the covariate-first bound does not.
Both retain the product of the two privacy penalties. These differences
produce the directional minima in the regression lower bound.

\begin{lemma}[Response-first null Fisher information bound]
\label{lem:null-fi-yx}
Consider the Gaussian cross-covariance model at $\theta=0$:
\[
(X_i,Y_i)\sim
N\!\left(
0,\
\begin{pmatrix}
I_d & 0\\
0 & 1
\end{pmatrix}
\right),
\qquad i=1,\dots,n.
\]
Let
\[
T_Y=T_Y(Y_1,\dots,Y_n,R),
\qquad
T_X=T_X(X_1,\dots,X_n,T_Y,R),
\]
where $R$ is public randomness independent of the data. Assume:
\begin{itemize}[leftmargin=1.5em]
    \item $T_Y$ is $(\eps_Y,\delta_Y)$-DP with respect to replacing one scalar
    observation $Y_i$;
    \item for every realized value of $(T_Y,R)$, the induced channel
    $x\mapsto T_X(x,T_Y,R)$ is $(\eps_X,\delta_X)$-DP with respect to replacing one
    vector observation $X_i\in\R^d$;
\end{itemize}
and
\[
0<\eps_X,\eps_Y\le 1,\qquad 0<\delta_X,\delta_Y<1/2,
\qquad
\delta_X\bigl(d+\log(1/\delta_X)\bigr)\lesssim \eps_X^2,
\qquad
\delta_Y\log(1/\delta_Y)\lesssim \eps_Y^2.
\]
Then
\[
\tr(I_F(T_Y,T_X;0))
\le
C_{\mathrm{dp}}(d\,n\eps_Y^2 \wedge n^2\eps_X^2\eps_Y^2).
\]
\end{lemma}

\begin{proof}
At the null, the score is
\[
S=\sum_{i=1}^n X_iY_i.
\]
Hence
\[
\tr(I_F(T_Y,T_X;0))
=
\E\norm{\E(S\mid T_Y,T_X,R)}_2^2.
\]
Because $X$ is independent of $(Y,T_Y,R)$ at the null and $T_X$ depends on $Y$
only through $(T_Y,R)$,
\[
\E(X_iY_i\mid T_Y,T_X,R)
=
\E(X_i\mid T_Y,T_X,R)\,\E(Y_i\mid T_Y,R).
\]
Define
\[
a_i:=\E(X_i\mid T_Y,T_X,R)\in\R^d,
\qquad
b_i:=\E(Y_i\mid T_Y,R)\in\R.
\]
Then
\[
\E(S\mid T_Y,T_X,R)=\sum_{i=1}^n a_i b_i.
\]
Condition on $(T_Y,R)$ and write
\[
b:=(b_1,\dots,b_n)^\top\in\R^n.
\]
Define the random Gram matrix
\[
G_X:=\bigl(\langle a_i,a_j\rangle\bigr)_{1\le i,j\le n}.
\]
Then
\[
\norm{\sum_{i=1}^n a_i b_i}_2^2
=
b^\top G_X b.
\]
Taking conditional expectation over $T_X$ given $(T_Y,R)$, define
\[
M_X:=\E(G_X\mid T_Y,R).
\]
Since $b$ is measurable with respect to $(T_Y,R)$, we have
\[
\E\!\left[
\norm{\E(S\mid T_Y,T_X,R)}_2^2
\middle|
T_Y,R
\right]
=
b^\top M_X b
=
\tr(M_X\,bb^\top).
\]
Because both $M_X$ and $bb^\top$ are positive semidefinite,
\[
\tr(M_X\,bb^\top)
\le
\norm{M_X}_{\mathrm{op}}\tr(bb^\top)
=
\norm{M_X}_{\mathrm{op}}\sum_{i=1}^n b_i^2.
\]
Now for any $u\in\R^n$,
\[
u^\top M_X u
=
\E\!\left[
\norm{\sum_{i=1}^n u_i a_i}_2^2
\middle|
T_Y,R
\right].
\]
Since $\sum_i u_i a_i=\E(\sum_i u_i X_i\mid T_Y,T_X,R)$, conditional $L_2$
contraction gives
\[
u^\top M_X u
\le
\E\!\left[
\norm{\sum_{i=1}^n u_i X_i}_2^2
\middle|
T_Y,R
\right].
\]
By isotropy of $X_i\sim N(0,I_d)$ and independence across $i$,
\[
\E\norm{\sum_{i=1}^n u_i X_i}_2^2
=
d\sum_{i=1}^n u_i^2.
\]
Hence
\[
u^\top M_X u\le d\norm{u}_2^2
\qquad\text{for every }u\in\R^n,
\]
so
\[
\norm{M_X}_{\mathrm{op}}\le d.
\]
Therefore
\[
\E\!\left[
\norm{\E(S\mid T_Y,T_X,R)}_2^2
\middle|
T_Y,R
\right]
\le
d\sum_{i=1}^n b_i^2.
\]
Taking expectation and applying Corollary~\ref{lem:scalar-dp-moment} to the
one-sample induced mechanisms on $Y_i$ gives
\[
\sum_{i=1}^n \E[b_i^2]\le C_{\mathrm{dp}}n\eps_Y^2.
\]
Hence
\[
\tr(I_F(T_Y,T_X;0))\le C_{\mathrm{dp}}\,d\,n\eps_Y^2.
\]

Second, fix $(T_Y,R)$ and define
$\widetilde a_i=\E(X_i\mid T_Y,T_X,R,X_{-i})$.
At the null $X_i$ is still standard Gaussian and independent of
$(T_Y,R,X_{-i})$. For each fixed value of these variables its
one-record channel is $(\eps_X,\delta_X)$-DP.
Lemma~\ref{lem:vector-dp-moment} bounds the squared moment of
$\widetilde a_i$ by $C_{\rm dp}\eps_X^2$.
Since $a_i=\E(\widetilde a_i\mid T_Y,T_X,R)$, conditional
Jensen followed by averaging over $X_{-i}$ gives
\[
\E\!\left[\norm{a_i}_2^2\,\middle|\,T_Y,R\right]\le C_{\mathrm{dp}}\eps_X^2
\qquad\text{a.s.}
\]
Summing yields
\[
\E\Bigl[\sum_{i=1}^n \norm{a_i}_2^2\,\Big|\,T_Y,R\Bigr]
\le C_{\mathrm{dp}}n\eps_X^2.
\]
For the second bound, apply Cauchy--Schwarz to $\E(S\mid T_Y,T_X,R)=\sum_i a_ib_i$:
\[
\norm{\sum_{i=1}^n a_ib_i}_2^2
\le
\Bigl(\sum_{i=1}^n\norm{a_i}_2^2\Bigr)\Bigl(\sum_{i=1}^n b_i^2\Bigr).
\]
Taking expectations and conditioning on $(T_Y,R)$ via the tower property,
and using that $\sum_i b_i^2$ is $(T_Y,R)$-measurable,
\[
\tr(I_F(T_Y,T_X;0))
\le
\E\!\left[
\Bigl(\sum_{i=1}^n b_i^2\Bigr)
\E\!\left[\sum_{i=1}^n\norm{a_i}_2^2\,\middle|\,T_Y,R\right]
\right].
\]
Substituting the a.s.\ bound $\E[\sum_i\norm{a_i}_2^2\mid T_Y,R]\le C_{\mathrm{dp}}n\eps_X^2$
and then $\sum_i\E[b_i^2]\le C_{\mathrm{dp}}n\eps_Y^2$ gives
\[
\tr(I_F(T_Y,T_X;0))\le C_{\mathrm{dp}}^2n^2\eps_X^2\eps_Y^2.
\]
Taking the minimum of the two bounds proves the claim.
\end{proof}

\begin{lemma}[Covariate-first null Fisher information bound]
\label{lem:null-fi-zw}
Consider the Gaussian cross-covariance model at $\theta=0$:
\[
(Z_i,W_i)\sim
N\!\left(
0,\
\begin{pmatrix}
I_d & 0\\
0 & 1
\end{pmatrix}
\right),
\qquad i=1,\dots,n.
\]
Let
\[
T_Z=T_Z(Z_1,\dots,Z_n,R),
\qquad
T_W=T_W(W_1,\dots,W_n,T_Z,R),
\]
where $R$ is public randomness independent of the data. Assume:
\begin{itemize}[leftmargin=1.5em]
    \item $T_Z$ is $(\eps_Z,\delta_Z)$-DP with respect to replacing one vector
    observation $Z_i\in\R^d$;
    \item for every realized value of $(T_Z,R)$, the induced channel
    $w\mapsto T_W(w,T_Z,R)$ is $(\eps_W,\delta_W)$-DP with respect to replacing one
    scalar observation $W_i$.
\end{itemize}
and
\[
0<\eps_Z,\eps_W\le 1,\qquad 0<\delta_Z,\delta_W<1/2,
\qquad
\delta_Z\bigl(d+\log(1/\delta_Z)\bigr)\lesssim \eps_Z^2,
\qquad
\delta_W\log(1/\delta_W)\lesssim \eps_W^2.
\]
Then
\[
\tr(I_F(T_Z,T_W;0))
\le
C_{\mathrm{dp}}(n\eps_Z^2 \wedge n^2\eps_Z^2\eps_W^2).
\]
\end{lemma}

\begin{proof}
At the null, the score is
\[
S=\sum_{i=1}^n Z_iW_i.
\]
Hence
\[
\tr(I_F(T_Z,T_W;0))
=
\E\norm{\E(S\mid T_Z,T_W,R)}_2^2.
\]
Define
\[
a_i:=\E(Z_i\mid T_Z,R)\in\R^d.
\]
Because $W$ is independent of $(Z,T_Z,R)$ at the null and $T_W$ depends on $Z$
only through $(T_Z,R)$,
\[
\E(Z_iW_i\mid T_Z,T_W,R)
=
\E(a_iW_i\mid T_Z,T_W,R).
\]
Hence
\[
\E(S\mid T_Z,T_W,R)
=
\E\!\left[
\sum_{i=1}^n a_iW_i
\middle|
T_Z,T_W,R
\right].
\]
By conditional $L_2$ contraction,
\[
\tr(I_F(T_Z,T_W;0))
\le
\E\norm{\sum_{i=1}^n a_iW_i}_2^2.
\]
Conditioning on $(T_Z,R)$, the vectors $(a_i)$ are fixed while
$W_1,\dots,W_n\stackrel{\mathrm{iid}}{\sim}N(0,1)$ remain independent of
$(T_Z,R)$. Therefore the cross terms vanish and
\[
\E\!\left[
\norm{\sum_{i=1}^n a_iW_i}_2^2
\middle|
T_Z,R
\right]
=
\sum_{i=1}^n \norm{a_i}_2^2.
\]
Thus
\[
\tr(I_F(T_Z,T_W;0))
\le
\sum_{i=1}^n \E\norm{a_i}_2^2.
\]

For the first bound, define the enlarged posterior means
\[
\widetilde a_i:=\E(Z_i\mid T_Z,R,Z_{-i}).
\]
Since $a_i=\E(\widetilde a_i\mid T_Z,R)$, Jensen's inequality gives
\[
\E\norm{a_i}_2^2\le \E\norm{\widetilde a_i}_2^2.
\]
Now fix $(R,Z_{-i})$. The induced one-sample mechanism
\[
z_i\mapsto T_Z(z_i,Z_{-i},R)
\]
remains $(\eps_Z,\delta_Z)$-DP, so Lemma~\ref{lem:vector-dp-moment} applied
conditionally gives
\[
\E\!\left[
\norm{\widetilde a_i}_2^2
\middle|
R,Z_{-i}
\right]
\le
C_{\mathrm{dp}}\eps_Z^2.
\]
Averaging yields
\[
\E\norm{a_i}_2^2\le C_{\mathrm{dp}}\eps_Z^2.
\]
Summing over $i$ proves
\[
\tr(I_F(T_Z,T_W;0))\le C_{\mathrm{dp}}n\eps_Z^2.
\]

For the second bound, define
\[
b_i:=\E(W_i\mid T_Z,T_W,R)\in\R.
\]
Since $a_i$ is measurable with respect to $(T_Z,R)$,
\[
\E(Z_iW_i\mid T_Z,T_W,R)=a_i b_i,
\]
so
\[
\E(S\mid T_Z,T_W,R)=\sum_{i=1}^n a_i b_i.
\]
Conditioning on $(T_Z,R)$ and using Cauchy--Schwarz,
\[
\norm{\sum_{i=1}^n a_i b_i}_2^2
\le
\Bigl(\sum_{i=1}^n \norm{a_i}_2^2\Bigr)\Bigl(\sum_{i=1}^n b_i^2\Bigr).
\]
Therefore
\[
\E\!\left[
\norm{\E(S\mid T_Z,T_W,R)}_2^2
\middle|
T_Z,R
\right]
\le
\Bigl(\sum_{i=1}^n \norm{a_i}_2^2\Bigr)
\E\!\left[
\sum_{i=1}^n b_i^2
\middle|
T_Z,R
\right].
\]
Now define enlarged posterior means
\[
\widetilde b_i:=\E(W_i\mid T_Z,T_W,R,W_{-i}).
\]
Since $b_i=\E(\widetilde b_i\mid T_Z,T_W,R)$, Jensen's inequality gives
\[
b_i^2\le \E(\widetilde b_i^2\mid T_Z,T_W,R).
\]
Taking conditional expectation with respect to $(T_Z,R)$ yields
\[
\E\!\left[
b_i^2
\middle|
T_Z,R
\right]
\le
\E\!\left[
\widetilde b_i^2
\middle|
T_Z,R
\right].
\]
For each fixed $(T_Z,R,W_{-i})$, the induced one-sample mechanism on $W_i$
remains $(\eps_W,\delta_W)$-DP, so Corollary~\ref{lem:scalar-dp-moment}
applied conditionally gives
\[
\E\!\left[
\widetilde b_i^2
\middle|
T_Z,R,W_{-i}
\right]
\le
C_{\mathrm{dp}}\eps_W^2.
\]
Averaging over $W_{-i}$ yields
\[
\E\!\left[
b_i^2
\middle|
T_Z,R
\right]
\le
C_{\mathrm{dp}}\eps_W^2.
\]
Summing over $i$ gives
\[
\E\!\left[
\sum_{i=1}^n b_i^2
\middle|
T_Z,R
\right]
\le
C_{\mathrm{dp}}n\eps_W^2.
\]
Therefore
\[
\tr(I_F(T_Z,T_W;0))
\le
C_{\mathrm{dp}}n\eps_W^2\,
\E\Bigl[\sum_{i=1}^n \norm{a_i}_2^2\Bigr].
\]
Using the already established bound
\[
\E\Bigl[\sum_{i=1}^n \norm{a_i}_2^2\Bigr]\le C_{\mathrm{dp}}n\eps_Z^2,
\]
we obtain
\[
\tr(I_F(T_Z,T_W;0))\le C_{\mathrm{dp}}n^2\eps_Z^2\eps_W^2.
\]
Taking the minimum of the two bounds proves the claim.
\end{proof}

\subsubsection{The interactive auxiliary lower bound}
\label{app:auxiliary-interactive}
We now combine the two directed information bounds across fresh
blocks and pass from the null covariance experiment to regression.
The notation and model are those of Section~\ref{sec:two-server-aux}.

\begin{lemma}[Interactive two-server Gaussian regression lower bound]
		\label{lem:two-server-sequential}
		Fix $\tau>0$. There are constants $c,c_0,c_\delta>0$, depending only on $\tau$, for
		which the following holds. Suppose the observations from
		model~\eqref{eq:two-server-setting} are partitioned into $K$ independent
		blocks of sizes $m_1,\ldots,m_K$. In each round, the response and covariate
		servers release one message each in an order measurable with respect to the
		past transcript and public randomness. Assume the response and covariate
		channels are conditionally $(\eps_Y,\delta_Y)$-DP and
		$(\eps_W,\delta_W)$-DP, respectively, in either order. Suppose $d\ge2$ and $0<\delta_W,\delta_Y<1/2$,
		\[
		0<\eps_W,\eps_Y\le c_0,
		\qquad
		\delta_Y\log(1/\delta_Y)\lesssim\eps_Y^2,
		\qquad
		\delta_W\bigl(d+\log(1/\delta_W)\bigr)\lesssim\eps_W^2.
		\]
		Let $\mathcal E^{W,Y}_{\rm INT}$ denote the estimators based on such
		interactive two-server protocols. Then
		\[
		\inf_{\widehat\theta\in\mathcal E^{W,Y}_{\rm INT}}
		\sup_{\|\theta\|_2\le1}
		\E_\theta\|\widehat\theta-\theta\|_2^2
		\ge
		c\left(1\wedge
		\frac{d^2}{\displaystyle\sum_{k=1}^K
			\left[
			\bigl(d m_k\eps_Y^2\vee m_k\eps_W^2\bigr)
			\wedge m_k^2\eps_W^2\eps_Y^2
			\right]}\right).
		\]
	\end{lemma}

\begin{proof}[Proof of Lemma~\ref{lem:two-server-sequential}]
Let
\[
\Gamma=\sum_{k=1}^K
\left[(d m_k\eps_Y^2\vee m_k\eps_W^2)
\wedge m_k^2\eps_W^2\eps_Y^2\right].
\]
Condition on the public history and the speaking order before each
fresh block. Lemmas~\ref{lem:null-fi-yx} and~\ref{lem:null-fi-zw}
bound its null information by, respectively,
$C(d m_k\eps_Y^2\wedge m_k^2\eps_W^2\eps_Y^2)$ and
$C(m_k\eps_W^2\wedge m_k^2\eps_W^2\eps_Y^2)$.
The maximum of these two bounds is the corresponding summand in
$C\Gamma$. To make the accumulation explicit, write
$S_k=\sum_{i\in\text{block }k}W_i\widetilde Y_i$,
$\mathcal F_k=\sigma(\Pi_1,\ldots,\Pi_k,R)$, and
$\mathcal F_0=\sigma(R)$. At the null, the fresh-block scores have
conditional mean zero. Future kernels use unchanged fresh blocks and
depend on block $k$ only through $\mathcal F_k$. Score projection and
Lemma~\ref{lem:ss-fi-decomp} therefore give
\begin{equation}\label{eq:two-server-seq-fi-decomp}
\tr I_F(\Pi;0)
=\sum_{k=1}^K\E\bigl\|\E(S_k\mid\mathcal F_k)\bigr\|_2^2
\le C\Gamma,
\end{equation}
including for history-dependent orders. This also proves the
information bound~\eqref{eq:two-server-seq-fi-bound} stated in the main paper.

Restrict the regression parameter to $\|\theta\|_2=1$. Its response
standard deviation is the fixed number $a_\tau=\sqrt{\tau^2+1}$.
Dividing the response by $a_\tau$ is a parameter-free local map, and
the normalized cross-covariance parameter is
$\vartheta=\theta/a_\tau$ on the sphere of radius
$r_\tau=1/a_\tau<1$. Lemma~\ref{lem:vector-reduction-general-to-null}
transfers the null information bound to every point on this sphere,
at cost $(1-r_\tau)^{-2}$, a constant depending only on $\tau$.
This bound applies to the augmented public-coin protocol because
the transport preserves both speaking orders and conditional privacy.

Apply the chart in Lemma~\ref{lem:fixed-radius} on that sphere.
For every regression estimator $\widehat\theta$, the first $d-1$
coordinates of $\widehat\theta/a_\tau$ estimate the chart coordinate.
The full regression loss dominates $a_\tau^2$ times that coordinate
loss. Thus, using $(d-1)^2\ge d^2/4$ for $d\ge2$,
\[
\sup_{\|\theta\|_2\le1}
\E_\theta\|\widehat\theta-\theta\|_2^2
\ge \frac{c_\tau d^2}{\Gamma+C_\tau d^2}
\ge c'_\tau\left(1\wedge\frac{d^2}{\Gamma}\right).
\]
The information bounds are uniform in the protocol and partition,
so taking the infimum proves the lemma.
\end{proof}

\subsection{Reductions for non-interactive protocols}\label{app:non-interactive-reductions}
The full squared error decomposes as
\[
\norm{\hat\beta-\beta}_2^2
=\norm{\hat\beta_X-\beta_X}_2^2+\norm{\hat\beta_Z-\beta_Z}_2^2.
\]
It therefore dominates either blockwise error on any admissible submodel.
We use an independent-design submodel with $\beta_X=0$ for the $Z$ block
and a covariance-encoded submodel with $\beta_Z=b e_1$ for the $X$ block.
The two restrictions need not coincide: the full worst-case risk
dominates the maximum of their lower bounds.

\subsubsection{Covariance-encoded structural identity}
\begin{lemma}[Structural identities for the $X$-block covariance-encoded branch]
\label{lem:ni-dependent-zx-structure}
Assume $d_Z\ge 1$. Fix $b>0$, let $\beta_X\in\R^{d_X}$ satisfy
$\norm{\beta_X}_2<b$, and consider the family
\[
\begin{pmatrix}
X_i\\ Z_i
\end{pmatrix}
\sim
N\!\left(
0,\
\begin{pmatrix}
I_{d_X} & -\beta_X e_1^\top/b\\
-e_1\beta_X^\top/b & I_{d_Z}
\end{pmatrix}
\right),
\qquad
Y_i=X_i^\top\beta_X+b\langle e_1,Z_i\rangle+\varepsilon_i,
\]
with $\varepsilon_i\sim N(0,\sigma^2)$ independent of $(X_i,Z_i)$. Then:
\begin{enumerate}[leftmargin=1.5em]
    \item if
    \[
    G_i:=\langle e_1,Z_i\rangle+\frac{X_i^\top\beta_X}{b},
    \]
    then $Y_i=bG_i+\varepsilon_i$ and $G_i\perp X_i$;
    \item consequently $Y_i\perp X_i$ for every $\beta_X$;
    \item fix any radius $B_*\in(0,b)$ and restrict to the sphere
    \[
    \Theta_*:=\{\beta_X\in\R^{d_X}:\norm{\beta_X}_2=B_*\}.
    \]
    Set
    \[
    \tau_*^2:=b^2+\sigma^2-B_*^2,
    \qquad
    \alpha_*:=\frac{\sigma^2}{\tau_*^2},
    \qquad
    V_i:=(1-\alpha_*)Y_i-b\langle e_1,Z_i\rangle.
    \]
    Then
    \[
    V_i=X_i^\top\beta_X+\xi_i,
    \qquad
    \xi_i:=(1-\alpha_*)\varepsilon_i-\alpha_* b G_i,
    \]
    where $\xi_i\sim N(0,\sigma_*^2)$ with
    \[
    \sigma_*^2:=(1-\alpha_*)^2\sigma^2+\alpha_*^2(b^2-B_*^2),
    \]
    so the law of $\xi_i$ is parameter-free on $\Theta_*$;
    \item if
    \[
    \mathcal N:=(Y^n,Z_{-1}^n),
    \]
    then $\mathcal N$ is independent of $(X^n,V^n)$ on the slice
    $\Theta_*$, and the law of $\mathcal N$ is parameter-free on $\Theta_*$.
\end{enumerate}
\end{lemma}

\begin{proof}
\begin{enumerate}[leftmargin=1.5em]
    \item By construction,
    \[
    Y_i
    =
    X_i^\top\beta_X+b\langle e_1,Z_i\rangle+\varepsilon_i
    =
    bG_i+\varepsilon_i.
    \]
    Also,
    \[
    \Cov(X_i,G_i)
    =
    \Cov(X_i,\langle e_1,Z_i\rangle)+\frac{1}{b}\Cov(X_i)\beta_X
    =
    -\frac{\beta_X}{b}+\frac{\beta_X}{b}
    =0.
    \]
    Since $(X_i,G_i)$ is jointly Gaussian, this implies $G_i\perp X_i$.

    \item Because $G_i\perp X_i$ and $\varepsilon_i$ is independent of
    $(X_i,Z_i)$, hence of $(X_i,G_i)$, the identity $Y_i=bG_i+\varepsilon_i$
    implies $Y_i\perp X_i$.

    \item On the slice $\norm{\beta_X}_2=B_*$ we have
    $G_i\sim N(0,1-B_*^2/b^2)$. Using
    \[
    \langle e_1,Z_i\rangle
    =
    G_i-\frac{X_i^\top\beta_X}{b},
    \]
    we obtain
    \[
    V_i
    =
    (1-\alpha_*)Y_i-b\langle e_1,Z_i\rangle
    =
    X_i^\top\beta_X+\bigl((1-\alpha_*)\varepsilon_i-\alpha_* b G_i\bigr),
    \]
    which is the stated identity. The formula for $\sigma_*^2$ is immediate from
    the independence of $G_i$ and $\varepsilon_i$ and depends only on
    $b,\sigma,B_*$.

    \item First, $\xi_i$ is independent of $Y_i$ because
    \[
    \Cov(\xi_i,Y_i)
    =
    (1-\alpha_*)\sigma^2-\alpha_*(b^2-B_*^2)
    =0,
    \]
    and $(\xi_i,Y_i)$ is jointly Gaussian. Since $Z_{i,-1}$ is independent of
    $(X_i,\langle e_1,Z_i\rangle,\varepsilon_i)$, it is independent of
    $(X_i,G_i,\xi_i,Y_i)$. By item 2, $Y_i\perp X_i$, and by item 3,
    $V_i=X_i^\top\beta_X+\xi_i$ with $\xi_i\perp Y_i$. Hence
    $(Y_i,Z_{i,-1})$ is independent of $(X_i,V_i)$ for each sample. The iid
    structure across $i$ yields the claim for $\mathcal N=(Y^n,Z_{-1}^n)$ and
    $(X^n,V^n)$.
\end{enumerate}
\end{proof}

\paragraph{Constants for the main-paper reduction.}

For completeness, the constants used in
Lemma~\ref{lem:covariance-slice} are
\[
r_b:=\frac{b}{2}\min\{1-c_1,c_2-1\},
\qquad
B_*:=\min\!\left\{1,\frac{r_b}{2}\right\},
\qquad
\tau_*^2:=b^2+\sigma^2-B_*^2,
\]
\[
\alpha_*:=\frac{\sigma^2}{\tau_*^2},
\qquad
\sigma_*^2:=(1-\alpha_*)^2\sigma^2
+\alpha_*^2(b^2-B_*^2).
\]

\begin{proof}[Proof of Lemma~\ref{lem:covariance-slice}]
Since $0<c_1<1<c_2$,
$B_*=b\min\{1-c_1,c_2-1\}/4$ for $0<b\le1$, so $0<B_*<b$.
The only eigenvalues of $\Sigma(\beta_X)$ different from one
are $1-B_*/b$ and $1+B_*/b$; they lie in $[c_1,c_2]$.
Also $\|\beta_X\|=B_*\le1$ and $\|\beta_Z\|=b\le1$.
Let $G_i=Z_{i,1}+X_i^\top\beta_X/b$. Direct covariance
calculation gives $G_i\perp X_i$ and
$\operatorname{Var}(bG_i)=b^2-B_*^2$. Therefore
$Y_i=bG_i+\varepsilon_i$ has the fixed variance $\tau_*^2$.
Substitution gives
\[
V_i=X_i^\top\beta_X+(1-\alpha_*)\varepsilon_i-\alpha_*bG_i
=:X_i^\top\beta_X+\xi_i.
\]
The noise is Gaussian, independent of $X_i$, and has variance
$\sigma_*^2=\sigma^2(b^2-B_*^2)/\tau_*^2>0$.
Furthermore,
$\operatorname{Cov}(\xi_i,Y_i)
=(1-\alpha_*)\sigma^2-\alpha_*(b^2-B_*^2)=0$.
Joint Gaussianity implies $Y_i\perp(X_i,\xi_i)$, and
$Z_{i,-1}$ is independent of all three. Hence
$(Y_i,Z_{i,-1})\perp(X_i,V_i)$.
Its law is the fixed product of $N(0,\tau_*^2)$ and
$N(0,I_{d_Z-1})$. Independence across rows proves the assertion
for the entire nuisance sample $\mathcal N$.
\end{proof}

\subsubsection{Lower bounds for the two coefficient blocks}

\begin{theorem}[Independent branch for $\beta_Z$]
\label{thm:beta-z-branch}
Assume $d_Z\ge 2$. Fix $\sigma>0$. There exists
$c=c(\sigma,c_1,c_2)>0$ such that the following holds. Consider a
$K$-round protocol satisfying Definitions~\ref{def:ni-two-server}
and~\ref{def:ni-two-server-dp} at budgets
$(\eps_1,\delta_1;\eps_2,\delta_2)$. Assume
$0<\delta_1,\delta_2<1/2$ and
\[
0<\eps_1,\eps_2\le c,
\qquad
\delta_1\bigl(d_X+\log(1/\delta_1)\bigr)\lesssim \eps_1^2,
\qquad
\delta_2\bigl(d_Z+\log(1/\delta_2)\bigr)\lesssim \eps_2^2.
\]
Define
\[
\Gamma_Z^{\mathrm{ind}}
:=
\sum_{k=1}^K
\Bigl(
m_k\eps_2^2
\wedge
d_Zm_k\eps_1^2
\Bigr).
\]
Take $\beta_X=0$, $\Sigma=I_{d_X+d_Z}$, and independent
Gaussian noise with variance $\sigma^2$. The expectation below is
under this submodel, and the infimum is over estimators from the
private protocol class just stated. Then
\[
\inf_{\widehat\beta_Z}
\sup_{\norm{\beta_Z}_2\le 1}
\E\norm{\widehat\beta_Z-\beta_Z}_2^2
\ge
c\min\!\left\{
1,\,
\frac{d_Z^2}{\Gamma_Z^{\mathrm{ind}}}
\right\}.
\]
\end{theorem}

\begin{proof}
Restrict to the submodel $(\beta_X,\beta_Z)=(0,\beta_Z)$ together with the
independent covariance subfamily
\[
\Sigma=\mathrm{diag}(I_{d_X},I_{d_Z}).
\]
Under this restriction, $X^n$ is independent of $(Y^n,Z^n)$ and its law is
parameter-free. Reveal $X^n$ publicly; this only enlarges the experiment.

Now fix any protocol from Definition~\ref{def:ni-two-server}. After adjoining $X^n$
to the public randomness, the same transcript law is reproducible by a
two-server sample-splitting non-interactive protocol on $(Z^n,Y^n)$:
\begin{itemize}[leftmargin=1.5em]
    \item the $Y$-side message is the original server-1 message evaluated at the
    public value of $X^n$;
    \item the $Z$-side message is unchanged.
\end{itemize}
Because replacing one $Y$-sample while holding the public $X$-sample fixed is a
special case of replacing one pair $(Y_i,X_i)$, the induced $Y$-side message is
still $(\eps_1,\delta_1)$-DP. The $Z$-side message is
$(\eps_2,\delta_2)$-DP by assumption. Therefore the induced experiment lies in
the class covered by Lemma~\ref{lem:ss-ni-two-server}, with covariate side $Z$,
response side $Y$, ambient dimension $d_Z$, regression radius $1$, and privacy
levels $(\eps_2,\eps_1)$.

Applying Lemma~\ref{lem:ss-ni-two-server} gives
\[
\inf_{\widehat\beta_Z}
\sup_{\norm{\beta_Z}_2\le 1}
\E\norm{\widehat\beta_Z-\beta_Z}_2^2
\gtrsim
\min\!\left\{
1,\,
\frac{d_Z^2}{
\sum_{k=1}^K
\bigl(
m_k\eps_2^2\wedge d_Zm_k\eps_1^2
\bigr)}
\right\},
\]
which is the stated bound.
\end{proof}

\begin{theorem}[Dependent-covariance branch for $\beta_X$]
\label{thm:beta-x-branch}
Assume $d_X\ge 2$ and $d_Z\ge 1$. Fix $0<b\le1$ and $\sigma>0$. There exists
$c=c(b,\sigma,c_1,c_2)>0$ such that the following holds. Consider a
$K$-round protocol satisfying Definitions~\ref{def:ni-two-server}
and~\ref{def:ni-two-server-dp} at budgets
$(\eps_1,\delta_1;\eps_2,\delta_2)$. Assume
$0<\delta_1,\delta_2<1/2$ and
\[
0<\eps_1,\eps_2\le c,
\qquad
\delta_1\bigl(d_X+\log(1/\delta_1)\bigr)\lesssim \eps_1^2,
\qquad
\delta_2\bigl(d_Z+\log(1/\delta_2)\bigr)\lesssim \eps_2^2.
\]
Define
\[
\Gamma_X^{\mathrm{corr}}
:=
\sum_{k=1}^K
\Bigl(
m_k\eps_1^2
\wedge
d_Xm_k\eps_2^2
\Bigr).
\]
Take $\beta_Z=b e_1$ and the covariance-encoded family
\eqref{eq:covariance-encoded-family} on the admissible sphere
$\Theta_*=\{\|\beta_X\|=B_*\}$, with $B_*$ specified below.
The expectation in the next display is under that family, and the
infimum is over estimators from the private protocol class just stated.
Then
\[
\inf_{\widehat\beta_X}
\sup_{\beta_X\in\Theta_*}
\E\norm{\widehat\beta_X-\beta_X}_2^2
\ge
c\min\!\left\{
1,\,
\frac{d_X^2}{\Gamma_X^{\mathrm{corr}}}
\right\}.
\]
\end{theorem}

\begin{proof}
Let $r_b$, $B_*$, and $\Theta_*$ be as in Lemma~\ref{lem:covariance-slice}.
Since $\Theta_*\subseteq\{\beta_X:\norm{\beta_X}_2\le 1\}$, it suffices to prove
the lower bound on $\Theta_*$.

Restrict to the covariance-encoded family from
Lemma~\ref{lem:covariance-slice}. Reveal
\[
\mathcal N=(Y^n,Z_{-1}^n)
\]
publicly; this only enlarges the experiment. By
Lemma~\ref{lem:covariance-slice}, on $\Theta_*$ the scalar
\[
V_i=(1-\alpha_*)Y_i-bZ_{i,1}
\]
satisfies
\[
V_i=X_i^\top\beta_X+\xi_i,
\qquad
\xi_i\sim N(0,\sigma_*^2),
\]
and $\mathcal N$ is parameter-free and independent of $(X^n,V^n)$.

Fix any original protocol $\Pi=(\Pi_1,\dots,\Pi_K)$ from
Definition~\ref{def:ni-two-server}. For each realized nuisance value
\[
\omega=(y,z_{-1})\in\R^n\times\R^{(d_Z-1)n},
\]
reconstruct the active coordinate by
\[
z_{i,1}=\frac{(1-\alpha_*)y_i-v_i}{b}.
\]
Equivalently, for each block $k$ define the measurable reconstruction map
\[
z_\omega^{(k)}(v^{(k)})
:=
\left(
\left(\frac{(1-\alpha_*)y_i-v_i}{b},\,z_{i,-1}\right)
\right)_i,
\]
where $i$ ranges over the samples in block $k$.

This yields an induced two-server sample-splitting protocol on $(X^n,V^n)$ with
shared randomness $(R,\omega)$:
\[
\widetilde\Pi_{1,k}^{\,\omega}
:=
M_{1,k}(y^{(k)},X^{(k)},\widetilde\Pi_{<k}^{\,\omega},R),
\qquad
\widetilde\Pi_{2,k}^{\,\omega}
:=
M_{2,k}(z_\omega^{(k)}(V^{(k)}),\widetilde\Pi_{<k}^{\,\omega},R).
\]
Under the event $\mathcal N=\omega$, the identities
\[
Y_i=y_i,
\qquad
Z_{i,-1}=z_{i,-1},
\qquad
Z_{i,1}=\frac{(1-\alpha_*)y_i-V_i}{b}
\]
show that the reconstructed block inputs coincide almost surely with the
original ones. Therefore, for every $\beta_X\in\Theta_*$,
\[
\Law_{\beta_X}\!\bigl(\widetilde\Pi^{\,\omega}\bigr)
=
\Law_{\beta_X}\!\bigl(\Pi\mid \mathcal N=\omega\bigr).
\]
Averaging over $\mathcal N$ and using that $\mathcal N$ is parameter-free and
independent of $(X^n,V^n)$ yields
\[
\Law_{\beta_X}(\widetilde\Pi)
=
\Law_{\beta_X}(\Pi)
\qquad\text{for every }\beta_X\in\Theta_*.
\]

The induced protocol inherits the required privacy levels:
\begin{itemize}[leftmargin=1.5em]
    \item replacing one $X$-sample while holding the public $Y$-sample fixed is
    a special case of replacing one pair $(Y_i,X_i)$, so the induced
    server-1 message is $(\eps_1,\delta_1)$-DP on $X$;
    \item for fixed $\omega$, replacing one scalar $V_i$ is equivalent through
    the affine bijection
    \[
    z_{i,1}=\frac{(1-\alpha_*)y_i-v_i}{b}
    \]
    to replacing one active coordinate $z_{i,1}$ while holding
    $(y_i,z_{i,-1})$ fixed, so the induced server-2 message is
    $(\eps_2,\delta_2)$-DP on $V$.
\end{itemize}

Hence the induced experiment lies in the class covered by Lemma~\ref{lem:ss-ni-two-server}, with covariate side $X$,
response side $V$, ambient dimension $d_X$, regression radius $B_*$, variance
$\sigma_*^2$, and privacy levels $(\eps_1,\eps_2)$. Applying the sphere
version established in the proof of that lemma gives
\[
\inf_{\widehat\beta_X}
\sup_{\beta_X\in\Theta_*}
\E\norm{\widehat\beta_X-\beta_X}_2^2
\gtrsim
\min\!\left\{
B_*^2,\,
\frac{d_X^2}{
\sum_{k=1}^K
\bigl(
m_k\eps_1^2\wedge d_Xm_k\eps_2^2
\bigr)}
\right\}.
\]
Since $B_*=\min\{1,r_b/2\}$ is a positive constant depending only on
$b,c_1,c_2$, this yields the stated bound on $\Theta_*$.
\end{proof}

\subsubsection{Proof of the non-interactive minimax lower bound}\label{app:proof-ni-minimax}

\begin{proof}[Proof of Theorem~\ref{th:lb-lin-reg-ni}]
Fix any non-interactive protocol, its fresh-block partition
$\sum_{k=1}^K m_k=n$, and an estimator $\widehat\beta$. Write
\[
\mathcal L(\widehat\beta)
:=
\sup_{\substack{\beta\in\cB_{XZ}\\\Sigma\in\cS_{XZ}}}
\E_{P_{\beta,\Sigma}}\norm{\widehat\beta-\beta}_2^2
\]
for its worst-case risk in the Gaussian subfamily.
For the $X$ block, restrict this supremum to the covariance-encoded
family of Lemma~\ref{lem:covariance-slice} with $b=1/2$ and
$\beta_Z=b e_1$. Its fixed-radius slice lies in the parameter and
covariance classes. Discarding the nonnegative $Z$-error and applying
Theorem~\ref{thm:beta-x-branch} gives the $X$ contribution below.
For the $Z$ block, restrict to $\beta_X=0$ and $\Sigma=I$, discard
the $X$-error, and apply Theorem~\ref{thm:beta-z-branch}.
Choose $c_0$ and $c_\delta$ in the main theorem small enough for both
branch bounds. Because $b$ and the admissible noise variance are fixed,
their constants depend only on the fixed model constants. Thus
\[
\mathcal L(\widehat\beta)
\ge c\max\left\{
1\wedge\frac{d_X^2}{\Gamma_X^{\mathrm{corr}}},
1\wedge\frac{d_Z^2}{\Gamma_Z^{\mathrm{ind}}}
\right\}.
\]
The block sizes enter linearly in these two information bounds:
\[
\begin{aligned}
\Gamma_X^{\mathrm{corr}}
&=\sum_{k=1}^K m_k(\eps_1^2\wedge d_X\eps_2^2)
=n\eps_1^2\wedge d_Xn\eps_2^2,\\
\Gamma_Z^{\mathrm{ind}}
&=\sum_{k=1}^K m_k(\eps_2^2\wedge d_Z\eps_1^2)
=n\eps_2^2\wedge d_Zn\eps_1^2.
\end{aligned}
\]
Taking reciprocals of these minima yields
\[
\mathcal L(\widehat\beta)
\ge c\left[1\wedge\max\left\{
\frac{d_X^2}{n\eps_1^2},\
\frac{d_X}{n\eps_2^2},\
\frac{d_Z}{n\eps_1^2},\
\frac{d_Z^2}{n\eps_2^2}
\right\}\right].
\]
For any four nonnegative numbers $a_1,\ldots,a_4$,
$1\wedge\max_j a_j\ge \frac14(1\wedge\sum_j a_j)$.
Consequently,
\[
\mathcal L(\widehat\beta)
\ge \frac c4\left[
1\wedge\left\{
\frac{d_X^2+d_Z}{n\eps_1^2}
+\frac{d_X+d_Z^2}{n\eps_2^2}
\right\}\right].
\]
This bound is uniform in the protocol, partition, and estimator.
Taking the infimum over $\cE_{\rm NI}$ and absorbing $1/4$ into $c$
proves the theorem.
\end{proof}

\subsection{Reductions for interactive protocols}\label{app:interactive-reductions}

We reuse the independent and covariance-encoded submodels from
Appendix~\ref{app:non-interactive-reductions}. The additional step is to preserve
both speaking orders and the conditional privacy budgets under each
reduction. The directed information bounds in
Lemmas~\ref{lem:null-fi-yx}--\ref{lem:null-fi-zw}, followed by the common
transport and fixed-radius prior, then apply. The original split remains
$(Y,X)$ versus $Z$ throughout.

\subsubsection{Lower bounds for the two coefficient blocks}

\begin{theorem}[Sequential interactive independent branch for $\beta_Z$]
\label{thm:seq-beta-z-branch}
Assume $d_Z\ge 2$. Fix $\sigma>0$. There exists
$c=c(\sigma,c_1,c_2)>0$ such that the following holds. Consider a
$K$-round protocol satisfying Definitions~\ref{def:seq-two-server}
and~\ref{def:seq-two-server-dp} at budgets
$(\eps_1,\delta_1;\eps_2,\delta_2)$. Assume
$0<\delta_1,\delta_2<1/2$ and
\[
0<\eps_1,\eps_2\le 1,
\qquad
\delta_1\bigl(d_X+\log(1/\delta_1)\bigr)\lesssim \eps_1^2,
\qquad
\delta_2\bigl(d_Z+\log(1/\delta_2)\bigr)\lesssim \eps_2^2.
\]
Define
\[
\Gamma_Z^{\mathrm{seq}}
:=
\sum_{k=1}^K
\Bigl(
\bigl(d_Zm_k\eps_1^2\vee m_k\eps_2^2\bigr)
\wedge
m_k^2\eps_1^2\eps_2^2
\Bigr).
\]
Take $\beta_X=0$, $\Sigma=I_{d_X+d_Z}$, and independent
Gaussian noise with variance $\sigma^2$. The expectation below is
under this submodel, and the infimum is over estimators from the
private protocol class just stated. Then
\[
\inf_{\widehat\beta_Z}
\sup_{\norm{\beta_Z}_2\le 1}
\E\norm{\widehat\beta_Z-\beta_Z}_2^2
\ge
c\min\!\left\{
1,\,
\frac{d_Z^2}{\Gamma_Z^{\mathrm{seq}}}
\right\}.
\]
\end{theorem}

\begin{proof}
Restrict to the submodel $(\beta_X,\beta_Z)=(0,\beta_Z)$ together with the
independent covariance subfamily
\[
\Sigma=\mathrm{diag}(I_{d_X},I_{d_Z}).
\]
Under this restriction, $X^n$ is parameter-free and independent of $(Y^n,Z^n)$.
Reveal $X^n$ publicly and absorb it into the shared randomness; this only
enlarges the experiment.

Restrict further to $\|\beta_Z\|=1$, put
$\tau_Z=\sqrt{\sigma^2+1}$, and set $W_i=Y_i/\tau_Z$ and
$\theta=\beta_Z/\tau_Z$. This is a parameter-free local rescaling
on the sphere. The induced transcript kernels extend to the full
Gaussian cross-covariance family of $(Z,W)$, with the public $X$-sample
drawn independently from its original, parameter-free law.
The original regression experiment is recovered on
$\|\theta\|=1/\tau_Z$; the auxiliary point $\theta=0$ is used only to
bound information. At that point define
\[
S_k^Z:=\sum_{i\in\mathrm{block}\ k}Z_iW_i,\qquad
\mathcal F_k:=\sigma(\Pi_1,\ldots,\Pi_k,R,X^n),\qquad
\mathcal F_0:=\sigma(R,X^n).
\]
The fresh pair $(Z^{(k)},W^{(k)})$ is independent of the public
history at the auxiliary null. Later kernels do not revisit block $k$,
so Lemma~\ref{lem:ss-fi-decomp} gives, with information taken in $\theta$,
\[
\tr I_F(\Pi;0)
=\sum_{k=1}^K \E_0\|\E_0(S_k^Z\mid\mathcal F_k)\|^2.
\]

Now fix $k$ and condition on $(\mathcal F_{k-1},O_k)$.
If $O_k=1\to 2$, then after freezing the public $X$-sample the round is exactly
a one-way response-first Gaussian regression experiment of order $Y\to Z$ on a
fresh sample of size $m_k$. Applying Lemma~\ref{lem:null-fi-yx} with $(d,\eps_Y,\eps_X)=(d_Z,\eps_1,\eps_2)$ gives
\[
\E_0\!\left[
\norm{\E_0(S_k^Z\mid \mathcal F_k)}_2^2
\middle|\mathcal F_{k-1},O_k=1\to 2
\right]
\le
C\Bigl(
d_Zm_k\eps_1^2\wedge m_k^2\eps_1^2\eps_2^2
\Bigr).
\]
If $O_k=2\to 1$, then after freezing the public $X$-sample the round is a
one-way covariate-first Gaussian regression experiment of order $Z\to Y$.
Applying Lemma~\ref{lem:null-fi-zw} with
$(d,\eps_Z,\eps_W)=(d_Z,\eps_2,\eps_1)$ gives
\[
\E_0\!\left[
\norm{\E_0(S_k^Z\mid \mathcal F_k)}_2^2
\middle|\mathcal F_{k-1},O_k=2\to 1
\right]
\le
C\Bigl(
m_k\eps_2^2\wedge m_k^2\eps_1^2\eps_2^2
\Bigr).
\]
Hence, regardless of order,
\[
\E_0\!\left[
\norm{\E_0(S_k^Z\mid \mathcal F_k)}_2^2
\middle|\mathcal F_{k-1},O_k
\right]
\le
C\Bigl(
\bigl(d_Zm_k\eps_1^2\vee m_k\eps_2^2\bigr)
\wedge
m_k^2\eps_1^2\eps_2^2
\Bigr).
\]
Taking conditional expectation with respect to $\mathcal F_{k-1}$ and summing
over $k$ yields
\[
\tr I_F(\Pi;0)\le C\Gamma_Z^{\mathrm{seq}}.
\]

For each point on $\|\theta\|=r_Z:=1/\tau_Z<1$,
Lemma~\ref{lem:vector-reduction-general-to-null} bounds the transcript
information by $C(1-r_Z)^{-2}\Gamma_Z^{\rm seq}$.
Apply Lemma~\ref{lem:fixed-radius} with $d=d_Z$ and $r=r_Z$.
The prior information is $O(d_Z^2/r_Z^2)$, also when $d_Z=2$.
Since $\beta_Z=\tau_Z\theta$ on this sphere, loss rescales by
$\tau_Z^2$; all radius and noise-variance factors are fixed constants.
The sphere lies inside the unit ball, giving
\[
\inf_{\widehat\beta_Z}
\sup_{\norm{\beta_Z}_2\le 1}
\E\norm{\widehat\beta_Z-\beta_Z}_2^2
\ge
c\min\!\left\{
1,\,
\frac{d_Z^2}{\Gamma_Z^{\mathrm{seq}}}
\right\}.
\]
\end{proof}

\begin{theorem}[Sequential interactive dependent branch for $\beta_X$]
\label{thm:seq-beta-x-branch}
Assume $d_X\ge 2$ and $d_Z\ge 1$. Fix $0<b\le1$ and $\sigma>0$. There exists
$c=c(b,\sigma,c_1,c_2)>0$ such that the following holds. Consider a
$K$-round protocol satisfying Definitions~\ref{def:seq-two-server}
and~\ref{def:seq-two-server-dp} at budgets
$(\eps_1,\delta_1;\eps_2,\delta_2)$. Assume
$0<\delta_1,\delta_2<1/2$ and
\[
0<\eps_1,\eps_2\le 1,
\qquad
\delta_1\bigl(d_X+\log(1/\delta_1)\bigr)\lesssim \eps_1^2,
\qquad
\delta_2\bigl(d_Z+\log(1/\delta_2)\bigr)\lesssim \eps_2^2.
\]
Define
\[
\Gamma_X^{\mathrm{seq}}
:=
\sum_{k=1}^K
\Bigl(
\bigl(d_Xm_k\eps_2^2\vee m_k\eps_1^2\bigr)
\wedge
m_k^2\eps_1^2\eps_2^2
\Bigr).
\]
Take $\beta_Z=b e_1$ and the covariance-encoded family
\eqref{eq:covariance-encoded-family} on the admissible sphere
$\Theta_*=\{\|\beta_X\|=B_*\}$, with $B_*$ specified below.
The expectation in the next display is under that family, and the
infimum is over estimators from the private protocol class just stated.
Then
\[
\inf_{\widehat\beta_X}
\sup_{\beta_X\in\Theta_*}
\E\norm{\widehat\beta_X-\beta_X}_2^2
\ge
c\min\!\left\{
1,\,
\frac{d_X^2}{\Gamma_X^{\mathrm{seq}}}
\right\}.
\]
\end{theorem}

\begin{proof}
Let $r_b$, $B_*$, and $\Theta_*$ be as in Lemma~\ref{lem:covariance-slice}.
Since $\Theta_*\subseteq\{\beta_X:\norm{\beta_X}_2\le 1\}$, it suffices to work
on the slice $\Theta_*$.

Restrict to the same covariance-encoded family as in
Lemma~\ref{lem:covariance-slice} and reveal
\[
\mathcal N:=(Y^n,Z_{-1}^n)
\]
publicly. By Lemma~\ref{lem:covariance-slice}, on $\Theta_*$ we have
\[
V_i=(1-\alpha_*)Y_i-bZ_{i,1}=X_i^\top\beta_X+\xi_i,
\]
where the law of $\xi_i$ is parameter-free, and $\mathcal N$ is parameter-free
and independent of $(X^n,V^n)$.

For each realized nuisance value
\[
\omega=(y,z_{-1})\in\R^n\times\R^{(d_Z-1)n},
\]
define the blockwise reconstruction
\[
z_\omega^{(k)}(v^{(k)})
:=
\left(
\left(\frac{(1-\alpha_*)y_i-v_i}{b},\,z_{i,-1}\right)
\right)_i
\]
over the samples in block $k$. Fix any original protocol
$\Pi=(\Pi_1,\dots,\Pi_K)$ from Definition~\ref{def:seq-two-server} and define the
induced sequential two-server protocol on $(X^n,V^n)$ with shared randomness
$(R,\omega)$ by:

If $O_k=1\to 2$, set
\[
\widetilde\Pi_{1,k}^{\,\omega}
:=
M_{1,k}(y^{(k)},X^{(k)},\widetilde\Pi_{<k}^{\,\omega},R),
\qquad
\widetilde\Pi_{2,k}^{\,\omega}
:=
M_{2,k}(z_\omega^{(k)}(V^{(k)}),\widetilde\Pi_{1,k}^{\,\omega},
\widetilde\Pi_{<k}^{\,\omega},R).
\]

If $O_k=2\to 1$, set
\[
\widetilde\Pi_{2,k}^{\,\omega}
:=
M_{2,k}(z_\omega^{(k)}(V^{(k)}),\widetilde\Pi_{<k}^{\,\omega},R),
\qquad
\widetilde\Pi_{1,k}^{\,\omega}
:=
M_{1,k}(y^{(k)},X^{(k)},\widetilde\Pi_{2,k}^{\,\omega},
\widetilde\Pi_{<k}^{\,\omega},R).
\]

Under the event $\mathcal N=\omega$, the identities
\[
Y_i=y_i,
\qquad
Z_{i,-1}=z_{i,-1},
\qquad
Z_{i,1}=\frac{(1-\alpha_*)y_i-V_i}{b}
\]
show that every reconstructed block equals the original one almost surely.
Hence, for every $\beta_X\in\Theta_*$,
\[
\Law_{\beta_X}\!\bigl(\widetilde\Pi^{\,\omega}\bigr)
=
\Law_{\beta_X}\!\bigl(\Pi\mid \mathcal N=\omega\bigr).
\]
Averaging over $\mathcal N$ and using $\mathcal N\perp(X^n,V^n)$ on $\Theta_*$
yields
\[
\Law_{\beta_X}(\widetilde\Pi)=\Law_{\beta_X}(\Pi)
\qquad\text{for every }\beta_X\in\Theta_*.
\]

The induced protocol inherits the needed privacy levels:
\begin{itemize}[leftmargin=1.5em]
    \item replacing one $X$-sample while holding the public $Y$-sample fixed is
    a special case of replacing one pair $(Y_i,X_i)$, so the induced
    server-1 channel is $(\eps_1,\delta_1)$-DP on $X$;
    \item for fixed $\omega$, replacing one scalar $V_i$ is equivalent through
    the affine bijection
    \[
    z_{i,1}=\frac{(1-\alpha_*)y_i-v_i}{b}
    \]
    to replacing one active coordinate $z_{i,1}$ while holding
    $(y_i,z_{i,-1})$ fixed, so the induced server-2 channel is
    $(\eps_2,\delta_2)$-DP on $V$.
\end{itemize}

Therefore the original interactive experiment on $\Theta_*$ is reduced to a
sequential two-server regression experiment on $(X^n,V^n)$:
\begin{itemize}[leftmargin=1.5em]
    \item if $O_k=1\to 2$, the reduced order is $X\to V$;
    \item if $O_k=2\to 1$, the reduced order is $V\to X$.
\end{itemize}

Use the parameter-free scaling
$\tau_X=\sqrt{\sigma_*^2+B_*^2}$, $W_i=V_i/\tau_X$,
and $\theta=\beta_X/\tau_X$ on the sphere $\Theta_*$.
Treat the induced kernels, with $\mathcal N$ drawn independently from
its fixed sphere law, as kernels for the full Gaussian cross-covariance
family $(X,W)$. The auxiliary null $\theta=0$ need not belong to
the original covariance-encoded slice. The law identity with the
original experiment is needed only on $\|\theta\|=B_*/\tau_X$.
At the auxiliary null put
\[
S_k^X:=\sum_{i\in\mathrm{block}\ k}X_iW_i,\qquad
\mathcal F_k:=\sigma(\widetilde\Pi_1,\ldots,\widetilde\Pi_k,R,\mathcal N).
\]
Freshness and Lemma~\ref{lem:ss-fi-decomp} yield, in the $\theta$ parameter,
\[
\tr I_F(\widetilde\Pi;0)
=\sum_{k=1}^K\E_0\|\E_0(S_k^X\mid\mathcal F_k)\|^2.
\]
Now condition on $(\mathcal F_{k-1},O_k)$.
If $O_k=1\to 2$, the reduced round has order $X\to V$, so Lemma~\ref{lem:null-fi-zw} with $(d,\eps_Z,\eps_W)=(d_X,\eps_1,\eps_2)$ gives
\[
\E_0\!\left[
\norm{\E_0(S_k^X\mid \mathcal F_k)}_2^2
\middle|\mathcal F_{k-1},O_k=1\to 2
\right]
\le
C\Bigl(
m_k\eps_1^2\wedge m_k^2\eps_1^2\eps_2^2
\Bigr).
\]
If $O_k=2\to 1$, the reduced round has order $V\to X$, so Lemma~\ref{lem:null-fi-yx} with $(d,\eps_Y,\eps_X)=(d_X,\eps_2,\eps_1)$ gives
\[
\E_0\!\left[
\norm{\E_0(S_k^X\mid \mathcal F_k)}_2^2
\middle|\mathcal F_{k-1},O_k=2\to 1
\right]
\le
C\Bigl(
d_Xm_k\eps_2^2\wedge m_k^2\eps_1^2\eps_2^2
\Bigr).
\]
Hence, regardless of order,
\[
\E_0\!\left[
\norm{\E_0(S_k^X\mid \mathcal F_k)}_2^2
\middle|\mathcal F_{k-1},O_k
\right]
\le
C\Bigl(
\bigl(d_Xm_k\eps_2^2\vee m_k\eps_1^2\bigr)
\wedge
m_k^2\eps_1^2\eps_2^2
\Bigr).
\]
Taking conditional expectation and summing over $k$ yields
\[
\tr I_F(\widetilde\Pi;0)\le C\Gamma_X^{\mathrm{seq}}.
\]

On the radius-$r_X:=B_*/\tau_X$ cross-covariance sphere, transport bounds
the information by $C(1-r_X)^{-2}\Gamma_X^{\rm seq}$.
Lemma~\ref{lem:fixed-radius} applies with $d=d_X$ and $r=r_X$,
including $d_X=2$. Multiplying its risk bound by $\tau_X^2$ and
using the exact sphere law identity established above gives
\[
\inf_{\widehat\beta_X}
\sup_{\beta_X\in\Theta_*}
\E\norm{\widehat\beta_X-\beta_X}_2^2
\gtrsim
\min\!\left\{
B_*^2,\,
\frac{d_X^2}{\Gamma_X^{\mathrm{seq}}}
\right\}.
\]
Since $B_*=\min\{1,r_b/2\}$ is a positive constant depending only on
$b,c_1,c_2$, this yields the stated lower bound on $\Theta_*$.
\end{proof}

\subsubsection{Proof of the interactive minimax lower bound}

\begin{proof}[Proof of Theorem~\ref{th:lb-lin-reg-int}]
Fix an admissible two-message interactive protocol and an estimator
$\widehat\beta$. Its fresh-block sizes satisfy $\sum_{k=1}^K m_k=n$.
Let $\mathcal L(\widehat\beta)$ denote its worst-case squared error
over $\beta\in\cB_{XZ}$ and $\Sigma\in\cS_{XZ}$ in the Gaussian subfamily.
Apply Theorem~\ref{thm:seq-beta-x-branch} on the covariance-encoded
slice with $b=1/2$ and $\beta_Z=b e_1$, and
Theorem~\ref{thm:seq-beta-z-branch} on the independent family with
$\beta_X=0$ and $\Sigma=I$. As in the non-interactive proof, both restrictions
are admissible, and the full risk dominates either blockwise risk.
The main theorem's $c_0$ and $c_\delta$ may be chosen to satisfy the
conditions of both branch bounds. We obtain
\[
\mathcal L(\widehat\beta)
\ge c\max\left\{
1\wedge\frac{d_X^2}{\Gamma_X^{\mathrm{seq}}},
1\wedge\frac{d_Z^2}{\Gamma_Z^{\mathrm{seq}}}
\right\}.
\]
These bounds already allow both speaking orders, including orders
chosen from the past transcript.

To remove the dependence on the partition, use $m_k\le n$ in each
summand:
\[
\begin{aligned}
\Gamma_X^{\mathrm{seq}}
&=\sum_{k=1}^K\Bigl[
\bigl(d_Xm_k\eps_2^2\vee m_k\eps_1^2\bigr)
\wedge m_k^2\eps_1^2\eps_2^2\Bigr]\\
&\le \sum_{k=1}^K m_k
\left[(d_X\eps_2^2\vee\eps_1^2)\wedge n\eps_1^2\eps_2^2\right]\\
&=(d_Xn\eps_2^2\vee n\eps_1^2)\wedge n^2\eps_1^2\eps_2^2.
\end{aligned}
\]
Interchanging the block labels and privacy budgets gives
\[
\Gamma_Z^{\mathrm{seq}}
\le(d_Zn\eps_1^2\vee n\eps_2^2)\wedge n^2\eps_1^2\eps_2^2.
\]
Define the four nonnegative contributions
\[
\begin{aligned}
A_X&=\frac{d_X}{n\eps_2^2}\wedge\frac{d_X^2}{n\eps_1^2},
& B_X&=\frac{d_X^2}{n^2\eps_1^2\eps_2^2},\\
A_Z&=\frac{d_Z}{n\eps_1^2}\wedge\frac{d_Z^2}{n\eps_2^2},
& B_Z&=\frac{d_Z^2}{n^2\eps_1^2\eps_2^2}.
\end{aligned}
\]
For positive $u,v$, reciprocation interchanges $u\wedge v$ and
$u^{-1}\vee v^{-1}$. The preceding information bounds therefore imply
\[
\frac{d_X^2}{\Gamma_X^{\mathrm{seq}}}\ge A_X\vee B_X,
\qquad
\frac{d_Z^2}{\Gamma_Z^{\mathrm{seq}}}\ge A_Z\vee B_Z.
\]
It follows that
\[
\begin{aligned}
\mathcal L(\widehat\beta)
&\ge c\,[1\wedge\max\{A_X,A_Z,B_X,B_Z\}]\\
&\ge \frac c4[1\wedge(A_X+A_Z+B_X+B_Z)].
\end{aligned}
\]
Substituting their definitions gives the bound in
Theorem~\ref{th:lb-lin-reg-int}. The argument is uniform over partitions,
adaptive speaking orders, and estimators, so it remains valid after
taking the infimum over $\cE_{\rm INT}$.
\end{proof}

\FloatBarrier
\clearpage
\section{Synthetic-Study Implementation and Results}\label{app:simulation-details}
This appendix specifies the synthetic study in Section~\ref{sec:simul}. The reproduction scripts,
raw replicate-level errors, summaries, and vector figures are supplied with the manuscript. We first give the public
tuning choices and privacy allocations, then compare the speaking orders and the full-moment and directional
estimators. The final subsection examines sensitivity to iteration count and step size.

\subsection{Public tuning and exact sensitivities}
\label{app:synthetic-tuning}

Let us put $\ell=\log n$. In all cases we use $\delta_1=\delta_2=10^{-5}$. For coordinatewise clipping, $R$ is the threshold for each coordinate; for Euclidean clipping, it is the threshold on the vector norm. The non-interactive procedure uses the common clipping threshold $R=1.3$, and the central benchmark uses $R=1.3$. The clipping thresholds for the interactive procedures are specified below. Iterative methods start at zero and project each coefficient block onto its Euclidean unit ball after each iteration. We use $T=5$ and $\eta=0.75$ for Algorithm~\ref{alg:lin-reg-gd-non-int} and $T=10$, $\eta=0.75$ for Algorithm~\ref{alg:lin-reg-gd} and the central private algorithm in Figure~\ref{fig:simul-all-mse}. For Figure~\ref{fig:simul-int-vs-eps1-eps2}, we use $\eta=0.75$ for all three procedures, with $T=10$ for alternating order and $T=5,3$ for fixed speaking order with Server~1 and Server~2 respectively. The tuning for each fit is fixed in advance.

\paragraph{Non-interactive procedure.}
Use Algorithm~\ref{alg:lin-reg-gd-non-int} on $2T$ disjoint blocks. Both updates within an iteration use the preceding coefficient pair. Clip the covariate vectors and the local $XY$ products coordinatewise, and clip the scalar projections and residuals directly. For a paired vector--scalar moment with vector dimension $p$ and allocated budgets $(e_U,d_U),(e_V,d_V)$, use
\[
m=\min\left\{N,\max\left(1,\left\lceil
\ell\sqrt{p\,\frac{\log(2/d_U)}{e_U^2}
	\frac{\log(2/d_V)}{e_V^2}}\right\rceil\right)\right\},
\qquad B=\lfloor N/m\rfloor.
\]
Here $N$ is the fresh-block size, and the last $N-Bm$ rows are ignored for that paired moment. 

For a local covariance query in dimension $p$, clip each covariate
vector coordinatewise at $R$, so that the clipped vector lies in
the $\ell_\infty$ ball of radius $R$. The empirical covariance
then has Frobenius replacement sensitivity at most $2pR^2/N$.
Add symmetric Gaussian noise with independent centered entries
in the upper triangle, with variance $s^2$ on the diagonal and
$s^2/2$ off the diagonal, where
\[
s=\frac{2pR^2}{N}\kappa(\eps,\delta)
\]
at the allocated privacy budget $(\eps,\delta)$. We reflect the off-diagonal
entries to obtain a symmetric matrix.

\paragraph{Alternating procedure.}
We use Algorithm~\ref{alg:lin-reg-gd} on $2T$ blocks. We clip both scalar messages at $R=1.3$ and the responding
gradients coordinatewise at the same threshold. The initial first messages are zero, and the coefficient pair is frozen
within each pair of blocks.

\paragraph{Server 1 first.}
We use Algorithm~\ref{alg:lin-reg-gd-asym} on $T$ blocks. We set the cross-gradient clipping threshold to $R_{z,(x)}=2$
and use the common threshold $R=1.3$ for all other clips. The recordwise $X$ vector, the local $X$ gradient, and both
responding gradients are clipped coordinatewise.

\paragraph{Server 2 first.}
We use Algorithm~\ref{alg:lin-reg-gd-asym-2} on $T$ blocks. We set the cross-gradient clipping threshold to $R_{x,(z)}=30$ and use the common threshold $R=1.3$ for all other clips. The recordwise $Z$ vector, the local $Z$ gradient, and both responding gradients are clipped coordinatewise.

\paragraph{One-step baseline.}
Use Algorithm~\ref{alg:lin-reg-gd-non-int-one-step} on the full sample. Release the two local covariance matrices, the local $XY$ moment, the paired $ZY$ moment, and the paired cross-covariance. Use the clipping and batching rules above.
For the cross-covariance, use $p=d_Xd_Z$ in the batch-size formula; the two vector batch means have sensitivity bounds
$2R\sqrt{d_X}/m$ and $2R\sqrt{d_Z}/m$. Server~1 divides its budget equally among four releases and Server~2 among three. Solve the noisy moment equations and project the concatenated coefficient onto the Euclidean ball
of radius $\sqrt{2}$. An exactly singular solve returns zero.

\paragraph{Central benchmark.}
Pool $\phi_i=(X_i^\top,Z_i^\top)^\top$ and use $T$ disjoint blocks. Within each block, clip each gradient
$\phi_i(\phi_i^\top b-Y_i)$ in Euclidean norm at $R$ and take the mean. We add isotropic Gaussian noise calibrated to sensitivity $2R/N$ at budget $(\min\{\eps_1,\eps_2\},10^{-5})$, take the gradient step, and project the two coefficient blocks. Disjoint blocks give the stated privacy budget for replacement of one complete aligned record.

\paragraph{Privacy accounting.}
Every query receives independent Gaussian noise calibrated to its own replacement sensitivity and allocated privacy budget. At allocated budget $(e,d)$, the noise standard deviation is the replacement sensitivity multiplied by the analytic Gaussian multiplier $\kappa(e,d)$. For symmetric matrix queries, calibration is in Frobenius-orthonormal coordinates.

For a coordinate-clipped mean in dimension $p$ with clipping threshold $r$, the sensitivity is $2r\sqrt p/N$; for a
Euclidean-clipped mean it is $2r/N$. A recordwise scalar release has sensitivity $2r$, a recordwise coordinate-clipped
vector has sensitivity $2r\sqrt p$, and its Euclidean-clipped counterpart has sensitivity $2r$. Any step-size or normalization factor applied to the released query is included in its sensitivity.

Here $r$ always denotes the threshold of the particular query. In particular, the cross-gradient queries use $r=2$ for
Algorithm~\ref{alg:lin-reg-gd-asym} and $r=30$ for Algorithm~\ref{alg:lin-reg-gd-asym-2}. These bounds hold on arbitrary input databases. The allocations, within one block, are
\[
\begin{array}{c|c|c}
\text{Procedure/block}&\text{Server 1}&\text{Server 2}\\ \hline
\text{Non-interactive, odd}&3\times(\eps_1/3,\delta_1/3)&(\eps_2,\delta_2)\\
\text{Non-interactive, even}&(\eps_1,\delta_1)&2\times(\eps_2/2,\delta_2/2)\\
\text{Alternating, either}&(\eps_1,\delta_1)&(\eps_2,\delta_2)\\
\text{Server 1 first}&3\times(\eps_1/3,\delta_1/3)&2\times(\eps_2/2,\delta_2/2)\\
\text{Server 2 first}&2\times(\eps_1/2,\delta_1/2)&3\times(\eps_2/3,\delta_2/3)\\
\text{One-step, full sample}&4\times(\eps_1/4,\delta_1/4)&3\times(\eps_2/3,\delta_2/3)
\end{array}
\]
The allocations in each row add up to the stated budget for each server. Disjoint blocks within an iterative procedure incur no further privacy cost. Each fitted method or tuning configuration is a separate mechanism; the collection of fits is not a single release at that same budget. Data-dependent responding queries are clipped after the first message has been frozen. The chosen clipping multipliers give these privacy guarantees, but may be smaller than the constants required by the uniform risk bounds. The simulations therefore evaluate these specific implementations, rather than directly verifying the risk theorems.

\subsection{Study grid and speaking-order comparisons}
\begin{figure}[htbp]
	\centering
	\includegraphics[width=\linewidth]
	{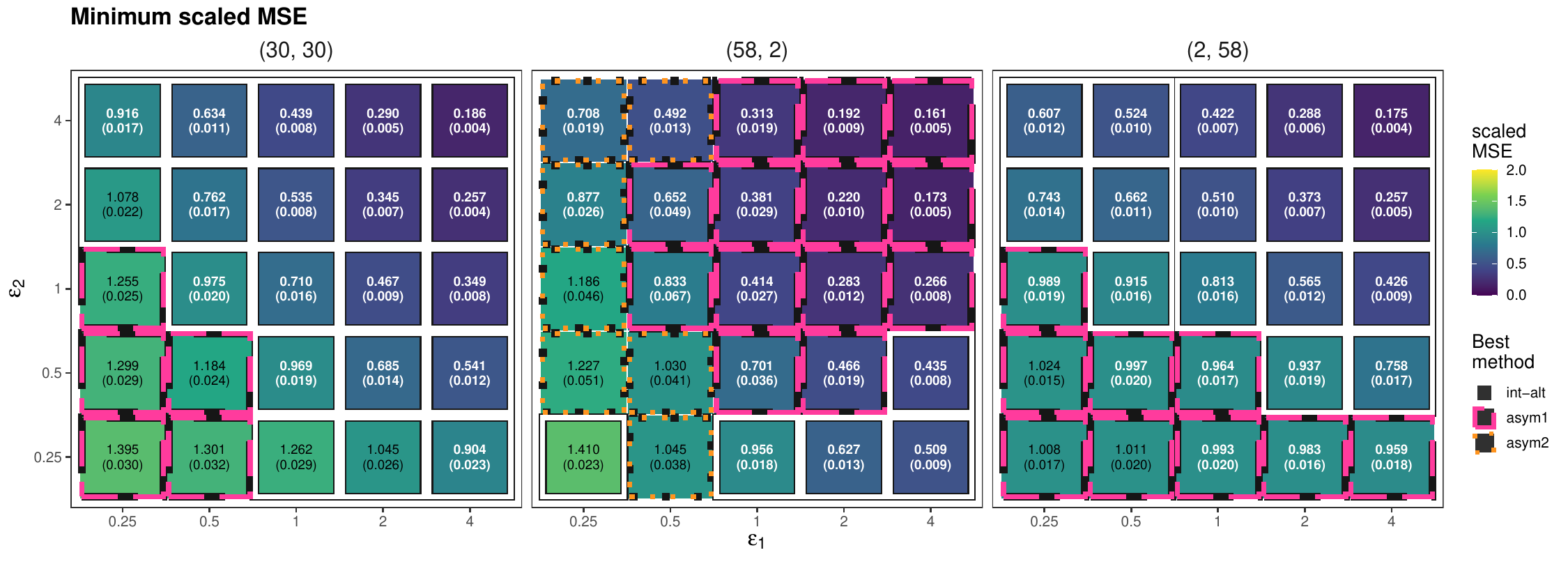}
	\caption{Scaled MSEs of the best estimator at different privacy budgets and sample size $n=20000$. All results are averaged over 50 replications.}
	\label{fig:best-interactive-appendix}
\end{figure}

\begin{figure}[htbp]
	\centering
	\includegraphics[width=\linewidth]
	{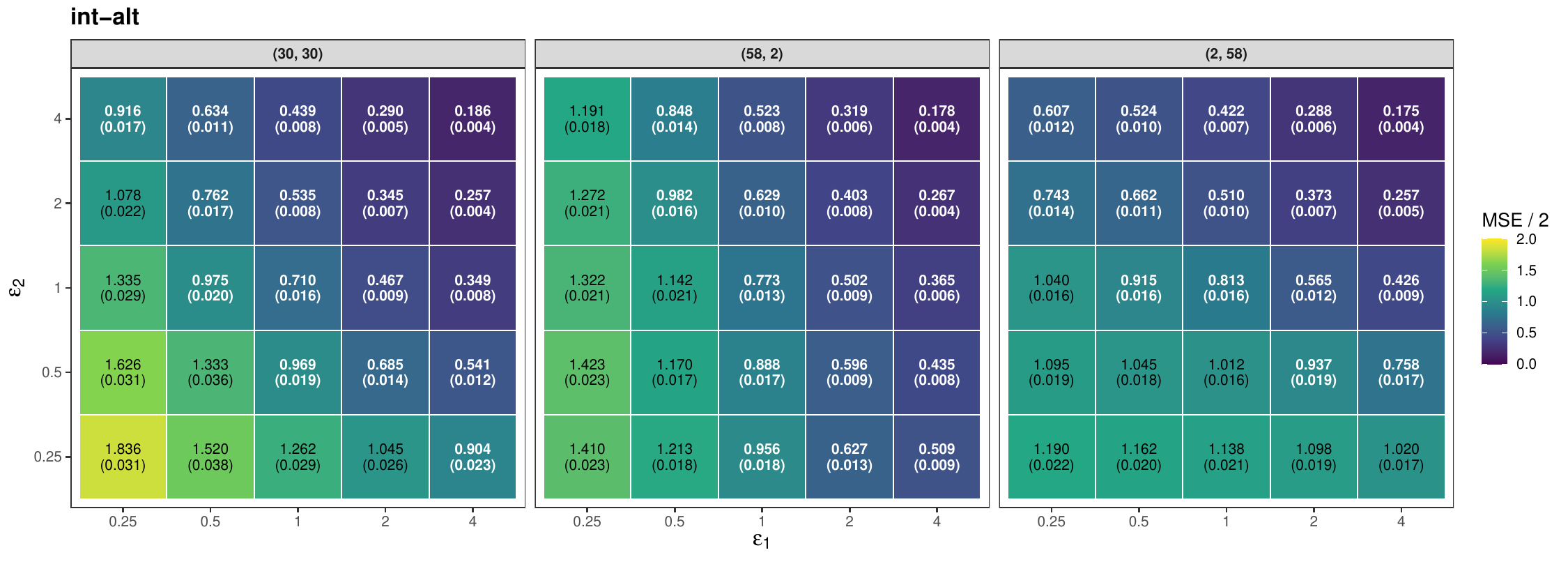}
	\caption{Scaled MSEs of the estimator from Algorithm~\ref{alg:lin-reg-gd} at different privacy budgets and sample size $n=20000$. All results are averaged over 50 replications.}
	\label{fig:simul-int-alt-vs-eps1-eps2}
\end{figure}

\begin{figure}[htbp]
	\centering
	\includegraphics[width=\linewidth]
	{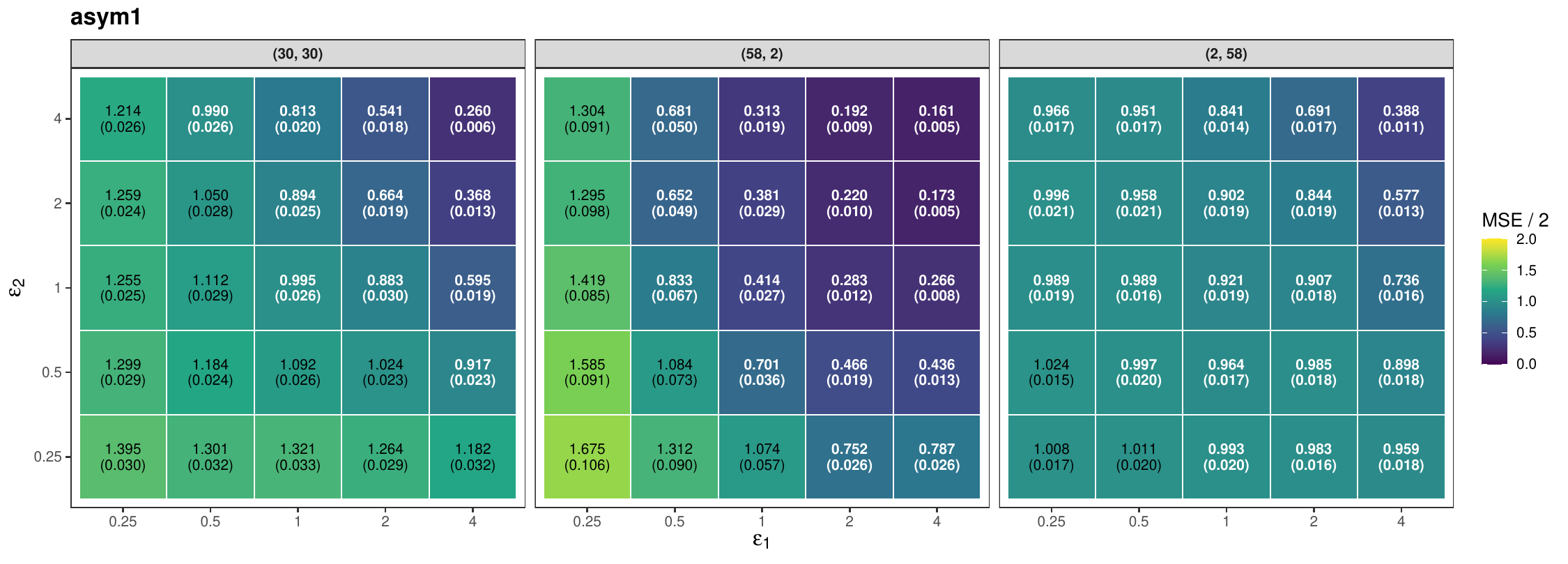}
	\caption{Scaled MSEs of the estimator from Algorithm~\ref{alg:lin-reg-gd-asym} at different privacy budgets and sample size $n=20000$. All results are averaged over 50 replications.}
	\label{fig:simul-asym1-vs-eps1-eps2}
\end{figure}

\begin{figure}[htbp]
	\centering
	\includegraphics[width=\linewidth]
	{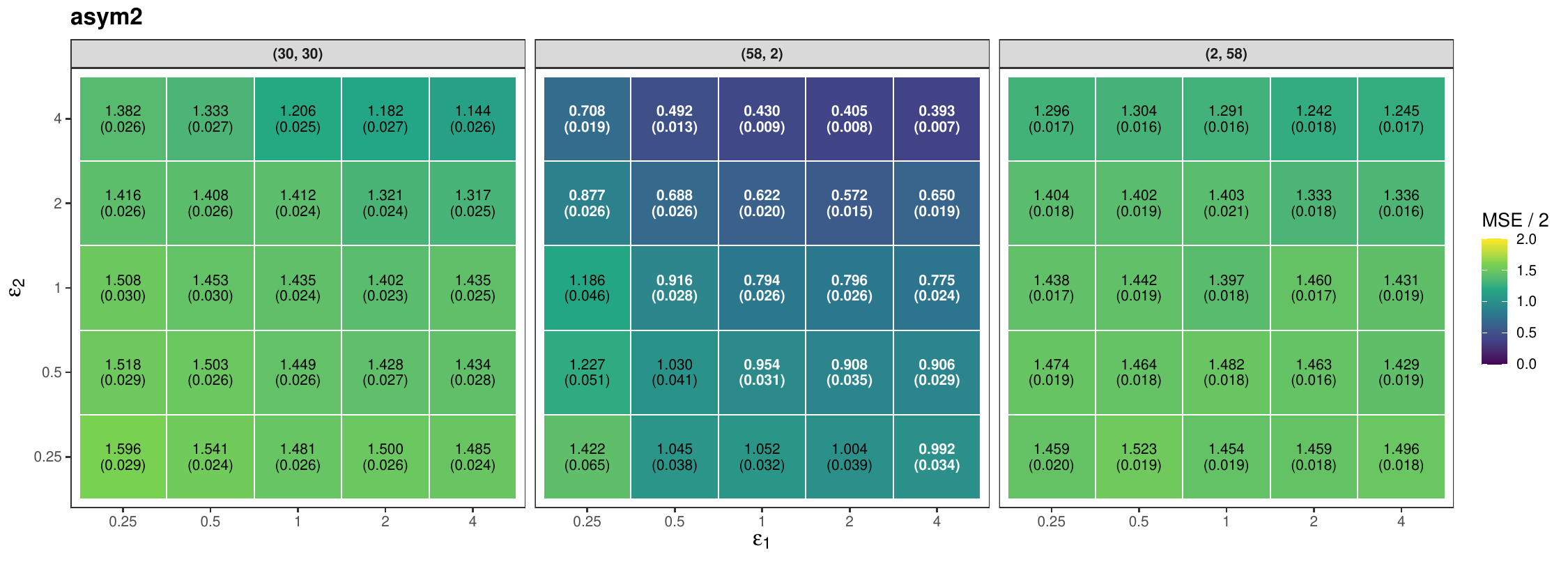}
	\caption{Scaled MSEs of the estimator from Algorithm~\ref{alg:lin-reg-gd-asym-2} at different privacy budgets and sample size $n=20000$. All results are averaged over 50 replications.}
	\label{fig:simul-asym2-vs-eps1-eps2}
\end{figure}

Scaled MSEs of the best, as well as each interactive algorithm across different privacy budgets, dimensions are given here keeping the sample size fixed at 20000. See Figures~\ref{fig:best-interactive-appendix}, \ref{fig:simul-int-alt-vs-eps1-eps2}, \ref{fig:simul-asym1-vs-eps1-eps2}, and \ref{fig:simul-asym2-vs-eps1-eps2}.

\subsection{Non-interactive Comparison: one-step moments versus directional updates}
This comparison examines the cost of recovering the full moment system
instead of only the directions needed for a gradient update. We first
specify the comparator and verify its privacy, then report the results.

\subsubsection{One-step moment estimator}\label{app:one-step}
	
The full-moment comparator estimates the complete system
$\nu=\Sigma\bbeta$ before inversion. Its unprojected estimate is
$\hat\Sigma^{-1}\hat\nu$, followed by projection onto a fixed ball.
Each server estimates its marginal covariance locally, and Server~1
also estimates $\nu_X=\E(XY)$. The cross moments
$\Sigma_{XZ}=\E(XZ^\top)$ and $\nu_Z=\E(ZY)$ use matched batches
of the aligned records.

For a scalar or vector pair $(A,B)$, the paired-batch construction
averages products of independently privatized clipped batch means,
multiplied by the batch size. The scalar--vector case estimates
$\nu_Z$; the vector--vector case estimates $\Sigma_{XZ}$.
The two servers use the same cross-covariance batches:
$m_{ZX}=m_{XZ}$ and $B_{zx}=B_{xz}=\lfloor n/m_{XZ}\rfloor$.
For outcome batches, $B_{zy}=\lfloor n/m_{ZY}\rfloor$.
Each vector--scalar or vector--vector product pairs means formed
from exactly the same row indices. Radial projections send zero to
zero; if the empirical covariance is singular, define the
comparator's output to be zero.
The explicit transcripts below and
Algorithm~\ref{alg:lin-reg-gd-non-int-one-step} specify the moment
estimates and final regression fit.
Lemma~\ref{lem:sigmaxz-est-bound} specifies the local covariance queries. The estimator serves only as a comparator for the directional
procedures, not as an additional minimax-optimal construction.

	The two transcripts use the analytic Gaussian multiplier
$\kappa(\eps,\delta)$ in~\eqref{eq:analytic-gaussian-multiplier}.
Server~2 forms $S^{(z)(1)}$ and $S^{(z)(2)}$ from the same observations
under different matched batchings; their budgets must therefore be composed.
	\begin{enumerate}
		\item Server 1 shares the $(\eps_1/4,\delta_1/4)$-differentially private covariance estimator $\hat{\Sigma}_{XX}$ and
		\begin{align*}\label{eq:def-transcripts-one-step-server-1}
		S^{(y)}=&~
		\sqrt{m_{ZY}}\left(
		\bar{Y}_{1}+w_{ZY,1}\,\ldots \,
		\bar{Y}_{B_{zy}}+w_{ZY,B_{zy}}
		\right)
		\\
		w_{ZY,i}\stackrel{iid}{\sim}& \mathcal{N}\left(0,\frac{4R_y^2(\kappa(\eps_1/4,\delta_1/4))^2}{m^2_{ZY}}\right)
		\\
		S^{(x)}=&~
		\sqrt{m_{XZ}}\left(
		\bar{X}_{1}+\bw_{XZ,1}\,\ldots \,
		\bar{X}_{B_{xz}}+\bw_{XZ,B_{xz}}
		\right)
		\\
		\bw_{XZ,i}\stackrel{iid}{\sim} &
		\mathcal{N}\left(0,
		\frac{4d_XR_x^2(\kappa(\eps_1/4,\delta_1/4))^2}{m^2_{XZ}}\II_{d_X}
		\right),
		\numberthis
		\end{align*}
		where $\bar Y_i$ and $\bar X_i$ are means of observations clipped
coordinatewise at $R_y$ and $R_x$, respectively, before averaging.
		
		\item Server 2 shares the $(\eps_2/3,\delta_2/3)$-differentially private covariance estimator $\hat{\Sigma}_{ZZ}$ and
		\begin{align*}\label{eq:def-transcripts-one-step-server-2}
		S^{(z)(1)}=&~\sqrt{m_{ZY}}\left(
		\bar{Z}_{1}+\bw_{ZY,1}\,\ldots \,
		\bar{Z}_{B_{zy}}+\bw_{ZY,B_{zy}}
		\right)
		\\
		\bw_{ZY,i}\stackrel{iid}{\sim} &
		\mathcal{N}\left(0,
		\frac{4d_ZR_z^2(\kappa(\eps_2/3,\delta_2/3))^2}{m^2_{ZY}}\II_{d_Z}
		\right)
		\\
		S^{(z)(2)}=&~
		\sqrt{m_{XZ}}\left(
		\bar{Z}_{1}+\bw_{ZX,1}\,\ldots \,
		\bar{Z}_{B_{zx}}+\bw_{ZX,B_{zx}}
		\right)
		\\
		\bw_{ZX,i}\stackrel{iid}{\sim} &
		\mathcal{N}\left(0,
		\frac{4d_ZR_z^2(\kappa(\eps_2/3,\delta_2/3))^2}{m^2_{ZX}}\II_{d_Z}
		\right)
		\numberthis
		\end{align*}
		where each $\bar Z_i$ is a mean of observations clipped
coordinatewise at $R_z$ before averaging, using the indicated batching.
	\end{enumerate}

	\begin{algorithm}[H]
		\caption{Non-interactive one-step moment estimator}\label{alg:lin-reg-gd-non-int-one-step}
		\begin{algorithmic}[1]
			\State \textbf{Input}: vertically split data $\mathcal D_n$, budgets $(\eps_1,\delta_1)$ and $(\eps_2,\delta_2)$, and public clipping radii, batch sizes, and projection radius.
			
			\State \textbf{Server 1} shares $S^{(x)}$, $S^{(y)}$, $\hat{\Sigma}_{XX}$ as defined in \eqref{eq:def-transcripts-one-step-server-1} and
			\[
			\hat{\bnu}_{X}=\frac{1}{n}
			\sum_{j=1}^{n}\Pi_{R_{x,y}}(X_jY_j)
			+\bw_{\nu_X},
			\quad
			\text{where}
			\quad\bw_{\nu_X}\sim \mathcal{N}\left(\mathbf{0},4d_X\left(\frac{R_{x,y}\kappa(\eps_1/4,\delta_1/4)}{n}\right)^2\II_{d_X}\right).
			\]
			\State \textbf{Server 2} shares $S^{(z)(1)}$, $S^{(z)(2)}$, $\hat{\Sigma}_{ZZ}$ as defined in \eqref{eq:def-transcripts-one-step-server-2}.
			\State Compute
			\[
			\hat{\bnu}_{Z}=\frac{1}{B_{zy}}
			\sum_{j=1}^{B_{zy}}(S^{(z)(1)})_j\left(S^{(y)}\right)_j
			\]
			\State Compute 
			\[
			\hat{\Sigma}_{XZ}=\frac{1}{B_{xz}}
			\sum_{j=1}^{B_{xz}}(S^{(x)})_j\left(S^{(z)(2)}\right)_j^{\top}
			\]
			\State Solve for $\hat{\bbeta}_X$, $\hat{\bbeta}_Z$ from:
			\[
			\begin{pmatrix}
			\hat{\Sigma}_{XX} &\hat{\Sigma}_{XZ}\\
			\hat{\Sigma}_{XZ}^{\top} &\hat{\Sigma}_{ZZ}
			\end{pmatrix}
			\begin{pmatrix}
			\hat{\bbeta}_X\\ \hat{\bbeta}_Z
			\end{pmatrix}
			=\begin{pmatrix}
			\hat{\bnu}_{X} \\ \hat{\bnu}_{Z}
			\end{pmatrix}.
			\]

			\State \textbf{Output}: $\hat{\bbeta}^{\rm (NI\text{--}\,one)}:=
			\left(
			\frac{C_p}{\sqrt{\|\hat{\bbeta}_X\|^2+\|\hat{\bbeta}_Z\|^2}}\wedge 1
			\right)
			\begin{pmatrix}
			\hat{\bbeta}_X\\ \hat{\bbeta}_Z
			\end{pmatrix}
			$.
		\end{algorithmic}
	\end{algorithm}
	
\paragraph{Tuning and privacy.}
The radii, batch sizes, and projection radius are public inputs; the
values used in the synthetic comparison are specified in
Appendix~\ref{app:synthetic-tuning}. The following accounting verifies
privacy for these inputs. We do not need a separate risk theorem for
this benchmark to establish the paper's minimax results.

\begin{proof}[Privacy of the one-step comparator]
We check each server's complete release, including components that
reuse the same records.
\paragraph{Non-interactive structure and post-processing.} Algorithm~\ref{alg:lin-reg-gd-non-int-one-step} is a one-round protocol, so $K=1$, the past transcript $\Pi_{<1}$ is empty, and there is no shared randomness on which to condition. Definition~\ref{def:ni-two-server-dp} therefore reduces to two separate statements: the mechanism
	\[
	M_1 \;:\; (Y,X) \;\longmapsto\; \Pi_1 = \bigl(S^{(x)},\, S^{(y)},\, \wh\Sigma_{XX},\, \wh\nu_X\bigr)
	\]
	must be $(\eps_1,\delta_1)$-DP with respect to replacing one sample $(Y_i,X_i)$,
	and
	\[
	M_2 \;:\; Z \;\longmapsto\; \Pi_2 = \bigl(S^{(z)(1)},\, S^{(z)(2)},\, \wh\Sigma_{ZZ}\bigr)
	\]
	must be $(\eps_2,\delta_2)$-DP with respect to replacing one sample $Z_i$. Since $M_1$ reads only $(Y,X)$ and $M_2$ reads only $Z$, the non-interactive message structure required by Definition~\ref{def:ni-two-server} holds by construction. Steps~4--7 of Algorithm~\ref{alg:lin-reg-gd-non-int-one-step} are	deterministic functions of $(\Pi_1,\Pi_2)$ and are covered by post-processing, so
	they carry no additional privacy cost. The Gaussian calibration used
here is derived directly in Appendix~\ref{app:upper-moments}. 
	
	\paragraph{Server 1.} Each of the four components of $\Pi_1$ is released at level $(\eps_1/4,\ \delta_1/4)$. For $S^{(y)}$, the batches $B_1,\dots,B_{B_{zy}}$ are disjoint, so replacing a single sample perturbs exactly one batch mean $\bar Y_i$ and leaves the others
	untouched; this is what prevents the sensitivity from growing with the number of batches. As $Y$ is winsorized at $R_y$, the two clipped values lie in $[-R_y,R_y]$ and
	\[
	\Delta_2\bigl(\bar Y_1,\dots,\bar Y_{B_{zy}}\bigr) \;\le\; \frac{2R_y}{m_{ZY}},
	\]
	attained when the replacement moves the clipped response from $+R_y$ to $-R_y$.	The factor $\sqrt{m_{ZY}}$ appearing in~\eqref{eq:def-transcripts-one-step-server-1} is applied after the noise is added and is post-processing. With $\delta = \delta_1/4$ 
    
    the variance displayed in~\eqref{eq:def-transcripts-one-step-server-1} is admissible since
	\[
	\sigma_{ZY}^2 \;=\; \frac{4R_y^2(\kappa(\eps_1/4,\delta_1/4))^2}{m_{ZY}^2\,}.
	\]
	
	For $S^{(x)}$ the argument is identical except that $X$ is clipped
	coordinatewise at $R_x$, so each clipped covariate lies in a box of side $2R_x$
	and $\Delta_2 \le 2\sqrt{d_X}R_x/m_{XZ}$, giving
	\[
	\sigma_{XZ}^2 \;=\; \frac{4 d_X R_x^2(\kappa(\eps_1/4,\delta_1/4))^2}{m_{XZ}^2}.
	\]
	For $\wh\nu_X$, each summand $\Pi_{R_{x,y}}(X_jY_j)$ has Euclidean norm at most
	$\sqrt{d_X}R_{x,y}$, so averaging over all $n$ samples gives
	$\Delta_2 \le 2\sqrt{d_X}R_{x,y}/n$ and
	\[
	\sigma_{\nu_X}^2 \;=\; \frac{4 d_X R_{x,y}^2(\kappa(\eps_1/4,\delta_1/4))^2}{n^2}.
	\]
	Finally, the covariance query in Lemma~\ref{lem:sigmaxz-est-bound},
at $N=n$, is $(\eps_1/4,\delta_1/4)$-DP. The four mechanisms are evaluated on the same $n$ observations, so their outputs must be composed rather than combined in non-interactive. Basic composition yields
	\(	4 \times (\eps_1/4,\ \delta_1/4) \;=\; (\eps_1,\ \delta_1),
	\)
	which is the first requirement of Definition~\ref{def:ni-two-server-dp}.
	
	\paragraph{Server 2.} The three components of $\Pi_2$ are released at level $(\eps_2/3,\ \delta_2/3)$. The point worth emphasizing is that $S^{(z)(1)}$ and $S^{(z)(2)}$ are formed from the \emph{same} observations $Z_1,\dots,Z_n$ under two different batchings, of sizes $m_{ZY}$ and $m_{ZX}$ respectively. Parallel composition therefore applies within each transcript, across its own disjoint	batches, but not across the two transcripts; this is precisely why the budget is
	divided three ways rather than used in full for each release. Within either transcript, replacing one sample perturbs a single batch mean of the	coordinatewise-clipped $Z$, so $\Delta_2 \le 2\sqrt{d_Z}R_z/m$ with $m \in	\{m_{ZY}, m_{ZX}\}$. Thus the variances
	\[
	\sigma_{ZY}^2 \;=\; \frac{4 d_Z R_z^2(\kappa(\eps_2/3,\delta_2/3))^2}{m_{ZY}^2},
	\qquad
	\sigma_{ZX}^2 \;=\; \frac{4 d_Z R_z^2(\kappa(\eps_2/3,\delta_2/3))^2}{m_{ZX}^2}
	\]
	suffice, and $\wh\Sigma_{ZZ}$ is again taken as an $(\eps_2/3,\delta_2/3)$-DP covariance estimator. Basic composition gives $3\times(\eps_2/3,\delta_2/3) = (\eps_2,\delta_2)$, which is the second requirement of Definition~\ref{def:ni-two-server-dp}.
\end{proof}

\subsubsection{Numerical comparison}
\begin{figure}[htbp]
	\centering
	\begin{subfigure}[htbp]{0.48\textwidth}
		\centering
		\includegraphics[width=\linewidth]
		{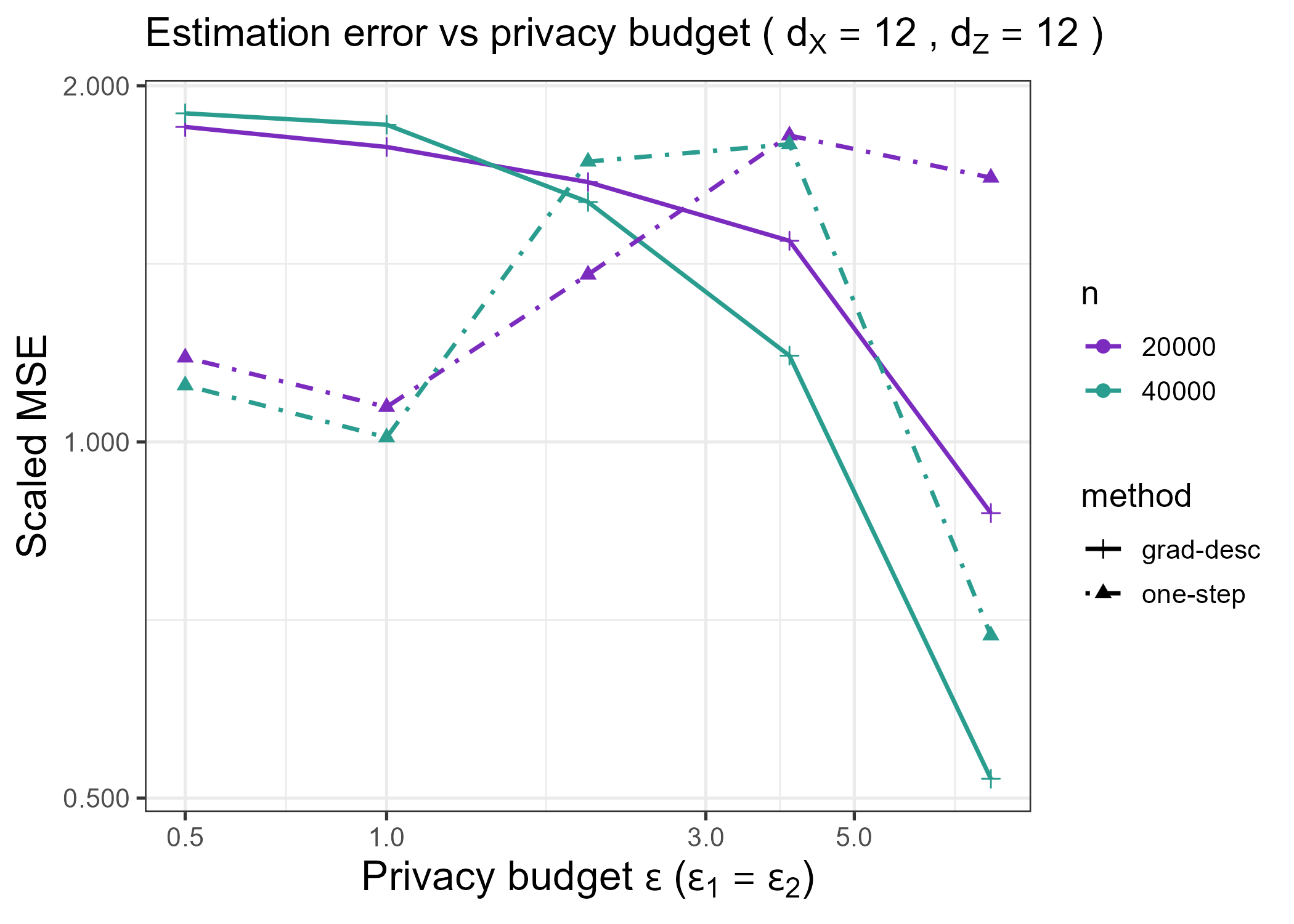}
		\caption{Mean squared errors against a common privacy budget $\varepsilon$ for various sample sizes $n$.}
		\label{fig:ni-comp-mse-vs-eps}
	\end{subfigure}\hfill
	\begin{subfigure}[htbp]{0.48\textwidth}
		\centering
		\includegraphics[width=\linewidth]
		{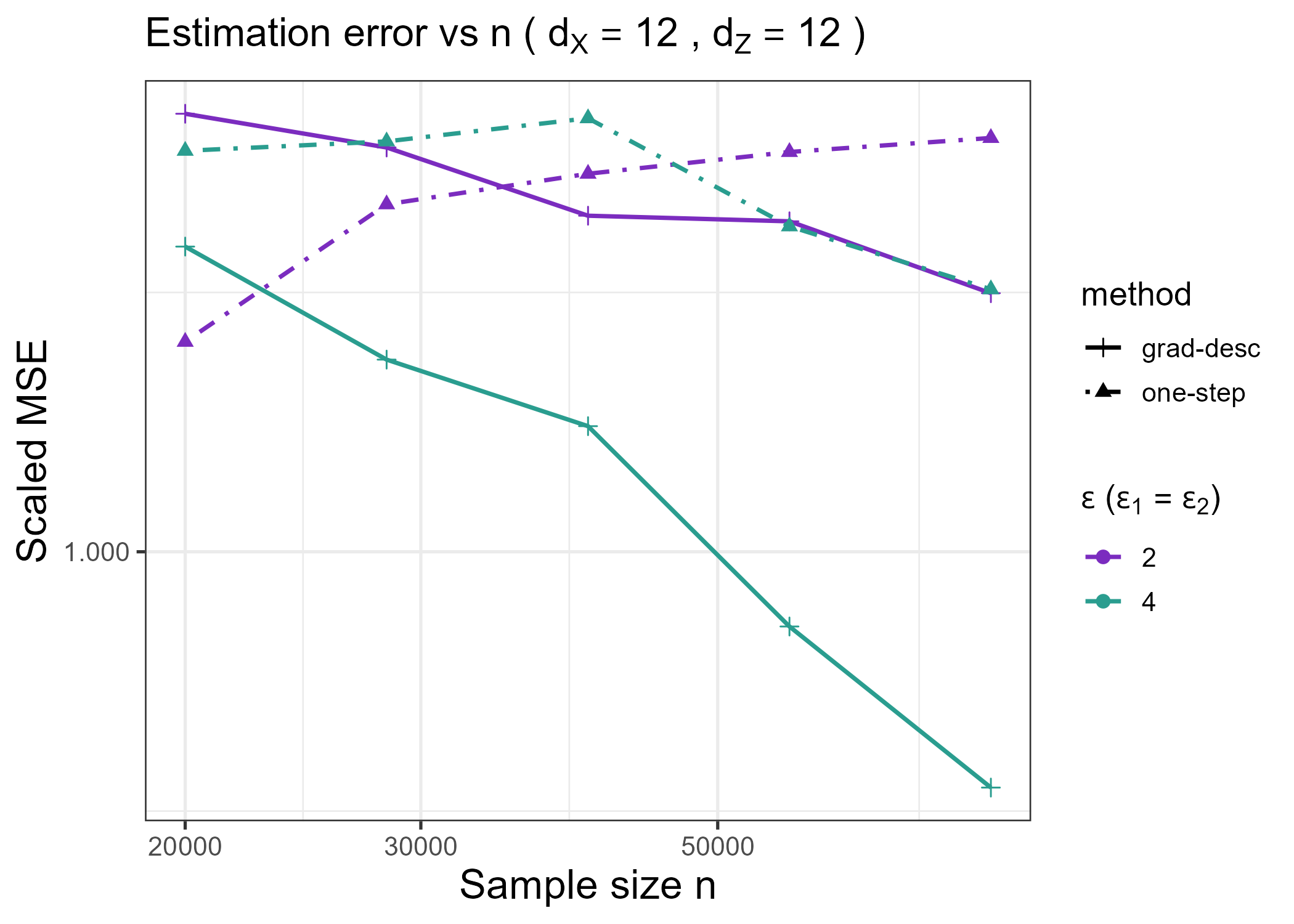}
		\caption{Mean squared errors against sample sizes for various values of the common privacy budget $\varepsilon$.}
		\label{fig:ni-comp-mse-vs-n}
	\end{subfigure}
	\caption{Mean squared errors under equal privacy budgets for different privacy mechanisms. Both X and Y axes use logarithmic scales.}
	\label{fig:one-step-comparison}
\end{figure}

Figure~\ref{fig:one-step-comparison} compares the two implemented
non-interactive procedures. 


\FloatBarrier
\subsection{Iteration count and step size}
\begin{figure}[htbp]
\centering
\includegraphics[width=\linewidth]{
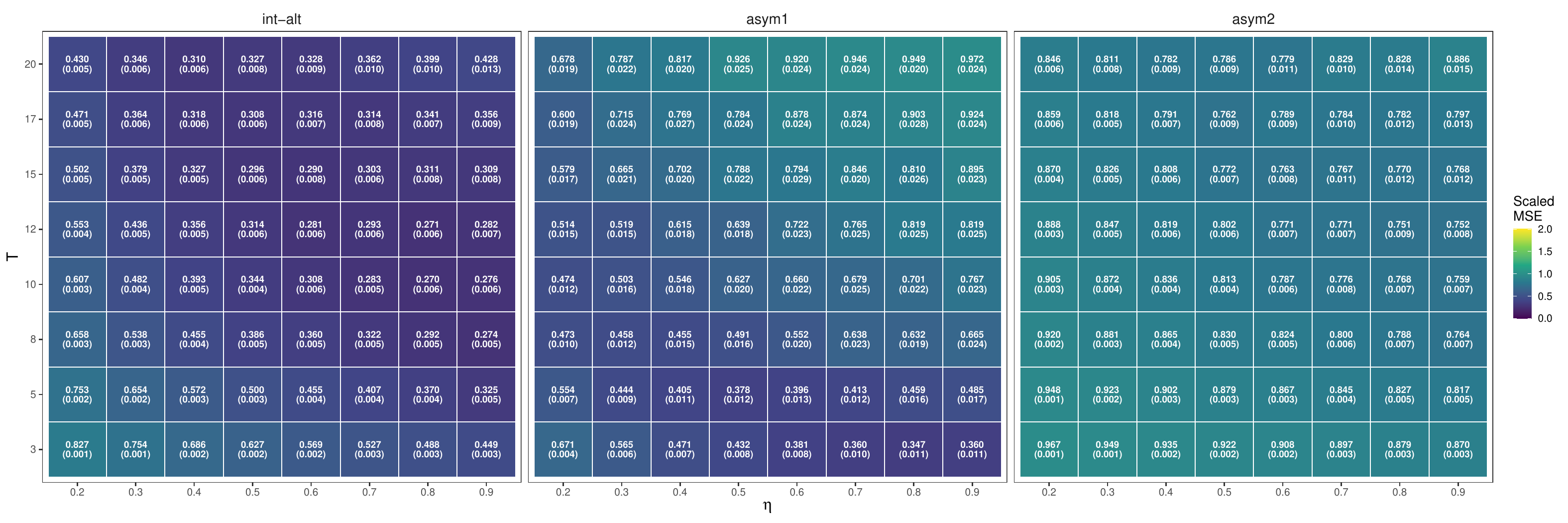
}
\caption{Sensitivity of the three interactive procedures to iteration count and step size. Each cell is mean scaled error (Monte Carlo standard error)
over 50 data-and-noise replications. All three panels use the same color
scale. The zero-estimator error is one.}
\label{fig:iteration-sensitivity}
\end{figure}

Figure~\ref{fig:iteration-sensitivity} varies
$T\in\{3,5,8,10,12,15,17,20\}$ and $\eta\in\{0.2,0.3,0.4,0.5,0.6,0.7,0.8,0.9\}$ at $n=30000$, $d_X=d_Z=20$, $\rho=0.25$, $\eps_1=\eps_2=2$, and the three different interactive methods given in Algorithms~\ref{alg:lin-reg-gd}, \ref{alg:lin-reg-gd-asym}, and \ref{alg:lin-reg-gd-asym-2}. Each panel uses 50 independent
datasets shared across its configurations, with separate mechanism
noise streams. These datasets are independent of the equal-budget study.
The initialization is the one specified above: at the first iteration,
both first messages are zero in Algorithm~\ref{alg:lin-reg-gd}. More iterations reduce optimization error but leave fewer records in each fresh block, increasing privatization noise. A default choice of $(T,\eta)=(10,0.5)$ is therefore not uniformly best. These
diagnostics do not select a tuning parameter from confidential data;
such selection would require its own privacy analysis.


\section{NHANES Implementation and Diagnostics}
\label{app:nhanes-implementation}

This appendix records the implementation choices underlying
Section~\ref{sec:nhanes-application}. The reported application uses the
alternating-order sample-splitting procedure of
Algorithm~\ref{alg:lin-reg-gd} with participant-level
Euclidean gradient clipping and exact Gaussian calibration. The message schedule and calibration below specify the procedure used in Figure~\ref{fig:nhanes-application}.

\subsection{Cohort, vertical partition, and preprocessing}

\paragraph{Cohort construction.}
We merge the 2017--March 2020 pre-pandemic demographic, questionnaire,
examination, and laboratory files by the NHANES participant identifier.
Average systolic blood pressure is the mean of the available first three
systolic readings. We retain adults aged at least 20 years with at least
one valid systolic reading and exclude participants recorded as pregnant.
This leaves 7,572 observations. A reproducible random split with seed 42
allocates 60\% to training, 20\% to validation, and 20\% to testing,
giving sample sizes 4,543, 1,514, and 1,515.

\paragraph{Variables.}
The label-holding MEC party has the response and eight predictors:
body-mass index, waist circumference, pulse, total cholesterol, HDL
cholesterol, triglycerides, glycated hemoglobin, and creatinine. The
Interview party has age and age squared, income-to-poverty ratio,
physical-activity and blood-pressure-medication indicators, and encoded
sex, race/ethnicity, education, smoking, and alcohol-use categories.
After reference-level dummy encoding, the Interview block has 20 columns.
The resulting dimensions are $d_X=8$ and $d_Z=20$.

\paragraph{Missingness and scaling.}
All preprocessing parameters are estimated using only the training split.
Continuous variables are median-imputed, categorical variables are
mode-imputed, and missing binary indicators are set to zero. Continuous
variables are standardized and categorical variables are dummy encoded.
Before the private optimization, all 28 encoded predictors are recentered
and rescaled using training means and standard deviations. The two
covariate blocks are then clipped rowwise in Euclidean norm, and the
centered response is clipped in absolute value. The fixed radii used in
the reported experiment are
\[
 R_X^{\rm row}=6.1462,\qquad R_Z^{\rm row}=6.6337,\qquad
 R_Y=59.4653.
\]
The coefficient iterates are projected onto Euclidean balls of radii
$4.1051$ for $\bbeta_X$ and $8.8081$ for $\bbeta_Z$.

\paragraph{Preprocessing and privacy scope.}
The public-data benchmark merges the NHANES files and performs
imputation, scaling, encoding, and selection of clipping constants without
privacy protection. These operations are separable by server in a distributed
deployment, but their estimation is not covered by the reported privacy
budgets. For any \emph{fixed} preprocessing map and hyperparameter choice,
the Gaussian releases below have the stated $(\eps_1,\delta_1)$ and
$(\eps_2,\delta_2)$ guarantees for their respective server inputs. The
data-dependent selection among these mechanisms is not covered by that
fixed-choice guarantee. Conditioning on a choice selected from the same
private data is not, by itself, a differential-privacy argument. The complete
benchmark must not be described as an end-to-end private pipeline.

\subsection{Private algorithm and noise calibration}

For $T$ iterations, the training sample is randomly divided into $2T$
disjoint blocks of size
\[
 m=\left\lfloor\frac{n_{\rm train}}{2T}\right\rfloor.
\]
The $X$ update uses block $J_{2t+1}$ and the $Z$ update uses block $J_{2t+2}$. Both updates are evaluated at the coefficient pair $(\bbeta_{X,t},\bbeta_{Z,t})$ fixed at the start of iteration $t$. The implementation prepares scalar messages for the next iteration in advance. After computing $\bbeta_{X,t+1}$, the MEC server prepares the scalar residual message for $J_{2t+4}$ using $\bbeta_{X,t+1}$. After computing
$\bbeta_{Z,t+1}$, the Interview server prepares the scalar projection message for $J_{2t+3}$ using $\bbeta_{Z,t+1}$. These are precisely the coefficients required by the two blocks in iteration $t+1$. Messages are prepared only when another iteration remains, and the messages on $J_1$ and
$J_2$ are initialized to zero.

Preparing these messages in advance changes only their timing: no intervening coefficient update uses them before their assigned blocks. For fixed blocks, clipping rules, normalization, and Gaussian draws, this schedule therefore produces the same coefficient iterates as preparing each
scalar message immediately before the response on its assigned block. Disjoint splitting ensures that a participant contributes to at most one private release at each server, so the full corresponding server budget is available for that release by parallel composition.

Let $G_X,G_Z$ denote participant-gradient clipping radii and let
$M_{XY},M_Z$ denote scalar-message clipping radii. Each participant
gradient is projected onto the corresponding Euclidean ball. Under
replacement adjacency, the sensitivities of the two coefficient updates
are therefore $2\eta G_X/m$ and $2\eta G_Z/m$, with no additional
dimension factor. A released block of scalar messages is treated as one
vector: replacing one participant changes one coordinate, giving
sensitivities $2M_{XY}$ and $2M_Z$.

Following \citet{balle2018improving}, let $\kappa(\eps,\delta)$ denote
the analytic Gaussian noise multiplier, defined as the positive solution of
\[
 \delta=
 \Phi\!\left(\frac{1}{2\kappa}-\eps\kappa\right)
 -e^{\eps}\Phi\!\left(-\frac{1}{2\kappa}-\eps\kappa\right).
\]
The implementation uses coordinatewise Gaussian standard deviations
\begin{align*}
 \sigma_{G_X}
 &=
 \frac{2\eta G_X}{m}\kappa(\eps_1,\delta_1),
 &
 \sigma_{G_Z}
 &=
 \frac{2\eta G_Z}{m}\kappa(\eps_2,\delta_2),\\
 \sigma_{M_{XY}}
 &=
 2M_{XY}\kappa(\eps_1,\delta_1),
 &
 \sigma_{M_Z}
 &=
 2M_Z\kappa(\eps_2,\delta_2).
\end{align*}
We set $\delta_1=\delta_2=10^{-5}$. This is a practical adaptation of
the paper's coordinatewise truncation formulas: the delayed communication
schedule is unchanged, while the noise is calibrated to the Euclidean
replacement sensitivities actually used in the NHANES code.  The displayed
calibration therefore establishes the claimed guarantee for each fixed-choice
message mechanism, subject to the disjoint-block ledger described above; it
does not account for the data-dependent selection described next.

\subsection{Validation tuning and final evaluation}

Hyperparameters are selected separately for every one of the 25 cells in
$(\eps_1,\eps_2)\in\{0.5,1,2,4,8\}^2$. The nominal step size is
$\eta_0=0.1485$. The search sets are
\begin{align*}
 T&\in\{2,3,5,8,10,15\},\\
 \eta/\eta_0&\in
 \{0.0625,0.125,0.25,0.5,1,1.5,2,3,4,5,6\},\\
 G_X/170.5659,\;G_Z/252.8759
 &\in\{0.03125,0.0625,0.125,0.25,0.5,1,2,4,8,16\},\\
 M_{XY}/54.5876,\;M_Z/18.9608
 &\in\{0.00390625,0.0078125,0.015625,0.03125,
 0.0625,0.125,0.25,0.5,1,2\}.
\end{align*}
We use a staged search to keep the computation manageable:
\begin{enumerate}[(i)]
 \item jointly select $(T,\eta)$ at the anchor clipping radii;
 \item select the Cartesian pair of gradient-radius multipliers;
 \item select the Cartesian pair of message-radius multipliers; and
 \item refine $(T,\eta)$ holding the selected clipping radii fixed.
\end{enumerate}
Every candidate is scored by mean validation $R^2$ over 10 common-seed
privacy draws. Candidate scores and cell-specific selections are
computed non-privately from the prepared validation data.  This choice is
deliberate: the experiment isolates the effect of asymmetric privacy budgets
on tuned estimators, while private hyperparameter selection in the vertical
setting is left for future work.
The held-out test outcomes are not used at any tuning stage. After
selection, each cell is rerun using 50 fresh seeds and the reported test
summaries are computed from those runs. Test evaluation is likewise an
offline, non-private benchmarking step rather than part of a deployed
private protocol. The full-grid experiment comprises 83,000 validation
fits and 1,250 final fits.

\paragraph{Scope of uncertainty.}
The 50 final fits vary the training-block assignments and Gaussian
privacy noise while keeping the train--validation--test split,
preprocessing, and selected tuning parameters fixed. Their
empirical quantiles describe variability from these two sources
of algorithmic randomness. They do not account for sampling
variation, cohort selection, estimation of preprocessing
parameters, or the choice of train--validation--test split, and
are not population confidence intervals.

\paragraph{One-sided non-private profiles.}
For the coefficient-error profiles, ``YX nonprivate'' sets
$(\eps_1,\eps_2)=(\infty,\eps)$ by turning off only the MEC gradient and
message noise; ``Z nonprivate'' analogously sets
$(\eps_1,\eps_2)=(\eps,\infty)$. Sample splitting, clipping, projection,
and noise from the finite-budget server remain unchanged. These 10 cells
are tuned separately. Because increasing a non-private server's clipping
radius does not increase its privacy noise, the profile search extends
the gradient multipliers to $\{16,32\}$ and the message multipliers to
$\{4,8\}$. It uses 39,700 validation fits and 500 fresh final fits.

\paragraph{Selected ranges and boundary checks.}
Across the 25 fully private cells, validation selects $T$ between 2 and
10 and step multipliers between $0.0625$ and $6$. Selected gradient
multipliers range from $0.25$ to $1$ for $X$ and from $0.125$ to $1$ for
$Z$; message multipliers range from $0.125$ to $0.5$ for $XY$ and from
$0.00390625$ to $0.25$ for $Z$. In the one-sided controls, selected $T$
ranges from 2 to 8 and step multipliers from 1 to 3. Their selected
gradient multiplier ranges are $0.25$--$4$ for $X$ and $0.5$--$2$ for
$Z$.

Every selected clipping-grid boundary was evaluated one further step
outward with common privacy seeds. The largest resulting improvement in
mean validation $R^2$ was $1.3\times10^{-5}$, well below the prespecified
$0.001$ tolerance. The two selected step-size boundaries were also
probed: moving from multipliers $0.0625$ to $0.03125$ and from $6$ to $8$
reduced mean validation $R^2$ by $0.0069$ and $0.0112$, respectively.
Thus the very small selected $Z$-message radii represent a substantive
low-message regime rather than an unresolved search boundary.

\subsection{Matched fits and fixed-tuning noise comparisons}
\label{app:nhanes-matched}
	The comparison in Table~\ref{tab:nhanes-matched} uses the same prepared training, validation, and test sets. Each joint fit divides training records into $2T$ fresh blocks and fixes the coefficient pair at the start of each iteration. The interactive fit uses the two scalar and gradient releases described above. In the parallel fit, the server updating its own coefficient releases a local gradient and an array of vector batch means, each at half its budget. The other server sends the matching private scalar batch means at its full budget. The vector mean uses Euclidean clipping, with sensitivity $2R/m$ for a batch of size $m$. Scalar clipping at $M$ gives sensitivity $2M/m$. Multiplying the private means and averaging is post-processing. The paired-moment contribution may be shrunk by a fixed multiplier, selected on validation. The examination-only fit randomly partitions all training records into $T$ disjoint blocks of sizes that differ by at most one. It clips each participant's gradient in Euclidean norm and normalizes each update by its own block size. On a block of size $m$, the sensitivity of the coefficient update is $2\eta G_X/m$. Each block uses the full Server~1 budget. Since each participant contributes to one block, the full transcript has the same budget by parallel composition. Server~2 sends no messages. The examination-only projection radius is $13.1746$.
	
	Each method selects $T\in\{2,3,5,8\}$, step size in $\{0.01,0.025,0.05,0.15,0.3,0.6\}$, and a common scale in $\{0.25,0.5,1\}$ for the gradient and scalar clipping radii. The anchor gradient radii are $170.5659$ and $252.8759$. The anchor scalar radii are $54.5876/4$ and $18.9608/64$. For the parallel fit, the batch size is the rounded-up product of the two allocated Gaussian multipliers times a factor chosen from $\{1,4,12\}$, capped at the block size. Its paired-moment shrinkage is selected from $\{1/16,1/4,1\}$. Each configuration is scored by mean $R^2$ over ten validation seeds. We evaluate the selected settings on the fixed split in 50 runs, using shared seeds across methods for the training-block assignments and privacy-noise draws. The full-grid interactive fits in Figure~\ref{fig:nhanes-application} use the separate staged search described above.
	
	The fixed-tuning comparison uses the parameters selected for the fully private fits at equal budgets $1$, $2$, and $4$. The 50 runs vary both the block assignment and the Gaussian noise. Within each run the three fits have the same block assignment and share the Gaussian draws for all noises left active. The only intervention is setting the desired server's message and update noise to zero. Figure~\ref{fig:nhanes-application}(b) instead uses the separately tuned profiles.

\end{document}